\documentclass[11pt,reqno]{amsart}
\usepackage[T1]{fontenc}
\usepackage[letterpaper,textwidth=6.8in,textheight=9in,centering,headheight=15pt,headsep=.50in]{geometry}
\usepackage{mathtools,amssymb,mathrsfs,anyfontsize}

\usepackage[nopatch=footnote]{microtype}
\usepackage{enumitem,booktabs,needspace,xcolor}
\definecolor{ink}{RGB}{12,67,90}
\usepackage[unicode=true,bookmarksnumbered=true]{hyperref}
\usepackage{bookmark}
\bookmarksetup{open,openlevel=1}
\usepackage[nameinlink,noabbrev,capitalise]{cleveref}
\hypersetup{pdftitle={The fractional De Giorgi conjecture in dimension eight for s from one half up to one},
	pdfsubject={One-dimensional symmetry for monotone solutions of the fractional Allen-Cahn equation},
	pdfkeywords={De Giorgi conjecture, fractional Laplacian, Allen-Cahn equation, stable solutions}}
\setlist{topsep=4pt,itemsep=2pt,parsep=1pt,leftmargin=2em}
\allowdisplaybreaks[2]
\theoremstyle{plain}
\newtheorem{theorem}{Theorem}[section]
\newtheorem{proposition}{Proposition}[section]
\newtheorem{lemma}{Lemma}[section]
\newtheorem{corollary}{Corollary}[section]
\theoremstyle{definition}
\newtheorem{definition}{Definition}[section]
\crefname{theorem}{Theorem}{Theorems}
\crefname{proposition}{Proposition}{Propositions}
\crefname{lemma}{Lemma}{Lemmas}
\crefname{corollary}{Corollary}{Corollaries}
\crefname{definition}{Definition}{Definitions}
\numberwithin{equation}{section}
\newcommand{\R}{\mathbb R}
\newcommand{\Sph}{\mathbb S}
\title[The fractional De Giorgi conjecture in dimension eight]
{The fractional De Giorgi conjecture in dimension eight\\ for $1/2\leq s<1$}
\date{}

	\author[C. Gui]{Changfeng Gui}
	\address{Department of Mathematics, University of Macau, Taipa,
		Macau, China.}
	\email{changfenggui@um.edu.mo}
	
	\author[J. Jin]{Jiaming Jin}
	\address{School of Mathematics and Computer Sciences,
		Nanchang University, Nanchang, China.}
	\email{jinjiaming@ncu.edu.cn}

	\author[Q. Li]{Qinfeng Li}
	\address{School of Mathematics, Hunan University, Changsha, Hunan, China}
	\email{liqinfeng1989@gmail.com}

	\author[W. Xie]{Weihong Xie}
	\address{School of Mathematics and Statistics, HNP-LAMA, Central South University, Changsha, Hunan, China}
	\email{wh.xie@csu.edu.cn}

	\author[W. Yang]{Wen Yang}
	\address{Department of Mathematics, University of Macau, Taipa,
		Macau, China.}
	\email{wenyang@um.edu.mo}

	\author[M. Zhao]{Mingfeng Zhao}
	\address{School of Mathematics, Southwestern University of Finance
		and Economics, Chengdu, China.}
	\email{mingfengzhao@swufe.edu.cn}

\begin{document}
	\setlength{\parskip}{0.2cm}
	\begin{abstract}
		We prove that every bounded solution~$U$ of the fractional Allen--Cahn equation
		$(-\Delta)^{s} U = U - U^{3}$ in~$\R^{8}$ with $\partial_{x_{8}}U > 0$
		is one-dimensional when $1/2 \leq s < 1$. The proof relies on a~classification
		result in one lower dimension, which we also establish: every bounded stable
		solution of the equation in~$\R^{7}$ is either one of the constants~$\pm 1$
		or a~one-dimensional layer.
		
	\end{abstract}
	\maketitle
	\begingroup
	\setlength{\parskip}{0pt}
	\linespread{1.00}\selectfont
	\tableofcontents
	\endgroup

	\section{Introduction}\label{sec:1}
	\subsection{Main results}\label{subsec:1-1}
	The fractional De Giorgi conjecture asks whether every bounded solution~$U$
	of the fractional Allen--Cahn equation
	$(-\Delta)^{s} U = U - U^{3}$ in~$\R^{8}$
	with $\partial_{x_{8}}U > 0$ is necessarily one-dimensional.
	In this paper we answer this question affirmatively in the range
	$1/2 \leq s < 1$.
	
	Throughout the paper we write~$p = 2s$. We use the unitary Fourier
	transform with phase $e^{-iX \cdot \xi}$ and define the fractional
	Laplacian by
	\begin{equation*}
		\widehat{(-\Delta)^{s} \phi}(\xi) = \lvert \xi \rvert^{p} \widehat{\phi}(\xi),
		\qquad \xi \in \R^{n}.
	\end{equation*}
	Our first theorem states the result precisely.
	
	\begin{theorem}\label{thm:1-1}
		Let~$1/2 \leq s < 1$ and suppose that~$U$ is
		a~bounded entire classical solution of
		\begin{equation} \label{eqn:1-1}
			(-\Delta)^{s} U = U - U^{3} \quad \textnormal{in } \R^{8}, \qquad
			\partial_{x_{8}}U > 0 .
		\end{equation}
		Then there exist a~vector~$e \in \Sph^{7}$
		with~$e_{8} > 0$, a~number~$a \in \R$ and
		a~strictly increasing classical solution~$q:\R \to (-1, 1)$ of
		\begin{equation} \label{eqn:1-2}
			(-\partial_{t}^{2})^{s} q = q - q^{3}, \qquad q(0) = 0, \qquad
			\lim_{t \longrightarrow \pm \infty}q(t) = \pm 1
		\end{equation}
		such~that
		\begin{equation*}
			U(X) = q(e \cdot X - a) \qquad \textnormal{for all }X \in \R^{8}.
		\end{equation*}
	\end{theorem}
	
	Write $X = (x', t) \in \R^{7} \times \R$. Under the additional
	assumption that
	\begin{equation*}
		\lim_{t \longrightarrow -\infty}U(x', t) = -1 \qquad \textnormal{and} \qquad
		\lim_{t \longrightarrow +\infty}U(x', t) = 1 \qquad \textnormal{for all }x' \in \R^{7},
	\end{equation*}
	Savin proved~\textbf{\cref{thm:1-1}} in~\cite[Theorem~1.3]{Savin2018Nonlocal}
	for~$1/2 < s < 1$ and in~\cite[Theorem~1.3]{SavinHalf}
	for~$s = 1/2$. In~\textbf{\cref{thm:1-1}} we impose no restriction on
	the two limits.
	
	Since~$U$ is bounded and~$\partial_{t}U > 0$, the
	following two limits exist for~every~$x' \in \R^{7}$:
	\begin{equation*}
		v^{-}(x') = \lim_{t \longrightarrow -\infty}U(x', t) \qquad \textnormal{and} \qquad
		v^{+}(x') = \lim_{t \longrightarrow +\infty}U(x', t).
	\end{equation*}
	As we show in~\textbf{Section~\ref{sec:12}}, both $v^{-}$
	and~$v^{+}$ are stable~solutions of the~same equation in~$\R^{7}$. In
	dimensions up~to seven, this reduces the monotonicity problem to the
	classification of stable~solutions in one lower dimension, a~standard
	reduction (see, for example,~\cite[Remark~1.4]{GuiLi2020}). In~dimension
	eight we must also handle the case in which at~least one of~$v^{-}$
	and~$v^{+}$ is nonconstant.
	
	A~solution~$v$ in~$\R^{n}$ is \emph{stable} if
	\begin{equation} \label{eqn:1-3}
		\int_{\R^{n}} \lvert \xi \rvert^{p} \lvert \widehat{\phi}(\xi) \rvert^{2} \, d \xi
		\  \geq \ \int_{\R^{n}}(1 - 3v^{2}) \phi^{2} \, dX
		\qquad (\phi \in C_{c}^{\infty}(\R^{n}; \R)).
	\end{equation}
	We denote by~$Q_{v}(\phi)$ the difference between the two sides
	of~\eqref{eqn:1-3}.

	Our second theorem classifies bounded stable~solutions in~$\R^{7}$.
	
	\begin{theorem}\label{thm:1-2}
		Let~$1/2 \leq s < 1$ and let~$v$ be a~bounded
		stable classical solution of
		\begin{equation*}
			(-\Delta)^{s} v = v - v^{3} \quad \textnormal{in } \R^{7} .
		\end{equation*}
		Then either~$v \equiv -1$, $v \equiv 1$, or there
		exist $\nu \in \Sph^{6}$ and~$a \in \R$ such~that
		\begin{equation*}
			v(x) = q(\nu \cdot x - a) \qquad \textnormal{for all } x \in \R^{7},
		\end{equation*}
		where~$q$ is the increasing solution of~\eqref{eqn:1-2}.
	\end{theorem}
	
	We refer to~$-1$ and~$1$ as the two wells. By
	a~layer we mean a~solution of the form~$q(e \cdot X - a)$,
	where~$\lvert e \rvert = 1$ and~$q$ is
	as~in~\textbf{\cref{thm:1-1}}.
	
	\subsection{The classical and fractional De Giorgi conjectures}\label{subsec:1-2}
	In 1978 De Giorgi~\cite{DeGiorgi1979} asked whether all the level surfaces of a~solution of
	\begin{equation*}
		-\Delta u = u - u^{3}, \qquad \lvert u \rvert < 1, \qquad \partial_{x_{n}}u > 0
		\quad \textnormal{in } \R^{n}
	\end{equation*}
	are hyperplanes when~$n \leq 8$. For~$n = 2$,
	Modica and Mortola~\cite{ModicaMortola1980} obtained an early result under an additional
	hypothesis. Ghoussoub and Gui~\cite{GhoussoubGui1998} proved the conjecture
	for~$n = 2$, and Ambrosio and Cabr\'e~\cite{AmbrosioCabre2000} proved
	it for~$n = 3$. The Liouville theorem underlying this problem is discussed
	in~\cite{BarlowBassGui2000}. For more general nonlinearities and a~geometric proof of
	symmetry in low dimensions, see~\cite{AlbertiAmbrosioCabre2001,FarinaSciunziValdinoci2008}.
	Ghoussoub and Gui~\cite{GhoussoubGui2003} also treated $n = 4, 5$ under
	an antisymmetry assumption.
	
	Write $X = (x', t) \in \R^{n - 1} \times \R$. If
	\begin{equation*}
		\lim_{t \to -\infty}u(x', t) = -1, \qquad
		\lim_{t \to +\infty}u(x', t) = 1
	\end{equation*}
	uniformly in~$x'$, then~$u$ depends only
	on~$t$ in every
	dimension~\cite{BerestyckiHamelMonneau2000,FarinaValdinoci2011}. Under the weaker assumption
	that the two limits hold at~each fixed~$x'$, Savin~\cite{Savin2009}
	proved the conjecture for~$n \leq 8$. He also proved that every bounded
	nonconstant global minimizer is one-dimensional for~$n \leq 7$;
	Wang~\cite{Wang2017} gave another proof of this result. For a~survey of the classical
	problem, see~\cite{FarinaValdinoci2009}.
	
	The dimension thresholds in these results reflect those in the Bernstein
	problem~\cite{BombieriDeGiorgiGiusti1969,Simons1968}. Starting from a~nonaffine minimal
	graph, del Pino, Kowalczyk and Wei~\cite{DelPinoKowalczykWei2011} constructed a~monotone
	solution that is not one-dimensional for~each~$n \geq 9$.
	In~$\R^{8}$, Pacard and Wei~\cite{PacardWei2013} constructed nonplanar
	stable~solutions, and Liu, Wang and Wei~\cite{LiuWangWei2017} constructed nonplanar global
	minimizers.
	
	The preprint~\cite{OpenAI2026} by OpenAI reports two results for the classical equation.
	If~$n = 7$ and~$u$ is a~nonconstant
	stable~solution with $\lvert u \rvert \leq 1$, then
	\begin{equation*}
		u(X) = \tanh \left(\frac{e \cdot X - a}{\sqrt{2}} \right),
		\qquad e \in \Sph^{n - 1}, \quad a \in \R .
	\end{equation*}
	If~$n = 8$, $\lvert u \rvert < 1$ and
	$\partial_{x_{8}}u > 0$, then the~same formula holds
	with~$e_{8} > 0$. Neither result requires an energy~growth bound.
	In~\textbf{\cref{thm:1-1,thm:1-2}} the corresponding profile is the
	solution~$q$ of~\eqref{eqn:1-2}.
	
	We turn to the symmetry of monotone solutions of
	$(-\Delta)^{s} u = u - u^{3}$. For~$n = 2$, the
	result is due to Cabr\'e and Sol\`a-Morales~\cite{CabreSola2005}
	for~$s = 1/2$, and to Sire and Valdinoci~\cite{SireValdinoci2009} and
	Cabr\'e and Sire~\cite{CabreSire2015} for~$0 < s < 1$. For a~proof
	using complex variables, see~\cite{DGSPV2026}. A~related planar symmetry theorem for other
	integral operators appears in~\cite{HRSV2017}.
	
	In~dimension~$n = 3$, Cabr\'e and
	Cinti~\cite{CabreCinti2010,CabreCinti2014} proved sharp energy estimates and one-dimensional
	symmetry for monotone solutions when~$1/2 \leq s < 1$. Dipierro, Farina
	and Valdinoci~\cite{DFV2018} proved symmetry for~$0 < s < 1/2$.
	At~$s = 1/2$, Figalli and Serra~\cite{FigalliSerra2020} established
	one-dimensional symmetry for bounded stable~solutions in~$\R^{3}$ and
	for bounded monotone solutions in~$\R^{4}$. Cabr\'e, Cinti and
	Serra~\cite{CCS2020,CCS2025} obtained the corresponding results
	for~$2s < 1$ sufficiently close to~$1$.
	
	The role of~$s = 1/2$ can be seen from the limiting energy.
	Let~$E$ be the region occupied by one of the two phases in~the~limit.
	By the~$\Gamma$-convergence theorem of Savin and
	Valdinoci~\cite{SVgamma2012}, the limiting energy in a~ball~$B$ is,
	up~to a~positive constant,
	\begin{align*}
		\begin{cases}
			\operatorname{Per}(E, B), & 1/2 \leq s < 1,\\[2pt]
			\displaystyle \iint_{(E \times E^{c}) \setminus (B^{c} \times B^{c})}
			\frac{dX \, dY}{\lvert X - Y \rvert^{n + 2s}}, & 0 < s < 1/2 .
		\end{cases}
	\end{align*}
	Density estimates are given in~\cite{SavinValdinociDensity2011}, and improvement of flatness
	for~$0 < s < 1/2$ is proved in~\cite{DSV2020}. For regularity of
	nonlocal minimal surfaces and the associated Bernstein problem,
	see~\cite{CRS2010,CaffarelliValdinoci2013,FigalliValdinoci2017,SVcones2013}. For stable
	nonlocal minimal surfaces, the~$BV$ estimates in~\cite{CSV2019} and the
	separation estimates in~\cite{CDSV2026} address two questions that also arise in the proof
	of~\textbf{\cref{thm:1-2}}.
	
	In even dimensions~$n = 2m$, one can also consider solutions with
	zero~set
	\begin{equation*}
		\{(x', x'') \in \R^{m} \times \R^{m}: \lvert x' \rvert = \lvert x'' \rvert \}.
	\end{equation*}
	For these saddle-shaped solutions of the classical equation,
	see~\cite{Cabre2012,CabreTerra2009,CabreTerra2010}. In the fractional case, see
	Cinti~\cite{Cinti2018} and Felipe-Navarro and Sanz-Perela~\cite{FNSP2020}, who
	proved stability for~$2m \geq 14$. For a~survey of phase transitions and
	minimal surfaces, see~\cite{DipierroValdinoci2023}.
	
	\subsection{Outline of the proofs}\label{subsec:1-3}
	We begin with the proof of~\textbf{\cref{thm:1-2}}. Let~$u$ be
	a~bounded stable~solution in~$\R^{7}$ and
	write~$7 = d + 1$, so that~$d = 6$. Since~$u$ has Morse~index zero,
	\cite[Theorems~1.1(i) and~1.2(i)]{FI} with~$I = 0$ yields,
	for~every~$1 \leq p < 2$,
	\begin{equation} \label{eqn:1-4}
		\sup_{z \in \R^{d + 1}, \, r \geq 1}\ r^{-d} \int_{B_{r}(z)} \lvert Du \rvert < \infty .
	\end{equation}
	We denote the supremum in~\eqref{eqn:1-4} by~$C_{u}$; we shall only need
	that~$C_{u}$ is finite for the given solution.
	
	In \textbf{Section~\ref{sec:2}} we recall properties of bounded solutions and derive
	estimates for their extensions. The results of \textbf{Section~\ref{sec:3}} on limits of
	smooth hypersurfaces apply both to~$1 < p < 2$ and
	to~$p = 1$.
	
	\noindent\textbf{Case I.} $1 < p < 2$.
	We compute the energy per unit area of a~layer in \textbf{Subsection~\ref{subsec:2-9}}. In
	\textbf{Section~\ref{sec:4}} we study the level surfaces of the extension
	of~$u$ in large balls. When~$u$ is nonconstant,
	every rescaled limit is a~hyperplane through the~origin with positive integer
	multiplicity~$m$. The plane may depend on the sequence of radii, but
	$m$ does not. When~$m = 1$, we compare the total
	variation of~$u$ with the area of the regular part of its zero~set.
	
	The main step is to prove that~$m = 1$. Suppose instead
	that~$m \geq 2$. In \textbf{Section~\ref{sec:5}} we choose sequences
	$R_{j} \to \infty$ and~$D_{j} = o(R_{j})$
	such~that
	\begin{equation*}
		D_{j} \longrightarrow \infty, \qquad \frac{R_{j}^{2}}{D_{j}^{p + 1}} \longrightarrow \lambda \in [0, \infty).
	\end{equation*}
	We divide the tangential coordinates by~$R_{j}$ and the normal
	coordinate by~$D_{j}$. In \textbf{Sections~\ref{sec:6} and~\ref{sec:7}}
	we order the intersections of the level surfaces with lines perpendicular to the
	limiting~plane. This yields~$m$ functions
	\begin{equation*}
		f_{1} \leq f_{2} \leq \cdots \leq f_{m} \qquad \textnormal{in } \R^{d}.
	\end{equation*}
	We also prove that the corresponding gradients converge strongly.
	
	In \textbf{Section~\ref{sec:8}} we compute the stress between consecutive layers.
	If~$\lambda = 0$, the functions $f_{i}$ all have
	the~same constant gradient, contradicting the choice of the normal~direction and the
	normalization of~$D_{j}$. If~$\lambda > 0$,
	we consider the difference~$G = f_{m} - f_{1}$. The equations
	for~$f_{i}$ and the stability inequality yield a~nonnegative
	function~$V$ such~that
	\begin{equation*}
		\Delta G \leq p^{-1}VG, \qquad
		V \geq c G^{-p - 1}, \qquad
		\int_{\R^{d}} V \phi^{2} \leq \int_{\R^{d}} \lvert D \phi \rvert^{2} .
	\end{equation*}
	Define~$q_{*} = p + 1$ and~$M = 3q_{*} + 1/2$.
	Since~$d = 6$, the estimate in \textbf{Subsection~\ref{subsec:8-3}}
	yields
	\begin{equation*}
		\int_{B_{R}}G^{-M} \leq C R^{6 - 2M/q_{*}} = C R^{-1/q_{*}}.
	\end{equation*}
	Since~$0 < G < \infty$ almost~everywhere, letting
	$R \to \infty$ yields a contradiction.
	
	\noindent\textbf{Case II.} $p = 1$.
	The variation bound~\eqref{eqn:1-4} still holds, although the energy of a~layer
	in~$B_{R} \subset \R^{7}$ is now
	of~order~$R^{6} \log R$. In \textbf{Section~\ref{sec:9}} we identify
	the limiting hyperplane by integrating with respect to~$\tau$ after the
	change of variables $y = R^{\tau}$,
	$0 < \tau < 1$. If~$m = 1$, a~contact argument in
	\textbf{Subsection~\ref{subsec:9-8}} yields the conclusion.
	For~$m \geq 2$, the two sequences satisfy
	\begin{equation*}
		R_{j}/\sqrt{\log R_{j}} \leq D_{j} = o(R_{j}), \qquad
		\frac{R_{j}^{2}}{D_{j}^{2} \log R_{j}} \longrightarrow \lambda \in [0, 1].
	\end{equation*}
	In \textbf{Section~\ref{sec:10}} we obtain the heights $f_{i}$ and
	a~stability inequality for the gaps $f_{i + 1} - f_{i}$. In
	\textbf{Section~\ref{sec:11}} we derive the equations for~$f_{i}$. The
	estimate in \textbf{Subsection~\ref{subsec:8-3}} remains valid
	for~$p = 1$ and leads to the~same contradiction as~in Case~I. This
	proves~\textbf{\cref{thm:1-2}}.
	
	In \textbf{Section~\ref{sec:12}} we apply~\textbf{\cref{thm:1-2}}
	to~$v^{-}$ and~$v^{+}$. If either limit is
	a~layer, all the zeros of~$U$ lie on one~side of a~hyperplane. We show
	that~$U$ is a~global minimizer and that, along a~sequence of balls, the
	ratio of the width of a~slab containing the zeros to the radius of the ball tends to~zero.
	Savin's results then yield~\textbf{\cref{thm:1-1}}.
	
	\subsection{Notation}\label{subsec:1-4}
	We write~$B_{R}(z)$ for the open~ball of
	radius~$R$ centered at~$z$ and
	define~$B_{R} = B_{R}(0)$. The area~element is denoted
	by~$dS$. We write~$\omega_{k}$ for the volume of
	the unit~ball in~$\R^{k}$ and~$I_{k}$ for
	the~$k \times k$ identity matrix. We use~$D$ for
	differentiation in all variables and~$D_{x}$ for differentiation
	in~$x$.
	
	We write~$A\lesssim B$ when~$A \leq CB$ for~some
	positive constant~$C$, and~$A \asymp B$ when both
	$A\lesssim B$ and~$B\lesssim A$ hold. The
	constants $c$ and~$C$ may change from line to
	line. They may depend on~$p = 2s$ and need not be uniform
	as~$p \downarrow 1$.
	
	A~function belongs to~$BV$ if it is integrable and its first
	distributional derivatives are finite measures. The subscript
	$\mathrm{loc}$ indicates that the property holds on every relatively
	compact open~subset.
	
	\section{The equation, the extension and the energy estimates}\label{sec:2}
	We recall some properties of bounded solutions for~$1 \leq p < 2$.
	For~$1 < p < 2$ we then study their extensions and compute the energy
	per unit area of a one-dimensional solution.
	
	\subsection{Normalization}\label{subsec:2-1}
	Write~$A = (-\Delta)^{p/2}$ and define~$f$
	and~$W$ by
	\begin{equation*}
		f(t) = t - t^{3} \qquad \textnormal{and} \qquad W(t) = \frac{1}{4}(1 - t^{2})^{2}.
	\end{equation*}
	Then~$W'(t) = -f(t)$ for~all~$t \in \R$. For
	a~ball~$B \subset \R^{n}$, define the
	constant~$c_{n, p}$, the domain~$\mathcal{Q}(B)$
	and the energy~$\mathcal{E}(v; B)$ by
	\begin{equation} \label{eqn:2-1}
		\begin{aligned}
			c_{n, p} &= \frac{2^{p} \Gamma((n + p)/2)}{\pi^{n/2} \lvert \Gamma(-p/2) \rvert},
			\\[2pt] \mathcal{Q}(B) &= (\R^{n} \times \R^{n}) \setminus (B^{c} \times B^{c}),\\
			\mathcal{E}(v; B) &= \frac{c_{n, p}}{4} \iint_{\mathcal{Q}(B)}
			\frac{\lvert v(X) - v(Y) \rvert^{2}}{\lvert X - Y \rvert^{n + p}} \, dX \, dY
			+\int_{B} W(v) \, dX .
		\end{aligned}
	\end{equation}
	Then the double integral includes every pair~$(X, Y)$ for which
	at~least one of the points~$X$ and~$Y$ lies
	in~$B$.
	
	Suppose that~$w$ and its first and second derivatives are bounded and
	continuous in~$\R^{n}$. We verify the formula
	\begin{equation} \label{eqn:2-2}
		Aw(X) = \frac{1}{2} \int_{\R^{n}}
		\bigl(2w(X) - w(X + Z) - w(X - Z) \bigr)K_{n}(Z) \, dZ, \qquad
		K_{n}(Z) = c_{n, p} \lvert Z \rvert^{-n - p}.
	\end{equation}
	Define~$b = (n + p)/2$. Since
	\begin{equation*}
		\lvert Z \rvert^{-n - p} = \frac{1}{\Gamma(b)}
		\int_{0}^{\infty} t^{b - 1}e^{-t \lvert Z \rvert^{2}} \, dt
	\end{equation*}
	and
	\begin{equation*}
		\int_{\R^{n}}e^{-t \lvert Z \rvert^{2}} \cos (\xi \cdot Z) \, dZ
		= \left(\frac{\pi}{t} \right)^{n/2}e^{-\lvert \xi \rvert^{2}/(4t)},
	\end{equation*}
	Tonelli's theorem yields
	\begin{align*}
		\int_{\R^{n}} \frac{1 - \cos (\xi \cdot Z)}{\lvert Z \rvert^{n + p}} \, dZ
		&= \frac{\pi^{n/2}}{\Gamma(b)}
		\int_{0}^{\infty} t^{p/2 - 1} \bigl(1 - e^{-\lvert \xi \rvert^{2}/(4t)} \bigr) \, dt\\
		&= \frac{\pi^{n/2} \lvert \xi \rvert^{p}}{2^{p} \Gamma(b)}
		\int_{0}^{\infty} (1 - e^{-r})r^{-1 - p/2} \, dr\\
		&= \frac{\pi^{n/2} \lvert \Gamma(-p/2) \rvert}{2^{p} \Gamma(b)} \lvert \xi \rvert^{p} .
	\end{align*}
	In the second equality we used the
	substitution~$r = \lvert \xi \rvert^{2}/(4t)$
	for~$\xi \ne 0$. The last~equality follows by integration by parts.
	Indeed,
	\begin{equation*}
		\int_{0}^{\infty}(1 - e^{-r})r^{-1 - p/2} \, dr
		= \frac{2}{p} \Gamma(1 - p/2) = \lvert \Gamma(-p/2) \rvert,
	\end{equation*}
	since~$(1 - e^{-r})r^{-p/2}$ vanishes at both endpoints.
	
	Taylor's formula yields
	\begin{equation*}
		\lvert 2w(X) - w(X + Z) - w(X - Z) \rvert
		\leq \min \{4 \lVert w \rVert_{\infty}, \lVert D^{2}w \rVert_{\infty} \lvert Z \rvert^{2}\}.
	\end{equation*}
	Since~$0 < p < 2$, the integral in~\eqref{eqn:2-2} is absolutely
	convergent. Similarly, every Schwartz function~$\phi$ satisfies
	\begin{equation*}
		\lVert 2 \phi - \phi(\cdot +Z) - \phi(\cdot -Z) \rVert_{1}
		\leq \min \{4 \lVert \phi \rVert_{1}, \lVert D^{2} \phi \rVert_{1} \lvert Z \rvert^{2}\}.
	\end{equation*}
	Fubini's theorem and a~change of variables allow us to transfer the second difference
	from~$w$ to~$\phi$. The cosine integral computed
	above yields the Fourier symbol of the resulting operator on~$\phi$
	as~$\lvert \xi \rvert^{p}$. This proves~\eqref{eqn:2-2}.
	
	For~$Z \in \R^{n}$,
	define~$\delta_{Z} w(X) = w(X + Z) - w(X)$. Then
	\begin{equation} \label{eqn:2-3}
		\int \phi Aw = \int w A \phi
		= \tfrac{1}{2} \iint K_{n}(Z)\delta_{Z} w(X)\delta_{Z} \phi(X) \, dX \, dZ.
	\end{equation}
	For the second equality, expand the product
	on~$\{\lvert Z \rvert > \epsilon\}$. Since
	\begin{equation*}
		\int_{\R^{n}} \lvert \delta_{Z} w(X)\delta_{Z} \phi(X) \rvert \, dX
		\leq C \min \{1, \lvert Z \rvert^{2}\},
	\end{equation*}
	we may let~$\epsilon \downarrow 0$. For~any real-valued
	function~$\phi \in L^{2}(\R^{n})$, Plancherel's theorem yields
	\begin{equation*}
		\lVert \delta_{Z} \phi \rVert_{2}^{2}
		= 2 \int_{\R^{n}}(1 - \cos (\xi \cdot Z)) \lvert \widehat{\phi}(\xi) \rvert^{2} \, d \xi.
	\end{equation*}
	Multiply by~$K_{n}(Z)/2$ and integrate in~$Z$.
	Tonelli's theorem yields
	\begin{equation} \label{eqn:2-4}
		\frac{1}{2} \iint K_{n}(X - Y)(\phi(X) - \phi(Y))^{2} \, dX \, dY
		= \int \lvert \xi \rvert^{p} \lvert \widehat{\phi}(\xi) \rvert^{2} \, d \xi .
	\end{equation}
	The identity remains valid when both integrals are infinite.
	
	Finally, let~$1 \leq k < n$
	and~$Z \in \R^{k} \setminus \{0\}$. Integrating first with respect
	to~$Y \in \R^{n - k}$ in the preceding representation
	of~$\lvert (Z, Y) \rvert^{-n - p}$ yields
	\begin{equation} \label{eqn:2-5}
		\int_{\R^{n - k}}K_{n}(Z, Y) \, dY
		= c_{n, p} \pi^{(n - k)/2} \frac{\Gamma((k + p)/2)}{\Gamma((n + p)/2)}
		\lvert Z \rvert^{-k - p} = K_{k}(Z).
	\end{equation}
	We use~\eqref{eqn:2-5} to compare the equations in~$\R^{n}$
	and~$\R^{k}$.
	
	\subsection{The resolvent and stable solutions}\label{subsec:2-2}
	In the next two lemmas we assume~$1 < p < 2$. We begin with the
	estimates of~\cite[Lemma~2.1]{FI}.
	
	\begin{lemma}\label{lem:2-1}
		Let~$\lambda > 0$. The kernel~$G_{\lambda}$ of
		$(A + \lambda)^{-1}$ is positive and radial, with
		$\int G_{\lambda} = 1/\lambda$.
		For~$r = \lvert X \rvert > 0$ we have
		\begin{align*}
			G_{\lambda}(X) \asymp
			\begin{cases}
				\max \{1, r^{p - n}\}, &0 < r \leq 1,\\
				r^{-n - p}, &r \geq 1,
			\end{cases}
			\qquad
			\lvert DG_{\lambda}(X) \rvert \leq C
			\begin{cases}
				r^{p - n - 1}, &0 < r \leq 1,\\
				r^{-n - p - 1}, &r \geq 1 .
			\end{cases}
		\end{align*}
		The constants depend only on~$n, p, \lambda$. In~particular,
		$DG_{\lambda} \in L^{1}$
		and~$\lvert DG_{\lambda} \rvert^{2} \leq C K_{n}G_{\lambda}$.
	\end{lemma}
	
	To see the last~inequality in~\textbf{\cref{lem:2-1}}, use the preceding bounds to obtain
	\begin{align*}
		\frac{\lvert DG_{\lambda}(X) \rvert^{2}}{K_{n}(X)G_{\lambda}(X)}
		\leq C\begin{cases}
			r^{2p - 2}, &0 < r \leq 1, \ n > p,\\
			r^{3p - 3}, &0 < r \leq 1, \ n = 1,\\
			r^{-2}, &r \geq 1.
		\end{cases}
	\end{align*}
	Since~$1 < p < 2$, the right-hand side is bounded in all three cases.
	
	\begin{lemma}\label{lem:2-2}
		Let $v, h \in L^{\infty}(\R^{n})$
		and~$\lambda > 0$. If $(A + \lambda)v \leq h$ in
		the sense of distributions, then $v\leq G_\lambda*h$
		almost everywhere, and everywhere if $v$ is continuous.
		If $(A+\lambda)v=h$, then
		\begin{equation*}
			v = G_{\lambda}*h \qquad \textnormal{and} \qquad Dv = DG_{\lambda}*h.
		\end{equation*}
	\end{lemma}
	
	\begin{proof}
		Let~$\rho \in C_{c}^{\infty}(\R^{n})$ be nonnegative. The second
		difference estimate for~$\rho$
		yields~$(A + \lambda) \rho \in L^{1}(\R^{n})$. By~\cite[Lemma~2.2]{FI}
		we have~$G_{\lambda}*((A + \lambda) \rho) = \rho$.
		Since~$\rho \geq 0$, convolution
		yields~$(A + \lambda)(\rho*v) \leq \rho*h$. The positivity
		of~$G_{\lambda}$ and Fubini's theorem then yield
		\begin{equation*}
			\rho*v = G_{\lambda}*((A + \lambda) \rho*v)
			\leq G_{\lambda}*(\rho*h) = \rho*(G_{\lambda}*h).
		\end{equation*}
		Choose a~standard mollifier~$\rho$ and let its support shrink to
		the~origin. We obtain $v\leq G_\lambda*h$ almost everywhere.
		Since $G_\lambda\in L^1$, we have
		\[
		\lVert (G_\lambda*h)(\cdot+Z)-G_\lambda*h\rVert_\infty
		\leq \lVert h\rVert_\infty\,
		\lVert G_\lambda(\cdot+Z)-G_\lambda\rVert_1\longrightarrow0
		\quad\text{as }Z\to0.
		\]
		Hence the inequality holds everywhere for continuous $v$.
		If~$(A + \lambda)v = h$, the~same argument applied
		to~$-v$ yields~$v = G_{\lambda}*h$.
		Since~$DG_{\lambda} \in L^{1}$ by~\textbf{\cref{lem:2-1}}, we also
		have~$Dv = DG_{\lambda}*h$.
	\end{proof}
	
	\begin{lemma}\label{lem:2-3}
		Let~$n \geq 1$ and~$1 \leq p < 2$.
		If~$u$ is a~bounded classical solution
		of~$Au = u - u^{3}$ in~$\R^{n}$,
		then~$\lvert u \rvert \leq 1$,
		$u \in C^{\infty}(\R^{n})$ and
		\begin{equation*}
			\lVert D^{k}u \rVert_{L^{\infty}(\R^{n})} \leq C_{n, p, k}
			\qquad (k = 0, 1, 2, \ldots).
		\end{equation*}
		Every sequence of such solutions has a~subsequence converging
		in~$C^{k}_{\mathrm{loc}}(\R^{n})$
		for~every~$k \geq 0$ to a~solution of the~same equation. This applies
		in~particular to any sequence of translations and rotations of~$u$.
		Moreover, stability passes to the limit. The only stable constant solutions
		are~$-1$ and~$1$.
		
		If~$1 \leq k < n$ and~$u(x, z) = v(x)$
		with~$x \in \R^{k}$, $z \in \R^{n - k}$, the
		equation and stability hold for~$u$
		in~dimension~$n$ if~and~only~if they hold for~$v$
		in~dimension~$k$.
	\end{lemma}
	
	\begin{proof}
		By~\cite[Lemma~2.3]{FI}, for $1\leq p<2$ we have the
		bounds and compactness stated above. The same lemma also proves that
		the extension $u(x,z)=v(x)$ of a stable solution $v$ is stable.
		It remains to prove the converse. Suppose that $u(x,z)=v(x)$ is a stable solution
		in~$\R^{n}$; we must show that~$v$ is a~stable~solution
		in~$\R^{k}$. By~\eqref{eqn:2-2} and~\eqref{eqn:2-5}, integration in the
		last~$n - k$ variables yields
		\begin{equation*}
			(-\Delta_{\R^{k}})^{p/2}v(x) = (-\Delta_{\R^{n}})^{p/2}u(x, z) = f(v(x)).
		\end{equation*}
		
		To prove stability of~$v$,
		take~$\phi \in C_{c}^{\infty}(\R^{k})$
		and~$\zeta \in C_{c}^{\infty}(\R^{n - k})$
		with~$\lVert \zeta \rVert_{2} = 1$. For~$L > 0$,
		test with~$\phi(x)\zeta(z/L)$ in~\eqref{eqn:1-3}. Dividing
		by~$L^{n - k}$ and changing variables yields
		\begin{equation*}
			\int_{\R^{k}}f'(v) \phi^{2} \, dx
			\leq \int_{\R^{k}} \int_{\R^{n - k}}
			(\lvert \xi \rvert^{2} + L^{-2} \lvert \eta \rvert^{2})^{p/2}
			\lvert \widehat{\phi}(\xi) \rvert^{2} \lvert \widehat{\zeta}(\eta) \rvert^{2} \, d \eta \, d \xi.
		\end{equation*}
		Since~$0 < p/2 < 1$, we have
		\begin{equation*}
			0 \leq (\lvert \xi \rvert^{2} + L^{-2} \lvert \eta \rvert^{2})^{p/2} - \lvert \xi \rvert^{p}
			\leq L^{-p} \lvert \eta \rvert^{p} .
		\end{equation*}
		Hence the right-hand side of the stability estimate differs
		from~$\int_{\R^{k}} \lvert \xi \rvert^{p} \lvert \widehat{\phi}(\xi) \rvert^{2} \, d \xi$
		by at~most
		\begin{equation*}
			L^{-p} \lVert \phi \rVert_{2}^{2} \int_{\R^{n - k}} \lvert \eta \rvert^{p} \lvert \widehat{\zeta}(\eta) \rvert^{2} \, d \eta
			\longrightarrow 0 .
		\end{equation*}
		Letting $L \to \infty$, we obtain~\eqref{eqn:1-3}
		for~$v$ in~$\R^{k}$.
	\end{proof}
	
	\begin{lemma}\label{lem:2-4}
		Let~$1 < p < 2$ and let~$u$ be
		as~in~\textbf{\cref{lem:2-3}}. For~any fixed real matrix~$B_{0}$
		with~$n$ columns, define the vector~$Y$ and its
		length~$\gamma$ by~$Y = B_{0}Du$
		and~$\gamma = \lvert Y \rvert$. Then
		\begin{equation} \label{eqn:2-6}
			(-\Delta)^{p/2} \gamma \leq (1 - 3u^{2})\gamma, \qquad
			\gamma \leq 2G_{1}*(\mathbf{1}_{\{\lvert u \rvert < \sqrt{2/3}\}} \gamma).
		\end{equation}
		The first~inequality holds in the sense of distributions and the second holds pointwise. More
		precisely, for~$\epsilon > 0$
		define~$\gamma_{\epsilon} = (\lvert Y \rvert^{2} + \epsilon^{2})^{1/2}$.
		Then
		\begin{equation} \label{eqn:2-7}
			\begin{aligned}
				\kappa_{\epsilon}(X)
				&= \frac{Y(X)}{\gamma_{\epsilon}(X)} \cdot AY(X) - A\gamma_{\epsilon}(X)\\
				&= \int K_{n}(X - X') \left[
				\gamma_{\epsilon}(X') - \gamma_{\epsilon}(X)
				-\frac{Y(X) \cdot (Y(X') - Y(X))}{\gamma_{\epsilon}(X)} \right] \, dX'\  \geq 0 ,
			\end{aligned}
		\end{equation}
		and $(A - f'(u))\gamma_{\epsilon} \leq -\kappa_{\epsilon} + 2 \epsilon$.
	\end{lemma}
	
	\begin{proof}
		The derivatives of~$u$ up~to order three are bounded
		by~\textbf{\cref{lem:2-3}}. We may therefore differentiate~\eqref{eqn:2-2} to
		obtain~$AY = f'(u)Y$.
		For~$H(a) = (\lvert a \rvert^{2} + \epsilon^{2})^{1/2}$ we compute
		\begin{equation*}
			D^{2}H(a) = \frac{I}{H(a)} - \frac{a \otimes a}{H(a)^{3}},
			\qquad 0 \leq D^{2}H(a) \leq \epsilon^{-1}I.
		\end{equation*}
		Taylor's formula bounds the expression in brackets in~\eqref{eqn:2-7}
		between~$0$
		and~$\lvert Y(X') - Y(X) \rvert^{2}/(2 \epsilon)$. The integral then
		converges absolutely, and subtracting the two singular integrals yields~\eqref{eqn:2-7}.
		Since~$\lvert Y \rvert^{2} = \gamma_{\epsilon}^{2} - \epsilon^{2}$
		and~$f'(u) \geq -2$, we have
		\begin{equation*}
			(A - f'(u))\gamma_{\epsilon}
			= -\kappa_{\epsilon} - f'(u) \epsilon^{2}/\gamma_{\epsilon}
			\leq -\kappa_{\epsilon} + 2 \epsilon .
		\end{equation*}
		Let~$\phi \in C_{c}^{\infty}(\R^{n})$ be nonnegative.
		Since~$A \phi \in L^{1}$
		and~$\lvert \gamma_{\epsilon} - \gamma \rvert \leq \epsilon$, we obtain
		\begin{equation*}
			\int \gamma(A \phi - f'(u) \phi)
			= \lim_{\epsilon \downarrow 0} \int \gamma_{\epsilon}(A \phi - f'(u) \phi)
			\leq \lim_{\epsilon \downarrow 0}2 \epsilon \int \phi = 0.
		\end{equation*}
		This proves the first~inequality in~\eqref{eqn:2-6}. Since
		\begin{equation*}
			(A + 1)\gamma \leq (2 - 3u^{2})\gamma
			\leq 2 \mathbf{1}_{\{\lvert u \rvert < \sqrt{2/3}\}} \gamma,
		\end{equation*}
		the pointwise bound follows from~\textbf{\cref{lem:2-2}} since $\gamma$ is continuous.
	\end{proof}
	
	\subsection{The layer and lower bounds}\label{subsec:2-3}
	Throughout this subsection, $1 \leq p < 2$. For the existence,
	uniqueness, decay and minimizing property of the one-dimensional solution,
	see~\cite{CabreSire2015,CabreSola2005,PSV2013}. We state the estimates
	as~in~\cite[Lemma~2.4]{FI}.
	\begin{lemma}\label{lem:2-5}
		There exists a~unique increasing solution~$q$ of~\eqref{eqn:1-2}. Any
		increasing solution of $(-\partial_{t}^{2})^{p/2}q = q - q^{3}$ with
		limits $\pm 1$ at~$\pm \infty$ is a~translate of
		this solution. Moreover, $q$ is odd and smooth,
		$q' > 0$, $\int_{\R} q' = 2$ and
		\begin{equation*}
			q'(t) \asymp (1 + \lvert t \rvert)^{-1 - p}, \qquad
			1 - \lvert q(t) \rvert \asymp (1 + \lvert t \rvert)^{-p}.
		\end{equation*}
		In addition, every layer is stable.
	\end{lemma}
	
	We apply~\cite[Proposition~4.1(i), (4.3)]{FI} in~\textbf{\cref{lem:2-6}}
	and~\cite[Theorems~1.1(ii) and~1.2(ii)]{FI} in~\textbf{\cref{lem:2-7}}. In each case we use
	the index bound~$I = 0$, so the constants are uniform over all
	stable~solutions.
	
	\begin{lemma}\label{lem:2-6}
		Let~$n \geq 1$, $1 \leq p < 2$, and
		let~$u$ be a~bounded stable entire solution
		of~$Au = u - u^{3}$. If~$u \geq 0$,
		then~$u \equiv 1$. If~$u \leq 0$,
		then~$u \equiv -1$. For a~constant~$C_{n, p}$
		depending only on~$n, p$, we have
		\begin{equation*}
			1 - \lvert u(X) \rvert \leq C_{n, p} \bigl(1 + \operatorname{dist}(X, \{u = 0\})\bigr)^{-p}.
		\end{equation*}
		In~particular, if $B_{R}(X_{0}) \subset \{\varsigma u > 0\}$ with
		$\varsigma \in \{-1, 1\}$, then
		\begin{equation*}
			\sup_{B_{R/2}(X_{0})} (1 - \varsigma u) \leq C_{n, p}(1 + R/2)^{-p}.
		\end{equation*}
		Here $\operatorname{dist}(X, \varnothing) = \infty$.
	\end{lemma}
	
	\begin{proof}
		Since stability means $\mathrm{ind}(u)=0$, we may take $N=n$
		and $I=0$ in~\cite[Proposition~4.1(i)]{FI} for every $1\leq p<2$.
		The argument immediately after (4.3) there proves that any
		nonnegative entire solution of finite index is identically $1$.
		Applying it to $-u$ treats the nonpositive case. Hence if the
		zero set is empty, the left side of the decay estimate is zero.
		Otherwise the estimate is the first inequality of~\cite[(4.3)]{FI}.
		
		Finally, if $B_{R}(X_{0}) \subset \{\varsigma u > 0\}$ and
		$X \in B_{R/2}(X_{0})$, then
		$\operatorname{dist}(X, \{u = 0\}) \geq R/2$ and
		$\lvert u(X) \rvert = \varsigma u(X)$. This proves the last~inequality.
	\end{proof}
	
	\begin{lemma}\label{lem:2-7}
		Let~$n = d + 1$, $d \geq 2$, and
		let~$u$ be a~bounded stable entire solution
		in~$\R^{n}$. For~every~$0 < \theta < 1$ there are
		constants $c_{\theta} > 0$
		and~$R_{\theta} \geq 1$, depending only
		on~$d, p, \theta$, such~that if
		$\lvert u(z) \rvert \leq \theta$
		and~$R \geq R_{\theta}$, then
		\begin{equation} \label{eqn:2-8}
			\int_{B_{R}(z)} \lvert Du \rvert \geq c_{\theta} R^{d}, \qquad
			\int_{B_{R}(z)}W(u) \geq c_{\theta} R^{d} .
		\end{equation}
	\end{lemma}
	
	\subsection{The Poisson kernel}\label{subsec:2-4}
	For the rest of this section assume~$1 < p < 2$.
	Write~$(X, y) \in \R^{n} \times (0, \infty)$,
	where~$n = d + 1$. We use the extension of Caffarelli and
	Silvestre~\cite{CaffarelliSilvestre2007}. For regularity at~$y = 0$ and
	Hamiltonian estimates, see~\cite{CabreSire2014}. For a~bounded
	function~$v$ on~$\R^{n}$, define its
	extension~$\mathcal{P}v$
	by~$\mathcal{P}v(X, y) = (P_{y}*v)(X)$, where
	\begin{equation*}
		P_{y}(X) = \frac{\kappa_{n, p}y^{p}}{(\lvert X \rvert^{2} + y^{2})^{(n + p)/2}}, \qquad
		\kappa_{n, p} = \frac{\Gamma((n + p)/2)}{\pi^{n/2} \Gamma(p/2)}, \qquad
		d_{p} = \frac{2^{p - 1} \Gamma(p/2)}{\Gamma(1 - p/2)} .
	\end{equation*}
	In~particular, $p d_{p} \kappa_{n, p} = c_{n, p}$. We
	write~$P_{y}^{(n)}$ to indicate the dimension when necessary.
	
	\begin{lemma}\label{lem:2-8}
		Let~$n \geq 1$ and~$1 < p < 2$.
		If~$v$ is a~bounded Lipschitz function
		on~$\R^{n}$, then for~all~$0 < T \leq \infty$ we
		have
		\begin{equation} \label{eqn:2-9}
			d_{p} \int_{0}^{T} y^{1 - p} \lvert D \mathcal{P}v(X, y) \rvert^{2} \, dy
			\leq C_{n, p} \int_{\R^{n}}
			\min \left(1, \frac{T}{\lvert H \rvert} \right) \lvert v(X - H) - v(X) \rvert^{2} K_{n}(H) \, dH .
		\end{equation}
	\end{lemma}
	
	\begin{proof}
		Logarithmic differentiation of~$P_{y}$ yields
		\begin{equation*}
			y \partial_{y} \log P_{y}(H) = p - (n + p) \frac{y^{2}}{\lvert H \rvert^{2} + y^{2}}, \qquad
			yD_{H} \log P_{y}(H) = -(n + p) \frac{yH}{\lvert H \rvert^{2} + y^{2}}.
		\end{equation*}
		Since $2y \lvert H \rvert \leq \lvert H \rvert^{2} + y^{2}$ and
		$\int_{\R^{n}}P_{y}(H) \, dH = 1$, we have
		\begin{equation*}
			\lvert DP_{y}(H) \rvert \leq \frac{C_{n, p}}{y}P_{y}(H), \qquad
			\int_{\R^{n}}DP_{y}(H) \, dH = 0.
		\end{equation*}
		Since~$p > 1$, the first~moment of the kernel is finite. Indeed,
		\begin{equation*}
			\int_{\R^{n}}(1 + \lvert H \rvert/y)P_{y}(H) \, dH
			= 1 + \int_{\R^{n}} \lvert Z \rvert P_{1}(Z) \, dZ < \infty.
		\end{equation*}
		Writing~$D \mathcal{P}v(X, y) = \int DP_{y}(H)(v(X - H) - v(X)) \, dH$
		and applying the Cauchy--Schwarz inequality, we find
		\begin{equation*}
			\lvert D \mathcal{P}v(X, y) \rvert^{2}
			\leq \frac{C_{n, p}}{y^{2}} \int
			\frac{P_{y}(H)}{1 + \lvert H \rvert/y} \lvert v(X - H) - v(X) \rvert^{2} \, dH .
		\end{equation*}
		Multiply by~$d_{p} y^{1 - p}$, integrate in~$y$
		from~$0$ to~$T$ and apply Tonelli's theorem.
		For~$r = \lvert H \rvert > 0$ the
		substitution~$y = rt$ yields
		\begin{equation*}
			\int_{0}^{T} \frac{dy}{(r + y)(r^{2} + y^{2})^{(n + p)/2}}
			= r^{-n - p} \int_{0}^{T/r} \frac{dt}{(1 + t)(1 + t^{2})^{(n + p)/2}}
			\leq C_{n, p} r^{-n - p} \min (1, T/r).
		\end{equation*}
		This proves~\eqref{eqn:2-9}. The boundedness and Lipschitz continuity
		of~$v$
		yield~$\lvert v(X - H) - v(X) \rvert^{2} \leq C \min \{\lvert H \rvert^{2}, 1\}$,
		so the right-hand side of~\eqref{eqn:2-9} is finite.
	\end{proof}
	
	\subsection{The extension equation and the trace inequality}\label{subsec:2-5}
	
	\begin{proposition}\label{prop:2-1}
		Let~$d \geq 2$, $n = d + 1$
		and~$1 < p < 2$. Let~$u$ be a~bounded stable
		entire classical solution of~$Au = u - u^{3}$
		in~$\R^{n}$. Define
		\begin{equation*}
			A_{u}(R) = \sup_{z \in \R^{n}} \int_{B_{R}(z)} \lvert Du \rvert \, dX, \qquad
			U = \mathcal{P}u, \qquad d \mu = d_{p} y^{1 - p} \, dX \, dy .
		\end{equation*}
		The extension $U$ satisfies
		\begin{equation*}
			\operatorname{div}(y^{1 - p}DU) = 0, \qquad U(\cdot, 0) = u, \qquad
			-d_{p}\lim_{y \downarrow 0}y^{1 - p}U_{y} = (-\Delta)^{p/2}u .
		\end{equation*}
		The extension equation and the conormal derivative formula hold in every
		dimension~$n \geq 1$ for bounded~$C^{2}$ data with
		bounded first and second derivatives. For such data we
		have~$\lvert U_{y} \rvert \leq Cy^{p - 1}$
		when~$0 < y \leq 1$, where~$C$ may depend on the
		supremum bounds for the data and their derivatives. Suppose that~$w$ is
		the difference of~two such traces and
		satisfies~$\lVert w \rVert_{\infty} \leq 2, \ \lVert Dw \rVert_{\infty} \leq C_{0}$
		and~$\lVert w \rVert_{C^{2}(B_{L}(X_{0}))} \leq \epsilon$
		with~$L \geq 4$. Then
		for~all~$X \in B_{L/4}(X_{0})$ and~$y > 0$,
		\begin{equation} \label{eqn:2-10}
			\begin{aligned}
				\lvert P_{y}*w \rvert + \lvert D_{X}(P_{y}*w) \rvert &\leq C_{n, p, C_{0}}(\epsilon + (y/L)^{p}),\\
				\lvert \partial_{y}(P_{y}*w) \rvert &\leq C_{n, p} y^{p - 1}(\epsilon + L^{-p}).
			\end{aligned}
		\end{equation}
		For~$h > 0$ and any Lipschitz function~$F$
		compactly supported in the closed upper half-space, we have
		\begin{equation} \label{eqn:2-11}
			\lVert F(\cdot, 0) \rVert_{2}^{2}
			\leq C_{p} h^{p - 2} \int \lvert F \rvert^{2} \, d \mu + C_{p} h^{p} \int \lvert DF \rvert^{2} \, d \mu.
		\end{equation}
		For the stable~solution~$u$ in~$\R^{d + 1}$ and
		any such function~$\Phi$ with
		$\phi = \Phi(\cdot, 0)$, we have
		\begin{equation*}
			\int \lvert D \Phi \rvert^{2} \, d \mu \geq \int_{\R^{n}} \lvert \xi \rvert^{p} \lvert \widehat{\phi} \rvert^{2} \, d \xi
			\geq \int_{\R^{n}}(1 - 3u^{2}) \phi^{2} \, dX .
		\end{equation*}
	\end{proposition}
	
	\begin{proof}
		By~\textbf{\cref{lem:2-3}}, $u$ and its derivatives are uniformly
		bounded. The equation for~$U$, the conormal derivative formula, the
		bound on~$U_{y}$ and the Fourier trace inequality follow
		from~\cite[Proposition~3.1]{FI}. Approximation in~$H^{1}$ extends the
		stability inequality to compactly supported Lipschitz functions.
		
		To prove~\eqref{eqn:2-10}, consider the convolutions~$P_{y}*w$
		and~$P_{y}*Dw$. If $X \in B_{L/4}(X_{0})$
		and~$\lvert H \rvert \leq L/2$,
		then~$X - H \in B_{L}(X_{0})$.
		Since~$\lvert w \rvert$ and~$\lvert Dw \rvert$
		are bounded by~$\epsilon$ in~$B_{L}(X_{0})$ and
		\begin{equation*}
			\int_{\lvert H \rvert > L/2}P_{y}(H) \, dH
			\leq Cy^{p} \int_{L/2}^{\infty} r^{-1 - p} \, dr \leq C(y/L)^{p},
		\end{equation*}
		the first~estimate in~\eqref{eqn:2-10} follows. For the second, use the evenness and
		vanishing integral of~$\partial_{y}P_{y}$ to write
		\begin{equation*}
			\partial_{y}(P_{y}*w)(X) = \tfrac{1}{2} \int \partial_{y}P_{y}(H)
			\bigl(w(X + H) + w(X - H) - 2w(X) \bigr) \, dH .
		\end{equation*}
		By Taylor's formula, the second difference is bounded in absolute value
		by~$C \epsilon \min \{\lvert H \rvert^{2}, 1\}$
		for~$\lvert H \rvert \leq L/2$ and by~$8$
		for~$\lvert H \rvert > L/2$.
		Using~$y^{1 - p} \lvert \partial_{y}P_{y}(H) \rvert \leq C \lvert H \rvert^{-n - p}$,
		we obtain
		\begin{align*}
			y^{1 - p} \lvert \partial_{y}(P_{y}*w)(X) \rvert
			&\leq C \epsilon \left(\int_{0}^{1}r^{1 - p} \, dr + \int_{1}^{\infty} r^{-1 - p} \, dr \right)
			+C \int_{L/2}^{\infty} r^{-1 - p} \, dr\\
			&\leq C \epsilon \left(\frac{1}{2 - p} + \frac{1}{p} \right)
			+\frac{C2^{p}}{pL^{p}}.
		\end{align*}
		If uniformly bounded solutions converge smoothly on compact~sets, their extensions converge
		smoothly on compact subsets of~$y > 0$. Indeed, on each~compact
		interval of positive heights, every differentiated kernel admits a~uniform integrable
		majorant.
		
		To prove~\eqref{eqn:2-11}, let~$F$ be a~compactly supported Lipschitz
		function on the closed upper half-space.
		Since~$F(X, 0) = F(X, y) - \int_{0}^{y} F_{t}(X, t) \, dt$,
		for~$0 < y < h$ we have
		\begin{equation*}
			\lvert F(X, 0) \rvert^{2} \leq 2 \lvert F(X, y) \rvert^{2} +
			\frac{2y^{p}}{p} \int_{0}^{y} t^{1 - p} \lvert F_{t}(X, t) \rvert^{2} \, dt
		\end{equation*}
		by the Cauchy--Schwarz inequality. Multiply by~$y^{1 - p}$, integrate
		in~$X$ and~$y$, and divide
		by~$\int_{0}^{h} y^{1 - p} \, dy = h^{2 - p}/(2 - p)$. This
		yields~\eqref{eqn:2-11} with constants~$2(2 - p)/d_{p}$
		and~$2/(pd_{p})$, respectively.
	\end{proof}
	
	\subsection{Energy estimates in balls}\label{subsec:2-6}
	Let~$u, U, A_{u}$ and~$d \mu$ be
	as~in~\textbf{\cref{prop:2-1}}. Throughout this subsection we
	write~$B = B_{R}(z)$, where~$z \in \R^{n}$
	and~$R \geq 1$. The constants are independent
	of~$z$ and~$R$. To estimate the energy in terms
	of the total variation of~$u$, define~$m_{z}$
	and~$D_{z}$ by
	\begin{equation*}
		m_{z}(r) = \int_{B_{r}(z)} \lvert Du \rvert \, dX, \qquad D_{z}(R) = m_{z}(2R) + R^{n - p}.
	\end{equation*}
	Also define~$\Gamma_{u}$ by
	\begin{equation*}
		\Gamma_{u}(X) = \int_{\R^{n}} K_{n}(H) \lvert u(X - H) - u(X) \rvert^{2} \, dH.
	\end{equation*}
	For~$0 < T \leq \infty$, introduce the
	kernels~$\mathscr{L}$ and~$\mathscr{L}_{T}$ given
	by
	\begin{equation*}
		\mathscr{L}(H) = \frac{\lvert H \rvert^{2 - n - p}}{1 + \lvert H \rvert} \qquad \textnormal{and} \qquad
		\mathscr{L}_{T}(H) = \mathscr{L}(H) \min (1, T/\lvert H \rvert).
	\end{equation*}
	
	\begin{proposition}\label{prop:2-2}
		Under the assumptions of~\textbf{\cref{prop:2-1}}, we have
		\begin{equation} \label{eqn:2-12}
			\mathcal{E}(u; B) + \int_{B}(1 - u^{2}) \, dX
			+\int_{B \times (0, \infty)} \lvert DU \rvert^{2} \, d \mu
			\leq C_{d, p} A_{u}(R).
		\end{equation}
		Here~$\mathcal{E}$ is the energy defined by~\eqref{eqn:2-1}.
		For~every~$0 < \theta < 1$ there exist
		$c_{*}, r_{*} > 0$ depending only
		on~$d, p, \theta$ such~that
		\begin{equation} \label{eqn:2-13}
			\mathbf{1}_{\{\lvert u \rvert \leq \theta\}}(X)
			\leq c_{*}^{-1} \int_{B_{r_{*}}(X)} \lvert Du \rvert.
		\end{equation}
		Moreover, $\mathscr{L} \in L^{1}(\R^{n})$ and
		\begin{equation} \label{eqn:2-14}
			(\mathscr{L}*\mathscr{L})(Z) \leq 2 \lVert \mathscr{L} \rVert_{1} \mathscr{L}(Z/2) \leq C \mathscr{L}(Z) \qquad (Z \ne 0).
		\end{equation}
		For~$0 < T \leq \infty$ and~$r \geq 1$,
		\begin{align}
			1 - u(X)^{2} + \Gamma_{u}(X)
			&\leq C \int_{\lvert H \rvert < r} \mathscr{L}(H) \lvert Du(X - H) \rvert \, dH + C r^{-p},
			\label{eqn:2-15}\\
			d_{p} \int_{0}^{T} y^{1 - p} \lvert DU(X, y) \rvert^{2} \, dy
			&\leq C(\mathscr{L}_{T}*\lvert Du \rvert)(X).
			\label{eqn:2-16}
		\end{align}
		In~particular, \eqref{eqn:2-15} holds with~$r = \infty$.
		
		Using the total variation on~$B_{2R}(z)$ instead yields
		\begin{equation} \label{eqn:2-17}
			\mathcal{E}(u; B) + \int_{B}(1 - u^{2}) \, dX +
			\int_{B \times (0, \infty)} \lvert DU \rvert^{2} \, d \mu \leq C D_{z}(R).
		\end{equation}
		For~$0 < h \leq 1 \leq T$, we also have
		\begin{equation} \label{eqn:2-18}
			\begin{aligned}
				\int_{B} \lvert DU(X, y) \rvert \, dX &\leq C \bigl[m_{z}(2R) + y^{p - 1}R^{n - p} \bigr] \qquad (y > 0),\\
				\int_{B \times (0, h)} \lvert DU \rvert^{2} \, d \mu &\leq C h^{2 - p}D_{z}(R),\\
				\int_{B \times (T, \infty)} \lvert DU \rvert^{2} \, d \mu
				&\leq C \bigl[T^{1 - p}m_{z}(2R) + R^{n - p} \bigr].
			\end{aligned}
		\end{equation}
		The constants in these bounds depend only on~$d, p$.
	\end{proposition}
	
	\begin{proof}
		We first~estimate the energy of~$U$
		in~$B \times (0, \infty)$, where~$B = B_{R}(z)$.
		As~in the proof of~\textbf{\cref{lem:2-8}}, we
		use~$\lvert DP_{y} \rvert \leq CP_{y}/y$
		and~$\int DP_{y} = 0$ to obtain
		\begin{equation*}
			\lvert DU(X, y) \rvert \leq \frac{C}{y} \int P_{y}(H) \lvert u(X - H) - u(X) \rvert \, dH .
		\end{equation*}
		For~$0 < r \leq \infty$, denote by~$J_{r}$ the
		integral on the right restricted to~$\lvert H \rvert \leq r$, including
		the factor~$C/y$. We claim that
		\begin{equation*}
			J_{r} \leq C \min (1, y^{-1}), \qquad
			J_{\infty} - J_{r} \leq C \min (y^{-1}, y^{p - 1}r^{-p}).
		\end{equation*}
		Indeed, the bounds~$\lvert u \rvert \leq 1$
		and~$\lvert Du \rvert \leq C$ yield
		\begin{equation*}
			J_{r} \leq \frac{C}{y} \min \left\{1, \int_{\R^{n}} \lvert H \rvert P_{y}(H) \, dH \right\}
			= \frac{C}{y} \min \left\{1, y \int_{\R^{n}} \lvert H \rvert P_{1}(H) \, dH \right\}.
		\end{equation*}
		The second inequality follows from
		$\int_{\lvert H \rvert > r}P_{y}(H) \, dH \leq \min \{1, C(y/r)^{p}\}$.
		Integrating~$Du$ along the segment joining~$X$
		to~$X - H$ yields
		\begin{align*}
			\int_{B} J_{r}(X, y) \, dX
			&\leq C \int_{\lvert H \rvert \leq r} \frac{\lvert H \rvert}{y} P_{y}(H)
			\int_{0}^{1} \int_{B - tH} \lvert Du \rvert \, dX \, dt \, dH\\
			&\leq C \min \{A_{u}(R), m_{z}(R + r)\}.
		\end{align*}
		We use the bound~$CA_{u}(R)$ when~$r = \infty$.
		Taking~$r = R$ and adding the integral
		of~$J_{\infty} - J_{R}$ over~$B$ yields the
		first~estimate in~\eqref{eqn:2-18}.
		
		To estimate the integral of~$\lvert DU \rvert^{2}$,
		write~$\lvert DU \rvert^{2} \leq 2J_{R}^{2} + 2(J_{\infty} - J_{R})^{2}$.
		For the first~term we use~$J_{R}^{2} \leq C \min \{1, y^{-1}\}J_{R}$.
		For the second, we have
		\begin{align*}
			\int_{0}^{\infty} y^{1 - p}(J_{\infty} - J_{R})^{2} \, dy
			&\leq C R^{-2p} \int_{0}^{R} y^{p - 1} \, dy + C \int_{R}^{\infty} y^{-1 - p} \, dy
			\leq C R^{-p}.
		\end{align*}
		If~$0 < h \leq 1 \leq T$, then
		\begin{align*}
			\int_{0}^{h} y^{1 - p}(J_{\infty} - J_{R})^{2} \, dy
			&\leq C h^{p} R^{-2p} \leq C h^{2 - p}R^{-p},\\
			\int_{0}^{h} y^{1 - p} \, dy &= \frac{h^{2 - p}}{2 - p}, \qquad
			\int_{T}^{\infty} y^{-p} \, dy = \frac{T^{1 - p}}{p - 1}.
		\end{align*}
		Together these inequalities yield~\eqref{eqn:2-18} and the bound on the energy
		of~$U$ in~\eqref{eqn:2-17}. The~same argument
		with~$r = \infty$ yields
		\begin{equation*}
			\int_{B \times (0, \infty)} \lvert DU \rvert^{2} \, d \mu \leq C A_{u}(R), \qquad
			\int_{B \times (T, \infty)} \lvert DU \rvert^{2} \, d \mu \leq C T^{1 - p}A_{u}(R).
		\end{equation*}
		
		We turn to the energy of~$u$ on~$B$.
		Applying~\textbf{\cref{lem:2-7}} with~$r_{*} = R_{\theta}$
		and~$c_{*} = c_{\theta} r_{*}^{d}$ yields~\eqref{eqn:2-13}.
		Define~$z_{u} = 1 - u^{2}$. The
		identities~$A(u^{2}) = 2uAu - \Gamma_{u}$
		and~$Au = u(1 - u^{2})$ imply
		\begin{equation*}
			(A + 1)z_{u} = (2z_{u} - 1)z_{u} + \Gamma_{u}
			\leq \mathbf{1}_{\{z_{u} \geq 1/2\}} + \Gamma_{u},
		\end{equation*}
		since~$0 \leq z_{u} \leq 1$.
		With~$g_{0} = \lvert Du \rvert$, we have
		\begin{equation*}
			\lvert u(X + H) - u(X) \rvert^{2}
			\leq C \min \{1, \lvert H \rvert \} \lvert H \rvert \int_{0}^{1}g_{0}(X + tH) \, dt .
		\end{equation*}
		In the integral defining~$\Gamma_{u}$, the
		substitution~$Z = tH$ yields
		\begin{equation*}
			\Gamma_{u} \leq K_{0}*g_{0}, \qquad
			K_{0}(Z) = C \lvert Z \rvert^{1 - n - p} \int_{0}^{1}t^{p - 1} \min \{1, \lvert Z \rvert/t\} \, dt .
		\end{equation*}
		For~$\lvert Z \rvert \leq 1$ the last~integral is at~most
		$\lvert Z \rvert^{p}/p + \lvert Z \rvert \int_{\lvert Z \rvert}^{1} t^{p - 2} \, dt \leq C_{p} \lvert Z \rvert$.
		Then~$K_{0}(Z) \leq C \lvert Z \rvert^{2 - n - p}$ on the unit~ball
		and~$K_{0}(Z) \leq C \lvert Z \rvert^{1 - n - p}$ outside it. Each power
		is integrable in the indicated region. In~particular,
		$K_{0} \leq C \mathscr{L}$ and~$\Gamma_{u}$ is
		bounded. In~\eqref{eqn:2-9} the~same substitution yields the additional
		factor~$\min (1, tT/\lvert Z \rvert) \leq \min (1, T/\lvert Z \rvert)$,
		proving~\eqref{eqn:2-16}.
		
		Since $z_u$ is continuous and
		$\{z_u\geq1/2\}=\{\lvert u\rvert\leq1/\sqrt2\}$, by
		\eqref{eqn:2-13} and~\textbf{\cref{lem:2-2}} we have at every point
		\begin{equation*}
			z_{u} \leq G_{1}*(c_{*}^{-1} \mathbf{1}_{B_{r_{*}}}*g_{0} + \Gamma_{u}).
		\end{equation*}
		The kernel~$\mathscr{L}$ is integrable. Indeed, in polar coordinates
		the radial integrand is bounded by constant multiples of~$r^{1 - p}$
		near~zero and~$r^{-p}$ at~infinity. We
		have~$G_{1} \leq C \mathscr{L}$ by~\textbf{\cref{lem:2-1}},
		since~$p - n > 2 - n - p$. For~$Z \ne 0$ split
		the convolution integral according to which of~$\lvert H \rvert$
		and~$\lvert Z - H \rvert$ is larger. The larger is
		at~least~$\lvert Z \rvert/2$. The corresponding factor is
		at~most~$\mathscr{L}(Z/2)$, and the other integrates to
		at~most~$\lVert \mathscr{L} \rVert_{1}$. This proves~\eqref{eqn:2-14}
		since~$\mathscr{L}(Z/2) \leq C \mathscr{L}(Z)$.
		
		To prove~\eqref{eqn:2-15}, suppose first
		that~$r \geq 2 \max \{1, r_{*}\}$. The function convolved
		with~$G_{1}$ is bounded. Hence, by~\textbf{\cref{lem:2-1}}, the
		integral over~$\lvert H \rvert > r/2$ in this convolution is
		at~most~$C \int_{\lvert H \rvert > r/2}G_{1}(H) \, dH \leq Cr^{-p}$.
		Similarly, the part of~$\Gamma_{u}$
		with~$\lvert H \rvert \geq r/2$ is bounded by
		$4 \int_{\lvert H \rvert \geq r/2}K_{n}(H) \, dH \leq C r^{-p}$. In the
		remaining terms each displacement, including the segment
		increment~$tH$, has length at~most~$r/2$. Their
		sum therefore has length at~most~$r$. Applying~\eqref{eqn:2-14} and the
		bound~$\mathbf{1}_{B_{r_{*}}} + K_{0} \leq C \mathscr{L}$
		proves~\eqref{eqn:2-15}. If $1 \leq r < 2 \max \{1, r_{*}\}$,
		then~\eqref{eqn:2-15} follows from the boundedness of~$z_{u}$
		and~$\Gamma_{u}$.
		
		Let~$r \to \infty$. By symmetry the kinetic part
		of~$\mathcal{E}(u; B)$ is
		at~most~$\frac{1}{2} \int_{B}\Gamma_{u}$,
		and~$W(u) = z_{u}^{2}/4 \leq z_{u}/4$. Then
		\begin{equation} \label{eqn:2-19}
			\begin{aligned}
				\mathcal{E}(u; B) + \int_{B} z_{u}
				&\leq C \int_{B} \mathscr{L}*g_{0}
				= C \int \mathscr{L}(H) \int_{B_{R}(z - H)}g_{0}(X) \, dX \, dH\\
				&\leq C \lVert \mathscr{L} \rVert_{1} A_{u}(R).
			\end{aligned}
		\end{equation}
		The~same integration with~$r = R$ in~\eqref{eqn:2-15} yields
		\begin{equation*}
			\mathcal{E}(u; B) + \int_{B} z_{u}
			\leq C \lVert \mathscr{L} \rVert_{1} m_{z}(2R) + C \lvert B \rvert R^{-p} \leq C D_{z}(R).
		\end{equation*}
		Together with the estimates for~$U$, this proves~\eqref{eqn:2-12}
		and~\eqref{eqn:2-17}.
	\end{proof}
	
	\subsection{Estimates for the derivatives}\label{subsec:2-7}
	We now use stability to estimate linear combinations of the derivatives
	of~$u$, both on the~trace and in the upper half-space. For the
	geometric Poincar\'e inequality for stable~solutions, see Sternberg and
	Zumbrun~\cite{SternbergZumbrun1998} for the classical equation and Sire and
	Valdinoci~\cite{SireValdinoci2009} for the fractional equation.
	
	\begin{proposition}\label{prop:2-3}
		Let~$u$ and~$U$ be
		as~in~\textbf{\cref{prop:2-1}}. Fix a~real matrix~$B_{0}$
		with~$n$ columns. Define~$J$,
		$w$, $g$ and~$b$
		by~$J = B_{0}D_{X}U$, $w = B_{0}Du$,
		$g = \lvert w \rvert$
		and~$b(X, Y) = g(X)g(Y) - w(X) \cdot w(Y)$. For a~compactly supported
		Lipschitz test function~$\eta$ on~$\R^{n}$,
		write~$\eta_{X} = \eta(X)$
		and~$\iint_{K} f = \iint K_{n}(X - Y)f(X, Y) \, dX \, dY$. Then
		\begin{equation} \label{eqn:2-20}
			\begin{aligned}
				0 \leq Q_{u}(g \eta)
				&= \tfrac{1}{2} \iint_{K} w(X) \cdot w(Y)(\eta_{X} - \eta_{Y})^{2}
				-\iint_{K} b(X, Y) \eta_{X} \eta_{Y}\\
				&= \tfrac{1}{2} \iint_{K} g(X)g(Y)(\eta_{X} - \eta_{Y})^{2}
				-\iint_{K} b(X, Y) \eta_{X}^{2} .
			\end{aligned}
		\end{equation}
		If~$\eta$ is a~smooth function with compact~support in the closed upper
		half-space, or if $\eta = \eta(X) \in C_{c}^{\infty}(\R^{n})$, then
		\begin{equation} \label{eqn:2-21}
			\int \eta^{2} \bigl(\lvert DJ \rvert^{2} - \lvert D \lvert J \rvert \rvert^{2} \bigr) \, d \mu
			\leq \int \lvert J \rvert^{2} \lvert D \eta \rvert^{2} \, d \mu.
		\end{equation}
		Here~$D$ denotes differentiation with respect
		to~$(X, y)$. When~$\eta = \eta(X)$,
		each~component also satisfies
		\begin{equation} \label{eqn:2-22}
			Q_{u}(w_{i} \eta) \leq \int J_{i}^{2} \lvert D_{X} \eta \rvert^{2} \, d \mu.
		\end{equation}
		For~any unit direction~$e$,
		let~$h = u_{e}, \ H = U_{e}$ and
		$h_{\pm} = \max \{\pm h, 0\}$. For
		$0 \leq \eta \in C_{c}^{\infty}(\R^{n})$,
		\begin{equation} \label{eqn:2-23}
			4c_{n, p} \iint \frac{h_{+}(X)h_{-}(Y) \eta(X) \eta(Y)}
			{\lvert X - Y \rvert^{n + p}} \, dX \, dY
			\leq \int H^{2} \lvert D_{X} \eta \rvert^{2} \, d \mu .
		\end{equation}
		For~each~$i$ and~$z \in \R^{n}$, we have
		\begin{equation*}
			\int_{B_{1}(z)} \lvert w_{i} \rvert^{2} \, dX \leq C_{d, p}
			\int_{B_{2}^{+}(z, 0)} \lvert J_{i} \rvert^{2} \, d \mu,
		\end{equation*}
		where~$B_{2}^{+}(z, 0)$ is the upper half-ball.
		
		In~particular, for~$B_{0} = I_{n}$, we
		have~$J = D_{X}U$.
		Let~$g_{U} = \lvert D_{X}U \rvert$
		and~$\nu = D_{X}U/g_{U}$ on~$\{g_{U} > 0\}$.
		With~$B = B_{R}(z)$ and~$D_{z}$ as~in
		\textbf{Subsection~\ref{subsec:2-6}}, for~$R \geq 1$ we have
		\begin{equation} \label{eqn:2-24}
			\int_{B \times (0, \infty)}g_{U}^{2} \lvert D \nu \rvert^{2} \, d \mu
			\leq C R^{-2}D_{z}(2R),
		\end{equation}
		where the integrand is defined to be zero on~$\{g_{U} = 0\}$.
	\end{proposition}
	
	\begin{proof}
		We first prove~\eqref{eqn:2-20} and~\eqref{eqn:2-21}.
		By~\textbf{\cref{lem:2-3}}, the second difference of $Du$ in
		\eqref{eqn:2-2} is bounded by $C\min\{\lvert Z\rvert^2,1\}$.
		Differentiating under the integral, we have
		\[
		Aw=B_0D(Au)=B_0D(f(u))=f'(u)w.
		\]
		For a compactly supported Lipschitz function $\phi$,
		apply~\textbf{\cref{prop:2-1}} to $\Phi(X,y)=\phi(X)\chi(y)$,
		where $\chi\in C_c^\infty([0,\infty))$ and $\chi(0)=1$.
		Then $Q_u(\phi)\geq0$.
		Multiply $Aw_i=f'(u)w_i$ by~$w_{i}\eta^2$, integrate
		over~$\R^{n}$ and sum over~$i$. We subtract the
		resulting identity from the expression for~$Q_{u}(g \eta)$.
		Both~$w_{i} \eta^{2}$ and~$g \eta$ are compactly
		supported Lipschitz functions. The identity~\eqref{eqn:2-3} extends to these test functions by
		mollification, since
		$\lVert \delta_{Z} w_{i} \rVert_{\infty} \lVert \delta_{Z} \phi \rVert_{1} \leq C \min (1, \lvert Z \rvert^{2})$
		uniformly for the mollified test functions~$\phi$. The potential terms
		cancel. To compare the kinetic terms in~\eqref{eqn:2-3} and~\eqref{eqn:2-4},
		write~$a = w(X)$, $b' = w(Y)$,
		$l = \eta_{X}$ and~$r = \eta_{Y}$. Then
		\begin{align*}
			(\lvert a \rvert l - \lvert b' \rvert r)^{2} - (a - b') \cdot (al^{2} - b'r^{2})
			&= a \cdot b'(l - r)^{2} - 2b(X, Y)lr\\
			&= \lvert a \rvert \lvert b' \rvert(l - r)^{2} - b(X, Y)(l^{2} + r^{2}).
		\end{align*}
		Multiply by~$K_{n}(X - Y)/2$ and integrate in~$X$
		and~$Y$. Symmetry yields~\eqref{eqn:2-20}.
		Since~$0 \leq 2b(X, Y) \leq \lvert w(X) - w(Y) \rvert^{2}$,
		$\lvert Dw \rvert \leq C$ and~$p < 2$, the
		integrals converge near~$X = Y$.
		For~$\lvert X - Y \rvert \geq 1$ we use the boundedness
		of~$w$ and the compact~support of~$\eta$.
		
		Since~$u$ has bounded derivatives through order three,
		$w_{i} \in C_{b}^{2}$. Applying~\textbf{\cref{prop:2-1}}
		to~$J_{i} = P_{y}*w_{i}$ yields
		\begin{equation*}
			\lvert (J_{i})_{y} \rvert \leq Cy^{p - 1} \quad (0 < y \leq 1), \qquad
			-d_{p}\lim_{y \downarrow 0}y^{1 - p}(J_{i})_{y} = Aw_{i} = f'(u)w_{i} .
		\end{equation*}
		We also
		have~$\lvert D_{X}J_{i} \rvert \leq \lVert Dw_{i} \rVert_{\infty}$.
		Then~$J_{i}$ is locally Lipschitz up~to the boundary, and dominated
		convergence allows us to pass to the boundary in the truncated Green identity.
		Let~$\eta$ be a~smooth test~function with compact~support in the closed
		upper half-space. Testing the derivative equations
		with~$J_{i} \eta^{2}$ and summing yields
		\begin{equation*}
			\int \bigl(\eta^{2} \lvert DJ \rvert^{2} + 2 \eta\textstyle \sum_{i}J_{i}DJ_{i} \cdot D \eta\bigr) \, d \mu
			= \int f'(u) \lvert J(X, 0) \rvert^{2} \eta(X, 0)^{2} \, dX.
		\end{equation*}
		Using~$\lvert J \rvert \eta$ as a~test~function in the stability
		inequality for~$U$ yields
		\begin{equation*}
			\int f'(u) \lvert J(X, 0) \rvert^{2} \eta(X, 0)^{2} \, dX
			\leq \int \left(\eta^{2} \lvert D \lvert J \rvert \rvert^{2} +
			2 \eta \lvert J \rvert D \lvert J \rvert \cdot D \eta + \lvert J \rvert^{2} \lvert D \eta \rvert^{2} \right) \, d \mu .
		\end{equation*}
		Since~$\lvert J \rvert D \lvert J \rvert = \sum_{i}J_{i}DJ_{i}$
		almost~everywhere, the mixed terms cancel upon subtraction. This proves~\eqref{eqn:2-21} for
		compactly supported test~functions. The angular integrand equals
		$\lvert J \rvert^{2} \lvert D(J/ \lvert J \rvert ) \rvert^{2}$
		on~$\{J \ne 0\}$, and vanishes almost~everywhere
		on~$\{J = 0\}$ since~$DJ = 0$ almost~everywhere
		on this set. If~$\eta$ depends only on~$X$, we
		replace $\eta$ by $\eta(X)\chi_{T}(y)$,
		where~$\chi_{T} = 1$ on~$[0, T]$,
		$\chi_{T} = 0$ on~$[2T, \infty)$,
		$0 \leq \chi_{T} \leq 1$ and
		$\lvert \chi_{T}' \rvert \leq C/T$. By the energy estimate
		for~$U$, we have
		\begin{equation*}
			\int \lvert J \rvert^{2} \eta^{2} \lvert \chi_{T}' \rvert^{2} \, d \mu
			\leq \frac{C}{T^{2}} \int_{\operatorname{supp} \eta \times (T, 2T)} \lvert J \rvert^{2} \, d \mu
			\longrightarrow 0 \qquad \textnormal{as }T \longrightarrow \infty.
		\end{equation*}
		Fatou's lemma on the left and dominated convergence on the right yield~\eqref{eqn:2-21}.
		
		To prove~\eqref{eqn:2-22}, define~$\psi = \eta(X)\chi_{T}(y)$.
		Using~$J_{i} \psi^{2}$ as a~test~function in the equation
		for~$J_{i}$ yields
		\begin{equation*}
			Q_{u}(w_{i} \eta)
			\leq \int \lvert D(J_{i} \psi) \rvert^{2} \, d \mu - \int f'(u)w_{i}^{2} \eta^{2} \, dX
			= \int J_{i}^{2} \lvert D \psi \rvert^{2} \, d \mu,
		\end{equation*}
		where the inequality follows from the~trace estimate for~$J_{i} \psi$.
		Letting~$T \to \infty$ as~above yields~\eqref{eqn:2-22}.
		
		For~$B_{0} = e^{T}$ the potential terms
		in~$Q_{u}(h \eta)$
		and~$Q_{u}(\lvert h \rvert \eta)$ agree. By~\eqref{eqn:2-4},
		\begin{equation*}
			Q_{u}(h \eta) - Q_{u}(\lvert h \rvert \eta)
			= \iint K_{n}(X - Y) \bigl(\lvert h(X)h(Y) \rvert - h(X)h(Y) \bigr)
			\eta(X) \eta(Y) \, dX \, dY.
		\end{equation*}
		The identity~$\lvert ab \rvert - ab = 2(a_{+}b_{-}+a_{-}b_{+})$ and
		symmetry yield
		\begin{equation*}
			Q_{u}(h \eta) - Q_{u}(\lvert h \rvert \eta)
			= 4 \iint K_{n}(X - Y)h_{+}(X)h_{-}(Y) \eta(X) \eta(Y) \, dX \, dY.
		\end{equation*}
		Stability yields~$Q_{u}(\lvert h \rvert \eta) \geq 0$.
		Applying~\eqref{eqn:2-22} to~$h$ now yields~\eqref{eqn:2-23}.
		
		For the estimate on~$B_{1}(z)$, choose
		a~cutoff~$\chi$ supported in~$B_{2}^{+}(z, 0)$
		up~to its flat face, equal to~one in~$B_{1}^{+}(z, 0)$ and
		satisfying~$\lvert D \chi \rvert \leq C$. Testing the Jacobi equation
		with~$\chi^{2}J_{i}$ yields
		\begin{equation*}
			\int \lvert D(\chi J_{i}) \rvert^{2} \, d \mu
			= \int J_{i}^{2} \lvert D \chi \rvert^{2} \, d \mu + \int f'(u)(\chi J_{i})^{2}(X, 0) \, dX.
		\end{equation*}
		Since~$f'(u) \leq 1$, we can apply~\eqref{eqn:2-11}
		to~$F = \chi J_{i}$ to obtain
		\begin{equation*}
			(1 - C_{p}h^{p}) \int \lvert \chi J_{i} \rvert^{2}(X, 0) \, dX
			\leq C_{p}h^{p - 2} \int \lvert \chi J_{i} \rvert^{2} \, d \mu +
			C_{p}h^{p} \int J_{i}^{2} \lvert D \chi \rvert^{2} \, d \mu.
		\end{equation*}
		Taking~$h > 0$ so small that~$C_{p}h^{p} \leq 1/2$
		yields the asserted bound
		on~$\int_{B_{1}(z)} \lvert w_{i} \rvert^{2} \, dX$.
		
		Finally, take~$B_{0} = I_{n}$ in~\eqref{eqn:2-21} and
		choose~$\eta = 1$ on~$B_{R}(z)$ with support
		in~$B_{2R}(z)$
		and~$\lvert D \eta \rvert \leq C/R$. By the estimate
		for~$U$ in~\eqref{eqn:2-17} of~\textbf{\cref{prop:2-2}}, we obtain
		\begin{equation*}
			\int_{B_{R}(z) \times (0, \infty)}g_{U}^{2} \lvert D \nu \rvert^{2} \, d \mu
			\leq \frac{C}{R^{2}} \int_{B_{2R}(z) \times (0, \infty)} \lvert D_{X}U \rvert^{2} \, d \mu
			\leq \frac{C}{R^{2}}D_{z}(2R).
		\end{equation*}
		This proves~\eqref{eqn:2-24}.
	\end{proof}
	
	\subsection{Comparison with a one-dimensional solution}\label{subsec:2-8}
	We compare~$u$ with the constant
	solutions~$\pm 1$ and the one-dimensional solutions. Define
	\begin{equation*}
		\mathcal{A} = \{-1, 1\} \cup
		\{X \mapsto q(e \cdot X - a): e \in \Sph^{n - 1}, \ a \in \R\}.
	\end{equation*}
	For~any~$L, \epsilon > 0$, we say that~$Z$ passes
	the local test if
	\begin{equation*}
		\inf_{w \in \mathcal{A}} \lVert u(Z + \cdot) - w \rVert_{C^{2}(B_{L})} < \epsilon.
	\end{equation*}
	We call~$Z$ exceptional otherwise. We first
	keep~$L$ and~$\epsilon$ fixed
	as~$R \to \infty$. In~\textbf{Section~\ref{sec:4}} we choose
	a~subsequence along which~$L \to \infty$
	and~$\epsilon \to 0$.
	
	We apply~\eqref{eqn:2-21} to the projection of~$D_{X}U$ onto a~fixed
	hyperplane.
	
	\begin{lemma}\label{lem:2-9}
		Let~$u$ and~$U$ be
		as~in~\textbf{\cref{prop:2-1}}. Let~$R \geq 1$
		and~$z \in \R^{n}$. For a~unit vector~$e$ let
		$J_{e} = P_{e^{\perp}}D_{X}U$, where
		$P_{e^{\perp}} = I_{n} - e \otimes e$.
		Fix~$L, \epsilon > 0$. If~$N$ disjoint unit balls
		have exceptional centers in~$B_{R}(z)$, then
		\begin{equation*}
			N \leq CR^{-2} \int_{B_{2R}(z) \times (0, \infty)} \lvert J_{e} \rvert^{2} \, d \mu.
		\end{equation*}
		The constant depends only on~$d, p, L, \epsilon$. For~each~compact
		set~$I\Subset(-1, 1)$, one can fix a~test and
		a~constant~$c_{I} > 0$ such~that at every~point passing the test
		with~$u \in I$, we
		have~$\lvert Du \rvert \geq c_{I}$.
	\end{lemma}
	
	\begin{proof}
		To count disjoint balls centered at exceptional points, we first examine the case in which
		\begin{equation*}
			\mathcal{A}_{e} := \lvert DJ_{e} \rvert^{2} - \lvert D \lvert J_{e} \rvert \rvert^{2} = 0
		\end{equation*}
		almost~everywhere in an open box in~$\{y > 0\}$.
		If~$J_{e}$ is nonzero at some point of the box,
		then~$J_{e} \ne 0$ in a~ball about that point.
		Since~$\mathcal{A}_{e} = \lvert J_{e} \rvert^{2} \lvert D(J_{e}/ \lvert J_{e} \rvert ) \rvert^{2}$
		in this ball, there is a~unit vector~$v \perp e$
		such~that~$J_{e}/\lvert J_{e} \rvert = v$ there.
		If~$J_{e}$ vanishes throughout the box, take any
		unit~vector~$v \perp e$. In~either case,
		\begin{equation*}
			w \cdot D_{X}U = 0 \quad \textnormal{on an open ball for every }w \perp e, v.
		\end{equation*}
		Real analyticity extends these identities to the entire upper half-space. Indeed, for
		complex~$(X, y)$ within distance~$c y_{0}$ of
		a~real point~$(X_{0}, y_{0})$ with~$y_{0} > 0$
		and for sufficiently small~$c$, we have
		\begin{equation*}
			\operatorname{Re} \bigl((X - H) \cdot (X - H) + y^{2} \bigr)
			\geq \tfrac{1}{2}(\lvert X_{0} - H \rvert^{2} + y_{0}^{2}).
		\end{equation*}
		Here the dot product is bilinear. The kernel is holomorphic in this neighborhood and bounded
		by~$C y_{0}^{p}(\lvert X_{0} - H \rvert^{2} + y_{0}^{2})^{-(n + p)/2}$,
		which is integrable in~$H$. Integration then preserves analyticity.
		Passing to the~trace shows that~$u$ depends only
		on~$e \cdot X$ and~$v \cdot X$.
		
		By~\textbf{\cref{lem:2-3}}, $u$ is a~stable~solution in these two
		variables. Hence~\cite[Corollary~3.1]{FI} yields~$u \in \mathcal{A}$.
		
		Define~$\mathcal{Q} = B_{1/4}(0) \times (1, 2)$. We claim that there is
		a~constant~$c_{L, \epsilon} > 0$ such~that for~every exceptional
		point~$X_{0}$ and every unit~vector~$e$,
		\begin{equation*}
			\int_{\mathcal{Q} + (X_{0}, 0)} \mathcal{A}_{e} \, d \mu \geq c_{L, \epsilon}.
		\end{equation*}
		Otherwise, translating the exceptional points to the~origin would yield bounded stable
		solutions~$u_{j}$ and unit vectors~$e_{j}$
		satisfying
		\begin{equation*}
			\inf_{w \in \mathcal{A}} \lVert u_{j} - w \rVert_{C^{2}(B_{L})} \geq \epsilon, \qquad
			\int_{\mathcal{Q}} \mathcal{A}_{e_{j}} \, d \mu \longrightarrow 0 .
		\end{equation*}
		By~\textbf{\cref{lem:2-3}}, after passing to a~subsequence, we
		have~$e_{j} \to e$ and~$u_{j} \to u$ smoothly on
		compact~sets, where~$u$ is stable. Convergence of the derivatives of
		the extensions in~$\mathcal{Q}$ yields convergence of the integrands
		wherever~$J_{e} \ne 0$. On~$\{J_{e} = 0\}$ we
		have~$\mathcal{A}_{e} = 0$ almost~everywhere, so Fatou's lemma
		yields~$\int_{\mathcal{Q}} \mathcal{A}_{e} \, d \mu = 0$. By the
		preceding argument,~$u \in \mathcal{A}$. This contradicts the
		first~inequality because~$u_{j} \to u$
		in~$C^{2}(\overline{B}_{L})$.
		
		For disjoint unit balls centered in~$B_{R}(z)$ the translated boxes are
		disjoint and lie in $B_{3R/2}(z) \times (1, 2)$.
		Choose~$\eta_{R}(X)$ equal to~one
		on~$B_{3R/2}(z)$, supported in~$B_{2R}(z)$ with
		$\lvert D \eta_{R} \rvert \leq C/R$. By~\eqref{eqn:2-21},
		\begin{equation*}
			c_{L, \epsilon}N
			\leq \int \eta_{R}^{2} \mathcal{A}_{e} \, d \mu
			\leq CR^{-2} \int_{B_{2R}(z) \times (0, \infty)} \lvert J_{e} \rvert^{2} \, d \mu.
		\end{equation*}
		For the lower~bound on~$\lvert Du \rvert$,
		choose~$0 < \theta_{1} < \theta_{2} < 1$
		such~that~$I \subset (-\theta_{1}, \theta_{1})$.
		By~\textbf{\cref{lem:2-5}} we
		have~$b = \min_{\{\lvert q \rvert \leq \theta_{2}\}}q' > 0$.
		Take~$L \geq 1$ and
		$0 < \epsilon < \min \{1 - \theta_{1}, \theta_{2} - \theta_{1}, b/2\}$.
		If~$u(X_{0}) \in I$ and~$X_{0}$ passes the local
		test, then the comparison function cannot be $1$
		or~$-1$. If it is~$q(e \cdot X - a)$ in the
		coordinates centered at~$X_{0}$, then
		\begin{equation*}
			\lvert q(-a) \rvert \leq \lvert u(X_{0}) \rvert + \epsilon < \theta_{2}, \qquad
			\lvert Du(X_{0}) \rvert \geq q'(-a) - \epsilon \geq b/2 .
		\end{equation*}
		Then we may take~$c_{I} = b/2$.
	\end{proof}
	
	\subsection{The stress tensor and the layer constant}\label{subsec:2-9}
	We use the first variation formula of~\cite[Lemma~3.2]{FI}
	with $W_0=W$. It holds for $1\leq p<2$ and compactly supported
	$H^1$ vector fields, so we will also use it in~\textbf{Section~\ref{sec:9}}.
	\begin{lemma}\label{lem:2-10}
		Let $1\leq p<2$. For a bounded smooth solution $u$
		of~$Au = -W'(u)$ in~$\R^{n}$,
		let~$U = \mathcal{P}u$. Define~$e$
		and~$M$ by
		\begin{equation*}
			e(X) = W(u(X)) + \frac{d_{p}}{2} \int_{0}^{\infty} y^{1 - p} \lvert DU \rvert^{2} \, dy,
			\qquad M(X) = d_{p} \int_{0}^{\infty} y^{1 - p}D_{X}U \otimes D_{X}U \, dy .
		\end{equation*}
		For~every compactly supported $H^{1}$ vector
		field~$Y$,
		\begin{equation} \label{eqn:2-25}
			\int_{\R^{n}}(eI_{n} - M):D_{X}Y \, dX = 0 .
		\end{equation}
		This identity requires neither stability nor a~growth bound.
	\end{lemma}
	
	\begin{lemma}\label{lem:2-11}
		Let $1<p<2$ and let $q$ be the increasing layer in~\eqref{eqn:1-2}.
		We
		define~$Q(t,y)=(P_y^{(1)}*q)(t)$. Define the
		constants~$\sigma_{W}$, $\sigma_{h}$
		and~$\sigma_{v}$ by
		\begin{equation*}
			\sigma_{W} = \int_{\R} W(q) \, dt, \qquad
			(\sigma_{h}, \sigma_{v}) = d_{p} \int_{\R \times (0, \infty)}
			y^{1 - p}(Q_{t}^{2}, Q_{y}^{2}) \, dt \, dy .
		\end{equation*}
		These integrals are finite and
		\begin{equation} \label{eqn:2-26}
			0 < \sigma_{p} := \sigma_{h} = \tfrac{1}{2}(\sigma_{h} + \sigma_{v}) + \sigma_{W} .
		\end{equation}
		For $n\geq2$ and $\lvert e\rvert=1$, we also have
		\[
		\int_{\R^n}P_y^{(n)}(X-Z)q(e\cdot Z-b)\,dZ=Q(e\cdot X-b,y).
		\]
	\end{lemma}
	
	\begin{proof}
		After a~rotation we may assume that the normal is the last coordinate vector.
		By~\eqref{eqn:2-5} and $p d_p\kappa_{n,p}=c_{n,p}$, we have
		\begin{align*}
			\int_{\R^{n-1}} P_y^{(n)}(x,t)\,dx
			&=\frac{y^p}{p d_p}\int_{\R^{n-1}}
			K_n\bigl(x,\sqrt{t^2+y^2}\bigr)\,dx\\
			&=\frac{y^p}{p d_p}K_1\bigl(\sqrt{t^2+y^2}\bigr)
			=P_y^{(1)}(t).
		\end{align*}
		Fubini's theorem now yields the asserted formula for the layer.
		To check finiteness, by~\textbf{\cref{lem:2-5}} we have
		$W(q(t)) \leq C(1 + \lvert t \rvert)^{-2p}$.
		Since~$q' \geq 0$, Fubini's theorem yields
		\begin{equation*}
			\int_{\R} \lvert q(t - H) - q(t) \rvert \, dt
			= \lvert H \rvert \int_{0}^{1} \int_{\R} q'(t - \theta H) \, dt \, d \theta = 2 \lvert H \rvert.
		\end{equation*}
		It follows that
		\begin{equation*}
			\int_{\R} \lvert q(t - H) - q(t) \rvert^{2} \, dt
			\leq 2 \lvert H \rvert \min (2, \lVert q' \rVert_{\infty} \lvert H \rvert).
		\end{equation*}
		Applying~\textbf{\cref{lem:2-8}} with~$n = 1$
		and~$T = \infty$ yields
		\begin{equation*}
			\sigma_{h} + \sigma_{v} \leq C \left(\int_{0}^{1} r^{1 - p} \, dr
			+\int_{1}^{\infty} r^{-p}\,dr\right)
			= C\left(\frac{1}{2-p}+\frac{1}{p-1}\right)<\infty .
		\end{equation*}
		In~particular, $e \in L^{1}(\R)$ for the layer.
		Since~$0 \leq M(t) \leq 2e(t)$, we also
		have~$e - M \in L^{1}(\R)$. By~\eqref{eqn:2-25},
		\begin{equation*}
			\int_{\R}(e - M) \eta' \, dt = 0 \quad (\eta \in C_{c}^{\infty}(\R)).
		\end{equation*}
		Then~$e - M$ is constant almost~everywhere.
		Since~$e - M \in L^{1}(\R)$, this constant must vanish,
		and~$e = M$ almost~everywhere. Integrating
		over~$\R$ yields
		\begin{equation*}
			\frac{1}{2}(\sigma_{h} + \sigma_{v}) + \sigma_{W}
			= \int_{\R} e(t) \, dt = \int_{\R} M(t) \, dt = \sigma_{h}.
		\end{equation*}
		Since~$W(q(0)) = 1/4$, we have~$\sigma_{W} > 0$.
		This proves~\eqref{eqn:2-26}.
	\end{proof}
	
	\section{Limits of stable hypersurfaces}\label{sec:3}
	Let~$n = d + 1$ and
	$X = (x, t) \in \R^{d} \times \R$. We call
	$\R^{d}$ the base. In the proof of~\textbf{\cref{thm:1-2}}, we
	take~$d = 6$.
	
	For convergence of minimizers of the classical Allen--Cahn energy to minimal interfaces,
	see~\cite{Modica1987,CaffarelliCordoba1995}. The integrality of limits of critical points and
	the regularity of limits of stable~solutions are treated in~\cite{HutchinsonTonegawa2000}
	and~\cite{TonegawaWickramasekera2012}, respectively.
	
	Consider a~sequence of embedded hypersurfaces with locally bounded integrals of the squared
	curvature and with boundary areas tending to~zero. If the limiting hypersurfaces have
	distinct tangent~planes along a~common boundary, a~suitable two-dimensional slice yields two
	arcs that must intersect. We use this observation to study the singular points of the limit.
	The results of this section are independent of~$p$.
	
	\subsection{Area and tangent planes}\label{subsec:3-1}
	We recall the notation of~\cite{Allard1972}. We identify an unoriented
	$d$-plane with the orthogonal projection~$P$ onto
	it. A~$d$-varifold~$V$ is a~positive Radon
	measure in the variables~$(X, P)$. We denote its projection onto the
	first variable by~$\lVert V \rVert$. For a~smooth
	hypersurface~$M$ of locally finite area with
	unit~normal~$\nu$, the associated
	varifold~$\lvert M \rvert$ is given by
	\begin{equation*}
		\lvert M \rvert(F) = \int_{M} F(X, I_{n} - \nu \otimes \nu) \, d \mathcal{H}^{d}(X).
	\end{equation*}
	The projection is independent of the choice of~$\nu$. Then
	a~test~function expressed in terms of~$\nu$ must be even
	in~$\nu$. For an integral varifold we use the~same formula on
	a~countably rectifiable set, taking the approximate tangent~plane and including the integer
	multiplicity in the area integral. Varifold convergence means weak convergence against
	compactly supported continuous functions. We say that~$V$ is stationary
	in~$\Omega$ if
	\begin{equation*}
		\int P:DY(X) \, dV(X, P) = 0
		\qquad (Y \in C_{c}^{1}(\Omega; \R^{d + 1})).
	\end{equation*}
	Here~$P:DY = \sum_{i, j}P_{ij} \partial_{j}Y_{i}$. On a~smooth sheet
	this is the tangential divergence. A~point of the support is regular if the support coincides
	locally with a~single smooth embedded hypersurface. We
	write~$\lvert A_{M} \rvert = \lvert D_{M} \nu \rvert$ for the norm of
	its second fundamental form.
	
	\begin{lemma}\label{lem:3-1}
		Let~$V$ be a~stationary integral~$d$-varifold in
		an open~set~$\Omega$. If its support in~$\Omega$
		is a~connected $C^{1}$ hypersurface $M$, then
		there exists a~positive integer $k$ such~that the multiplicity
		of~$V$ is~$k$
		at~$\mathcal{H}^{d}$-almost~every~point of~$M$.
	\end{lemma}
	
	\begin{proof}
		Since~$M$ is connected, it suffices to work in a~graph~chart.
		Let~$K$ be the graph over a~closed~ball in the chart. Choose
		a~nonnegative radial function~$\psi \in C_{c}^{\infty}(B_{1}^{d + 1})$
		with~$\int_{\R^{d}} \psi(x, 0) \, dx = 1$.
		Define~$a$ by
		\begin{equation*}
			a(z, r) = r^{-d} \int \psi((X - z)/r) \, d \lVert V \rVert(X), \qquad z \in K .
		\end{equation*}
		We claim that
		$\sup_{z \in K} \operatorname{dist}(a(z, r), \mathbb{Z}) \to 0$
		as~$r \downarrow 0$. To prove this, take
		any~$z_{j} \in K$ and~$r_{j} \downarrow 0$.
		Passing to a~subsequence, we may assume that~$z_{j} \to z \in K$. The
		monotonicity formula yields, for fixed small~$\rho > 0$
		and~$Lr_{j} < \rho$,
		\begin{equation*}
			r_{j}^{-d} \lVert V \rVert(B_{Lr_{j}}(z_{j}))
			\leq (L/\rho)^{d} \lVert V \rVert(B_{\rho}(z_{j})) \leq C_{K}L^{d} .
		\end{equation*}
		By Allard's compactness theorem~\cite[Theorem~6.4]{Allard1972}, a~subsequence of the rescaled
		varifolds converges to a~stationary integral varifold. Since~$M$ is of
		class~$C^{1}$, the limit is supported
		in~$T_{z}M$. After a~rotation we may assume
		that~$T_{z}M = \R^{d} \times \{0\}$. The weight measure of the limit is
		then~$w \, \mathcal{H}^{d}\restriction \R^{d}$,
		with~$w$ integer valued. Testing stationarity in
		the~$i$th coordinate direction
		yields~$\int w \partial_{i} \zeta = 0$
		for~every~$\zeta \in C_{c}^{1}(\R^{d})$ and
		every~$1 \leq i \leq d$. Hence~$w$ is a~constant
		integer, possibly zero. By our choice of~$\psi$, we
		obtain~$a(z_{j}, r_{j}) \to w$, as~claimed.
		
		Then for~some~$r_{0} > 0$ the image
		of~$K \times (0, r_{0})$ under~$a$ lies
		in~$\bigcup_{k \in \mathbb{Z}}(k - 1/4, k + 1/4)$.
		As~$a$ is continuous and~$K \times (0, r_{0})$ is
		connected, the image lies in a~single interval of this union. By differentiation on the
		graph, for almost~every~$z \in K$ the
		limit~$\lim_{r \downarrow 0}a(z, r)$ is the integer density
		of~$V$ at~$z$. This density must be the center of
		the interval. Since~$M$ is the support of~$V$,
		the density cannot vanish. The constants agree on overlapping charts.
	\end{proof}
	
	\subsection{Exclusion of a common boundary}\label{subsec:3-2}
	\begin{lemma}\label{lem:3-2}
		Let~$d \geq 2$ and let $\Omega \subset \R^{d + 1}$
		be open. Let~$M_{j}$ be smooth oriented embedded hypersurfaces
		in~$\Omega$, possibly cut along piecewise smooth boundaries. We require
		their closures relative to~$\Omega$ to be properly embedded manifolds
		with corners and interior $M_{j}$. We
		write~$\partial M_{j}$ for the union of the boundary faces
		in~$\Omega$ and~$A_{j} = A_{M_{j}}$ for the
		second fundamental form of~$M_{j}$. Suppose that for~every~compact
		$K \subset \Omega$,
		\begin{equation*}
			\sup_{j} \int_{M_{j} \cap K}(1 + \lvert A_{j} \rvert^{2}) \, d \mathcal{H}^{d} < \infty, \qquad
			\mathcal{H}^{d - 1}(\partial M_{j} \cap K) \longrightarrow 0,
		\end{equation*}
		and that~$\lvert M_{j} \rvert$ converges to an integral stationary
		varifold $V$. Then no singular point has a neighborhood where the
		support of~$V$ consists of finitely many embedded
		$C^{1, \alpha}$ hypersurfaces with boundary meeting only along a~common
		$C^{1, \alpha}$ boundary through that point,
		for~any~$0 < \alpha < 1$.
		
		We shall also use the following integration by parts formula on a
		hypersurface $M$ satisfying the same smoothness and properness
		assumptions up to its boundary faces.
		Define~$P = P_{TM}$
		and~$\mathsf{A}_{ikl} = P_{iq} \partial_{q}P_{kl}$
		as~in~\cite{Hutchinson1986}. Since only tangential derivatives occur, we can use any smooth
		extension of~$P$. For~each~$i$ and every
		compactly supported~$C^{1}$
		function~$\Psi(X, P)$, the formula reads
		\begin{equation} \label{eqn:3-1}
			\int_{M} \left(P_{ij} \partial_{X_{j}} \Psi +
			\mathsf{A}_{ikl} \partial_{P_{kl}} \Psi +
			\mathsf{A}_{jij} \Psi \right) \, d \mathcal{H}^{d}
			= \int_{\partial M} \Psi \eta_{i} \, d \mathcal{H}^{d - 1}.
		\end{equation}
		Here~$\eta$ denotes the outward unit conormal, and we sum over repeated
		indices. In the matrix variable we extend the test~function smoothly to a neighborhood of the
		orthogonal projectors. Moreover,
		$\lvert\mathsf{A}\rvert^2=2\lvert A_M\rvert^2$.
	\end{lemma}
	
	\begin{proof}
		Suppose first that~$\int_{M_{j}} \lvert A_{j} \rvert \to 0$ locally. We
		claim that the limit cannot be a~union of~two or more distinct planes of positive integer
		multiplicity containing a~common~$(d - 1)$-dimensional axis.
		A~rescaling at a~suitable point of the common boundary will reduce the general case to this
		one.
		
		Suppose otherwise. Choose
		coordinates~$(z, x, t) \in \R^{d - 1} \times \R^{2}$ in which the axis
		is~$\{x = t = 0\}$ and the planes have
		equations~$t = bx$ with all slopes~$b$ finite.
		Denote the corresponding multiplicities and projections
		by~$q_{b} \geq 1$ and~$P_{b}$, respectively.
		Fix~$L > 4 + 4\max_{b} \lvert b \rvert$. A~fixed dilation about a~point
		on the axis allows us to work in a neighborhood
		of~$\overline{B}^{d - 1}_{2} \times [-2, 2] \times [-L, L]$. The
		integrals of~$\lvert A_{j} \rvert$ and the boundary areas still tend
		to~zero.
		
		We seek a~single slice on which we can approximate both the heights and the tangent~planes of
		the limiting graphs. Let~$\pi(z, x, t) = (z, x)$,
		$Q = B^{d - 1}_{1} \times (0, 1)$
		and~$Q' = B' \times I'\Subset Q$, where~$B'$ is
		a~ball and~$I'$ is an interval. For~each
		slope~$b$ and each sufficiently
		small~$\delta > 0$, choose a~smooth nonnegative function
		\begin{equation*}
			\chi(X, P) = \chi_{b, \delta}(t - bx, P - P_{b})
		\end{equation*}
		equal to~one near $(t - bx, P - P_{b}) = (0, 0)$ and supported where
		$\lvert t - bx \rvert + \lVert P - P_{b} \rVert < \delta$.
		Choose~$\delta < 1$ smaller~than the distance between any two distinct
		projectors. Above $Q$ this cutoff stays away from the top and bottom of
		the cylinder.
		
		On~$M_{j}$
		write~$P = I_{n} - \nu_{j} \otimes \nu_{j}$,
		$a = \nu_{j} \cdot e_{t}$. For
		almost~every~$\xi \in Q$, define the weighted
		count~$\rho_{j}(\xi)$ by
		\begin{equation*}
			\rho_{j}(\xi) = \sum_{X \in M_{j} \cap \pi^{-1}(\xi)} \lvert a \rvert \chi(X, P).
		\end{equation*}
		Since the Jacobian of~$\pi$ on~$M_{j}$
		is~$\lvert a \rvert$, the area~formula and varifold convergence yield
		\begin{equation*}
			\int_{Q} \rho_{j} \psi = \int_{M_{j}} a^{2} \chi \, \psi \circ \pi \, d \mathcal{H}^{d}
			\longrightarrow \frac{q_{b}}{\sqrt{1 + b^{2}}} \int_{Q} \psi
			\qquad (\psi \in C_{c}(Q)).
		\end{equation*}
		Indeed, $a^{2} = 1 - e_{t} \cdot Pe_{t}$ depends continuously on the
		plane, and the area factor of the limiting graph is~$\sqrt{1 + b^{2}}$.
		
		For~$Y \in C_{c}^{1}(Q'; \R^{d})$, extend~$Y$ by
		appending a~zero component and taking the extension to be independent
		of~$t$. Then~$T = aY - (\nu_{j} \cdot Y)e_{t}$ is
		tangent to~$M_{j}$ and satisfies
		\begin{equation*}
			\operatorname{div}_{M_{j}}T
			= a(\operatorname{div}Y - \nu_{j} \cdot DY \, \nu_{j})
			-\nu_{j} \cdot DY \, Pe_{t} = a \operatorname{div}Y .
		\end{equation*}
		In the first equality the terms involving derivatives of~$\nu_{j}$
		cancel by the symmetry of the second fundamental form, which
		yields~$D_{PY} \nu_{j} \cdot e_{t} = D_{Pe_{t}} \nu_{j} \cdot Y$. The
		last~equality uses~$DY \, e_{t} = 0$. Integrating the divergence
		of~$a \chi T$ and
		using~$\lvert D_{M_{j}}P \rvert \leq 2 \lvert A_{j} \rvert$, we obtain
		for~$\lVert Y \rVert_{\infty} \leq 1$
		\begin{equation*}
			\left\lvert \int_{Q'} \rho_{j} \operatorname{div}Y \right\rvert 
			\leq C_{\delta} \left(\mathcal{H}^{d - 1}(\partial M_{j} \cap K)
			+\int_{M_{j} \cap K} \lvert A_{j} \rvert \, d \mathcal{H}^{d} \right)
			+2 \int_{M_{j} \cap K} \lvert \partial_{X} \chi \rvert \, d \mathcal{H}^{d} ,
		\end{equation*}
		where~$K$ is a~fixed compact cylinder containing the support
		over~$\overline{Q'}$. In~$\partial_{X}$ we
		hold~$P$ fixed. It vanishes on each limiting branch when evaluated at
		the corresponding projector. Inserting an ambient cutoff equal to~one
		on~$K$ and applying varifold convergence, we see that the last~term
		tends to~zero.
		
		Then~$\lvert D \rho_{j} \rvert(Q') \to 0$. Since the boundary
		of~$Q'$ has measure~zero, the average
		of~$\rho_{j}$ over~$Q'$ tends
		to~$q_{b}/\sqrt{1 + b^{2}}$. The~$BV$ Poincar\'e
		inequality yields
		\begin{equation*}
			\int_{Q'} \left\lvert \rho_{j} - \frac{q_{b}}{\sqrt{1 + b^{2}}} \right\rvert \longrightarrow 0 .
		\end{equation*}
		Since~$q_{b} > 0$, we can exclude a~subset
		of~$Q'$ of measure~$o(1)$ so~that above each
		remaining~$\xi$ there is a~point
		satisfying~$\lvert t - bx \rvert + \lVert P - P_{b} \rVert < \delta$.
		As there are only finitely many slopes, we can
		take~$\delta_{j} \downarrow 0$ sufficiently slowly that the conclusion
		holds for~all slopes simultaneously with~$\delta = \delta_{j}$.
		
		Consider the slice at fixed~$z$. By Sard's theorem, for
		almost~every~$z$ this slice is a~smooth embedded curve except at its
		endpoints on the cut boundaries. To compute the Jacobian~$J$ of the
		projection onto the~$z$ coordinates,
		write~$\nu_{j} = (\nu_{z}, \nu_{x, t})$. The tangential gradients of
		the~$z$ coordinates have Gram
		matrix~$I_{d - 1} - \nu_{z} \otimes \nu_{z}$. Hence
		\begin{equation*}
			J^{2} = \det(I_{d - 1} - \nu_{z} \otimes \nu_{z}) = 1 - \lvert \nu_{z} \rvert^{2} = \lvert \nu_{x, t} \rvert^{2}.
		\end{equation*}
		Parametrize the slice by arclength. Its acceleration
		is~$\kappa(0, \nu_{x, t}/J)$, whose scalar product
		with~$\nu_{j}$ yields~$A_{j}(v, v) = \kappa J$
		up~to sign, with~$v$ the unit~tangent.
		Then~$\lvert \kappa \rvert J \leq \lvert A_{j} \rvert$. The
		coarea~formula yields
		\begin{equation*}
			\int dz \int_{(M_{j})_{z}} \lvert \kappa \rvert \leq \int_{M_{j}} \lvert A_{j} \rvert \longrightarrow 0
		\end{equation*}
		on the fixed compact cylinder. The projection of the cut boundaries onto
		the~$z$ coordinates has measure
		at~most~$\mathcal{H}^{d - 1}(\partial M_{j})$ there. Outside this
		projection, no endpoint in the rectangle can come from a~cut, and properness rules out any
		other endpoint. We have
		\begin{equation*}
			\int_{B'} \left(\int_{(M_{j})_{z}} \lvert \kappa \rvert +
			\bigl\lvert \{x \in I':\textnormal{the above approximation fails for some slope at }(z, x)\} \bigr\rvert 
			\right) \, dz = o(1),
		\end{equation*}
		where the curve integral is over the fixed compact cylinder. Removing the projections of the
		cut boundaries and the critical values leaves a~subset of~$B'$ of
		measure at~least~$\lvert B' \rvert/2$ for
		large~$j$. We can then choose a~regular slice on which both~terms tend
		to~zero. For~some~$x_{0} \in I'$ the approximation then holds for two
		distinct slopes at the~same point~$(z, x_{0})$.
		
		Let~$\tau$ denote the unit~tangent of a~selected arc, oriented
		so~that~$\tau_{x} > 0$ at the chosen point.
		Let~$\ell_{0}$ be the arclength parameter of this point
		and~$x_{0} \in I'$ its $x$ coordinate.
		Since~$\nu_{z} = o(1)$, we have~$J = 1 + o(1)$ at
		this point. Since the tangent to the section is perpendicular
		to~$\nu_{x, t}$ and~$P = P_{b} + o(1)$, we obtain
		\begin{equation*}
			\tau(\ell_{0}) = \frac{(1, b)}{\sqrt{1 + b^{2}}} + o(1).
		\end{equation*}
		Write~$\epsilon_{j}$ for the total absolute curvature in the rectangle.
		Up~to the first exit, arclength integration yields
		\begin{equation*}
			\lvert \tau(\ell) - \tau(\ell_{0}) \rvert \leq \int \lvert \kappa \rvert \, d \ell \leq \epsilon_{j} = o(1).
		\end{equation*}
		Apply this estimate in~both directions until the arc leaves the rectangle or returns to its
		starting point. Since~$\tau_{x} \geq (2 \sqrt{1 + b^{2}})^{-1}$ for~all
		sufficiently large~$j$, the arc cannot return and must leave the
		rectangle in finite arclength. Moreover,
		$dt/dx = \tau_{t}/\tau_{x} = b + o(1)$ uniformly. Hence
		\begin{equation*}
			\lvert t(x) - bx \rvert \leq \lvert t(x_{0}) - bx_{0} \rvert + \lvert x - x_{0} \rvert \sup \lvert \, dt/dx - b \rvert = o(1).
		\end{equation*}
		By the choice of~$L$, the arc cannot
		reach~$\lvert t \rvert = L$ before its projection
		covers~$[-1, 1]$. For~$b_{1} \ne b_{2}$, the
		height differences at~$x = 1$ and~$x = -1$
		are~$b_{1} - b_{2} + o(1)$
		and~$-(b_{1} - b_{2}) + o(1)$, respectively. They have opposite signs,
		so the graphs intersect. Their slopes there are distinct, contradicting embeddedness of the
		slice.
		
		For the general case, suppose that near a~singular point the support
		of~$V$ consists of the hypersurfaces~$\Sigma_{i}$
		in the statement, with common boundary~$L$. After shrinking the
		neighborhood we may assume that the interiors~$\Sigma_{i} \setminus L$
		are connected and pairwise disjoint. By~\textbf{\cref{lem:3-1}} each has constant positive
		integer multiplicity~$q_{i}$.
		Since~$\mathcal{H}^{d}(L) = 0$, there is no additional contribution
		from~$L$. On each interior graph, division of the stationarity identity
		by~$q_{i}$ yields the weak minimal surface equation. Uniform ellipticity
		on compact subsets of the chart and the Schauder estimates yield smoothness of the graph.
		
		At each~point~$z \in L$, the~$C^{1, \alpha}$
		parametrizations of the hypersurfaces, after dilation about $z$,
		converge together with their first derivatives to the parametrizations of the tangent
		half-hyperplanes. By the area~formula, the tangent varifold at~$z$ is
		unique and is the union of these half-hyperplanes with multiplicities
		$q_{i}$. In~particular, for small~$r$ we have
		$\lVert V \rVert(B_{r}(z)) \leq C_{z}r^{d}$, uniformly on compact
		subsets of~$L$.
		
		Passing to a~subsequence, we may assume that
		$\lvert A_{j} \rvert^{2} \mathcal{H}^{d}\restriction M_{j}\rightharpoonup \lambda$
		locally. Then for
		$\mathcal{H}^{d - 1}$-almost~every~$z \in L$,
		\begin{equation*}
			r^{2 - d} \lambda(B_{r}(z)) \longrightarrow 0 .
		\end{equation*}
		To prove this, fix a~compact portion~$K$ of~$L$.
		Since~$L$ is of class~$C^{1}$, we
		have~$\mathcal{H}^{d - 1}(K \cap B_{r}(X)) \leq C_{K}r^{d - 1}$
		for~every~$X$ and all sufficiently small~$r$.
		Let~$K_{1} \subset \Omega$ be a~fixed compact neighborhood
		of~$K$. Tonelli's theorem yields
		\begin{equation*}
			\int_{K} r^{2 - d} \lambda(B_{r}(z)) \, d \mathcal{H}^{d - 1}(z)
			\leq C_{K} r \, \lambda(K_{1}).
		\end{equation*}
		Taking~$r = 2^{-l}$ and summing over large~$l$,
		we obtain the desired convergence for almost~every~$z$ along these
		radii. For $2^{-l - 1} < r \leq 2^{-l}$, we use
		$B_{r}(z) \subset B_{2^{-l}}(z)$ and
		$r^{2 - d} \leq 2^{d - 2}(2^{-l})^{2 - d}$. This also proves the
		assertion when~$d = 2$.
		
		Choose such a~$z$. For~each~fixed integer
		$k \geq 1$, $r^{2 - d} \lambda(B_{2kr}(z)) \to 0$.
		Choose~$r_{i} \downarrow 0$ so~that these quantities are
		less~than~$1/i$ for~$k \leq i$ and
		$B_{2ir_{i}}(z)\Subset\Omega$.
		For~each~fixed~$i$, first let~$j \to \infty$ and
		then choose~$j(i)$ large~enough that
		\begin{equation*}
			M_{i}^{*} = r_{i}^{-1}(M_{j(i)} - z), \qquad
			\int_{M_{i}^{*} \cap B_{k}} \lvert A_{i}^{*} \rvert^{2} \, d \mathcal{H}^{d} < 2/i, \qquad
			\mathcal{H}^{d - 1}(\partial M_{i}^{*} \cap B_{k}) < 1/i \quad (k \leq i).
		\end{equation*}
		Indeed the scaling factors are~$r_{i}^{2 - d}$
		and~$r_{i}^{1 - d}$, respectively. For the first~bound test the
		curvature measure with a~cutoff equal to~one on~$B_{kr_{i}}(z)$ and
		supported in~$B_{2kr_{i}}(z)$. Require also that the varifold integrals
		on~$M_{i}^{*}$ differ by less~than~$1/i$ from
		those on the dilation of~$V$ for the first $i$
		members of a~countable determining family, including cutoffs on all integer balls. The
		rescaled surfaces then converge to the tangent cone $C$ described
		above. Their areas are locally bounded, so
		$\int \lvert A_{i}^{*} \rvert \to 0$ locally by Cauchy--Schwarz.
		
		To obtain~\eqref{eqn:3-1}, apply the tangential divergence theorem
		to~$\Psi(X, P)Pe_{i}$. The first~two terms on the left follow from the
		chain rule and~$P_{jq}P_{ji} = P_{qi}$. The remaining terms follow from
		\begin{equation*}
			\operatorname{div}_{M}(Pe_{i}) = P_{jq} \partial_{q} P_{ji}
			= \mathsf{A}_{jij}, \qquad (Pe_{i}) \cdot \eta = \eta_{i} .
		\end{equation*}
		The formula follows by applying the divergence theorem face by face, since the corners have
		zero~$\mathcal{H}^{d - 1}$ measure.
		Moreover,~$D_{v}P = -D_{v} \nu \otimes \nu - \nu \otimes D_{v} \nu$
		for~every tangent vector~$v$. The two terms are orthogonal
		since~$D_{v} \nu \perp \nu$. Summing the squared norms over an
		orthonormal basis of the tangent~space
		yields~$\lvert \mathsf{A} \rvert^{2} = 2 \lvert A \rvert^{2}$.
		
		Take~$\Psi = \chi(P)Y_{i}(X)$ in~\eqref{eqn:3-1},
		with~$Y$ compactly supported and~$\chi$ smooth.
		Sum over~$i$ and apply the formula to the rescaled hypersurfaces.
		Since~$\lvert \mathsf{A} \rvert = \sqrt{2} \lvert A \rvert$ and the
		integral of~$\lvert A \rvert$ tends to~zero locally, both~terms
		containing~$\mathsf{A}$ vanish in~the~limit. The bound on the rescaled
		boundary area yields the~same conclusion for the boundary integral. We obtain
		\begin{equation*}
			\int \chi(P) \operatorname{div}_{P} Y \, dC = 0.
		\end{equation*}
		Fix one of the finitely many planes containing the half-hyperplanes
		of~$C$. Choose~$\chi$ equal to~one at the
		projector onto this plane and zero at the other projectors. The half-hyperplanes in the
		chosen plane form a~stationary varifold. Since the two possible conormals are opposite, the
		total multiplicity on one~side equals that on the other. Then each plane is complete.
		
		If there were two distinct planes, applying the first~part of the proof
		to~$M_{i}^{*}$ would yield a contradiction. Hence all the tangent
		half-hyperplanes lie in one plane.
		
		We have proved that the tangent~planes coincide
		at~$\mathcal{H}^{d - 1}$-almost~every~point of the edge. Such points
		are dense in each smaller patch. The tangent~planes of the finitely many incident pieces vary
		continuously up~to the edge and therefore agree everywhere along it.
		The~$C^{1, \alpha}$ parametrizations yield a~unique tangent varifold at
		each edge~point, namely the weighted union of the corresponding linear half-hyperplanes.
		
		Dilations preserve stationarity, and the first~variation passes to the limit under varifold
		convergence. This tangent varifold is therefore stationary. As all the half-hyperplanes lie
		in one plane, the total weights on the two sides must be equal and positive. In~particular,
		at~least one piece meets the edge from each~side.
		
		At a~fixed edge~point, project onto the common tangent~plane. By the inverse function theorem
		up~to the boundary, each~piece is a~$C^{1, \alpha}$ graph on one~side
		of the projected edge~$x_{d} = h(x')$. Choose the base
		cylinder~$D$ small~enough that each~side is connected and each~graph
		covers its side.
		
		Join one graph from each~side. Their values agree along the edge, as do their gradients,
		since the tangent~planes agree there. The resulting function~$g$
		is~$C^{1, \alpha}$ on~$D$. To compare gradients
		at points on opposite sides, use a~point where the segment joining them meets the edge.
		
		On each open~side the vector
		field~$b(Dg) = Dg/\sqrt{1 + \lvert Dg \rvert^{2}}$ has zero divergence.
		For $\phi\in C_c^\infty(D)$, let
		$D^\pm_\varepsilon=\{x\in D:\pm(x_d-h(x'))>\varepsilon\}$
		and $x_h=(x',h(x'))$. The two outward unit normals on the cut surfaces are
		$\mp(-Dh,1)/\sqrt{1+\lvert Dh\rvert^2}$. Since $Dg$ is continuous across
		the edge, integration by parts on each side yields
		\begin{equation*}
			\lim_{\varepsilon\downarrow0}
			\int_{D^\pm_\varepsilon} b(Dg)\cdot D\phi\,dx
			=\mp\int_{\{x':\,x_h\in D\}}
			\phi(x_h)\,b(Dg(x_h))\cdot(-Dh(x'),1)\,dx' .
		\end{equation*}
		Adding the two equalities, we obtain
		\begin{equation*}
			\int_{D} b(Dg) \cdot D \phi \, dx = 0 .
		\end{equation*}
		On smaller cylinders this equation is uniformly elliptic. Indeed, each difference quotient
		of~$g$ satisfies a~linear equation in divergence form. Its coefficient
		matrix is the average of~$Db$ along the segment joining the two
		gradients. These matrices have uniformly bounded~$C^{\alpha}$ norms.
		Interior Schauder estimates and passage to the limit
		yield~$Dg \in C^{1, \alpha}$ locally. Iteration yields smoothness.
		
		To prove uniqueness, suppose two graphs lie on the~same side. Join both to a~single graph on
		the other side. The resulting smooth functions~$g_{1}$
		and~$g_{2}$ coincide on one~side and have disjoint graphs on the other.
		Interchanging the indices if~necessary, we
		have~$w = g_{1} - g_{2} \geq 0$ on~$D$.
		Subtracting the equations yields
		\begin{equation*}
			\operatorname{div}(B Dw) = 0, \qquad
			B = \int_{0}^{1} Db \bigl(Dg_{2} + \tau(Dg_{1} - Dg_{2}) \bigr) \, d \tau .
		\end{equation*}
		For~every vector~$h$,
		\begin{equation*}
			h \cdot Db(\xi)h =
			\frac{(1 + \lvert \xi \rvert^{2}) \lvert h \rvert^{2} - (\xi \cdot h)^{2}}{(1 + \lvert \xi \rvert^{2})^{3/2}}
			\geq (1 + \lvert \xi \rvert^{2})^{-3/2} \lvert h \rvert^{2}.
		\end{equation*}
		Then~$B$ is smooth and uniformly elliptic on a~smaller cylinder.
		Since~$w$ vanishes at an interior point, the strong minimum
		principle~\cite[Theorem~3.5]{GT} yields~$w \equiv 0$, a contradiction.
		The~same argument applies on the opposite side. The support is therefore a~single
		smooth~graph near the given point, contradicting its singularity.
	\end{proof}
	
	\subsection{Classification and the curvature inequality}\label{subsec:3-3}
	\begin{proposition}\label{prop:3-1}
		Let~$2 \leq d \leq 6$. Suppose~$V$ is an integral
		stationary $d$-varifold in~$\R^{d + 1}$ with
		$\lVert V \rVert(B_{r}(z)) \leq C r^{d}$
		for~every~$z$ and~$r > 0$. Assume either that its
		support is a~smooth embedded hypersurface or that it has the approximating hypersurfaces
		of~\textbf{\cref{lem:3-2}}. Write
		$S = \operatorname{spt} \lVert V \rVert$ and let
		$S_{\mathrm{reg}}$ be the regular part of~$S$.
		Suppose
		\begin{equation*}
			\int_{S_{\mathrm{reg}}} \lvert A \rvert^{2} \phi^{2} \, d \mathcal{H}^{d}
			\leq \int_{S_{\mathrm{reg}}} \lvert \nabla_{S} \phi \rvert^{2} \, d \mathcal{H}^{d}
			\qquad (\phi \in C_{c}^{1}(S_{\mathrm{reg}})).
		\end{equation*}
		Then~$V$ is a~finite~sum of parallel affine hyperplanes with constant
		positive integer multiplicities.
	\end{proposition}
	
	\begin{proof}
		For~$V = 0$ the empty~sum yields the conclusion. Assume henceforth
		that~$V \ne 0$. Fix~$\alpha = 1/4$,
		$a \in S$ and~$r > 0$.
		Write~$V_{r}$ for the image of~$V$
		under~$T_{r}(X) = (X - a)/r$, restricted
		to~$B_{2}$.
		
		We verify that~$V_{r}$ belongs to the
		class~$\mathcal{S}_{\alpha}$ of~\cite[Section~3]{Wickramasekera2014}.
		The support contains
		the~origin,~$\lVert V_{r} \rVert(B_{2}) \leq 2^{d} C$, and stationarity
		(S1) follows by scaling. For (S2), pull a~compactly supported intrinsic test~function on the
		regular part back to~$B_{2r}(a)$ and extend it by~zero on the rest of
		the regular part of~$V$. Both integrals in the stability inequality
		acquire the factor~$r^{2 - d}$, with area counted once. The structural
		condition (S3) follows from~\textbf{\cref{lem:3-2}} in the approximation case and is
		automatic for smooth support. For~$2 \leq d \leq 6$, it follows
		from~\cite[Theorem~3.1]{Wickramasekera2014}
		that~$S = \operatorname{spt} \lVert V \rVert$ is smooth everywhere.
		
		For~$r_{j} \to \infty$, the compactness part of the~same theorem yields
		a~smoothly convergent subsequence on compact subsets of~$B_{2}$,
		possibly with several sheets. The limit contains the~origin. Indeed, monotonicity for
		stationary varifolds and the positive integer density at~$a$
		yield~$\lVert V_{r_{j}} \rVert(\overline{B}_{\rho}) \geq \omega_{d} \rho^{d}$
		for~$0 < \rho < 2$. Smooth convergence bounds the curvatures of the
		sheets through the~origin, so
		\begin{equation*}
			r_{j} \lvert A_{S}(a) \rvert = \lvert A_{T_{r_{j}}(S)}(0) \rvert \leq C_{a}.
		\end{equation*}
		Letting~$j \to \infty$ yields~$A_{S}(a) = 0$
		for~every~$a \in S$. The tangent~plane is therefore constant on each
		connected component of~$S$. Each~component is open in an affine plane
		and, since~$S$ is closed, is also closed in that plane. Hence
		each~component is an entire plane. Distinct components are disjoint, so these planes are
		parallel. By~\textbf{\cref{lem:3-1}} each has constant positive integer multiplicity.
		
		For~any finite collection of components~$\Sigma_{i}$ with weights
		$q_{i}$, each ratio
		$\mathcal{H}^{d}(\Sigma_{i} \cap B_{R})/(\omega_{d}R^{d})$ tends
		to~one. Consequently
		\begin{equation*}
			\sum_{i} q_{i} \leq \liminf_{R \longrightarrow \infty}
			\frac{\lVert V \rVert(B_{R})}{\omega_{d}R^{d}} \leq C/\omega_{d}.
		\end{equation*}
		Since~$q_{i} \geq 1$, this bounds the total number of components.
	\end{proof}
	
	\begin{lemma}\label{lem:3-3}
		Let~$V$ be an integral stationary $d$-varifold.
		Write $\langle \, \cdot \, \rangle_{j}$ for integration over a~family
		of smooth hypersurfaces with cuts as~in~\textbf{\cref{lem:3-2}}, followed by integration in
		the parameters against a~nonnegative measure. Write~$A_{j}$ for the
		second fundamental form on each surface. Suppose that for~every continuous compactly
		supported test~$f(Z, P)$,
		\begin{equation*}
			\langle f \rangle_{j} \longrightarrow b_{*} V(f), \qquad b_{*} > 0 .
		\end{equation*}
		On every~compact subset assume that the averaged boundary area tends to~zero and the averaged
		integral of~$\lvert A_{j} \rvert^{2}$ is bounded. Then for~any
		$\phi \in C_{c}^{\infty}$ supported away from the singular set
		of~$V$,
		\begin{equation*}
			b_{*} \int_{\operatorname{reg}V} \phi^{2} \lvert A_{V} \rvert^{2} \, d \lVert V \rVert
			\leq \liminf_{j} \langle \phi^{2} \lvert A_{j} \rvert^{2} \rangle_{j} .
		\end{equation*}
	\end{lemma}
	
	\begin{proof}
		First extend the tangent projection~$P_{0}(Z)$ smoothly to a
		neighborhood of the regular part of the support of~$V$
		meeting~$\operatorname{supp} \phi$. Use local~graph charts and
		a~partition of unity, then multiply by a~cutoff.
		Define~$B_{ikl} = (P_{0})_{ia} \partial_{a}(P_{0})_{kl}$. On the limiting
		surface only tangential derivatives enter this expression.
		For~each~$i$, take as the test~function in~\eqref{eqn:3-1}
		\begin{equation*}
			\Psi_{i}(Z, P) = \phi(Z)^{2} B_{ikl}(Z) \bigl(P_{kl} - (P_{0})_{kl}(Z) \bigr)
		\end{equation*}
		where we sum over $k, l$. Integrating~\eqref{eqn:3-1} in the parameters
		and summing over $i$, we see that the boundary term tends to~zero by
		the assumption on the averaged boundary area. As~in the proof of~\eqref{eqn:3-1},
		$\lvert \mathsf{A}^{j} \rvert^{2} = 2 \lvert A_{j} \rvert^{2}$ on the
		approximating surfaces
		and~$\lvert B \rvert^{2} = 2 \lvert A_{V} \rvert^{2}$ on the regular
		support. Since~$\Psi_{i} = 0$ on~$V$,
		Cauchy--Schwarz yields
		\begin{equation*}
			\left\lvert \left\langle \sum_{i, a} \mathsf{A}^{j}_{aia}\Psi_{i} \right\rangle_{j} \right\rvert 
			\leq C \langle \mathbf{1}_{\operatorname{supp} \phi} \lvert \mathsf{A}^{j} \rvert^{2} \rangle_{j}^{1/2}
			\left\langle \sum_{i} \lvert \Psi_{i} \rvert^{2} \right\rangle_{j}^{1/2}
			\longrightarrow 0 .
		\end{equation*}
		At~$P = P_{0}$, differentiation with respect
		to~$Z$ followed by contraction with~$P$ and
		summation
		yields~$-\phi^{2} B_{ikl}(P_{0})_{ia} \partial_{a}(P_{0})_{kl} = -\phi^{2} \lvert B \rvert^{2}$.
		Differentiation with respect to~$P_{kl}$
		yields~$\phi^{2} B_{ikl}$. Hence
		\begin{equation*}
			\langle \phi^{2} B:\mathsf{A}^{j} \rangle_{j}
			\longrightarrow b_{*} \int \phi^{2} \lvert B \rvert^{2} \, d \lVert V \rVert.
		\end{equation*}
		Completing the square, we obtain
		\begin{align*}
			\liminf_{j} \langle \phi^{2} \lvert A_{j} \rvert^{2} \rangle_{j}
			&\geq \lim_{j} \left(\langle \phi^{2} B:\mathsf{A}^{j} \rangle_{j}
			-\tfrac{1}{2} \langle \phi^{2} \lvert B \rvert^{2} \rangle_{j} \right)\\
			&= \tfrac{b_{*}}{2} \int \phi^{2} \lvert B \rvert^{2} \, d \lVert V \rVert
			= b_{*} \int_{\operatorname{reg}V} \phi^{2} \lvert A_{V} \rvert^{2} \, d \lVert V \rVert.
		\end{align*}
		The last~equality uses
		$\lvert B \rvert^{2} = 2 \lvert A_{V} \rvert^{2}$ on the smooth
		surface.
	\end{proof}
	
	\section{The limiting hyperplane and its multiplicity}\label{sec:4}
	Throughout~\textbf{Sections~\ref{sec:4}--\ref{sec:8}} we
	assume~$1 < p < 2$ unless stated otherwise. We apply the results
	of~\textbf{Section~\ref{sec:3}} to the level surfaces
	of~$U = \mathcal{P}u$. For a~fixed nonconstant stable~solution
	satisfying~\eqref{eqn:1-4}, we show that the multiplicity of the limiting hyperplane is
	independent of the choice of radii.
	
	\subsection{Quantization of the limiting measures}\label{subsec:4-1}
	\begin{proposition}\label{prop:4-1}
		Let~$2 \leq d \leq 6$, $n = d + 1$,
		$1 < p < 2$, and let~$u_{j}$ be bounded stable
		entire classical solutions in~$\R^{n}$ for the~same
		$p$. Let~$R_{j} \to \infty$. Suppose there
		is~$C_{0} < \infty$ such~that
		for~each~fixed~$b \geq 1$,
		\begin{equation} \label{eqn:4-1}
			\int_{B_{bR_{j}}} \lvert Du_{j} \rvert \, dX \leq C_{0} (bR_{j})^{d}
			\qquad \textnormal{for all } j \geq j(b).
		\end{equation}
		The constant~$C_{0}$ is independent of~$b$. For
		a~fixed~$u_{j}$ we impose no estimate at arbitrary centers and radii.
		With~$e_{j}$ and~$M_{j}$
		as~in~\textbf{\cref{lem:2-10}}, define the dilation~$T_{j}$ and the two
		measures by
		\begin{equation*}
			T_{j}(X) = X/R_{j}, \quad
			\mathfrak{e}_{j} = R_{j}^{-d}(T_{j})_\#(e_{j} \, dX), \quad
			\mathfrak{M}_{j} = R_{j}^{-d}(T_{j})_\#(M_{j} \, dX).
		\end{equation*}
		Then there exist a~subsequence and an integral varifold $V$
		such~that~$V$ is a~finite~sum of parallel affine planes with integer
		multiplicities and
		\begin{equation*}
			\mathfrak{e}_{j}\rightharpoonup \sigma_{p} \lVert V \rVert, \qquad
			\mathfrak{M}_{j}\rightharpoonup \sigma_{p}(\nu \otimes \nu) \lVert V \rVert.
		\end{equation*}
		Here~$\nu$ denotes a~unit normal, the empty~sum is permitted, and the
		total multiplicity is bounded in terms of~$d, p, C_{0}$. Moreover,
		for~any compact interval~$I\Subset(-1, 1)$ and any continuous compactly
		supported function~$F$ of the position and the unit~normal, even in the
		normal, we have
		\begin{equation} \label{eqn:4-2}
			\int_{I} \left\lvert R_{j}^{-d} \int_{\{u_{j} = c\}}F(X/R_{j}, Du_{j}/\lvert Du_{j} \rvert) \, d \mathcal{H}^{d}
			-V(F) \right\rvert \, dc \longrightarrow 0 .
		\end{equation}
		In~$V(F)$ we identify an unoriented plane with its two normals.
	\end{proposition}
	
	\begin{proof}
		Write~$R = R_{j}$, $u = u_{j}$,
		$U = \mathcal{P}u_{j}$ and suppress the index~$j$
		in~$e_{j}$ and~$M_{j}$. The derivative bounds
		in~\textbf{\cref{lem:2-3}} are uniform in~$j$.
		By~\textbf{\cref{lem:2-5}} all comparison layers have the~same
		profile~$q$. Their extensions have the
		profile~$Q$ of~\textbf{\cref{lem:2-11}}. More precisely,
		\begin{equation*}
			\int_{\R^{d}}P_{y}^{(d + 1)}(x, t) \, dx
			= \kappa_{d + 1, p} \frac{\pi^{d/2} \Gamma((1 + p)/2)}
			{\Gamma((d + 1 + p)/2)}
			\frac{y^{p}}{(t^{2} + y^{2})^{(1 + p)/2}} = P_{y}^{(1)}(t).
		\end{equation*}
		Reversing the normal accounts for either orientation.
		
		We begin with derivative estimates for~$U$ in large balls.
		Define~$g = \lvert D_{X}U \rvert$
		and~$\nu = D_{X}U/g$ on~$\{g > 0\}$. For~each
		fixed~$b \geq 1$, the estimates~\eqref{eqn:4-1}, \eqref{eqn:2-17},
		\eqref{eqn:2-18} and~\eqref{eqn:2-24} yield
		\begin{equation} \label{eqn:4-3}
			\begin{aligned}
				\int_{B_{bR}} \bigl(e + 1 - u^{2} \bigr) \, dX
				+R^{2} \int_{B_{bR} \times (0, \infty)}g^{2} \lvert D \nu \rvert^{2} \, d \mu
				&\leq C(bR)^{d},\\
				\sup_{y > 0} \int_{B_{bR}} \lvert DU(X, y) \rvert \, dX
				&\leq C(bR)^{d}
			\end{aligned}
		\end{equation}
		for~all large~$j$. The constant is independent
		of~$b$, since $(bR)^{n - p} \leq (bR)^{d}$. In the
		second~estimate use $y^{p - 1}(bR)^{n - p} \leq (bR)^{d}$
		for~$y \leq bR$ and~$\lvert DU \rvert \leq C/y$
		for~$y > bR$.
		
		Fix a~compact interval~$I\Subset(-1, 1)$ of positive length and
		take~$T > 0$, $\eta > 0$. For the local
		comparison with radius~$L$ and
		tolerance~$\epsilon$, choose a~maximal family of disjoint unit balls
		centered at exceptional points in~$B_{bR}$. The concentric balls of
		radius two cover all the exceptional points there. By~\textbf{\cref{lem:2-9}} the number of
		balls is at~most
		\begin{equation*}
			CR^{-2} \int_{B_{2bR} \times (0, \infty)} \lvert D_{X}U \rvert^{2} \, d \mu
			\leq C_{b}R^{d - 2}
		\end{equation*}
		The constants here may depend on~$L$
		and~$\epsilon$. We claim that one can choose~$L$
		and~$\epsilon$ so~that outside the enlarged balls,
		wherever~$U \in I$ and~$0 \leq y \leq T$, the
		function~$g$ has a~positive lower~bound and
		\begin{equation*}
			\lvert D_{X}U \rvert = g_{y}(U) + O(\eta), \qquad U_{y} = r_{y}(U) + O(\eta),
		\end{equation*}
		where~$Q(t_{y}(c), y) = c$,
		$g_{y}(c) = Q_{t}(t_{y}(c), y)$ and
		$r_{y}(c) = Q_{y}(t_{y}(c), y)$. At the~trace we
		use~$Q(t, 0) = q(t)$ and~$Q_{y}(t, 0) = 0$.
		If~$X$ passes the test with~$L \geq 4(T + 1)$,
		write~$w$ for the difference between $u$ and its
		comparison function. By~\eqref{eqn:2-10}, at~$X$
		and~$0 < y \leq T$,
		\begin{equation*}
			\lvert P_{y}*w \rvert + \lvert D_{X}(P_{y}*w) \rvert + y^{1 - p} \lvert \partial_{y}(P_{y}*w) \rvert
			\leq C_{T}(\epsilon + L^{-p}).
		\end{equation*}
		Splitting the convolution $P_{y}*D^{2}w$ at~$L/2$
		yields the~same bound for the horizontal second derivatives. If the comparison function is
		a~well, then~$1 - \lvert U \rvert \leq C_{T}(\epsilon + L^{-p})$. This
		rules out~$U \in I$ when~$L$ is large
		and~$\epsilon$ is small. For uniform inversion
		on~$I \times [0, T]$ we use the estimate, valid
		for~$t > 0$,
		\begin{equation*}
			1 - Q(t, y) \leq 1 - q(t/2) + 2 \int_{\lvert h \rvert > t/2}P_{y}^{(1)}(h) \, dh
			\leq C_{T} t^{-p} \qquad (t \geq 1).
		\end{equation*}
		By oddness we have the analogous bound at the negative end.
		Hence~$t_{y}(c)$ remains in a~fixed compact interval even
		when~$c$ varies over a~slightly larger phase~interval. The continuity
		and strict positivity of~$Q_{t}$ on this compact~set
		yield~$g_{y}(c) \geq c_{I, T} > 0$.
		Differentiating~$Q(t_{y}(c), y) = c$ yields
		\begin{equation*}
			\partial_{c}g_{y}(c) = \frac{Q_{tt}}{Q_{t}}(t_{y}(c), y), \qquad
			\partial_{c}r_{y}(c) = \frac{Q_{ty}}{Q_{t}}(t_{y}(c), y).
		\end{equation*}
		The first quotient is bounded. The second is~$O_{I, T}(y^{p - 1})$ by
		the normal derivative estimate for~$q'$. At
		phase~$U$ the comparison errors are therefore
		$O_{I, T}(\epsilon + L^{-p})$ for~$g_{y}$ and
		$O_{I, T}((\epsilon + L^{-p})y^{p - 1})$
		for~$r_{y}$.
		
		Take~$L$ large and then~$\epsilon$ small, both
		independently of~$R$, to make the error
		at~most~$\eta$. For sufficiently small~$\eta$
		this also yields~$g \geq \tfrac{1}{2}\min_{I \times [0, T]}g_{y}(c) > 0$
		outside the enlarged balls in the specified range of phases and heights.
		
		We next choose the radii of the balls to be removed. For~each
		integer~$\ell \geq 2$ apply the comparison
		in~$B_{(\ell + 3)R_{j}}$
		with~$(c, y) \in [-1 + 1/\ell, 1 - 1/\ell] \times [0, \ell]$. Take the
		error at~most~$1/\ell$ and strictly less~than half the minimum
		of~$g_{y}(c)$ on this rectangle. We shall
		let~$\ell = \ell(j) \to \infty$ sufficiently slowly.
		For~$b_{j} \in (\ell, \ell + 1)$, define the
		domain~$D_{j}$ by
		\begin{equation*}
			D_{j} = B_{b_{j}R_{j}} \setminus \bigcup_{k} \overline{B}_{r_{j, k}}(X_{j, k}).
		\end{equation*}
		Take~$3 < r_{j, k} < 4$ so~that each deleted ball contains the
		concentric ball of radius two. Include the outer sphere among the boundary faces. For~each
		subfamily of spheres with centers~$Z_{i}$,
		define~$H(X) = (\lvert X - Z_{i} \rvert^{2})_{i}$ and apply Sard's theorem
		to
		\begin{equation*}
			X \mapsto H(X), \qquad X \mapsto (H(X), u(X)), \qquad
			(X, y) \mapsto (H(X), U(X, y), y) \quad (y > 0).
		\end{equation*}
		By Fubini's theorem, for almost~every choice of the squared radii the faces meet transversely
		and their intersections are transverse to the levels for
		almost~every~$(c, y)$ and to the~trace levels for
		almost~every~$c$. There are only finitely many subfamilies
		for~each~$j$.
		
		The gradient~bound on the rectangle holds up~to the boundary
		of~$D_{j}$. At transverse parameters the gradients of the level
		function and the active face functions are independent. These functions can then serve as
		part of a~local coordinate system. In~particular, the cut levels are oriented embedded
		hypersurfaces with corners as~in~\textbf{\cref{lem:3-2}}.
		
		In rescaled coordinates, fix a~compact set~$K \subset B_{\ell}$. The
		outer sphere is disjoint from~$K$. There are
		at~most~$C_{\ell} R_{j}^{d - 2}$ deleted balls. By~\eqref{eqn:2-17} and
		the uniform derivative bound, each~ball has bounded energy. Each boundary sphere also has
		bounded area. For~any subrectangle~$I \times [h, T]$ of the preceding
		rectangle, coarea on the boundary yields
		\begin{equation*}
			\int_{I} \int_{h}^{T} \mathcal{H}^{d - 1} \bigl(\partial [R_{j}^{-1}(\{U(\cdot, y) = c\} \cap D_{j})] \cap K\bigr) \, dy \, dc
			\leq C_{\ell, I, h, T, K}R_{j}^{-1}
		\end{equation*}
		with a~constant bounded by~$C_{\ell}$. Indeed, on each spherical face
		$S$ the unscaled boundary measure integrates
		in~$c$ to at~most
		$\int_{S} \lvert D_{S}U \rvert \, d \mathcal{H}^{d} \leq C \mathcal{H}^{d}(S)$.
		Since the scaling factor is~$R_{j}^{1 - d}$, after integration over the
		height interval the boundary term is bounded by
		$C_{\ell} R_{j}^{1 - d}R_{j}^{d - 2} = C_{\ell}/R_{j}$.
		
		We increase $C_{\ell}$ if~necessary so~that it bounds all the constants
		for this $\ell$. We can choose integers
		$j_{\ell}$ increasing strictly to~infinity such~that
		if~$j \geq j_{\ell}$, then
		$R_{j} \geq \ell C_{\ell}$ and~\eqref{eqn:4-1} holds on all the enlarged
		balls used for this $\ell$.
		Taking~$\ell(j) = \ell$ when
		$j_{\ell} \leq j < j_{\ell + 1}$, we have
		$\ell(j) \to \infty$. On each~fixed compact domain the normalized
		energy and the normalized area of the deleted spheres are
		$O(C_{\ell(j)}R_{j}^{-2})$, and the averaged scaled boundary areas tend
		to~zero. On each~fixed rectangle the gradient~bound stays positive uniformly
		in~$j$ by the comparison with~$g_{y}(c)$.
		
		We now show that the limits of the level integrals are independent
		of~$c$ and~$y$. Let~$F$ be
		a~smooth compactly supported test~function of position and tangent~plane, even in the normal.
		Choose~$b < \infty$ so~that the support of~$F$ in
		the position variable lies in~$B_{b}$. Define the level integral by
		\begin{equation*}
			L_{j}(c, y; F) = R_{j}^{-d} \int_{\{U(\cdot, y) = c\} \cap D_{j}}F(X/R_{j}, \nu) \, d \mathcal{H}^{d}.
		\end{equation*}
		Take~$b_{0} \in C_{c}^{1}(\operatorname{int} I)$
		with~$\lVert b_{0} \rVert_{\infty} \leq 1$ and
		define~$G(X, y) = F(X/R_{j}, \nu(X, y))$. The coarea~formula yields,
		for~every~$0 \leq y \leq T$,
		\begin{equation*}
			I_{j}(y) := \int_{I} b_{0}(c)L_{j}(c, y; F) \, dc
			= R_{j}^{-d} \int_{D_{j}} b_{0}(U)gG \, dX .
		\end{equation*}
		This expression is continuous at~$y = 0$, since the Poisson formula
		yields~$U \to u$ locally in the horizontal $C^{1}$
		norm. The integrands involving~$\nu$ below are supported in a~band
		where~$g \geq c_{I, T} > 0$ on the selected closure. We may extend them
		by~zero outside a~slightly larger band.
		
		Using~$D_{X}U = g \nu$
		and~$\partial_{y} g = \nu \cdot D_{X}U_{y}$
		for~$y > 0$, we compute
		\begin{align*}
			b_{0}'(U)gG &= \operatorname{div}_{X}(b_{0}(U)G \nu)
			-b_{0}(U) \operatorname{div}_{X}(G \nu),\\
			\partial_{y}(b_{0}(U)gG) &= \operatorname{div}_{X}(b_{0}(U)U_{y}G \nu)\\
			& \quad +b_{0}(U) \bigl[g \partial_{y}G - U_{y} \operatorname{div}_{X}(G \nu) \bigr].
		\end{align*}
		In the second formula the two terms containing $b_{0}'$ agree. The
		first formula holds also at the~trace. After integration in~$X$, the
		boundary terms in~both formulas, divided by~$R_{j}^{d}$, are bounded at
		each height by
		$C_{F, T}R_{j}^{-d} \mathcal{H}^{d}(\partial D_{j} \cap B_{bR_{j}}) = o(1)$
		since~$\lvert U_{y} \rvert \leq C$. In the interior use
		\begin{equation*}
			\lvert D_{X}G \rvert \leq C_{F}(R_{j}^{-1} + \lvert D_{X} \nu \rvert), \qquad
			\lvert \partial_{y}G \rvert \leq C_{F} \lvert \nu_{y} \rvert.
		\end{equation*}
		On
		$E_{j} = \{(X, y):X \in D_{j} \cap B_{bR_{j}}, \ 0 < y < T, \ U(X, y) \in I\}$,
		the volume of every horizontal slice is at~most
		$C \int_{B_{bR_{j}}}g \, dX \leq CR_{j}^{d}$. Then
		\begin{align*}
			R_{j}^{-d} \int_{E_{j}} \lvert D \nu \rvert \, dX \, dy
			&\leq R_{j}^{-d} \left(\int_{E_{j}}g^{2} \lvert D \nu \rvert^{2} \, d \mu \right)^{1/2}
			\left(\int_{E_{j}} \frac{y^{p - 1}}{d_{p}g^{2}} \, dX \, dy \right)^{1/2}\\
			&\leq C R_{j}^{-d}R_{j}^{(d - 2)/2}R_{j}^{d/2} = C/R_{j}
		\end{align*}
		by~\eqref{eqn:4-3}. The boundedness of~$g$
		and~$U_{y}$ and the second differentiation formula
		yield~$\int_{0}^{T} \lvert I_{j}'(y) \rvert \, dy = o(1)$ uniformly
		in~$b_{0}$. We integrate first from a~positive height and then let that
		height decrease to~zero. Using continuity at~zero and taking the supremum
		over~$b_{0}$ yields
		\begin{equation*}
			\sup_{0 \leq y \leq T}
			\lVert L_{j}(\cdot, y; F) - L_{j}(\cdot, 0; F) \rVert_{L^{1}(I)} = o(1).
		\end{equation*}
		Average in the height variable by
		setting~$\overline{L}_{j}(c) = T^{-1} \int_{0}^{T} L_{j}(c, y; F) \, dy$.
		Integrating the first~identity over~$D_{j} \times (0, T)$ and applying
		coarea on the left, we obtain from the~same estimates
		\begin{equation*}
			\lvert D_{c} \overline{L}_{j} \rvert(\operatorname{int} I)
			= \sup_{b_{0}} \left\lvert \int_{I} b_{0}'(c) \overline{L}_{j}(c) \, dc \right\rvert = o(1).
		\end{equation*}
		The one-dimensional $BV$ Poincar\'e inequality shows
		that~$\overline{L}_{j}$ differs from its mean
		in~$L^{1}(I)$ by~$o(1)$. By the comparison
		between heights, the distance of~$L_{j}(\cdot, y; F)$ from this mean
		satisfies the~same bound uniformly for~$0 \leq y \leq T$.
		
		At each height we have~$R_{j}^{-d} \int_{B_{bR_{j}}}g \, dX \leq C_{b}$.
		By coarea, the averages over any fixed rectangle~$I \times [0, T]$ are
		locally bounded. On one such rectangle the averages define positive measures on pairs
		consisting of a~point and an unoriented plane. Pass to a~subsequence on which these measures
		converge weakly to~$V$.
		
		Given a~second rectangle, apply the preceding estimates on a~rectangle containing both.
		Integrating the error over each of the two smaller rectangles shows that their averages
		differ by~$o(1)$. In~particular,
		\begin{equation} \label{eqn:4-4}
			\sup_{0 \leq y \leq T} \int_{I} \lvert L_{j}(c, y; F) - V(F) \rvert \, dc \longrightarrow 0.
		\end{equation}
		The bound on the areas integrated in~$c$ allows us to pass by uniform
		approximation to continuous compactly supported tests of position and tangent~plane.
		
		To prove that~$V$ is integral, we select one level surface
		for~each~$j$. Let~$\mathcal{R} = I \times (h, T)$
		with~$0 < h < T < \infty$. For
		almost~every~$(c, y) \in \mathcal{R}$, define the rescaled
		surface~$M_{j, c, y}$ by
		\begin{equation*}
			M_{j, c, y} = R_{j}^{-1} \bigl(\{U(\cdot, y) = c\} \cap D_{j}\bigr).
		\end{equation*}
		Write~$A_{j, c, y}$ for its second fundamental form. On any fixed
		compact~set~$K$, let $E_{j, \mathcal{R}, K}$
		denote the part of $D_{j} \times (0, \infty)$ with
		$(U, y) \in \mathcal{R}$ and~$X/R_{j} \in K$.
		Dilation by~$R_{j}^{-1}$ multiplies curvature
		by~$R_{j}$ and area by~$R_{j}^{-d}$. Coarea and
		the lower~bound on the gradient yield
		\begin{equation} \label{eqn:4-5}
			\begin{aligned}
				\int_{\mathcal{R}} \int_{M_{j, c, y} \cap K} \lvert A_{j, c, y} \rvert^{2} \, d \mathcal{H}^{d} \, dc \, dy
				&\leq R_{j}^{2 - d} \int_{E_{j, \mathcal{R}, K}}g \lvert D_{X} \nu \rvert^{2} \, dX \, dy\\
				&\leq C_{\mathcal{R}}R_{j}^{2 - d} \int_{E_{j, \mathcal{R}, K}}g^{2} \lvert D_{X} \nu \rvert^{2} \, d \mu
				\leq C_{\mathcal{R}, K}.
			\end{aligned}
		\end{equation}
		The last bound uses the angular estimate. The integrated boundary measure
		on~$K$ tends to~zero by the cut estimate.
		
		Let~$K_{k}$ be compact balls increasing
		to~$\R^{n}$ and choose a~countable
		family~$\{F_{k}\}$ of compactly supported continuous functions
		determining weak convergence. For~each~$K_{k}$ include a~nonnegative
		cutoff equal to~one on that ball. Write the Lebesgue average
		over~$\mathcal{R}$ as~$\mathbb{E}_{\mathcal{R}}$.
		For~each~$k$, define
		\begin{equation*}
			B_{j, k} = \int_{M_{j, c, y} \cap K_{k}} \lvert A_{j, c, y} \rvert^{2} \, d \mathcal{H}^{d}, \qquad
			e_{j, k} = \lvert L_{j}(c, y; F_{k}) - V(F_{k}) \rvert +
			\mathcal{H}^{d - 1}(\partial M_{j, c, y} \cap K_{k}).
		\end{equation*}
		For~each~fixed~$k$ we have
		$\mathbb{E}_{\mathcal{R}} B_{j, k} \leq C_{k}$ eventually and
		$\mathbb{E}_{\mathcal{R}} e_{j, k} \to 0$. Pass to a~subsequence on
		which the first $j$ bounds hold and
		$\mathbb{E}_{\mathcal{R}} \sum_{k \leq j}e_{j, k} \leq j^{-2}$. Since
		\begin{equation*}
			\mathbb{E}_{\mathcal{R}} \left(\sum_{k \leq j} \frac{2^{-k}B_{j, k}}{1 + C_{k}}
			+j \sum_{k \leq j}e_{j, k} \right) \leq 1 + j^{-1},
		\end{equation*}
		the sum is at~most~$3$ on a~set of positive measure.
		Choose~$(c_{j}, y_{j})$ in this set so~that all intersections with the
		faces are transverse. For~every fixed~$k$ and
		all~$j \geq k$ along this subsequence, we then have
		\begin{equation*}
			B_{j, k} \leq 3 \cdot 2^{k}(1 + C_{k}), \qquad e_{j, k} \leq 3/j.
		\end{equation*}
		The cutoff tests bound the local areas. The remaining tests identify the varifold limit
		as~$V$. On~$K_{k}$ the total first variation is
		bounded by
		\begin{equation*}
			\sqrt{d} \, \mathcal{H}^{d}(M_{j, c_{j}, y_{j}} \cap K_{k})^{1/2} B_{j, k}^{1/2}
			+\mathcal{H}^{d - 1}(\partial M_{j, c_{j}, y_{j}} \cap K_{k})
		\end{equation*}
		at the selected parameters, by tangential integration by parts. The hypersurfaces have
		multiplicity one, so Allard's compactness theorem~\cite[Theorem~6.4]{Allard1972} implies
		that~$V$ is integral. Once we establish the stationarity
		of~$V$, we can use these hypersurfaces in~\textbf{\cref{lem:3-2}}.
		
		We now compute the limits of the energy and the matrix measure.
		For~$0 < h \leq 1 \leq T$, the estimate~\eqref{eqn:2-18} yields
		\begin{equation*}
			R^{-d} \int_{B_{bR} \times ((0, h) \cup (T, \infty))} \lvert DU \rvert^{2} \, d \mu
			\leq C_{b}(h^{2 - p} + T^{1 - p} + R^{1 - p}).
		\end{equation*}
		We first let~$j \to \infty$, then let~$I$
		increase to~$(-1, 1)$, and finally
		let~$h \downarrow 0$ and~$T \uparrow \infty$.
		If~$h \leq y \leq T$, then applying
		$\lvert DP_{y} \rvert \leq Cy^{-1}P_{y}$ to the nonnegative functions
		$1 + u$ and~$1 - u$, respectively, we obtain
		$\lvert DU \rvert \leq C_{h}(1 - \lvert U \rvert)$. It follows that
		\begin{equation*}
			\int_{B_{bR} \cap \{\lvert U \rvert > 1 - \delta\}} \lvert DU \rvert^{2}
			\leq C_{h} \delta \int_{B_{bR}} \lvert DU \rvert \leq C_{b, h, T} \delta R^{d}
		\end{equation*}
		by~\eqref{eqn:4-3}. Likewise on the~trace,
		$W(u) \leq C \delta(1 - u^{2})$
		when~$\lvert u \rvert > 1 - \delta$, so its integral over those phases
		is~$O_{b}(\delta R^{d})$. The deleted balls have negligible normalized
		energy as shown above. For a~compactly supported smooth $\phi$,
		the~trace coarea identity is
		\begin{align*}
			R_{j}^{-d} \int_{D_{j} \cap \{u \in I\}} W(u) \phi(X/R_{j}) \, dX
			&= \int_{I} W(c)R_{j}^{-d} \int_{D_{j} \cap \{u = c\}}
			\frac{\phi(X/R_{j})}{\lvert Du \rvert} \, d \mathcal{H}^{d} \, dc\\
			&= \int_{I} \frac{W(c)}{g_{0}(c)}L_{j}(c, 0; \phi) \, dc + o(1).
		\end{align*}
		On this interval~$\lvert Du \rvert$
		and~$g_{0}(u)$ are bounded~below by~$c_{I} > 0$.
		The comparison with a~layer implies
		\begin{equation*}
			\left\lvert \frac{1}{\lvert Du \rvert} - \frac{1}{g_{0}(u)} \right\rvert 
			\leq c_{I}^{-2} \bigl\lvert \lvert Du \rvert - g_{0}(u) \bigr\rvert = o(1).
		\end{equation*}
		The integral of the rescaled areas over $I$ is bounded. By
		the~$L^{1}(I)$ convergence of the level integrals, the limit is
		\begin{equation*}
			\int \phi \, d \lVert V \rVert \int_{I} \frac{W(c)}{g_{0}(c)} \, dc, \qquad
			\int_{I} \frac{W(c)}{g_{0}(c)} \, dc
			= \int_{q^{-1}(I)}W(q(t)) \, dt .
		\end{equation*}
		Let~$I$ increase to~$(-1, 1)$. The omitted phases
		are controlled by $W(u) \leq C \delta(1 - u^{2})$ as~above. At positive
		height the coarea factor is~$1/g$. For the energy and the horizontal
		tensor, respectively, the densities on compact rectangles in the variables
		$(c, y)$ converge uniformly to
		\begin{equation*}
			\frac{d_{p} y^{1 - p}}{2} \left(g_{y}(c) + \frac{r_{y}(c)^{2}}{g_{y}(c)} \right),
			\qquad
			d_{p} y^{1 - p}g_{y}(c) \, \nu \otimes \nu .
		\end{equation*}
		In the second expression, $\nu$ denotes the normal of the level surface
		under consideration. We apply~\eqref{eqn:4-4} to~$\phi$
		and~$\phi \nu_{i} \nu_{k}$ and integrate against the bounded
		coefficients on each rectangle. By the preceding estimates we can let the rectangles increase to
		$(-1, 1) \times (0, \infty)$. For fixed~$y$ we
		make the change of variables $c = Q(t, y)$,
		$dc = Q_{t}(t, y) \, dt$. For example, we have
		\begin{equation*}
			\int_{-1}^{1} \frac{r_{y}(c)^{2}}{g_{y}(c)} \, dc
			= \int_{\R} \lvert Q_{y}(t, y) \rvert^{2} \, dt .
		\end{equation*}
		The full coefficients are
		then~$\tfrac{1}{2}(\sigma_{h} + \sigma_{v}) + \sigma_{W}$
		and~$\sigma_{h}$. Both equal~$\sigma_{p}$
		by~\eqref{eqn:2-26}. Hence
		\begin{equation*}
			\mathfrak{e}_{j}\rightharpoonup \sigma_{p} \lVert V \rVert, \qquad
			\int \phi \, d \mathfrak{M}_{j} \longrightarrow
			\sigma_{p} \int \phi(Z)(I_{n} - P) \, dV(Z, P).
		\end{equation*}
		At this point the normal projection $I_{n} - P$ may still depend on the
		point of integration.
		
		We now verify the hypotheses of~\textbf{\cref{prop:3-1}}. To prove stationarity
		of~$V$, fix~$Y \in C_{c}^{1}(\R^{n}; \R^{n})$.
		Using~$Y(X/R_{j})$ as a~test~function in~\eqref{eqn:2-25} and
		multiplying by~$R_{j}^{1 - d}$, we obtain
		\begin{equation*}
			0 = R_{j}^{-d} \int (eI_{n} - M):DY(X/R_{j}) \, dX
			\longrightarrow \sigma_{p} \int P:DY(Z) \, dV(Z, P).
		\end{equation*}
		Since~$\sigma_{p} > 0$, $V$ is stationary.
		
		For the growth bound, apply~\eqref{eqn:4-3} for~each fixed~$b \geq 1$.
		Since~$B_{b}$ is open,
		\begin{equation*}
			\sigma_{p} \lVert V \rVert(B_{b}) \leq \liminf_{j} \mathfrak{e}_{j}(B_{b}) \leq C b^{d} .
		\end{equation*}
		For~$z \in \R^{d + 1}$ and~$0 < r < b$,
		stationarity and the monotonicity formula~\cite[Section~5]{Allard1972} yield
		\begin{equation*}
			r^{-d} \lVert V \rVert(B_{r}(z)) \leq b^{-d} \lVert V \rVert(B_{b}(z))
			\leq C'(1 + \lvert z \rvert/b)^{d} .
		\end{equation*}
		Letting~$b \to \infty$ yields the desired estimate with a~constant
		independent of both center and radius.
		
		It remains to prove the stability inequality on the regular part
		of~$V$. Let~$\phi$ be a~smooth function of
		compact~support which vanishes in a neighborhood of the singular set
		of~$V$. We first~estimate the integral of the squared curvature on
		$\mathcal{R} = I \times (h, T)$ and then let~$I$
		increase to~$(-1, 1)$, $h \downarrow 0$
		and~$T \uparrow \infty$. For a~function of position and tangent~plane
		we use the notation
		\begin{equation*}
			\langle f \rangle_{j} = \int_{\mathcal{R}} b(c, y) \int_{M_{j, c, y}} f \, d \mathcal{H}^{d} \, dc \, dy,
			\qquad b(c, y) = d_{p} y^{1 - p}g_{y}(c), \qquad b_{\mathcal{R}} = \int_{\mathcal{R}} b(c, y) \, dc \, dy.
		\end{equation*}
		This notation will also be used for tensors of the approximating levels. By~\eqref{eqn:4-4},
		$\langle f \rangle_{j} \to b_{\mathcal{R}} V(f)$ for continuous
		compactly supported $f(Z, P)$, and~\eqref{eqn:4-5} bounds the local
		curvature integral with this weight.
		
		The estimates on the cuts imply that the averaged boundary areas tend to~zero.
		Then~\textbf{\cref{lem:3-3}} with~$b_{*} = b_{\mathcal{R}}$ yields
		\begin{equation*}
			b_{\mathcal{R}} \int_{\operatorname{reg}V} \phi^{2} \lvert A_{V} \rvert^{2} \, d \lVert V \rVert
			\leq \liminf_{j} \langle \phi^{2} \lvert A_{j, c, y} \rvert^{2} \rangle_{j} .
		\end{equation*}
		
		The norm of the second fundamental form of the original level surface is bounded
		by~$\lvert D_{X} \nu \rvert$. Applying coarea and rescaling as~before,
		we find
		\begin{align*}
			R_{j}^{2 - d} \int g^{2} \lvert D \nu \rvert^{2} \phi^{2}(X/R_{j}) \, d \mu
			&\geq \int_{\mathcal{R}} d_{p} y^{1 - p}
			\int_{M_{j, c, y}} g(R_{j}Z, y) \lvert A_{j, c, y} \rvert^{2} \phi^{2}(Z) \, d \mathcal{H}^{d}(Z) \, dc \, dy\\
			&= \langle \phi^{2} \lvert A_{j, c, y} \rvert^{2} \rangle_{j} + o(1).
		\end{align*}
		In the last~equality we replaced~$g$
		by~$g_{y}(c)$. The uniform error in this replacement multiplies an
		integral bounded by~\eqref{eqn:4-5}. Let~$j \to \infty$ and then
		exhaust~$(-1, 1) \times (0, \infty)$ by rectangles. The change of
		variables~$c = Q(t, y)$ for the layer extension yields the limiting
		coefficient
		\begin{equation*}
			d_{p} \int_{0}^{\infty} \int_{-1}^{1} y^{1 - p}g_{y}(c) \, dc \, dy
			= d_{p} \int_{0}^{\infty} \int_{\R} y^{1 - p}Q_{t}(t, y)^{2} \, dt \, dy = \sigma_{p}.
		\end{equation*}
		In~\eqref{eqn:2-21} take~$J = D_{X}U$ and test
		with~$\phi(X/R_{j})$, then multiply
		by~$R_{j}^{2 - d}$.
		Since~$\operatorname{tr}(I_{n} - P) = 1$, taking the~trace of the
		limiting matrix identity with test function~$\lvert D \phi \rvert^{2}$
		shows that the right-hand side tends
		to~$\sigma_{p} \int \lvert D \phi \rvert^{2} \, d \lVert V \rVert$.
		Dividing by~$\sigma_{p} > 0$ yields
		\begin{equation*}
			\int_{\operatorname{reg}V} \lvert A_{V} \rvert^{2} \phi^{2}d \lVert V \rVert
			\leq \int_{\operatorname{reg}V} \lvert D \phi \rvert^{2}d \lVert V \rVert.
		\end{equation*}
		Since~$D \phi$ vanishes near the singular support, we need no estimate
		for the measure of the singular set.
		
		The support of an intrinsic $C_{c}^{1}$ test on the regular part is
		covered by finitely many connected graph charts and hence meets only finitely many
		components. On each~component, choose a~tubular neighborhood of the support of the restricted
		test that avoids the singular support and all other components. Extend the test by nearest
		point projection and multiply by an ambient cutoff equal to~one near its support on the
		component.
		
		On the surface, the differential of the projection is the orthogonal projection onto the
		tangent~plane. Then the ambient gradient of the extension agrees there with the intrinsic
		gradient. By approximation in~$C^{1}$ we may use the extension in the
		preceding inequality. On each~component divide by the constant positive multiplicity given
		by~\textbf{\cref{lem:3-1}}. Summing yields the intrinsic stability inequality
		in~\textbf{\cref{prop:3-1}}.
		
		We have verified all the hypotheses of~\textbf{\cref{prop:3-1}}.
		Then~$V$ is a~finite~sum of parallel affine planes with total
		multiplicity at~most the growth constant divided by~$\omega_{d}$. The
		planes have a~common normal~$\nu$,
		so~$I_{n} - P = \nu \otimes \nu$ on~$V$. This
		proves the assertion about the matrix measure.
		
		Finally, we prove~\eqref{eqn:4-2}. By~\eqref{eqn:4-4}, we have
		$L_{j}(\cdot, 0; F) \to V(F)$ in~$L^{1}(I)$. The
		contribution from the balls removed in the definition of~$D_{j}$ is
		bounded by
		\begin{equation*}
			R_{j}^{-d} \lVert F \rVert_{\infty} \int_{\{u \in I\} \cap (B_{bR_{j}} \setminus D_{j})}
			\lvert Du \rvert \, dX = o(1)
		\end{equation*}
		by coarea, the uniform gradient~bound and the choice of the diagonal in the cut construction.
		This proves~\eqref{eqn:4-2}.
	\end{proof}
	
	\subsection{The multiplicity at infinity}\label{subsec:4-2}
	For a~bounded solution of~$-\Delta v = v - v^{3}$
	in~$\R^{n}$, Modica's formula~\cite{Modica1985,Modica1989} yields
	\begin{equation*}
		\frac{1}{2} \lvert Dv \rvert^{2} \leq W(v), \qquad
		\frac{d}{dR} \left[R^{1 - n} \int_{B_{R}}
		\left(\frac{1}{2} \lvert Dv \rvert^{2} + W(v) \right) \, dX \right] \geq 0 .
	\end{equation*}
	In~particular, if the quantity in brackets is bounded, it has a~limit
	as~$R \to \infty$. For the fractional equation we must show that the
	integer obtained along a~sequence of radii is independent of the sequence.
	
	\begin{proposition}\label{prop:4-2}
		Let~$2 \leq d \leq 6$ and let~$u$ satisfy the
		hypotheses of~\textbf{\cref{prop:2-1}} and~\eqref{eqn:1-4}. Let~$e, M$
		be as~in~\textbf{\cref{lem:2-10}} and~$\sigma_{p}$
		as~in~\textbf{\cref{lem:2-11}}. Then there exists an integer $m \geq 0$
		such~that for~any sequence $R_{j} \to \infty$, we can find
		a~subsequence and a~unit vector~$e_{0}$ with the following property.
		For~$T_{j}(X) = X/R_{j}$, we have
		\begin{align*}
			R_{j}^{-d}(T_{j})_\#(e \, dX)
			&\rightharpoonup \sigma_{p} m \mathcal{H}^{d}\restriction e_{0}^{\perp},\\
			R_{j}^{-d}(T_{j})_\#(M \, dX)
			&\rightharpoonup \sigma_{p} m(e_{0} \otimes e_{0}) \mathcal{H}^{d}\restriction e_{0}^{\perp} .
		\end{align*}
		The covariance integrals~$M_{R} = \int_{B_{R}}M(X) \, dX$ depend
		continuously on~$R$ and are nondecreasing in the positive semidefinite
		order. If~$\lambda_{1} \geq \lambda_{2} \geq \cdots$ are the eigenvalues,
		then as~$R \to \infty$ along the full family of radii,
		\begin{equation*}
			\frac{\lambda_{1}(M_{R})}{R^{d}} \to \sigma_{p} m \omega_{d}, \qquad
			\frac{E(R)}{R^{d}} \longrightarrow 0, \qquad
			E(R) := \operatorname{tr}M_{R} - \lambda_{1}(M_{R}).
		\end{equation*}
		In~particular when~$m \geq 1$, the gap
		$\lambda_{1}(M_{R}) - \lambda_{2}(M_{R})$ is at~least
		$cR^{d}$ for~all sufficiently large~$R$.
		For~every fixed local test the number of disjoint unit balls with exceptional centers
		in~$B_{R}$ is~$o(R^{d - 2})$. The multiplicity is
		invariant under fixed translations of~$u$.
		
		Moreover, along the~same subsequence, for~each~compact
		interval~$I\Subset(-1, 1)$ and each compactly supported continuous
		function~$F$ of the position and normal, even in the normal, we have
		\begin{equation*}
			\int_{I} \left\lvert R_{j}^{-d} \int_{\{u = c\}}
			F(X/R_{j}, Du/\lvert Du \rvert) \, d \mathcal{H}^{d}
			-m \int_{e_{0}^{\perp}}F(Z, e_{0}) \, d \mathcal{H}^{d}(Z) \right\rvert \, dc \longrightarrow 0.
		\end{equation*}
		Here the integrals are over the entire levels for almost~every~$c$.
	\end{proposition}
	
	\begin{proof}
		Let~$R_{j} \to \infty$. Since~\eqref{eqn:1-4} implies~\eqref{eqn:4-1},
		we may apply~\textbf{\cref{prop:4-1}} with~$u_{j} = u$. We first
		recover the limit of the total variation from the convergence of the level sets. This allows
		us to compare~$V$ with the measure used in~\cite[Sections~6 and~8]{FI}.
		
		Define~$a = \sqrt{2/3}$
		and~$E_{a} = \{\lvert u \rvert < a\}$. We claim that
		for~every~$L \geq 1$ one can
		choose~$\delta_{L} \in (0, L^{-1}]$ such~that
		\begin{equation*}
			\operatorname{dist}(X, E_{a}) \leq L
			\quad \Longrightarrow \quad \lvert u(X) \rvert \leq 1 - 2\delta_{L} .
		\end{equation*}
		If this is false, then by local compactness a~sequence of translates converges locally
		smoothly to a~solution~$w$
		with~$\lvert w(0) \rvert = 1$
		and~$\lvert w(Y) \rvert \leq a$ for~some
		$\lvert Y \rvert \leq L + 1$. Replacing $w$
		by~$-w$ if~necessary, we may assume
		that~$w(0) = 1$. Since~$w \leq 1$, the identity
		\begin{equation*}
			0 = Aw(0) = \int (1 - w(Z))K_{n}(Z) \, dZ
		\end{equation*}
		implies that~$w \equiv 1$, which contradicts
		$\lvert w(Y) \rvert \leq a$. By~\textbf{\cref{lem:2-4}} and~\eqref{eqn:1-4},
		for~$r \geq 1$ we have
		\begin{align*}
			\int_{B_{r} \cap \{\lvert u \rvert > 1 - \delta_{L}\}} \lvert Du \rvert
			&\leq 2 \int_{\lvert H \rvert > L}G_{1}(H) \int_{B_{r}(-H)} \lvert Du \rvert \, dX \, dH\\
			&\leq C C_{u} r^{d} L^{-p}.
		\end{align*}
		Let $F \in C_{c}^{1}(\R^{d + 1})$ be supported
		in~$B_{A}$, $A \geq 1$. By the coarea~formula
		and~\eqref{eqn:4-2} on $[-1 + \delta_{L}, 1 - \delta_{L}]$, we obtain
		\begin{equation*}
			\limsup_{j} \left\lvert R_{j}^{-d} \int F(X/R_{j}) \lvert Du \rvert \, dX
			-2(1 - \delta_{L}) \int F \, d \lVert V \rVert \right\rvert \leq C_{u, A, F}L^{-p}.
		\end{equation*}
		Letting $L \to \infty$, we have
		\begin{equation*}
			\lim_{j} R_{j}^{-d} \int F(X/R_{j}) \lvert Du \rvert \, dX = 2 \int F \, d \lVert V \rVert.
		\end{equation*}
		
		We next prove that the density of the regular part of the zero~set has a~limit at~infinity.
		Fix~$0 < b < q'(0)/4$. Define the set~$S_{b}$ and
		its area measure~$\mu_{b}$ by
		\begin{equation*}
			S_{b} = \{u = 0, \ \lvert Du \rvert \geq b\}, \qquad
			\mu_{b} = \mathcal{H}^{d}\restriction S_{b} .
		\end{equation*}
		Apply~\cite[Proposition~6.1, (6.4)]{FI} on~$B_{2A R_{j}}$ with zero
		vector field and scalar test
		function~$F(X/R_{j})/(1 + \lVert F \rVert_{\infty} + 2A \lVert DF \rVert_{\infty})$.
		For~some~$\delta > 0$ this yields
		\begin{align*}
			\left\lvert \int F(X/R_{j}) \lvert Du \rvert \, dX - 2 \int F(X/R_{j}) \, d \mu_{b} \right\rvert 
			&\leq C_{F} R_{j}^{-\delta}
			\left(\int_{B_{C_{A} R_{j}}} \lvert Du \rvert \, dX + R_{j}^{d} \right)\\
			&\leq C_{F, u}R_{j}^{d - \delta}.
		\end{align*}
		By (6.3) of~\cite{FI}, $\mu_{b}(B_{r}) \leq C \int_{B_{2r}} \lvert Du \rvert
		\leq C C_{u} r^{d}$ for~$r \geq 2$. This local bound extends
		convergence from smooth tests to continuous compactly supported tests. We obtain
		\begin{equation*}
			R_{j}^{-d}(T_{j})_\#\mu_{b}\rightharpoonup \lVert V \rVert.
		\end{equation*}
		This argument needs only the phase average in~\eqref{eqn:4-2}.
		
		Let~$\varphi$ be smooth and nonincreasing
		on~$[0, \infty)$, equal to~one on~$[0, 1]$ and
		zero on~$[2, \infty)$. The constant~$c_{\varphi}$
		and the function~$\Theta$ are defined by
		\begin{equation*}
			c_{\varphi} = \int_{\R^{d}} \varphi(\lvert x \rvert) \, dx, \qquad
			\Theta(r) = \frac{1}{c_{\varphi} r^{d}} \int \varphi(\lvert X \rvert/r) \, d \mu_{b}(X).
		\end{equation*}
		By the bound for $\mu_b$, $\Theta$ is bounded on $[2,\infty)$.
		Apply the first inequality of~\cite[(6.7)]{FI} at the origin.
		Here $n=d+1$, $u$ is stable, $0<b<q'(0)/4$, and the cutoff
		is the one used in that estimate. For fixed $\Lambda\geq1$ as
		in~\cite[Section~6.3]{FI}, by~\eqref{eqn:1-4} we have
		\begin{align*}
			r\Theta'(r)
			&\geq -C r^{-\delta}
			\left(1+\frac{1}{(\Lambda r)^d}
			\int_{B_{\Lambda r}}\lvert Du\rvert\,dX\right)
			\geq -C(1+C_u)r^{-\delta},\qquad r\geq2.
		\end{align*}
		Since $\delta>0$, the function
		$\Theta(r)-C(1+C_u)r^{-\delta}/\delta$ is nondecreasing and
		bounded above. Hence $\Theta(r)$ has a limit. Denote the
		limit by~$m$. If the parallel planes of~$V$ have
		distances~$a_{i}$ from the~origin and integer
		weights~$k_{i}$, then for~every~$t > 0$,
		\begin{equation} \label{eqn:4-6}
			m = \lim_{j} \Theta(tR_{j}) =
			\frac{1}{c_{\varphi}} \sum_{i} k_{i} \int_{\R^{d}}
			\varphi \left(\sqrt{\lvert x \rvert^{2} + a_{i}^{2}/t^{2}} \right) \, dx .
		\end{equation}
		Since the integrands are bounded by~$\mathbf{1}_{B_{2}^{d}}$, we may
		pass to the limits~$t \downarrow 0$
		and~$t \to \infty$ by dominated convergence. Comparing the limits
		yields~$m = \sum_{a_{i} = 0}k_{i} = \sum_{i} k_{i}$. All the
		weights~$k_{i}$ are positive, so~$a_{i} = 0$
		for~every~$i$. The planes then coincide and have total
		multiplicity~$m$. For the empty limit, $m = 0$.
		The function~$\Theta$ depends only
		on~$u, b, \varphi$, so every subsequence yields
		the~same~$m$. This proves the assertions for the energy, the matrix
		measure and the level sets.
		
		Since each matrix measure~$\mathfrak{M}_{j}$ is positive semidefinite,
		its trace measure bounds the variation of every entry. The~trace measures converge
		to~$\sigma_{p} m \mathcal{H}^{d}\restriction e_{0}^{\perp}$. This
		measure vanishes on~$\partial B_{1}$,
		since~$\partial B_{1} \cap e_{0}^{\perp}$ has
		dimension~$d - 1$.
		Approximating~$\mathbf{1}_{B_{1}}$ by continuous cutoffs incurs an
		error bounded by the~trace measure of a~shrinking annulus. We obtain
		\begin{equation*}
			R_{j}^{-d}M_{R_{j}} = \mathfrak{M}_{j}(B_{1}) \longrightarrow
			\sigma_{p} m \omega_{d} \, e_{0} \otimes e_{0}.
		\end{equation*}
		Local integrability and positive semidefiniteness of~$M$ imply
		that~$M_{R}$ is continuous and nondecreasing
		in~$R$. By continuity of the eigenvalues,
		both~$R_{j}^{-d} \lambda_{1}(M_{R_{j}})$
		and~$R_{j}^{-d} \operatorname{tr}M_{R_{j}}$ tend
		to~$\sigma_{p} m \omega_{d}$ along this subsequence. Every sequence
		admits such a~subsequence with the~same~$m$, so both~limits hold
		as~$R \to \infty$.
		
		In~particular, $E(R) = o(R^{d})$. When~$m \geq 1$,
		the lower~bound on~$\lambda_{1} - \lambda_{2}$ follows
		from~$\lambda_{2} \leq E(R)$. Using a~unit eigenvector
		for~$\lambda_{1}(M_{2R})$ in the counting estimate
		of~\textbf{\cref{lem:2-9}} yields~$N \leq CE(2R)/R^{2} = o(R^{d - 2})$.
		Approximating~$\mathbf{1}_{B_{1}}$ as~above
		for~$\mathfrak{e}_{j}$
		yields~$\int_{B_{R}}e \, dX/(\sigma_{p} \omega_{d} R^{d}) \to m$.
		
		For fixed~$Z$, the measure~$\mu_{b}$ associated
		with~$u(\cdot +Z)$ is the translate of the original measure.
		For~$R \geq 2 + \lvert Z \rvert$ the two normalized cutoff integrals
		differ by at~most
		\begin{equation*}
			\frac{\lVert \varphi' \rVert_{\infty} \lvert Z \rvert}{c_{\varphi} R^{d + 1}} \mu_{b}(B_{2R + \lvert Z \rvert})
			\leq C_{u}'\frac{\lvert Z \rvert}{R}.
		\end{equation*}
		Letting~$R \to \infty$ shows that translations preserve the limiting
		density and hence the multiplicity.
		
	\end{proof}
	
	\subsection{Angular control at the trace}\label{subsec:4-3}
	The estimate~\eqref{eqn:2-21} controls the change in direction of the gradient in the upper
	half-space. We now prove an analogous estimate on the~trace. To obtain the
	factor~$R^{-2}$ we work directly with the nonlocal quadratic form.
	
	\begin{lemma}\label{lem:4-1}
		Let~$u, U$ satisfy the hypotheses of the first~part
		of~\textbf{\cref{prop:2-1}} and write~$n = d + 1$. Let each~component
		of~$Y$ be a~constant linear combination of first derivatives
		of~$u$. The functions $\gamma$
		and~$\mathcal{A}_{Y}$ are defined
		by~$\gamma = \lvert Y \rvert$ and
		$\mathcal{A}_{Y} = \lvert DY \rvert^{2} - \lvert D \gamma \rvert^{2}$.
		Assume $A_{u}(r) \leq C_{0} r^{d}$
		for~all~$r \geq 1$. For~every~$z$
		and~$R \geq 1$,
		\begin{equation} \label{eqn:4-7}
			\int_{B_{R}(z)} \mathcal{A}_{Y} \, dX
			\leq \frac{C}{R^{2}} \int_{B_{8R}(z)} \gamma^{2} \, dX +
			C R^{d} \int_{\lvert X - z \rvert > 8R} \frac{\gamma(X)^{2}}{\lvert X - z \rvert^{n + p}} \, dX .
		\end{equation}
		In~particular, in an orthonormal frame $X = (x, t)$
		let~$Z_{0} = (D_{x}u, au_{t})$, $0 < a \leq 1$,
		$S = a^{2}R^{d}$. If
		\begin{equation} \label{eqn:4-8}
			\int_{B_{r} \times (0, \infty)} \lvert D_{x}U \rvert^{2} \, d \mu
			\leq C_{1} a^{2}r^{d}(1 + \log (r/R))^{2} \qquad (r \geq R),
		\end{equation}
		then, for~$b > 0$,
		\begin{equation*}
			\int_{B_{r}} \lvert Z_{0} \rvert^{2} \, dX \leq Ca^{2}r^{d}(1 + \log (r/R))^{2} \quad (r \geq R),
			\qquad \int_{B_{bR}} \mathcal{A}_{Z_{0}} \, dX \leq C_{b} S/R^{2}.
		\end{equation*}
		The constants are independent of~$a, R$ at
		fixed~$C_{1}$ and growth constant.
	\end{lemma}
	
	\begin{proof}
		Define~$\beta = 3(1 - u^{2})$
		and~$\mathcal{L} = A - f'(u) = A + 2 - \beta$.
		By~\textbf{\cref{lem:2-1,lem:2-2,lem:2-3}} we have~$AY = f'(u)Y$
		and~$Y = G_{2}*(\beta Y)$.
		
		First apply stability to a regularization of~$\gamma$.
		By~\eqref{eqn:2-7},
		\begin{equation*}
			\gamma_{\epsilon} = (\lvert Y \rvert^{2} + \epsilon^{2})^{1/2}, \qquad
			\mathcal{L}\gamma_{\epsilon} \leq -\kappa_{\epsilon} + 2 \epsilon .
		\end{equation*}
		To control the angular error even where~$\gamma$ is small, introduce
		the weights
		\begin{equation*}
			F_{\epsilon} = G_{2}*(\beta\gamma_{\epsilon}), \quad
			F_{0} = G_{2}*(\beta \gamma), \quad
			J_{\epsilon} = F_{\epsilon} + \gamma_{\epsilon}, \quad J = F_{0} + \gamma .
		\end{equation*}
		Because $\beta \geq 0$, the representation of~$Y$
		implies $F_{\epsilon} \geq F_{0} \geq \gamma$. The source
		$\beta\gamma_{\epsilon}$ is smooth with bounded derivatives for
		fixed~$\epsilon > 0$. The~same holds
		for~$F_{\epsilon}$ by convolution. By~\cite[Lemma~2.2]{FI},
		$(A + 2)F_{\epsilon} = \beta\gamma_{\epsilon}$ in distributions, hence
		pointwise by~\eqref{eqn:2-2}. Since
		$\gamma_{\epsilon} - \gamma \leq \epsilon$
		and~$\beta \leq 3$,
		\begin{equation*}
			\mathcal{L} F_{\epsilon} = \beta(\gamma_{\epsilon} - F_{\epsilon})
			\leq 3 \epsilon, \qquad
			\mathcal{L} J_{\epsilon} \leq -\kappa_{\epsilon} + 5 \epsilon .
		\end{equation*}
		Let~$\eta$ be a~smooth function supported
		in~$B_{2R}(z)$ such~that~$0 \leq \eta \leq 1$,
		$\eta = 1$ in~$B_{R}(z)$
		and~$\lvert D \eta \rvert \leq C/R$.
		Taking~$J_{\epsilon} \eta$ as a~test~function in the stability
		inequality and applying~\eqref{eqn:2-4} and~\eqref{eqn:2-3}
		to~$J_{\epsilon}$ and $J_{\epsilon} \eta^{2}$, we
		obtain
		\begin{align*}
			0 \leq Q_{u}(J_{\epsilon} \eta)
			&= \int \eta^{2} J_{\epsilon} \mathcal{L} J_{\epsilon} \, dX\\
			& \quad +\tfrac{1}{2} \iint K_{n}(X - X')J_{\epsilon}(X)J_{\epsilon}(X')
			(\eta(X) - \eta(X'))^{2} \, dX \, dX'.
		\end{align*}
		Here we expanded
		$(al - br)^{2} - (a - b)(al^{2} - br^{2}) = ab(l - r)^{2}$ in the
		bilinear form.
		
		On~$\{\gamma > 0\}$ define~$\omega = Y/\gamma$ and
		extend it by~zero elsewhere. Applying Fatou's lemma to the nonnegative expression in brackets
		yields
		\begin{equation*}
			\kappa(X) := \int K_{n}(X - X')\gamma(X')
			(1 - \omega(X) \cdot \omega(X')) \, dX'
			\leq \liminf_{\epsilon \downarrow 0} \kappa_{\epsilon}(X)
			\quad (\gamma(X) > 0).
		\end{equation*}
		Since~$J_{\epsilon} \to J$ uniformly, Fatou's lemma and dominated
		convergence in the cutoff term yield
		\begin{equation} \label{eqn:4-9}
			\int_{\{\gamma > 0\}} \eta^{2} J \kappa
			\leq \tfrac{1}{2} \iint K_{n}(X - X')J(X)J(X')
			(\eta(X) - \eta(X'))^{2} \, dX \, dX' .
		\end{equation}
		Here~$R$ is fixed while
		$5 \epsilon \int \eta^{2} J_{\epsilon} \to 0$. The dominating kernel in
		the double integral is a~constant times
		$K_{n}(X - X') \min (1, \lvert X - X' \rvert^{2})$ with one endpoint
		in~$B_{2R}(z)$.
		
		At a~point where~$\gamma > 0$, let~$P$ be the
		orthogonal projection onto $\omega^{\perp}$, so
		$P = I - \omega \otimes \omega$. By
		$DY = DG_{2}*(\beta Y)$, Cauchy--Schwarz and
		$\lvert DG_{2} \rvert^{2}/K_{n} \leq CG_{2}$,
		\begin{align*}
			\mathcal{A}_{Y}(X) = \lvert P DY \rvert^{2}
			&\leq \left(\int K_{n}(X - X')\gamma(X') \lvert P \omega(X') \rvert^{2} \, dX' \right)\\
			& \qquad \cdot
			\left(\int \frac{\lvert DG_{2}(X - X') \rvert^{2}}{K_{n}(X - X')}
			\beta(X')^{2} \gamma(X') \, dX' \right)\\
			&\leq C \kappa(X)F_{0}(X) \leq C \kappa(X)J(X).
		\end{align*}
		Indeed
		$\lvert P \omega(X') \rvert^{2} \leq 2(1 - \omega(X) \cdot \omega(X'))$
		and $\beta^{2} \leq 3 \beta$. On~$\{\gamma = 0\}$,
		$\mathcal{A}_{Y} = 0$ almost~everywhere by Sobolev locality.
		
		To bound the right-hand side of~\eqref{eqn:4-9}, translate
		so~that~$z = 0$. Define~$\Lambda = G_{2}*\beta$
		and~$B = G_{2}*(\beta \gamma^{2})$.
		Since~$J \leq 2F_{0}$
		and~$F_{0}^{2} \leq \Lambda B$, we have
		\begin{equation*}
			J(X)J(X') \leq 2 \bigl(B(X)\Lambda(X') + \Lambda(X)B(X') \bigr).
		\end{equation*}
		By the deficit estimate~\eqref{eqn:2-12} and~$\int G_{2} = 1/2$,
		\begin{equation*}
			\int_{B_{r}(Z)}\Lambda \leq \tfrac{3}{2}
			\sup_{W} \int_{B_{r}(W)}(1 - u^{2}) \leq C r^{d} \qquad (r \geq 1).
		\end{equation*}
		Also $\lVert \Lambda \rVert_{\infty} \leq 3/2$. Consequently
		\begin{equation*}
			\sup_{X} \int \lvert X - X' \rvert^{2 - n - p}\Lambda(X') \, dX'
			\leq C \left(\int_{0}^{1} r^{1 - p} \, dr +
			\sum_{k \geq 0}2^{k(1 - p)} \right) < \infty .
		\end{equation*}
		For~$\lvert X \rvert \leq 4R$, use this estimate and the Lipschitz
		constant of~$\eta$. For~$\lvert X \rvert > 4R$
		only $X' \in B_{2R}$ contributes and
		$\lvert X - X' \rvert \geq \lvert X \rvert/2$. Then
		\begin{align*}
			\int K_{n}(X - X')\Lambda(X')(\eta(X) - \eta(X'))^{2} \, dX'
			\leq C \, \zeta_{R}(X), \qquad
			\zeta_{R}(X) =
			\begin{cases}
				R^{-2}, &\lvert X \rvert \leq 4R,\\
				R^{d} \lvert X \rvert^{-n - p}, &\lvert X \rvert > 4R .
			\end{cases}
		\end{align*}
		The right~side of~\eqref{eqn:4-9} is at~most
		$C \int B\zeta_{R} = C \int \beta \gamma^{2}(G_{2}*\zeta_{R})$. We have
		$\lVert \zeta_{R} \rVert_{\infty} \leq R^{-2}$ and
		$\lVert \zeta_{R} \rVert_{1} \leq C(R^{n - 2} + R^{d - p}) \leq CR^{d}$.
		For~$\lvert X \rvert > 8R$, splitting
		$G_{2}*\zeta_{R}$
		at~$\lvert X' \rvert = \lvert X \rvert/2$ yields
		\begin{equation*}
			(G_{2}*\zeta_{R})(X) \leq C \lvert X \rvert^{-n - p} \lVert \zeta_{R} \rVert_{1} +
			C R^{d} \lvert X \rvert^{-n - p} \lVert G_{2} \rVert_{1} \leq C R^{d} \lvert X \rvert^{-n - p}.
		\end{equation*}
		In~$B_{8R}$ we instead
		use~$G_{2}*\zeta_{R} \leq \lVert G_{2} \rVert_{1} \lVert \zeta_{R} \rVert_{\infty}$.
		This proves~\eqref{eqn:4-7}.
		
		Finally, apply~\eqref{eqn:4-7} to~$Y = Z_{0}$.
		Cover~$B_{r}$ by unit balls centered at a~maximal
		$1$-separated subset of~$B_{r}$. The concentric
		balls of radius two have bounded overlap in~$B_{3r}$, so the~trace
		estimate for~each~component in~\textbf{\cref{prop:2-3}} yields
		\begin{equation*}
			\int_{B_{r}} \lvert Z_{0} \rvert^{2} \, dX
			\leq C \int_{B_{3r} \times (0, 2)} \lvert D_{x}U \rvert^{2} \, d \mu +
			C a^{2} \int_{B_{r}} \lvert Du \rvert \, dX
			\leq Ca^{2}r^{d}(1 + \log (r/R))^{2} \quad (r \geq R).
		\end{equation*}
		We apply~\eqref{eqn:4-7} with radius~$bR$, replacing
		$b$ by one if~$b < 1$. Then the first~term
		is~$O_{b}(S/R^{2})$. Summing over the annuli of radii
		$r_{k} = 2^{k}8bR$, we bound the second~term by
		\begin{equation*}
			C_{b} R^{d} a^{2} \sum_{k \geq 0} r_{k}^{d - n - p}(1 + k)^{2}
			\leq C_{b} S R^{-1 - p} \leq C_{b} S/R^{2} .
		\end{equation*}
		This finishes the proof.
	\end{proof}
	
	\begin{corollary}\label{cor:4-1}
		Along the subsequence in~\textbf{\cref{prop:4-1}}, the scaled zero sets converge locally as
		closed sets to $\operatorname{spt} \lVert V \rVert$. In~fact, for~every
		fixed~$0 < \theta < 1$, any convergent sequence
		$X_{j}/R_{j}$ with
		$\lvert u_{j}(X_{j}) \rvert \leq \theta$ has its limit in this support,
		and this holds along all further subsequences. In~\textbf{\cref{prop:4-2}} a~nonconstant
		solution has $m \geq 1$, and for the
		plane~$\Pi = e_{0}^{\perp}$ there,
		\begin{align*}
			\sup_{\substack{\lvert X \rvert \leq LR_{j}\\ \lvert u(X) \rvert \leq \theta}}
			\operatorname{dist}(X/R_{j}, \Pi) \longrightarrow 0
			\qquad (L < \infty)
		\end{align*}
		with supremum zero for an empty set.
	\end{corollary}
	
	\begin{proof}
		Suppose~$X_{j}/R_{j} \to X_{*}$ and
		$\lvert u_{j}(X_{j}) \rvert \leq \theta$ in~\textbf{\cref{prop:4-1}}.
		Since~$e_{j} \geq W(u_{j})$, the uniform estimate~\eqref{eqn:2-8}
		implies for~every fixed~$r > 0$ and all large~$j$
		that
		\begin{equation*}
			\mathfrak{e}_{j}(\overline{B}_{2r}(X_{*})) \geq
			R_{j}^{-d} \int_{B_{rR_{j}}(X_{j})}W(u_{j}) \, dX \geq c_{\theta} r^{d} .
		\end{equation*}
		Weak convergence and the upper~bound for closed balls
		yield~$\sigma_{p} \lVert V \rVert(\overline{B}_{2r}(X_{*})) \geq c_{\theta} r^{d}$.
		As this holds for~every~$r > 0$, we
		have~$X_{*} \in \operatorname{spt} \lVert V \rVert$.
		
		Conversely, fix an open~ball meeting the support. Suppose that along a~subsequence of
		indices~$j$ this ball contains no rescaled zero. Shrink the ball
		concentrically so~that it still meets the support. The smaller~ball stays a~fixed positive
		distance from the rescaled zeros. Then~\textbf{\cref{lem:2-6}}
		yields~$\lvert u_{j} \rvert > 1/2$ on the corresponding unscaled ball
		for~all sufficiently large~$j$.
		Taking~$I = [-1/2, 1/2]$ and a~smooth nonnegative test supported in the
		smaller~ball with positive $V$-integral contradicts~\eqref{eqn:4-2}.
		
		For a~fixed nonconstant solution, take a~point
		where~$\lvert u \rvert < 1$ and choose~$\theta$
		larger~than the absolute value of the solution there. This point rescales to the~origin
		in~the~limit, so the limiting support is nonempty and~$m \geq 1$. If
		uniform confinement failed on a~bounded rescaled ball, we could pass to a~convergent
		subsequence of points violating the bound, contrary to the first~part of the proof.
	\end{proof}
	
	\subsection{The case of multiplicity one}\label{subsec:4-4}
	\begin{proposition}\label{prop:4-3}
		Under the hypotheses of~\textbf{\cref{prop:4-2}}, if~$m = 1$,
		then~$u$ is a~layer.
	\end{proposition}
	
	\begin{proof}
		Since~$M = 0$ for a~constant solution
		and~$m = 1$, $u$ is nonconstant.
		By~\textbf{\cref{lem:2-6}}, there exists $Z$
		such~that~$u(Z) = 0$. Then~$u(\cdot +Z)$ is
		stable and vanishes at the~origin. Let~$0 < b < q'(0)/4$ and
		let $\varphi$ be the cutoff in~\eqref{eqn:4-6}. The
		density $\Theta_0$
		of $u(\cdot+Z)$ in~\cite[Section~6.3]{FI} uses the measure
		$\mathcal H^d\restriction\{u(\cdot+Z)=0,\ \lvert Du(\cdot+Z)\rvert\geq b\}$.
		By~\eqref{eqn:4-6} and translation invariance, it satisfies
		$\lim_{r\to\infty}\Theta_0(r)=m=1$.
		Applying~\cite[Proposition~8.1]{FI} to~$u(\cdot +Z)$, we conclude
		that~$u$ is a~layer.
	\end{proof}
	
	\section{Choice of scales and estimates for the intersections}\label{sec:5}
	\subsection{Two length scales}\label{subsec:5-1}
	
	We begin by choosing the two lengths used to rescale the solution.
	By~\textbf{\cref{prop:4-2}}, $E(R)$ is continuous
	and~$E(R) = o(R^{d})$. These two facts alone do not guarantee that
	$\sqrt{E(R)/R^{d - 2}}$ tends to~infinity. We therefore add
	$R^{d - 1}$ to~$E(R)$, which ensures that the
	corresponding length is at~least~$\sqrt{R}$.
	For~$m \geq 2$, a~comparison of~two crossings with opposite signs
	in~\textbf{\cref{prop:5-2}} will show that this extra term is negligible.
	
	We call $R_{j}$ a~record radius
	if~$S(r)/r^{d - 3/2}$ attains its maximum over
	$[1, R_{j}]$ at~$R_{j}$
	and~$S(r)/r^{d}$ attains its maximum over
	$[R_{j}, \infty)$ at the~same~point.
	
	\begin{lemma}\label{lem:5-1}
		Let~$d \geq 2$ be an integer and let
		$E:[1, \infty) \to [0, \infty)$ be continuous
		with~$E(r) = o(r^{d})$. Define $S$
		and~$\alpha$ by
		\begin{equation*}
			S(r) = E(r) + r^{d - 1}, \qquad \alpha = d - \frac{3}{2}.
		\end{equation*}
		There is a~sequence $R_{j} \to \infty$ such~that, on writing
		\begin{equation*}
			S_{j} = S(R_{j}) = a_{j}^{2}R_{j}^{d} = R_{j}^{d - 2}D_{j}^{2},
		\end{equation*}
		we have
		\begin{equation*}
			S(r) \leq S_{j}(r/R_{j})^{d} \quad (r \geq R_{j}), \qquad
			S(r) \leq S_{j}(r/R_{j})^{\alpha} \quad (1 \leq r \leq R_{j}).
		\end{equation*}
		With~$a_{j}, D_{j} > 0$ we also have
		\begin{equation*}
			a_{j} \longrightarrow 0, \quad D_{j} = a_{j}R_{j} \geq \sqrt{R_{j}} \longrightarrow \infty,
			\quad D_{j}a_{j}^{1/4} \geq R_{j}^{3/8} \longrightarrow \infty.
		\end{equation*}
		For $D_{j} \leq r \leq R_{j}$ define $w_{j}$ by
		$w_{j}(r) = D_{j}(r/R_{j})^{1/4}$. Then
		\begin{equation*}
			\sup_{D_{j} \leq r \leq R_{j}} \frac{w_{j}(r)}{r} = a_{j}^{1/4} \longrightarrow 0,
			\qquad \inf_{D_{j} \leq r \leq R_{j}}w_{j}(r) = D_{j}a_{j}^{1/4} \longrightarrow \infty.
		\end{equation*}
		The sum of~$w_{j}(r)$ over any dyadic grid
		in~$[D_{j}, R_{j}]$ is at~most $CD_{j}$, and the
		number of grid radii is~$o(D_{j})$.
	\end{lemma}
	
	\begin{proof}
		Define $F(r) = S(r)/r^{\alpha}$
		and~$G(r) = S(r)/r^{d}$. Since~$F$ is continuous
		and $F(r) \geq r^{1/2} \to \infty$, for~each sufficiently large integer
		$j$ there is a~first radius~$t_{j}$ at
		which~$F(t_{j}) = j$. Then $F(r) \leq F(t_{j})$
		for~$1 \leq r \leq t_{j}$. Boundedness of~$F$ on
		compact intervals implies that~$t_{j} \to \infty$.
		
		Since~$G$ is continuous, $G > 0$ and
		$\lim_{r \to \infty}G(r) = 0$, we may
		choose~$R_{j} \geq t_{j}$ such~that
		$G(R_{j}) = \max_{r \geq t_{j}}G(r)$. This yields the desired estimate
		for~$r \geq R_{j}$. For $t_{j} \leq r \leq R_{j}$ we
		have
		\begin{equation*}
			F(r) = r^{3/2}G(r) \leq R_{j}^{3/2}G(R_{j}) = F(R_{j})
			\qquad (t_{j} \leq r \leq R_{j}).
		\end{equation*}
		Our choice of the first radius yields the~same bound on~$[1, t_{j}]$,
		proving both inequalities.
		
		Since~$G(R_{j}) \to 0$, after removing finitely many terms we may
		assume that $a_{j} = G(R_{j})^{1/2} < 1$. Then
		\begin{equation*}
			R_{j}^{-1/2} \leq a_{j} \longrightarrow 0, \quad D_{j} = a_{j}R_{j} \geq R_{j}^{1/2},
			\qquad D_{j} a_{j}^{1/4} \geq R_{j}^{1/2 - 1/8} = R_{j}^{3/8}.
		\end{equation*}
		Since~$w_{j}(r)$ is increasing and~$w_{j}(r)/r$
		is decreasing, both extrema occur at~$D_{j}$. On any dyadic grid in the
		interval we sum backwards from the largest radius to obtain
		\begin{equation*}
			\sum_{r} w_{j}(r) \leq D_{j} \sum_{k \geq 0}2^{-k/4}, \qquad
			\frac{\#\{r\}}{D_{j}}
			\leq \frac{1 + \log_{2}(R_{j}/D_{j})}{\sqrt{R_{j}}} \longrightarrow 0 .
		\end{equation*}
	\end{proof}
	
	\begin{lemma}\label{lem:5-2}
		Let~$d \geq 2$ and~$n \geq 2$ be integers.
		For~$r \geq 1$ let~$M(r)$ be a~symmetric positive
		semidefinite $n \times n$ matrix. Suppose that this family is
		nondecreasing in the positive semidefinite order and that, for~all sufficiently
		large~$r$,
		\begin{equation*}
			\operatorname{tr}M(r) \leq Cr^{d}, \qquad
			\lambda_{1}(M(r)) - \lambda_{2}(M(r)) \geq cr^{d}.
		\end{equation*}
		Suppose $E(r) = \operatorname{tr}M(r) - \lambda_{1}(M(r))$ is
		continuous and~$o(r^{d})$.
		Choose~$R_{j}, S_{j}, D_{j}$ as~in~\textbf{\cref{lem:5-1}}.
		Let~$e_{r}$ be a~unit eigenvector corresponding to the largest
		eigenvalue of~$M(r)$ and regard it as an unoriented axis. Write
		\begin{align*}
			b_{j}(r) =
			\begin{cases}
				w_{j}(r)/r, &D_{j} \leq r \leq R_{j},\\
				a_{j}(1 + \log (r/R_{j})), &r \geq R_{j} .
			\end{cases}
		\end{align*}
		The two expressions agree at~$R_{j}$. We
		take~$a_{j} < 1$ as~in~\textbf{\cref{lem:5-1}}.
		For~every~$r \geq D_{j}$,
		\begin{equation} \label{eqn:5-1}
			\angle(e_{r}, e_{R_{j}}) \leq C b_{j}(r), \qquad
			\operatorname{tr}M(r) - e_{R_{j}}^{T}M(r)e_{R_{j}}
			\leq Cr^{d} b_{j}(r)^{2} .
		\end{equation}
		We take the angle between the axes in~$[0, \pi/2]$. The
		constant~$C$ is independent of~$j, r$.
	\end{lemma}
	
	\begin{proof}
		Consider two sufficiently large radii $r$ and~$t$
		with~$t \geq r$. To estimate the angle between the corresponding axes,
		write~$e_{t} = a e_{r} + v$ with~$v \perp e_{r}$
		and define $\vartheta = \angle(e_{r}, e_{t})$. By the spectral theorem,
		\begin{align*}
			\lambda_{1}(M(r)) - e_{t}^{T}M(r)e_{t}
			&= \lambda_{1}(M(r)) \lvert v \rvert^{2} - v^{T}M(r)v\\
			&\geq (\lambda_{1}(M(r)) - \lambda_{2}(M(r))) \sin^{2} \vartheta .
		\end{align*}
		The difference $\operatorname{tr}B - e_{t}^{T}Be_{t}$ is the sum of the
		values of the quadratic form of~$B$ on an orthonormal basis
		of~$e_{t}^{\perp}$. For~$B = M(t) - M(r)$ this
		sum is nonnegative. Hence
		\begin{equation*}
			cr^{d} \sin^{2} \vartheta
			\leq \operatorname{tr}M(r) - e_{t}^{T}M(r)e_{t}
			\leq E(t).
		\end{equation*}
		For comparable radii, the bounds on~$S$ in~\textbf{\cref{lem:5-1}} yield
		\begin{align*}
			E(t) \leq
			\begin{cases}
				2^{d - 3/2}S_{j}(r/R_{j})^{d - 3/2}
				= 2^{d - 3/2}r^{d - 2}w_{j}(r)^{2}, &D_{j} \leq r \leq t \leq \min (2r, R_{j}),\\
				2^{d}a_{j}^{2}r^{d}, &R_{j} \leq r \leq t \leq 2r .
			\end{cases}
		\end{align*}
		To compare $e_{r}$ with~$e_{R_{j}}$, start at the
		smaller radius and double it at each step, stopping at the larger radius so~that the last
		ratio is at~most two. The angle between unoriented axes satisfies the triangle inequality
		since it is the spherical distance modulo $e \sim -e$. Using
		$\vartheta \leq (\pi/2) \sin \vartheta$, we bound the sum of the angles
		for~$r \leq R_{j}$ by
		\begin{equation*}
			C \sum_{k \geq 0} \frac{w_{j}(r)}{r} \, 2^{-3k/4}
			\leq C'\frac{w_{j}(r)}{r} .
		\end{equation*}
		When~$r \geq R_{j}$ there are at~most
		$1 + \log_{2}(r/R_{j})$ terms, each bounded
		by~$Ca_{j}$.
		
		Finally, by the choice of the radii, $E(r) \leq r^{d} b_{j}(r)^{2}$.
		Using the~same orthogonal decomposition and the
		inequality~$v^{T}M(r)v \geq 0$, we obtain
		\begin{equation*}
			\operatorname{tr}M(r) - e_{R_{j}}^{T}M(r)e_{R_{j}}
			\leq E(r) + \lambda_{1}(M(r)) \sin^{2} \angle(e_{r}, e_{R_{j}})
			\leq Cr^{d} b_{j}(r)^{2} .
		\end{equation*}
		We have proved~\eqref{eqn:5-1} whenever~$D_{j}$ is large~enough for the
		spectral gap estimate to hold. For~each of the finitely many other indices,
		$b_{j}$ is bounded away from~zero
		on~$[D_{j}, \infty)$. On this interval
		$r^{-d} \operatorname{tr}M(r)$ is bounded by monotonicity on compact
		intervals and the growth assumption at~infinity. A~single increase
		in~$C$ therefore suffices.
	\end{proof}
	
	\subsection{Counting intersections and estimating their separation}\label{subsec:5-2}
	
	Fix a~phase $c$. For~each vertical line we count its intersections
	with~$\{u = c\}$ and sum their absolute heights. The count can change
	at a~tangency. To obtain locally Lipschitz sums we assign a~weight to each intersection, then
	estimate the errors in the count and the sum of the absolute heights.
	
	\begin{proposition}\label{prop:5-1}
		Assume~$2 \leq d \leq 6$ and~$1 < p < 2$.
		Let~$u$ satisfy the hypotheses of~\textbf{\cref{prop:2-1}}
		and~\eqref{eqn:1-4}, and suppose that the multiplicity~$m$ of the
		limiting~plane in~\textbf{\cref{prop:4-2}} satisfies~$m \geq 1$. Define
		\begin{equation*}
			M(r) = M_{r} = \int_{B_{r} \times (0, \infty)}D_{X}U \otimes D_{X}U \, d \mu,
			\qquad E(r) = \operatorname{tr}M(r) - \lambda_{1}(M(r)),
		\end{equation*}
		and choose the radii $R_{j}$ as~in~\textbf{\cref{lem:5-1}}, so~that
		\begin{equation*}
			S_{j} = E(R_{j}) + R_{j}^{d - 1} = a_{j}^{2}R_{j}^{d} = R_{j}^{d - 2}D_{j}^{2}.
		\end{equation*}
		Take as the vertical direction a~unit eigenvector $e_{R_{j}}$
		corresponding to the largest eigenvalue of~$M(R_{j})$, and denote the
		coordinate in this direction by~$t$. Fix a~compact
		interval~$I\Subset(-1, 1)$ of positive length. For~any
		fixed~$b_{0}, b_{1} > 0$ there exists $C > 0$
		such~that, with
		$\mathcal{Q}_{j} = B_{b_{0}R_{j}}^{d} \times (-b_{1}R_{j}, b_{1}R_{j})$,
		\begin{equation*}
			\int_{\mathcal{Q}_{j} \cap \{u \in I\}} \lvert t \rvert \, \lvert u_{t} \rvert \, dX \leq CD_{j}R_{j}^{d}.
		\end{equation*}
		Let~$N_{j}(x, c)$ count all roots in
		$(-b_{1}R_{j}, b_{1}R_{j})$ of~$u(x, t) = c$.
		Then
		\begin{equation*}
			R_{j}^{-d} \int_{B_{b_{0}R_{j}}^{d} \times I} \lvert N_{j} - m \rvert \, dx \, dc \longrightarrow 0.
		\end{equation*}
		In~particular, for~every sufficiently large~$j$ there is a~set of pairs
		$(x, c)$ of measure at~least $c_{*}R_{j}^{d}$ for
		which the list consists of~$m$ simple roots satisfying
		$\sum_{k} \lvert t_{k} \rvert \leq CD_{j}$.
		
		A~complete list includes all roots in the stated normal window. For~every~compact
		interval~$J\Subset(-1, 1)$ and fixed~$B, T > 0$,
		\begin{equation*}
			\sup \{\lvert t \rvert: \lvert x \rvert \leq BR_{j}, \ \lvert t \rvert \leq TR_{j}, \ u(x, t) \in J\} = o(R_{j})
		\end{equation*}
		with the convention that the supremum of the empty family is zero. Then any two such windows
		over the~same base eventually yield identical lists for~every phase
		in~$J$. For large~$j$, the values on each cap
		$t = \pm TR_{j}$ lie in a~single component of
		$[-1, 1] \setminus J$ throughout the base.
		If~$0 \in J$, the sign on each cap is independent
		of~$x$ and, after passage to a~subsequence,
		of~$j$.
	\end{proposition}
	
	\begin{proof}
		Throughout the proof we use the derivative estimates in~\textbf{\cref{lem:2-3}}. For
		simplicity, we write~$R = R_{j}$, $D = D_{j}$,
		$a = a_{j}$, $S = S_{j} = a^{2}R^{d}$ and
		$w_{r} = D(r/R)^{1/4}$. In~particular, $S$
		includes the term~$R^{d - 1}$. Let
		$I_{1}, I'\Subset(-1, 1)$ be compact intervals such~that
		$I \subset \operatorname{int}I_{1}$ and
		$I_{1} \subset \operatorname{int}I'$. The constants below may depend on
		the fixed intervals and the sizes of the cylinders.
		
		By~\textbf{\cref{lem:2-10,prop:4-2}}, $M(r)$ satisfies the hypotheses
		of~\textbf{\cref{lem:5-2}}. Write~$a_{r} = w_{r}/r$. For
		fixed~$K, L \geq 1$,
		\begin{equation} \label{eqn:5-2}
			\int_{B_{Kr} \times (0, \infty)} \lvert D_{x}U \rvert^{2} \, d \mu
			\leq C_{K, L} \, a_{r}^{2} r^{d}
			\qquad (D \leq r \leq LR).
		\end{equation}
		Indeed, the left-hand side is the second expression in~\eqref{eqn:5-1} at
		radius~$Kr$. For~$Kr \leq R$ we have
		$b_{j}(Kr) = K^{-3/4}a_{r}$, while for
		$R \leq Kr \leq KLR$ we have
		$b_{j}(Kr) \leq a(1 + \log (KL))$ and
		$a_{r} = a(r/R)^{-3/4}$. In~particular,
		$\sup_{D \leq r \leq LR}a_{r} = a^{1/4} \to 0$.
		
		We first show that the heights of the intersections are small compared
		with~$R$. Consider a~point~$X$ in the enlarged
		cylinder with~$u(X)$ in a~fixed compact subinterval
		of~$(-1, 1)$. Setting
		$\rho = \max \{D, \lvert X \rvert \}$, we claim that, uniformly
		in~$X$,
		\begin{equation*}
			\frac{\lvert X \cdot e_{\rho} \rvert}{\rho} = o(1).
		\end{equation*}
		Otherwise we could find a~sequence of points violating this estimate with
		$\rho \geq D_{j} \to \infty$. By~\textbf{\cref{prop:4-2}} a~subsequence
		yields a~limiting~plane. The rescaled covariance matrices converge to a~positive semidefinite
		matrix of rank one, so the axes $e_{\rho}$ converge to the normal axis
		of that plane. But by~\textbf{\cref{cor:4-1}} the distance
		from~$X/\rho$ to the plane tends to~zero, a contradiction. Since
		$\sin \angle(e_{R}, e_{\rho}) \leq C w_{\rho}/\rho$
		for~$\rho \leq R$ and is~$O(a)$
		for~$R < \rho \leq CR$, we have
		\begin{equation*}
			\lvert t \rvert = \lvert X \cdot e_{R} \rvert
			\leq \lvert X \cdot e_{\rho} \rvert + \lvert X \rvert \sin \angle(e_{R}, e_{\rho})
			\leq \epsilon_{j}(\lvert X \rvert + D), \qquad \epsilon_{j} \longrightarrow 0.
		\end{equation*}
		For the first~inequality, decompose $e_{R}$ into its components
		parallel and perpendicular to~$e_{\rho}$.
		For~$\lvert X \rvert \leq CR$ we obtain the asserted
		$o(R)$ bound. Each cap is connected and its values
		avoid~$J$, so they lie in a~single component of the complement.
		If~$0 \in J$, we can fix both signs by passing to a~subsequence.
		
		Fix~$L > 2 + b_{0} + b_{1}$ and enlarge the normal window
		to~$(-LR, LR)$. For~each~radius~$D \leq r \leq LR$,
		consider the roots in this window over the corresponding base. For phases
		in~$I'$, the preceding confinement estimate yields
		\begin{equation*}
			\lvert t \rvert \leq \epsilon_{j}(\lvert x \rvert + \lvert t \rvert + D) \leq \epsilon_{j}(2r + \lvert t \rvert),
			\qquad \lvert t \rvert \leq 4 \epsilon_{j} r
		\end{equation*}
		for large~$j$. Then over $B_{r}^{d}$ the lists of
		roots in~$(-LR, LR)$ and~$(-r, r)$ coincide. By
		the assertion about the caps, the list over the prescribed base also coincides with the one
		obtained using~$(-b_{1}R, b_{1}R)$.
		
		To define the weight at each intersection, write~$v = D_{x}u$,
		$h = u_{t}$, $g = \lvert Du \rvert$
		and~$\nu = Du/g$ on~$\{g > 0\}$. Cover
		$B_{Cr}$ by unit balls with bounded overlap. Applying the~trace
		estimate in~\textbf{\cref{prop:2-3}} componentwise and using~\eqref{eqn:5-2}, we obtain
		\begin{equation*}
			\int_{B_{Cr}} \lvert v \rvert^{2} \leq
			C \int_{B_{Cr + 2} \times (0, \infty)} \lvert D_{x}U \rvert^{2} \, d \mu
			\leq C a_{r}^{2} r^{d}, \qquad a_{r} = w_{r}/r.
		\end{equation*}
		By~\eqref{eqn:2-12} and the growth estimate,~\eqref{eqn:4-8} holds
		with~$a = 1$. We therefore apply~\textbf{\cref{lem:4-1}}
		with~$a = 1$ and radius~$r$ to obtain
		\begin{equation*}
			\int_{B_{Cr} \cap \{g > 0\}}g^{2} \lvert D_{X} \nu \rvert^{2}
			\leq C r^{d - 2}.
		\end{equation*}
		Choose a~test as~in~\textbf{\cref{lem:2-9}} for~$I'$, and
		take~$2 \gamma > 0$ strictly less~than the lower~bound it yields for the
		gradient. Every~point with~$u \in I'$
		and~$g \leq 2 \gamma$ fails this test. A~maximal disjoint family of unit
		balls centered at such points in~$B_{Cr}$ has at~most
		\begin{equation*}
			C r^{-2} \int_{B_{2Cr} \times (0, \infty)} \lvert D_{x}U \rvert^{2} \, d \mu
			\leq C a_{r}^{2} r^{d - 2}
		\end{equation*}
		members. The concentric balls of twice the radius cover this set, so its volume is
		at~most~$C a_{r}^{2}r^{d - 2}$.
		
		Let~$\chi$ and~$\psi$ be smooth functions with
		values in~$[0, 1]$ such~that~$\chi = 0$
		on~$[0, \gamma]$, $\chi = 1$ on
		$[2 \gamma, \infty)$, $\psi = 0$
		on~$[0, 1/2]$ and~$\psi = 1$
		on~$[3/4, \infty)$. The weight of each~root is defined by
		\begin{equation*}
			b(X) = \chi(g) \psi(\lvert h \rvert/g), \qquad b = 0\textnormal{ if }g = 0 .
		\end{equation*}
		This is smooth since the cutoffs are constant near~zero. On the support
		of~$b$ we have~$g \geq \gamma$ and
		$\lvert h \rvert \geq g/2 \geq \gamma/2$. In the central band the omitted
		set~$\{b < 1\}$ is contained in the union of
		\begin{equation*}
			E_{0} = \{g \leq 2 \gamma\}, \qquad
			E_{1} = \{g \geq \gamma, \ \lvert h \rvert \leq 3g/4\}.
		\end{equation*}
		On~$E_{1}$ one has
		$\lvert v \rvert^{2} = g^{2} - h^{2} \geq 7 \gamma^{2}/16$. For
		$Q_{r} = B_{r}^{d} \times (-r, r)$ and
		$C_{r} = Q_{r} \cap \{u \in I_{1}\}$ we conclude that
		\begin{equation*}
			\lvert C_{r} \rvert \leq Cr^{d}, \quad \lvert C_{r} \cap E_{0} \rvert \leq Ca_{r}^{2}r^{d - 2},
			\qquad \lvert C_{r} \cap E_{1} \rvert \leq C a_{r}^{2}r^{d}.
		\end{equation*}
		Indeed, $1 - u^{2} \geq c_{I_{1}}$ on~$C_{r}$, so
		the first~bound follows from~\eqref{eqn:2-19} and~\eqref{eqn:1-4}. The uniform Hessian bound
		controls $D \chi(g)$, while
		$\lvert D \psi( \lvert h \rvert /g) \rvert \leq C \lvert D_{X} \nu \rvert$
		on~$g \geq \gamma$. Consequently,
		\begin{equation} \label{eqn:5-3}
			\begin{aligned}
				\int_{C_{r}} \lvert Db \rvert
				&\leq C \lvert C_{r} \cap E_{0} \rvert + C \lvert C_{r} \cap E_{1} \rvert^{1/2}
				\left(\int_{C_{r} \cap E_{1}}g^{2} \lvert D_{X} \nu \rvert^{2} \right)^{1/2}\\
				&\leq C(a_{r}^{2}r^{d - 2} + a_{r} r^{d - 1}) \leq C a_{r} r^{d - 1},\\
				\int_{C_{r}}(1 - b) \lvert h \rvert &\leq C a_{r}^{2}r^{d}.
			\end{aligned}
		\end{equation}
		The small factor~$a_{r}$ in the derivative bound comes from the volume
		of the region where the normal makes a~large angle with the~$t$-axis.
		
		We now estimate the two weighted sums. For
		$(x, c) \in B_{LR}^{d} \times I_{1}$ define
		\begin{equation*}
			N^{b}(x, c) = \sum_{u(x, t) = c} b(x, t), \qquad
			M^{b}(x, c) = \sum_{u(x, t) = c} \lvert t \rvert b(x, t)
		\end{equation*}
		where we sum over roots in~$(-LR, LR)$ and omit terms of zero weight.
		Any limit of roots with positive weight lies in the interior of the interval and
		satisfies~$\lvert h \rvert \geq \gamma/2$. For
		fixed~$(x, c)$ there can be only finitely many such roots, for
		otherwise $h$ would vanish at an accumulation point. The implicit
		function theorem yields smooth graphs through these roots in pairwise disjoint neighborhoods.
		Compactness of the closed interval ensures that, for nearby pairs, every root with positive
		weight lies on one of these graphs. Both weighted sums are therefore locally Lipschitz even
		where the number of roots changes.
		
		Denote the unweighted count by~$N$ and the unweighted sum of absolute
		heights by~$M^{1}$. The set of pairs with a~multiple root is
		measurable, being a~countable union of images of compact~sets of critical points under
		$(x, t) \mapsto (x, u(x, t))$. For~each fixed~$x$
		its section has measure~zero by Sard's theorem in one variable. Then the set is null in the
		product. At every other pair there are finitely many roots, all simple, and the~same graph
		argument yields local continuity of the ordered~roots and their sums. For~any nonnegative
		Borel weight~$F$ in the physical variables, the area~formula on each
		line yields
		\begin{equation*}
			\int_{B_{r}^{d} \times I_{1}} \sum_{u(x, t) = c}F(x, t) \, dx \, dc
			= \int_{C_{r}} F(x, t) \lvert h(x, t) \rvert \, dX .
		\end{equation*}
		Here the lists can be taken in the common window by confinement. Together
		with~\eqref{eqn:5-3} this proves
		\begin{equation} \label{eqn:5-4}
			0 \leq \int (N - N^{b}) \leq C a_{r}^{2}r^{d}, \qquad
			0 \leq \int (M^{1} - M^{b}) \leq C a_{r}^{2}r^{d + 1},
		\end{equation}
		where the integrals are over $B_{r}^{d} \times I_{1}$.
		
		On each contributing graph~$t = T(x, c)$ we
		have~$D_{x}T = -v/h$. Differentiating there and using the~same
		area~formula, we obtain
		\begin{align*}
			\int \lvert D_{x}N^{b} \rvert &\leq \int_{C_{r}}(\lvert h \rvert \, \lvert D_{x}b \rvert + \lvert v \rvert \, \lvert b_{t} \rvert) \, dX
			\leq C a_{r} r^{d - 1},\\
			\int \lvert D_{x}M^{b} \rvert &\leq \int_{C_{r}} \lvert v \rvert \, dX + Cr \int_{C_{r}} \lvert Db \rvert \, dX
			\leq C a_{r} r^{d} .
		\end{align*}
		We used
		$\bigl\lvert D_{x} \lvert T \rvert \bigr\rvert \leq \lvert D_{x}T \rvert$
		almost~everywhere and
		$\int_{C_{r}} \lvert v \rvert \leq \lvert C_{r} \rvert^{1/2} \lVert v \rVert_{L^{2}(C_{r})} \leq C a_{r} r^{d}$.
		
		To estimate the sum of the absolute heights, let~$G_{r}(c)$ denote the
		average of~$G(\cdot, c)$ over $B_{r}^{d}$. Define
		the mean oscillation by
		\begin{equation*}
			\mathcal{O}_{r}(G) = r^{-d} \int_{B_{r}^{d} \times I_{1}} \lvert G(x, c) - G_{r}(c) \rvert \, dx \, dc .
		\end{equation*}
		Applying Poincar\'e's inequality in~$x$ and then integrating
		in~$c$, we have
		\begin{equation*}
			\mathcal{O}_{r}(G) \leq Cr^{1 - d} \int \lvert D_{x}G \rvert, \qquad
			\mathcal{O}_{r}(N^{b}) \leq Ca_{r}, \qquad \mathcal{O}_{r}(M^{b}) \leq Cw_{r} .
		\end{equation*}
		At~$r = D$ the area~formula
		and~$\lvert C_{D} \rvert \leq CD^{d}$ imply
		\begin{equation*}
			\int_{I_{1}}(M^{b})_{D}(c) \, dc
			\leq CD^{1 - d} \int_{C_{D}} \lvert h \rvert \, dX \leq CD .
		\end{equation*}
		For~$r \leq s \leq 2r$, the lists of roots over
		$B_{r}^{d}$ agree at radii $r$
		and~$s$. Hence
		\begin{equation*}
			\int_{I_{1}} \lvert (M^{b})_{r} - (M^{b})_{s} \rvert \, dc
			\leq \lvert B_{r}^{d} \rvert^{-1}s^{d} \mathcal{O}_{s}(M^{b}) \leq Cw_{s} .
		\end{equation*}
		Double the radius from~$D$ to~$LR$, shortening
		the last step if~necessary so~that the final ratio is at~most two. Since
		$\sum_{s} w_{s} \leq C_{L}D$, summing the differences of successive
		averages yields $\int_{I_{1}}(M^{b})_{LR} \, dc \leq C_{L}D$.
		By~\eqref{eqn:5-4}, removing the weights increases the integral of this average by at~most
		$C a_{LR}^{2} LR \leq C_{L}D$. Restriction to the prescribed base and
		level interval followed by the area~formula yields the bound for the sum of the absolute
		heights.
		
		To show that the root count converges to~$m$, write
		$\bar{N}_{j}(c) = (N^{b})_{LR}(c)$ for the average of the weighted
		count over the largest base. The oscillation estimate and~\eqref{eqn:5-4} yield
		\begin{equation*}
			\int_{B_{L}^{d} \times I_{1}} \lvert N(R \xi, c) - \bar{N}_{j}(c) \rvert \, d \xi \, dc
			\leq C_{L}(a_{LR} + a_{LR}^{2}) \longrightarrow 0 .
		\end{equation*}
		Choose a~nonnegative $\varphi \in C_{c}^{\infty}(B_{L}^{d})$ of
		integral one and a~function $\zeta \in C_{c}^{\infty}((-L, L))$ equal
		to~one near~zero. By confinement and the area~formula for projection onto the base, for
		almost~every~$c \in I_{1}$ we have
		\begin{equation*}
			\int \varphi(\xi)N(R \xi, c) \, d \xi
			= R^{-d} \int_{\{u = c\}}
			\varphi(x/R)\zeta(t/R) \lvert \nu \cdot e_{t} \rvert \, d \mathcal{H}^{d} .
		\end{equation*}
		The difference between the left-hand side and~$\bar{N}_{j}$ tends
		to~zero in~$L^{1}(I_{1})$. From any subsequence we may extract
		a~further subsequence along which the frames converge and a~limiting~plane exists
		as~in~\textbf{\cref{prop:4-2}}. The limiting covariance matrix
		on~$B_{1}$ has rank one, so the limiting $t$-axis
		is normal to this plane. In the original coordinates the test~functions in the last~integral
		have common compact~support and converge uniformly. We may approximate the limit uniformly by
		smooth even functions since
		\begin{equation*}
			R^{-d} \int_{I_{1}} \mathcal{H}^{d}(\{u = c\} \cap B_{2LR}) \, dc
			\leq R^{-d} A_{u}(2LR) \leq C_{L} .
		\end{equation*}
		By~\textbf{\cref{prop:4-2}} the projected level integral therefore converges to
		$m \zeta(0) \int \varphi = m$ in~$L^{1}(I_{1})$.
		This limit is independent of the subsequence, so the whole sequence converges. Restriction to
		the product in the statement yields the claimed convergence of the root count.
		
		Since~$N$ is integer valued, the pairs
		with~$N \ne m$ form a~set of measure $o(R^{d})$.
		Markov's inequality bounds the measure of the pairs with~$M^{1} > KD$
		by~$CR^{d}/K$. Choosing $K$ sufficiently large
		proves the assertion about simple roots. Increasing the constant in the estimate for the sum
		of the absolute heights covers the finitely many indices omitted above.
	\end{proof}
	
	\begin{proposition}\label{prop:5-2}
		Under the hypotheses and notation of~\textbf{\cref{prop:5-1}}, assume additionally that the
		integer multiplicity in~\textbf{\cref{prop:4-2}} is~$m \geq 2$. Use
		$d \mu = d_{p}y^{1 - p} \, dX \, dy$ as~in~\textbf{\cref{prop:2-1}}.
		Let~$e_{j} = e_{R_{j}}$ be the unit eigenvector chosen above and
		write~$V_{j} = D_{x}U$ in that orthonormal frame. After discarding
		finitely many indices if~necessary,
		\begin{equation*}
			\frac{R_{j}^{2}}{D_{j}^{p + 1}} \leq C,
			\qquad \frac{R_{j}^{d - 1}}{S_{j}} \longrightarrow 0,
			\qquad \frac{E(R_{j})}{S_{j}} \longrightarrow 1.
		\end{equation*}
		Moreover there is a~constant~$C$, independent
		of~$j$ and~$L \geq 2$, such~that
		\begin{equation*}
			\int_{B_{LR_{j}} \times (0, \infty)} \lvert V_{j} \rvert^{2} \, d \mu
			\leq C S_{j}L^{d}(1 + \log L)^{2}.
		\end{equation*}
	\end{proposition}
	
	\begin{proof}
		We first prove that $R_{j}^{2}/D_{j}^{p + 1} \leq C$.
		Write~$R = R_{j}$, $D = D_{j}$
		and~$n = d + 1$. By~\textbf{\cref{lem:5-1}} we
		have~$D = o(R)$ and~$D \to \infty$.
		Since~$m \geq 2$, the first~two intersections yield a~lower bound for the
		left-hand side of~\eqref{eqn:2-23}. Define~$I = [-1/2, 1/2]$ and
		$Y_{j} = B_{2R}^{d} \times I$, and consider all roots
		with~$\lvert t \rvert < R$. Let~$A_{j}$ consist
		of pairs in~$Y_{j}$ with exactly $m$ roots, all
		simple, and $\sum_{k} \lvert t_{k} \rvert \leq KD$.
		By~\textbf{\cref{prop:5-1}} and the nullity of critical values on each line,
		$\lvert Y_{j} \setminus A_{j} \rvert \leq o(R^{d}) + CR^{d}/K$.
		Fix~$K$ large~enough that for~all large~$j$,
		\begin{equation*}
			\lvert Y_{j} \setminus A_{j} \rvert \leq \tfrac{1}{4} \lvert B_{R}^{d} \rvert \, \lvert I \rvert.
		\end{equation*}
		The values on the lower cap lie on the~same side of~$I$ throughout the
		base. Then $u_{t}$ has opposite signs at the first~two crossings, and
		its sign $\epsilon$ at the first crossing is the~same for~all lists
		in~$A_{j}$. With~$e = \epsilon e_{t}$ the
		derivative~$h = u_{e}$ is positive at the first root and negative at
		the second.
		
		For~each~$\lvert z \rvert < D$, consider
		$(x, c, c') \in B_{R}^{d} \times I^{2}$
		with~$(x, c) \in A_{j}$
		and~$(x + z, c') \in A_{j}$. The omitted measure is at~most
		$2 \lvert I \rvert \, \lvert Y_{j} \setminus A_{j} \rvert$,
		since~$D < R$ for large~$j$. The remaining
		measure is at~least
		$\tfrac{1}{2} \lvert B_{R}^{d} \rvert \, \lvert I \rvert^{2}$. We
		apply~\eqref{eqn:2-23} with this $e$ and a~nonnegative smooth
		function~$\eta$ supported in~$B_{4R}$
		such~that~$\eta = 1$ on~$B_{3R}$
		and~$\lvert D \eta \rvert \leq C/R$. We only consider the first root
		over $(x, c)$ and the second root over
		$(x + z, c')$. For~all sufficiently large~$j$,
		both points belong to~$B_{3R}$, and their squared distance is at~most
		$(1 + 4K^{2})D^{2}$. In the integral over ordered pairs the change of
		base~variables $(x, z) \mapsto (x, x + z)$ has Jacobian one. The
		factors $h_{+} \, dt$ and~$h_{-} \, dt'$ become
		$dc$ and~$dc'$ by the area~formula on the two
		lines. Each ordered pair determines $x, z, c, c'$, so there is no
		overcounting. Integrating over $\lvert z \rvert < D$ yields
		\begin{equation*}
			\frac{2c_{n, p} \lvert B_{R}^{d} \rvert \, \lvert I \rvert^{2} \lvert B_{D}^{d} \rvert}
			{(1 + 4K^{2})^{(n + p)/2}D^{n + p}}
			\leq \frac{C}{R^{2}} \int_{B_{4R} \times (0, \infty)} \lvert U_{e} \rvert^{2} \, d \mu
			\leq C R^{d - 2}
		\end{equation*}
		by~\eqref{eqn:2-12} and~\eqref{eqn:1-4}. In~particular
		$R^{2}/D^{p + 1} \leq C$.
		Since~$S_{j} = R^{d - 2}D^{2}$,
		\begin{equation*}
			\frac{R^{d - 1}}{S_{j}} = \frac{R}{D^{2}}
			\leq C R^{1 - 4/(p + 1)} \longrightarrow 0, \qquad
			\frac{E(R)}{S_{j}} = 1 - \frac{R^{d - 1}}{S_{j}} \longrightarrow 1.
		\end{equation*}
		
		Finally, apply~\eqref{eqn:5-1} at~$r = LR_{j}$ in the frame
		at~$R_{j}$. For~every~$L \geq 2$ we obtain
		\begin{equation*}
			\int_{B_{LR_{j}} \times (0, \infty)} \lvert V_{j} \rvert^{2} \, d \mu
			\leq C(LR_{j})^{d} a_{j}^{2}(1 + \log L)^{2}
			= C S_{j} L^{d}(1 + \log L)^{2} .
		\end{equation*}
	\end{proof}
	
	\subsection{Convolutions over the exceptional part of the base}\label{subsec:5-3}
	
	To rule out $m \geq 2$ we use test~functions that vanish at points of
	the base where we cannot follow the intersections. The nonlocal convolution still involves
	the values above these points. We estimate their contribution under the assumptions
	$1 < p < 2$, $3 \leq d \leq 6$,
	$n = d + 1$ and
	$X = (x, t) \in \R^{d} \times \R$.
	
	\begin{lemma}\label{lem:5-3}
		Let~$R \geq 1$, $q, \theta \in H^{1}(\R^{d})$,
		$q \geq 0$ and $0 \leq \theta \leq 1$. Suppose
		that~$q = q_{0}$ almost~everywhere
		on~$\{\theta > 0\}$, with~$q_{0}$ constant.
		Let~$E \subset \R^{d}$ and~$m$
		on~$\R^{n}$ be measurable, with
		\[
		\begin{gathered}
			E \subset \{\theta = 0\}, \qquad
			m_{E}(z, s) = \mathbf{1}_{E}(z/R)m(z, s), \quad m \geq 0,\\
			\int_{\R} m(R \eta, s) \, ds \leq C_{0}q(\eta)^{2} \quad \textnormal{for a.e. } \eta .
		\end{gathered}
		\]
		For~$K \geq 0$ on~$\R^{n}$, define the truncated
		moment $\mathscr{M}_{R}(K)$ by
		\begin{equation*}
			\mathscr{M}_{R}(K) = \int_{\R^{n}} \min (1, \lvert Z \rvert/R)K(Z) \, dZ .
		\end{equation*}
		If $\mathscr{M}_{R}(K) < \infty$, then
		\begin{equation} \label{eqn:5-5}
			\int_{\R^{n}} \theta(x/R)^{2}(K*m_{E})(X) \, dX
			\leq C C_{0} R^{d} \mathscr{M}_{R}(K)
			\bigl(q_{0}^{2} \lVert \theta \rVert_{H^{1}}^{2} + \lVert q \rVert_{H^{1}}^{2}\bigr)
		\end{equation}
		with an absolute constant~$C$.
	\end{lemma}
	
	\begin{proof}
		In the convolution integral define~$Z = (R \eta, s)$
		and~$X = Z + H$, where~$H = (h, v)$. The Jacobian
		is~$R^{d}$. Tonelli's theorem and the assumed bound for the integral
		of~$m$ along each line yield
		\begin{align*}
			\int_{\R^{n}} \theta(x/R)^{2}(K*m_{E})(X) \, dX
			&\leq C_{0} R^{d} \int K(H)A(h/R) \, dH,\\
			A(b) &= \int_{E} q(\eta)^{2} \theta(\eta + b)^{2} \, d \eta .
		\end{align*}
		We write $\delta_{b} f = f(\cdot +b) - f$.
		Since~$\theta = 0$ almost~everywhere on~$E$ and
		$q \theta = q_{0} \theta$ almost~everywhere
		in~$\R^{d}$, for almost~every~$\eta \in E$ we
		have
		\begin{equation*}
			q(\eta) \theta(\eta + b)
			= q_{0}\delta_{b} \theta(\eta) - \theta(\eta + b)\delta_{b}q(\eta).
		\end{equation*}
		Moreover, for~each~$f \in H^{1}(\R^{d})$ we have
		\begin{equation*}
			\lVert \delta_{b} f \rVert_{2}^{2}
			\leq \min \{4 \lVert f \rVert_{2}^{2}, \lvert b \rvert^{2} \lVert Df \rVert_{2}^{2}\}
			\leq 4 \min (1, \lvert b \rvert) \lVert f \rVert_{H^{1}}^{2} .
		\end{equation*}
		Indeed, for smooth $f$ we have
		$\delta_{b} f(\eta) = \int_{0}^{1} Df(\eta + tb) \cdot b \, dt$. The
		estimate extends by density to all~$f \in H^{1}(\R^{d})$. Then
		\begin{equation*}
			A(b) \leq 2q_{0}^{2} \lVert \delta_{b} \theta \rVert_{2}^{2} + 2 \lVert \delta_{b} q \rVert_{2}^{2}
			\leq 8 \min (1, \lvert b \rvert) \bigl(q_{0}^{2} \lVert \theta \rVert_{H^{1}}^{2} + \lVert q \rVert_{H^{1}}^{2}\bigr).
		\end{equation*}
		Taking~$b = h/R$ and
		using~$\lvert h \rvert \leq \lvert H \rvert$, we obtain the desired
		estimate.
	\end{proof}
	
	For the scale~$S = R^{d - 2}D^{2}$ in~\textbf{\cref{prop:5-2}}, the
	estimate $R^{2}/D^{p + 1} \leq C$ implies
	$S \geq cR^{d - 2 + 4/(p + 1)}$. Hence
	\begin{equation} \label{eqn:5-6}
		\frac{R^{d + 1 - p}}{S} \leq C R^{3 - p - 4/(p + 1)}
		= C R^{-(p - 1)^{2}/(p + 1)} \longrightarrow 0 .
	\end{equation}
	
	\begin{lemma}\label{lem:5-4}
		Assume $1<p<2$.
		Let~$P_{y}$ be the Poisson~kernel on~$\R^{n}$
		and~$G_{1}$ the resolvent kernel of~\textbf{\cref{lem:2-1}}.
		With~$\mathscr{L}$ as~in~\textbf{\cref{prop:2-2}}, define the
		kernel~$\mathcal{B}_{y}$ and the measure
		$\Lambda$ by
		\begin{equation*}
			\mathcal{B}_{y} = P_{y}*G_{1}, \qquad
			d\Lambda(Z, y) = d_{p} \frac{y^{1 - p}}{1 + y} \mathcal{B}_{y}(Z) \, dZ \, dy .
		\end{equation*}
		Let~$\Lambda_{Z}$ be the projection of~$\Lambda$
		onto the~$Z$ variable. For a~measure $\nu$ define
		the truncated moment by
		$\mathscr{M}_{R}(\nu) = \int \min (1, \lvert Z \rvert/R) \, d \nu(Z)$.
		Suppose~$0 \leq m \leq C_{0}$ with
		$\int_{B_{r}(X)}m \leq C_{0}r^{n - 1}$ at every center
		for~$r \geq 1$. Then
		\begin{equation} \label{eqn:5-7}
			\lVert P_{y}*m \rVert_{\infty} + \lVert \mathcal{B}_{y}*m \rVert_{\infty}
			\leq C/(1 + y), \qquad \lVert \mathscr{L}*m \rVert_{\infty} \leq C .
		\end{equation}
		Both $\mathscr{L} \, dZ$ and~$\Lambda$ are finite
		measures. For~$R \geq 1$,
		\begin{equation} \label{eqn:5-8}
			\mathscr{M}_{R}(\mathscr{L}) + \mathscr{M}_{R}(\Lambda_{Z}) + \Lambda\{(Z, y):\lvert Z \rvert > R\  \textnormal{or} \ y > R\}
			\leq C R^{1 - p}.
		\end{equation}
		Here~$C$ depends only on~$n, p$ and,
		in~\eqref{eqn:5-7}, on~$C_{0}$.
	\end{lemma}
	
	\begin{proof}
		Since $\int G_{1} = \int P_{y} = 1$, the integrals
		of~$\mathscr{L}$ and~$d\Lambda$ over their
		respective domains are
		\begin{equation*}
			\lvert \Sph^{n - 1} \rvert \int_{0}^{\infty} \frac{r^{1 - p}}{1 + r} \, dr, \qquad
			d_{p} \int_{0}^{\infty} \frac{y^{1 - p}}{1 + y} \, dy ,
		\end{equation*}
		respectively. Both are finite since~$1 < p < 2$. In~particular,
		$\lVert \mathscr{L}*m \rVert_{\infty} \leq C_{0} \lVert \mathscr{L} \rVert_{1}$.
		Direct integration yields
		\begin{equation*}
			\frac{\mathscr{M}_{R}(\mathscr{L})}{\lvert \Sph^{n - 1} \rvert}
			\leq \frac{1}{R} \int_{0}^{R} r^{1 - p} \, dr + \int_{R}^{\infty} r^{-p} \, dr
			= \left(\frac{1}{2 - p} + \frac{1}{p - 1} \right)R^{1 - p}.
		\end{equation*}
		By~\textbf{\cref{lem:2-1}} and the scaling of~$P_{y}$,
		\begin{equation*}
			\int_{\R^{n}} \lvert Z \rvert \mathcal{B}_{y}(Z) \, dZ
			\leq \int \lvert Z \rvert G_{1}(Z) \, dZ + y \int \lvert Z \rvert P_{1}(Z) \, dZ
			\leq C(1 + y).
		\end{equation*}
		Indeed, for~$r \geq 1$ the radial integrand
		for~$\lvert Z \rvert P_{1}(Z)$ is bounded
		by~$Cr^{-p}$. For~$y \leq R$ the integral
		of~$\min (1, \lvert Z \rvert/R)$ against
		$\mathcal{B}_{y}$ and the integral
		of~$\mathcal{B}_{y}$ outside $B_{R}$ are both
		bounded by~$C(1 + y)/R$. For~$y > R$ we use
		$\int \mathcal{B}_{y} = 1$. Hence
		\begin{equation*}
			\mathscr{M}_{R}(\Lambda_{Z}) + \Lambda\{\lvert Z \rvert > R\  \textnormal{or} \ y > R\}
			\leq \frac{C}{R} \int_{0}^{R} y^{1 - p} \, dy + C \int_{R}^{\infty} y^{-p} \, dy
			\leq C'R^{1 - p}.
		\end{equation*}
		
		For the first~inequality in~\eqref{eqn:5-7}, the case~$0 < y \leq 1$
		follows from~$m \leq C_{0}$ and
		$\int P_{y} = \int \mathcal{B}_{y} = 1$.
		For~$y > 1$ the contribution to~$P_{y}*m$
		from~$\lvert Z \rvert < y$ is bounded by
		$Cy^{-n}y^{n - 1} = C/y$. The annulus
		$2^{k}y \leq \lvert Z \rvert < 2^{k + 1}y$ contributes at~most
		\begin{equation*}
			C y^{-n}2^{-k(n + p)}(2^{k + 1}y)^{n - 1} \leq C'2^{-k(p + 1)}/y .
		\end{equation*}
		Summing over $k \geq 0$ and using
		$\mathcal{B}_{y}*m = G_{1}*(P_{y}*m)$
		and~$\int G_{1} = 1$, we obtain the desired estimate.
	\end{proof}
	
	\subsection{Large gradients and Sobolev test functions}\label{subsec:5-4}
	
	The first lemma estimates the integral over the region where the gradient is large after
	rescaling the normal coordinate. The second justifies the use of Sobolev test~functions in
	the limiting equations. We need these tests to select a~strip between two heights that have
	only weak derivatives.
	
	\begin{lemma}\label{lem:5-5}
		Let~$d > 2$, $R > 0$,
		$0 < a \leq 1$ and let~$u$ be smooth
		on~$\R^{d + 1}$. For~$X = (x, t)$, write
		\begin{equation*}
			Z_{0} = (D_{x}u, au_{t}), \qquad \gamma = \lvert Z_{0} \rvert, \qquad
			\mathcal{A}_{Z_{0}} = \lvert D_{X} Z_{0} \rvert^{2} - \lvert D_{X} \gamma \rvert^{2}, \qquad S = a^{2}R^{d} .
		\end{equation*}
		Let~$I$ be a~compact interval
		and~$0 \leq \chi \leq 1$ a~smooth compactly supported cutoff
		such~that~$\lvert Du \rvert > 0$ on
		$\operatorname{supp} \chi \cap \{u \in I\}$. On this regular region we
		use the coarea notation
		$\int \delta(u - c)F \, dX = \int_{\{u = c\}}F \lvert Du \rvert^{-1} \, d \mathcal{H}^{d}$.
		Suppose that
		\begin{equation*}
			\int_{\{\chi = 1\}} \delta(u - c)\gamma^{2} \, dX \leq C_{0} S
			\quad \textnormal{for a.e. }c \in I, \qquad
			\int_{\{u \in I\}} \bigl(\chi^{2} \mathcal{A}_{Z_{0}} +
			\gamma^{2} \lvert D_{X} \chi \rvert^{2}\bigr) \, dX
			\leq C_{1} S/R^{2} .
		\end{equation*}
		Then for~$K \geq 1$,
		\begin{equation*}
			\frac{1}{S} \int_{\{\chi = 1, \, u \in I, \, \gamma > Ka\}} \gamma^{2} \, dX
			\leq C_{d} C_{0}^{2/d}C_{1} K^{-2/d}.
		\end{equation*}
	\end{lemma}
	
	\begin{proof}
		Make the change of variables $t = as$ and
		write~$z = (x, s)$ and~$F(z) = u(x, as)$.
		Then~$D_{z}F = Z_{0}$ and~$dz = dX/a$.
		For~each~$c \in I$ satisfying the first hypothesis,
		let~$\Sigma$ denote the regular part
		of~$\{F = c\}$ and define
		$\widehat{\Sigma} = R^{-1}\Sigma$. At a~point
		$z/R \in \widehat{\Sigma}$ we evaluate functions
		of~$X$ at~$X = (x, as)$. Writing
		$\ell = \gamma/a$ and changing variables in the surface integral, we
		obtain
		\begin{equation*}
			\int_{\widehat{\Sigma}} \varphi \, d \mathcal{H}^{d}
			= R^{-d} \int \delta(F - c) \lvert D_{z}F \rvert \varphi \, dz
			= \frac{1}{aR^{d}} \int \delta(u - c)\gamma \varphi \, dX .
		\end{equation*}
		All tests are supported in the regular region. In~particular
		$\int_{\widehat{\Sigma} \cap \{\chi = 1\}} \ell \leq C_{0}$
		since~$S = a^{2}R^{d}$.
		
		In an orthonormal frame tangent and normal to~$\Sigma$, the Hessian
		$D_{z}^{2}F$ has tangential block
		$\gamma A_{\Sigma}$, mixed block
		$D_{\Sigma} \gamma$, and normal entry
		$\partial_{\nu} \gamma$,
		where~$\nu = Z_{0}/\gamma$. Subtracting
		$\lvert D_{z} \gamma \rvert^{2}$ from its squared norm yields
		\begin{align*}
			\gamma^{2} \lvert A_{\Sigma} \rvert^{2} + \lvert D_{\Sigma} \gamma \rvert^{2}
			&= \lvert D_{z}Z_{0} \rvert^{2} - \lvert D_{z} \gamma \rvert^{2}\\
			&= \sum_{\alpha = 1}^{d} \lvert P_{\nu^{\perp}} \partial_{x_{\alpha}}Z_{0} \rvert^{2}
			+a^{2} \lvert P_{\nu^{\perp}} \partial_{t}Z_{0} \rvert^{2}
			\leq \mathcal{A}_{Z_{0}}.
		\end{align*}
		The last~inequality uses $a \leq 1$. Define
		$q_{\mathrm{S}} = d/(d - 2)$ and
		$g = \chi \sqrt{\ell}$. Since~$\gamma > 0$ on the
		support of~$\chi$ on the level surface, $g$ is
		a~$C^{1}$ function compactly supported in the regular part
		of~$\widehat{\Sigma}$. We apply the Michael--Simon
		inequality~\cite{MichaelSimon1973} in the form given
		in~\cite[Theorem~1.1]{CabreMiraglio2020}. In~dimension~$d > 2$ with
		exponent~$2$ the Sobolev exponent is
		$2d/(d - 2) = 2q_{\mathrm{S}}$. Then
		\begin{align*}
			\left(\int_{\widehat{\Sigma}} \chi^{2q_{\mathrm{S}}} \ell^{q_{\mathrm{S}}} \right)^{1/q_{\mathrm{S}}}
			&\leq C_{d} \int_{\widehat{\Sigma}}
			\left(\lvert D_{\widehat{\Sigma}}(\chi \sqrt{\ell}) \rvert^{2} +
			\lvert H_{\widehat{\Sigma}} \rvert^{2} \chi^{2} \ell \right)\\
			&\leq \frac{C_{d} R^{2}}{S} \int \delta(u - c)
			\bigl(\chi^{2} \mathcal{A}_{Z_{0}} + \gamma^{2} \lvert D_{X} \chi \rvert^{2}\bigr) \, dX
			= :B(c).
		\end{align*}
		In the second inequality, rescaling multiplies both tangential derivatives and curvature
		by~$R$. Before rescaling we have
		$\lvert D_{\Sigma} \sqrt{\ell} \rvert^{2} = \lvert D_{\Sigma} \gamma \rvert^{2}/(4a \gamma)$,
		$\lvert H_{\Sigma} \rvert^{2} \leq d \lvert A_{\Sigma} \rvert^{2}$ and
		$\lvert D_{z} \chi \rvert \leq \lvert D_{X} \chi \rvert$. The product
		rule, with the area factor included, yields
		\begin{align*}
			&\frac{\gamma R^{2}}{aR^{d}}
			\left(\lvert D_{\Sigma}(\chi \sqrt{\ell}) \rvert^{2} + \lvert H_{\Sigma} \rvert^{2} \chi^{2} \ell \right)\\
			& \quad \leq \frac{R^{2}}{S}
			\left(2 \gamma^{2} \lvert D_{X} \chi \rvert^{2} +
			\chi^{2} \left(\tfrac{1}{2} \lvert D_{\Sigma} \gamma \rvert^{2} + d \gamma^{2} \lvert A_{\Sigma} \rvert^{2} \right) \right).
		\end{align*}
		The Hessian identity bounds the last~two terms by
		$d \chi^{2} \mathcal{A}_{Z_{0}}$. Coarea now yields
		$\int_{I} B(c) \, dc \leq C_{d} C_{1}$.
		
		Let $E = \widehat{\Sigma} \cap \{\chi = 1, \ell > K\}$. Since
		$\int_{E} \ell \leq C_{0}$, the area of~$E$ is
		at~most $C_{0}/K$. By H\"older's inequality, we obtain
		\begin{equation*}
			\frac{1}{S} \int_{\{\chi = 1, \gamma > Ka\}} \delta(u - c)\gamma^{2} \, dX
			= \int_{E} \ell \leq \lvert E \rvert^{1 - 1/q_{\mathrm{S}}} B(c) \leq (C_{0}/K)^{2/d}B(c).
		\end{equation*}
		Integrating this inequality with respect to~$c$ completes the proof.
	\end{proof}
	
	\begin{lemma}\label{lem:5-6}
		Let $\Omega \subset \R^{d}$ be bounded and open. If
		$J \in L^{2}(\Omega; \R^{d})$,
		$\operatorname{div}J \in L^{1}(\Omega)$ and
		$b \in H^{1}(\Omega) \cap L^{\infty}(\Omega)$ has compact~support
		in~$\Omega$, then
		\begin{equation} \label{eqn:5-9}
			\int J \cdot Db = -\int b \, \operatorname{div}J .
		\end{equation}
		Under the same hypotheses on~$b$, let
		$J_{j}, J \in L^{2}(\Omega; \R^{d})$
		satisfy~$J_{j} \to J$ in distributions, with
		$(\operatorname{div}J_{j})$ uniformly integrable
		in~$L^{1}$. Suppose the functions
		$b_{j} \in H^{1}(\Omega)$ have common compact~support
		in~$\Omega$, are uniformly bounded
		in~$L^{\infty}$ and converge to~$b$ in~measure.
		Then
		\begin{equation*}
			\int J_{j} \cdot Db_{j} \longrightarrow \int J \cdot Db .
		\end{equation*}
		A~uniform $L^{2}$ bound on the~$J_{j}$ is
		unnecessary.
	\end{lemma}
	
	\begin{proof}
		To prove~\eqref{eqn:5-9}, extend $b$ by~zero outside
		$\Omega$ and mollify. The resulting smooth functions
		$b^{\varepsilon}$ have common compact~support
		in~$\Omega$ for~all sufficiently
		small~$\varepsilon$. Moreover,
		$b^{\varepsilon} \to b$ in~$H^{1}(\Omega)$ and
		almost~everywhere, with
		$\lVert b^{\varepsilon} \rVert_{\infty} \leq \lVert b \rVert_{\infty}$.
		Then
		\begin{equation*}
			\int J \cdot Db = \lim_{\varepsilon} \int J \cdot Db^{\varepsilon}
			= -\lim_{\varepsilon} \int b^{\varepsilon} \operatorname{div}J
			= -\int b \operatorname{div}J
		\end{equation*}
		by Cauchy--Schwarz and dominated convergence. This proves~\eqref{eqn:5-9} at each index
		as~well.
		
		We now prove the convergence assertion. Let
		$g_{j} = \operatorname{div}J_{j}$. For~any bounded
		function~$w$ and any~$\tau > 0$, we have
		\begin{equation*}
			\int \lvert w g_{j} \rvert
			\leq \tau \sup_{k} \lVert g_{k} \rVert_{1} +
			\lVert w \rVert_{\infty} \int_{\{\lvert w \rvert > \tau\}} \lvert g_{j} \rvert.
		\end{equation*}
		Apply this estimate first with~$w = b_{j} - b$ and then with
		$w = b - b^{\varepsilon}$. Uniform integrability and convergence
		in~measure yield, on letting $\tau \downarrow 0$,
		\begin{equation*}
			\int \lvert (b_{j} - b)g_{j} \rvert \longrightarrow 0, \qquad
			\lim_{\varepsilon \downarrow 0} \sup_{j}
			\int \lvert (b - b^{\varepsilon})g_{j} \rvert = 0 .
		\end{equation*}
		For fixed~$\varepsilon$ we have
		$\int J_{j} \cdot Db^{\varepsilon} \to \int J \cdot Db^{\varepsilon}$
		by distributional convergence. Applying~\eqref{eqn:5-9} to~$J_{j}$ we
		obtain
		\begin{equation*}
			\limsup_{j} \left\lvert \int J_{j} \cdot Db_{j} - \int J \cdot Db \right\rvert 
			\leq \sup_{j} \int \lvert (b - b^{\varepsilon})g_{j} \rvert
			+\lVert J \rVert_{2} \lVert Db^{\varepsilon} - Db \rVert_{2} .
		\end{equation*}
		Since both~terms tend to~zero as $\varepsilon \downarrow 0$, the proof
		is complete.
	\end{proof}

	\section{Selection of the ordered roots}\label{sec:6}
	
	Consider the roots of~$u_{j}(x, t) = c$ for
	fixed~$x$ and~$c$. Arrange them in increasing
	order of~$t$ and call the~$k$th root the height
	of rank~$k$. The force between two~layers depends on their ranks, so we
	must show that the selected roots keep their ranks in the full list.
	In~\textbf{Section~\ref{sec:7}} we use these roots to study the solution near each~layer.
	
	\subsection{Notation for the two scales}\label{subsec:6-1}
	We recall the notation for the heights and their equations.
	Write~$X = (x, t)$, where~$x \in \R^{d}$
	and~$t \in \R$. The extension variable is~$y > 0$
	and the radius chosen in~\textbf{\cref{lem:5-1}} is~$R_{j}$.
	\begin{center}
		\small
		\begin{tabular}{@{}ll@{}}
			\toprule
			Quantity & Meaning\\
			\midrule
			$R_{j}, \ D_{j}$ & radius in the base and scale of relative heights\\
			$a_{j} = D_{j}/R_{j}$ & ratio of the two lengths\\
			$S_{j} = R_{j}^{d - 2}D_{j}^{2}$ & scale of the transverse energy\\
			$F_{j} = S_{j}/D_{j}$ & scale of the integrated force\\
			$\lambda_{j} = R_{j}^{2}/D_{j}^{p + 1}$ & relative size of the interaction\\
			$V_{j} = D_{x} U_{j}, \ H_{j} = \partial_{t} U_{j}$ & transverse and axial derivatives\\
			$Z_{j} = (V_{j}, a_{j}H_{j})$ & gradient with rescaled axial component\\
			$m$ & integer multiplicity of the plane at infinity\\
			\bottomrule
		\end{tabular}
	\end{center}
	To explain the scales $S_{j}$ and~$F_{j}$,
	consider the graph~$t = D_{j} f(x/R_{j})$. Since
	$D_{x}t = a_{j}Df(x/R_{j})$, we have
	$\int_{B_{R_{j}}^{d}} \lvert D_{x}t \rvert^{2} \, dx = S_{j} \int_{B_{1}^{d}} \lvert Df \rvert^{2}$.
	After rescaling, a~force of~order~$D_{j}^{-p}$ yields a contribution
	of~order $R_{j}^{d}D_{j}^{-p}/F_{j} = \lambda_{j}$.
	
	\begin{definition}\label{def:6-1}
		Let~$3 \leq d \leq 6$ and~$1 < p < 2$. Assume
		that~$u$ satisfies the hypotheses of~\textbf{\cref{prop:2-1}}
		and~\eqref{eqn:1-4}. Let~$U$ be the Poisson extension
		of~$u$ and $d \mu = d_{p}y^{1 - p} \, dX \, dy$.
		Suppose that the integer multiplicity in~\textbf{\cref{prop:4-2}}
		is~$m \geq 2$. Recall that the covariance matrix and its transverse
		trace are defined by
		\begin{equation*}
			M(r) = \int_{B_{r} \times (0, \infty)}D_{X}U \otimes D_{X}U \, d \mu,
			\qquad E(r) = \operatorname{tr}M(r) - \lambda_{1}(M(r)).
		\end{equation*}
		By~\textbf{\cref{lem:2-10,prop:4-2}}, the function~$E$ is continuous,
		nonnegative and~$o(r^{d})$. Choose the radii
		$R_{j}$ as~in~\textbf{\cref{lem:5-1}}.
		For~each~$j$ take orthonormal coordinates
		with~$e_{j} = e_{R_{j}}$ as the~$t$-axis, and
		write~$u_{j}, U_{j}$ for the solution and its extension in this frame.
		By~\textbf{\cref{prop:5-2}} we may pass to a~subsequence such~that
		\[
		\begin{gathered}
			R_{j} \to \infty, \qquad S_{j} = E(R_{j}) + R_{j}^{d - 1} = a_{j}^{2}R_{j}^{d} = R_{j}^{d - 2}D_{j}^{2}, \qquad
			E(R_{j})/S_{j} \to 1,\\
			a_{j} \to 0, \qquad D_{j} = a_{j}R_{j} \to \infty, \qquad
			\lambda_{j} = R_{j}^{2}/D_{j}^{p + 1} \to \lambda \in [0, \infty).
		\end{gathered}
		\]
		In~particular, we have $D_{j} \geq cR_{j}^{2/(p + 1)}$,
		and~\eqref{eqn:5-6} holds with~$R = R_{j}$,
		$S = S_{j}$. In these coordinates we write
		$X = (x, t) \in \R^{d} \times \R$,
		$V_{j} = D_{x}U_{j}$,
		$H_{j} = \partial_{t} U_{j}$ and
		$Z_{j} = (V_{j}, a_{j}H_{j})$. In the following, a~fixed enlargement is
		contained in~$B_{bR_{j}}$ for~some fixed~$b$. The
		constants may depend on~$b$. Unless otherwise stated, we integrate
		in~$y$ over $(0, \infty)$. We normalize the force
		by $F_{j} = R_{j}^{d - 2}D_{j} = S_{j}/D_{j}$.
	\end{definition}
	
	\subsection{Large slopes in the extension and on the trace}\label{subsec:6-2}
	
	\begin{lemma}\label{lem:6-1}
		Under the assumptions of~\textbf{\cref{def:6-1}},
		for~any~$0 < b < \infty$, we have
		\begin{equation} \label{eqn:6-1}
			\int_{B_{bR_{j}} \times (0, \infty)}
			\left(\lvert Z_{j} \rvert^{2} + R_{j}^{2} \mathcal{A}_{Z_{j}} \right) \, d \mu \leq C_{b} S_{j}, \qquad
			\mathcal{A}_{Z_{j}} = \lvert DZ_{j} \rvert^{2} - \lvert D \lvert Z_{j} \rvert \rvert^{2},
		\end{equation}
		and
		\begin{equation*}
			\lim_{K \longrightarrow \infty}\limsup_{j} \frac{1}{S_{j}}
			\int_{(B_{bR_{j}} \times (0, \infty)) \cap \{\lvert V_{j} \rvert > Ka_{j} \lvert H_{j} \rvert \}} \lvert V_{j} \rvert^{2} \, d \mu = 0 .
		\end{equation*}
		On~$\{y = 0\}$, let
		$v_{j} = D_{x}u_{j}, \ h_{j} = \partial_{t} u_{j}$,
		$Z_{0, j} = (v_{j}, a_{j}h_{j})$, and
		$\gamma_{j} = \lvert Z_{0, j} \rvert$. Then
		\begin{equation} \label{eqn:6-2}
			\int_{B_{bR_{j}}}(\gamma_{j}^{2} + R_{j}^{2} \mathcal{A}_{Z_{0, j}}) \, dX
			\leq C_{b} S_{j}, \qquad
			\mathcal{A}_{Z_{0, j}} = \lvert D_{X} Z_{0, j} \rvert^{2} - \lvert D_{X}\gamma_{j} \rvert^{2} .
		\end{equation}
		For~any compact interval~$I\Subset(-1, 1)$ and
		any~$K \geq 1$, we have
		\begin{equation} \label{eqn:6-3}
			S_{j}^{-1} \int_{B_{bR_{j}} \cap \{u_{j} \in I, \ \gamma_{j} > Ka_{j}\}}
			\gamma_{j}^{2} \, dX \leq C_{I, b}(K^{-2/d} + R_{j}^{-2}).
		\end{equation}
		In~particular, for~any bounded measurable subset $\Omega$
		of~$\R^{d}$, with~$\xi = x/R_{j}$, and
		any~$c_{0} > 0$ and~$K \geq 1$, we have
		\begin{equation} \label{eqn:6-4}
			\int_{\Omega \times I} \sum_{\substack{u_{j}(R_{j} \xi, t) = c\\ \lvert t \rvert < R_{j}, \ \lvert h_{j} \rvert \geq c_{0}}}
			\lvert z \rvert^{2} \mathbf{1}_{\{\lvert z \rvert > K\}} \, d \xi \, dc
			\leq C_{\Omega, I, c_{0}}(K^{-2/d} + R_{j}^{-2}), \qquad z = \frac{v_{j}}{a_{j}h_{j}}.
		\end{equation}
	\end{lemma}
	
	\begin{proof}
		Suppress the index~$j$. By~\textbf{\cref{lem:2-3}} the derivatives
		of~$u$ are uniformly bounded. Since~\eqref{eqn:1-4} is invariant under
		rotations,~\eqref{eqn:2-12} and~\textbf{\cref{prop:5-2}} yield, for~each
		fixed~$b' \geq \max (2, b)$,
		\begin{equation*}
			\int_{B_{b'R} \times (0, \infty)} \lvert Z \rvert^{2} \, d \mu
			\leq C_{b'}S + C a^{2} A_{u}(b'R) \leq C_{u, b'}S .
		\end{equation*}
		To prove~\eqref{eqn:6-1}, we apply~\eqref{eqn:2-21} with
		$\operatorname{diag}(1, \ldots, 1, a)$ and a~smooth~cutoff
		of~$X$ equal to~one on~$B_{bR}$, supported
		in~$B_{(b + 2)R}$ and with derivative bounded
		by~$C/R$. To prove~\eqref{eqn:6-2}, it suffices to
		check~\eqref{eqn:4-8} in~\textbf{\cref{lem:4-1}}. If~$r \geq 2R$, this
		follows from~\textbf{\cref{prop:5-2}}. If~$R \leq r < 2R$, we use
		$B_{r} \subset B_{2R}$.
		
		We next prove~\eqref{eqn:6-3}. Define~$n = d + 1$,
		$Z_{0} = (v, ah)$
		and~$\gamma = \lvert Z_{0} \rvert$. For the
		interval~$I$ choose the local comparison in~\textbf{\cref{lem:2-9}}
		with gradient lower~bound~$c_{I}$.
		For~each~$c \in I$ consider
		\begin{equation*}
			\Gamma_{c} = \{X \in B_{(b + 2)R}:u(X) = c, \ \lvert Du(X) \rvert \geq c_{I}\}.
		\end{equation*}
		We verify the hypothesis on the level surfaces in~\textbf{\cref{lem:5-5}}. At
		every~$X \in \Gamma_{c}$ there is an index~$i$
		with $\lvert \partial_{i} u(X) \rvert \geq c_{I}/\sqrt{n}$. The uniform
		bound on~$\lvert D^{2}u \rvert$ implies that
		$\lvert \partial_{i} u \rvert \geq c_{I}/(2 \sqrt{n})$ in a~ball of
		fixed~radius centered at~$X$. In this ball each line parallel to
		the~$i$th axis meets the level surface at~most once. The area~formula
		for graphs and the upper~bound on~$\lvert Du \rvert$ yield, uniformly
		in~$Y$ and~$c$,
		\begin{align*}
			\mathcal{H}^{d}(\Gamma_{c} \cap B_{r}(Y)) \leq
			\begin{cases}
				C_{I} r^{d}, &0 < r \leq 1,\\
				C_{I} r^{n}, &r \geq 1.
			\end{cases}
		\end{align*}
		Indeed, for small~$r$ and a~nonempty intersection, center a~ball of
		radius~$2r$ at a~point of the intersection. For
		larger~$r$, cover the ball by balls of a~fixed small~radius.
		By~\textbf{\cref{lem:2-1}} the integral of~$G_{1}(X - Y)$ over
		$\Gamma_{c} \cap (B_{2r}(Y) \setminus
		B_{r}(Y))$ is at~most $C_{I}r^{p - 1}$
		for~$r \leq 1$ and~$C_{I}r^{-p}$
		for~$r > 1$. Since~$p > 1$, these bounds are
		summable over all dyadic radii.
		
		Since~$\int G_{1} = 1$,~\eqref{eqn:2-6} and Jensen's inequality yield
		$\gamma^{2} \leq 4G_{1}*\gamma^{2}$. Integrate this inequality
		over~$\Gamma_{c}$.
		For~$\lvert Y \rvert \leq (b + 3)R$ use the preceding bound on the
		integral of~$G_{1}$.
		For~$\lvert Y \rvert > (b + 3)R$ we
		have~$\lvert X - Y \rvert > R$, so this part of the convolution is
		bounded by
		$4 \lVert \gamma \rVert_{\infty}^{2} \int_{\lvert Z \rvert > R}G_{1}(Z) \, dZ \leq CR^{-p}$.
		Using $\mathcal{H}^{d}(\Gamma_{c}) \leq C_{I, b}R^{n}$ yields
		\begin{equation*}
			\int_{\Gamma_{c}} \frac{\gamma^{2}}{\lvert Du \rvert} \, d \mathcal{H}^{d}
			\leq C_{I, b} \left(\int_{B_{(b + 3)R}} \gamma^{2} \, dX + R^{d + 1 - p} \right)
			\leq C'_{I, b} S
		\end{equation*}
		by~\eqref{eqn:6-2} and~\eqref{eqn:5-6}.
		
		Take a~maximal family of disjoint unit balls centered at exceptional points
		in~$B_{(b + 2)R}$. By~\textbf{\cref{lem:2-9,prop:5-2}} there are
		at~most $C_{I, b}S/R^{2}$ such balls, and the concentric balls of
		radius two cover all exceptional points. Start with a~smooth~cutoff supported
		in~$B_{(b + 2)R}$, equal to~one on~$B_{bR}$, with
		derivative bounded by~$C/R$. For~each center multiply this cutoff by
		a~smooth factor with values in~$[0, 1]$ and bounded derivative,
		vanishing within radius three and equal to~one outside radius four. The
		product~$\chi$ satisfies
		$\operatorname{supp} \chi \cap \{u = c\} \subset \Gamma_{c}$.
		Disjointness of the unit balls yields bounded overlap of the balls of radius four.
		Then~\eqref{eqn:6-2} and $\lVert \gamma \rVert_{\infty} \leq C$ yield
		\begin{equation*}
			\int_{\{u \in I\}}(\chi^{2} \mathcal{A}_{Z_{0}} + \gamma^{2} \lvert D_{X} \chi \rvert^{2}) \, dX
			\leq C S/R^{2} + C\#\{\textnormal{exceptional centers in the family}\}
			\leq C_{I, b}S/R^{2} .
		\end{equation*}
		Apply~\textbf{\cref{lem:5-5}} on~$I$.
		Since~$\gamma$ is uniformly bounded and there are at~most
		$C_{I, b}S/R^{2}$ exceptional balls, the integral
		of~$\gamma^{2}$ over their fixed enlargements, divided
		by~$S$, is at~most $C R^{-2}$. This
		proves~\eqref{eqn:6-3}. At the roots in~\eqref{eqn:6-4}, the
		inequality~$\lvert z \rvert > K$
		implies~$\gamma > c_{0}Ka$. The one-dimensional
		coarea~formula~$dc = \lvert h \rvert \, dt$ and the identity
		$a^{-2}R^{-d} = S^{-1}$ yield
		\begin{align*}
			\int_{\Omega \times I} \sum_{\substack{u(R \xi, t) = c\\ \lvert t \rvert < R, \ \lvert h \rvert \geq c_{0}}}
			\lvert z \rvert^{2} \mathbf{1}_{\{\lvert z \rvert > K\}} \, d \xi \, dc
			\leq \frac{1}{c_{0} S}
			\int_{B_{bR} \cap \{u \in I, \ \gamma > c_{0}Ka\}} \lvert v \rvert^{2} \, dX .
		\end{align*}
		Here we choose~$b$ so~that the cylinder is contained
		in~$B_{bR}$. If~$c_{0}K < 1$, we
		use~\eqref{eqn:6-2}. Otherwise, we apply~\eqref{eqn:6-3} with~$c_{0}K$
		in place of~$K$.
		
		We next estimate~$V$ in terms of~$v$. Let
		$\mathcal{T} = \{\lvert u \rvert < \sqrt{2/3}\}$,
		$\mathcal{B}_{y} = P_{y}*G_{1}$ and
		$m_{v} = \mathbf{1}_{\mathcal{T}} \lvert v \rvert^{2}$.
		For~every~$r \geq 1$, \eqref{eqn:2-12} yields
		\begin{equation*}
			\lvert \mathcal{T} \cap B_{r}(z) \rvert
			\leq 3 \int_{B_{r}(z)}(1 - u^{2}) \, dX \leq C A_{u}(r) \leq C C_{u} r^{d}.
		\end{equation*}
		Since~$V = P_{y}*v$, we can apply~\eqref{eqn:2-6}
		to~$v = D_{x}u$ and use the Cauchy--Schwarz inequality together
		with~\textbf{\cref{lem:5-4}} to obtain
		\begin{equation} \label{eqn:6-5}
			\begin{aligned}
				\lvert V \rvert &\leq 2 \mathcal{B}_{y}*(\mathbf{1}_{\mathcal{T}} \lvert v \rvert),\\
				\lvert V \rvert^{2} &\leq 4(\mathcal{B}_{y}*\mathbf{1}_{\mathcal{T}})(\mathcal{B}_{y}*m_{v})
				\leq \frac{C}{1 + y}(\mathcal{B}_{y}*m_{v}).
			\end{aligned}
		\end{equation}
		
		Let~$\Lambda$ be the finite measure of~\textbf{\cref{lem:5-4}}, so~that
		\begin{equation*}
			d\Lambda(Z, y) = d_{p} \frac{y^{1 - p}}{1 + y} \mathcal{B}_{y}(Z) \, dZ \, dy .
		\end{equation*}
		For $0 \leq m' \leq m_{v}$ and any measurable
		set~$A$ of pairs $(Z, y)$, we have
		\begin{equation} \label{eqn:6-6}
			\int_{A} \int_{B_{bR}}m'(X - Z) \, dX \, d\Lambda(Z, y)
			\leq \Lambda(A) \int_{B_{(b + 1)R}}m' \, dX + C_{b}R^{d + 1 - p}.
		\end{equation}
		Indeed, for~$\lvert Z \rvert \leq R$ we have
		$B_{bR} - Z \subset B_{(b + 1)R}$.
		For~$\lvert Z \rvert > R$ the integral bound
		for~$\mathcal{T}$ and the uniform bound on~$v$
		yield an upper~bound of~$C_{b}R^{d}$ for the inner integral, independent
		of the center. By~\eqref{eqn:5-8} we have
		$\Lambda\{\lvert Z \rvert > R\} \leq CR^{1 - p}$. The last~term
		in~\eqref{eqn:6-6} is therefore $o(S)$ by~\eqref{eqn:5-6}.
		
		Fix~$N \geq 1$. Where~$\lvert V \rvert > 4Na$, the
		part of the first convolution in~\eqref{eqn:6-5}
		from~$\{\lvert v \rvert \leq Na\}$, including its factor two, is at~most
		$2Na < \lvert V \rvert/2$ since
		$\int \mathcal{B}_{y} = 1$. Consequently
		\begin{equation*}
			\lvert V \rvert^{2} \mathbf{1}_{\{\lvert V \rvert > 4Na\}} \leq
			\frac{C}{1 + y} \, \mathcal{B}_{y}*(m_{v} \mathbf{1}_{\{\lvert v \rvert > Na\}}).
		\end{equation*}
		Integrate this inequality and apply~\eqref{eqn:6-6} with
		$A = \R^{n} \times (0, \infty)$. We can then use~\eqref{eqn:6-3} with
		$I = [-\sqrt{2/3}, \sqrt{2/3}]$.
		Since~$\lvert v \rvert \leq \gamma$, this yields
		\begin{equation} \label{eqn:6-7}
			\limsup_{j} \frac{1}{S} \int_{B_{bR} \times (0, \infty)}
			\lvert V \rvert^{2} \mathbf{1}_{\{\lvert V \rvert > 4Na\}} \, d \mu \leq C_{b} N^{-2/d}.
		\end{equation}
		
		It remains to estimate the integral over
		$\{\lvert V \rvert > Ka \lvert H \rvert \}$. We first consider points
		far from~$\mathcal{T}$ or with~$y$ large.
		Fix~$L \geq 1$. In the region~$y > L$ or
		$\operatorname{dist}(X, \mathcal{T}) > L$, any nonzero contribution to
		$\mathcal{B}_{y}*m_{v}$ must have~$y > L$
		or~$\lvert Z \rvert > L$. The~$\Lambda$-measure
		of this set is at~most $CL^{1 - p}$ by~\eqref{eqn:5-8}.
		By~\eqref{eqn:6-2}, \eqref{eqn:6-5} and~\eqref{eqn:6-6}, we obtain
		\begin{align*}
			\int_{\substack{X \in B_{bR}, \ y > 0\\
					y > L\  \textnormal{or} \ \operatorname{dist}(X, \mathcal{T}) > L}}
			\lvert V \rvert^{2} \, d \mu \leq C_{b} L^{1 - p}S + o(S).
		\end{align*}
		
		In the complementary region, outside the exceptional set of a~fixed test depending
		on~$L$, we claim
		\begin{equation} \label{eqn:6-8}
			\lvert (V, H) \rvert \geq c_{L} > 0 \qquad (0 \leq y \leq L).
		\end{equation}
		Indeed, some point of~$\mathcal{T}$ lies within
		distance~$L + 1$ of~$X$.
		Choose~$W > 4(L + 1)$ and a~comparison error of at~most
		$(1 - \sqrt{2/3})/2$. Neither $1$ nor
		$-1$ approximates $u$ at this point to within the
		prescribed error. The comparison function must therefore be a~layer
		$q(\nu \cdot (\cdot -X) + b_{0})$, and its value at the nearby point
		yields
		\begin{equation*}
			\lvert b_{0} \rvert \leq L + 1 + \max_{\lvert c \rvert \leq (1 + \sqrt{2/3})/2} \lvert q^{-1}(c) \rvert = :M_{L} .
		\end{equation*}
		By~\textbf{\cref{lem:2-11}}, the norm of the $X$-gradient of the extension of this layer
		at~$(X, y)$ is~$Q_{t}(b_{0}, y)$,
		where~$Q$ is the extension of~$q$. The derivative
		has a~positive minimum on $[-M_{L}, M_{L}] \times [0, L]$
		by~\textbf{\cref{lem:2-5}}, the Poisson formula and continuity. Denote this minimum
		by~$\delta_{L}$. Choose~$W$ large and
		the~$C^{2}$ error $\epsilon$ small~enough that
		the error in the extension gradient in~\eqref{eqn:2-10} is bounded by
		$C(\epsilon + (L/W)^{p}) \leq \delta_{L}/2$. This proves~\eqref{eqn:6-8}
		with~$c_{L} = \delta_{L}/2$. By~\textbf{\cref{lem:2-9,prop:5-2}},
		a~maximal disjoint family of unit balls with exceptional centers
		in~$B_{bR}$ has at~most $C_{L, b}S/R^{2}$
		members. The balls of radius two cover all exceptional points
		in~$B_{bR}$. Over these balls, with~$0 < y \leq L$
		the integral of~$\lvert V \rvert^{2}$ is at~most
		$C_{L, b}S/R^{2}$ by boundedness of~$V$
		and~$p < 2$.
		
		At a~remaining point with~$\lvert V \rvert > Ka \lvert H \rvert$,
		\begin{equation*}
			\lvert V \rvert \geq \frac{c_{L}Ka}{\sqrt{1 + K^{2}a^{2}}} \geq c_{L}Ka/2
		\end{equation*}
		for fixed~$K$ and large~$j$.
		Take~$N = c_{L}K/10$ in~\eqref{eqn:6-7} for~$K$
		sufficiently large. Then
		\begin{equation*}
			\limsup_{j} S^{-1}
			\int_{(B_{bR} \times (0, \infty)) \cap \{\lvert V \rvert > Ka \lvert H \rvert \}} \lvert V \rvert^{2} \, d \mu
			\leq C_{b} L^{1 - p} + C_{L, b}K^{-2/d}.
		\end{equation*}
		The conclusion follows by letting $K \to \infty$ and
		then~$L \to \infty$.
	\end{proof}
	
	\subsection{Selecting regular roots jointly in the base and the phase}\label{subsec:6-3}
	
	We construct cutoffs in the physical variables. Together with the slopes of the level
	surfaces, these cutoffs will allow us to select $m$ roots for~each
	admissible pair $(\xi, c)$.
	
	Let~$I_{l}$ and~$I'_{l}$ be compact intervals
	such~that $I_{l}\Subset I'_{l}\Subset I_{l + 1}\Subset(-1, 1)$ and
	$\bigcup_{l} I_{l} = (-1, 1)$.
	
	\begin{lemma}\label{lem:6-2}
		Under the assumptions of~\textbf{\cref{def:6-1}}, there exist integers
		$l = l(j) \to \infty$, radii $W_{l} \to \infty$
		and smooth functions
		$0 \leq \chi_{+, j} \leq \chi_{0, j} \leq \chi_{-, j} \leq 1$
		on~$\R^{d + 1}$ with the following properties. Define
		\begin{equation*}
			\mathcal{Q}_{j}^{\mathrm{in}} = B_{2lR_{j}}^{d} \times (-2lR_{j}, 2lR_{j}), \qquad
			\kappa_{j} = \frac{1}{l + 2}.
		\end{equation*}
		Then $\kappa_{j} \downarrow 0$ and
		$a_{j} \kappa_{j}^{-2 - 2d} \to 0$. If
		$X = (x, t) \in \mathcal{Q}_{j}^{\mathrm{in}}$
		and~$u_{j}(X) \in I'_{l}$, then
		$\lvert t \rvert \leq R_{j}/(l + 2)$.
		
		There are balls with fixed~radius~$C_{0}$ and centers
		$X_{j, i}$ at which the local comparison in~\textbf{\cref{lem:2-9}}
		fails, such~that
		\[
		\begin{gathered}
			\{\chi_{0, j} < 1\} \cap \mathcal{Q}_{j}^{\mathrm{in}}
			\subset \mathcal{B}_{j} := \bigcup_{i} B_{C_{0}}(X_{j, i}),\\
			\#\{i\} \leq C_{j} a_{j}^{2}R_{j}^{d - 2}, \qquad
			C_{j}(a_{j} + R_{j}^{-2}) \to 0 .
		\end{gathered}
		\]
		For~each~fixed~$A > 0$,
		\begin{align*}
			\lvert \{X:\operatorname{dist}(X, \mathcal{B}_{j}) < A\} \rvert
			&\leq C_{A} C_{j} a_{j}^{2}R_{j}^{d - 2} = o(S_{j}),\\
			\int \sum_{s \in \{-, 0, +\}} \lvert D\chi_{s, j} \rvert^{2} \, dX &\leq C_{j} a_{j}^{2} R_{j}^{d - 2}.
		\end{align*}
		The three cutoffs equal one outside $\mathcal{B}_{j}$ and satisfy
		\begin{equation*}
			\chi_{0, j} > 0\  \Longrightarrow \ \chi_{-, j} = 1, \qquad
			\chi_{0, j} < 1\  \Longrightarrow \ \chi_{+, j} = 0 .
		\end{equation*}
		At every~point in $\mathcal{Q}_{j}^{\mathrm{in}}$
		where~$\chi_{-, j} > 0$, we can compare $u_{j}$
		with a~layer or a~well on a~ball of radius~$W_{l(j)}$
		with~$C^{2}$ error at~most $\kappa_{j}^{4}$. At
		these points, if~$u_{j} \in I'_{l}$, then
		$\lvert Du_{j} \rvert \geq c_{I'_{l}} > 0$. More precisely,
		for~each~fixed compact interval~$I\Subset(-1, 1)$, there exists
		$c_{I} > 0$ independent of~$j$ such~that for~all
		large~$j$,
		\begin{equation*}
			X \in \mathcal{Q}_{j}^{\mathrm{in}}, \quad \chi_{-, j}(X) > 0, \quad u_{j}(X) \in I
			\quad \Longrightarrow \quad \lvert Du_{j}(X) \rvert \geq c_{I} .
		\end{equation*}
		For~any fixed~$b \geq 1$, $c_{*} > 0$
		and~$I'\Subset(-1, 1)$,
		\begin{equation} \label{eqn:6-9}
			\frac{\lvert \{X \in B_{bR_{j}}:u_{j} \in I', \ \lvert D_{x}u_{j} \rvert \geq c_{*} \kappa_{j}^{2}\} \rvert}{S_{j}}
			\leq C \kappa_{j}^{-4} \bigl((a_{j}/\kappa_{j}^{2})^{2/d} + R_{j}^{-2}\bigr)
			\longrightarrow 0 .
		\end{equation}
	\end{lemma}
	
	\begin{proof}
		We choose the comparisons so~that a~single sequence works for~every~compact interval
		in~$(-1, 1)$. For~$I'_{l}$ take the gradient test
		in~\textbf{\cref{lem:2-9}} with radius~$L_{l}$ and tolerance
		$\epsilon_{l}$. At stage $l$ define
		\begin{equation*}
			W_{l} = l + \max_{i \leq l}L_{i}, \qquad
			\eta_{l} = \min \{(l + 2)^{-4}, \epsilon_{1}, \ldots, \epsilon_{l}\}.
		\end{equation*}
		If the comparison holds at a~point at stage $l$, then all the first
		$l$ comparisons hold there. In~particular, on each~fixed interval the
		lower~bound for~$\lvert Du_{j} \rvert$ is independent
		of~$l$ for~all sufficiently large~$l$.
		
		Choose~$b_{l} \geq 2$ so~that~$B_{b_{l}R_{j}}$
		contains the~$R_{j}$-neighborhood of the inner box
		$B_{2lR_{j}}^{d} \times (-2lR_{j}, 2lR_{j})$. In this ball take
		a~maximal family of disjoint unit balls centered at points where the comparison fails. The
		concentric balls of radius two cover all such points. By~\textbf{\cref{lem:2-9,prop:5-2}} the
		number of balls is at~most
		\begin{equation*}
			\frac{C(W_{l}, \eta_{l})}{(b_{l}R_{j})^{2}}
			\int_{B_{2b_{l}R_{j}} \times (0, \infty)} \lvert V_{j} \rvert^{2} \, d \mu
			\leq C(l) S_{j}/R_{j}^{2} .
		\end{equation*}
		We absorb a~dimensional factor into~$C(l)$ for the following cutoff estimates. By~\textbf{\cref{prop:5-1}}, at each~fixed stage the roots in the inner box with phase
		in~$I'_{l}$ satisfy
		$\lvert t \rvert \leq R_{j}/(l + 2)$ for~all sufficiently
		large~$j$. Choose strictly increasing integers
		$J_{l}$ so~that for~every~$j \geq J_{l}$ this
		height bound holds along with
		\begin{equation*}
			W_{l}/R_{j} \leq 1/l, \qquad C(l)(a_{j} + R_{j}^{-2}) \leq 1/l, \qquad
			l + 2 \leq \log R_{j}, \qquad a_{j}(l + 2)^{2 + 2d} \leq 1/l .
		\end{equation*}
		Such a~choice is possible since~$R_{j} \to \infty$
		and~$a_{j} \to 0$. For~$j \geq J_{1}$ define
		\begin{equation*}
			l(j) = \max \{l:J_{l} \leq j\}, \qquad
			\kappa_{j} = 1/(l(j) + 2), \qquad C_{j} = C(l(j)).
		\end{equation*}
		On the set in~\eqref{eqn:6-9} the squared norm~$\gamma_{j}^{2}$ is
		at~least~$c_{*}^{2} \kappa_{j}^{4}$. Apply~\eqref{eqn:6-3} with
		$K = c_{*} \kappa_{j}^{2}/(2a_{j}) \geq 1$ for
		large~$j$. The two terms on the right of~\eqref{eqn:6-9} are then
		bounded by $C(a_{j}/\kappa_{j}^{2 + 2d})^{2/d}$ and
		$CR_{j}^{-2} \log^{4} R_{j}$, respectively. Both bounds tend to~zero.
		
		To construct the three cutoffs near the exceptional balls,
		fix~$l = l(j)$ and denote the centers
		by~$X_{j, i}$. For~$0 < s < t$ choose a~smooth
		nondecreasing function~$\phi_{s, t}$ that vanishes
		on~$[0, s]$, equals one on~$[t, \infty)$ and is
		strictly increasing between these intervals. Define
		\begin{equation*}
			P_{s, t}(X) = \prod_{i} \phi_{s, t}(\lvert X - X_{j, i} \rvert), \qquad
			\chi_{-, j} = P_{4, 5}, \quad \chi_{0, j} = P_{6, 8}, \quad \chi_{+, j} = P_{8, 9}.
		\end{equation*}
		If there are no exceptional balls, we take the product to be one. By construction all three
		functions vanish near the exceptional points, and we have
		\[
		\begin{gathered}
			0 \leq \chi_{+, j} \leq \chi_{0, j} \leq \chi_{-, j} \leq 1,\\
			\chi_{0, j} > 0\  \Longrightarrow \ \chi_{-, j} = 1, \qquad
			\chi_{0, j} < 1\  \Longrightarrow \ \chi_{+, j} = 0 .
		\end{gathered}
		\]
		For the last~two implications, compare the distance to the nearest center with six and eight,
		respectively. Take~$C_{0} = 9$. The balls of radius nine have overlap
		at~most $10^{d + 1}$. Indeed, the disjoint unit balls whose centers lie
		within distance nine of a~point all lie in the ball of radius ten about that point. The
		product rule and the bound on the number of balls yield
		\begin{equation*}
			\lvert \mathcal{B}_{j} \rvert + \int \sum_{s \in \{-, 0, +\}} \lvert D\chi_{s, j} \rvert^{2} \, dX
			\leq C_{j} S_{j}/R_{j}^{2} .
		\end{equation*}
		Replacing nine by~$9 + A$ in the volume estimate proves the assertion
		about the~$A$-neighborhood. Every~point of the inner box
		with~$\chi_{-, j} > 0$ passes the comparison of
		radius~$W_{l(j)}$.
	\end{proof}
	
	We use~$\chi_{0, j}$ to select the roots
	and~$\chi_{-, j}$ and~$\chi_{+, j}$ to exclude
	roots with weights strictly between zero and one.
	
	\begin{lemma}\label{lem:6-3}
		Adopt the notation of~\textbf{\cref{lem:6-2}} and define~$x = R_{j} \xi$.
		Let~$N_{j}(x, c)$ count the roots
		of~$u_{j}(x, t) = c$
		in~$\lvert t \rvert < R_{j}$. There exist open sets
		$O_{j} \subset \R^{d} \times (-1, 1)$ and continuous cutoffs
		$0 \leq \theta_{j} \leq 1$ with
		$\operatorname{supp} \theta_{j}\Subset O_{j}$. For~every bounded
		Lipschitz base $\Omega$ and every~compact
		interval~$I\Subset(-1, 1)$ of positive length, we have
		\begin{equation*}
			\theta_{j} \longrightarrow 1 \quad \textnormal{in }H^{1}(\Omega \times I).
		\end{equation*}
		All assertions on fixed products or trace boxes hold for~all sufficiently
		large~$j$.
		
		On~$O_{j}$ we can select $m$ smooth ordered~roots
		$T_{j, k}(x, c)$, evaluated at~$x = R_{j} \xi$,
		with
		\begin{equation*}
			\lvert D_{x} T_{j, k} \rvert \leq \kappa_{j}^{2}, \qquad
			\lvert \partial_{t} u_{j}(x, T_{j, k}) \rvert \geq c_{I} > 0 \quad (c \in I).
		\end{equation*}
		Let~$\mathcal{E}_{j}$ consist of all pairs outside
		$O_{j}$ and all pairs in~$O_{j}$ for which there
		is an additional root or a~nonsimple root. Then
		$\lvert \mathcal{E}_{j} \cap (\Omega \times
		I) \rvert \to 0$.
		
		The selection uses $\chi_{0, j}$ from~\textbf{\cref{lem:6-2}} and
		a~smooth~cutoff $0 \leq \psi_{j} \leq 1$ independent of the phase and
		rank. For~$r \geq 0$, $\psi_{j}(r) = 1$ exactly
		on~$[0, \kappa_{j}^{2}]$ and~$\psi_{j}(r) > 0$
		exactly on~$[0, \kappa_{j})$. Moreover
		$\lvert \psi_{j}'(r) \rvert \leq C/(r \lvert \log \kappa_{j} \rvert)$
		for~$r > 0$. We write~$v_{j} = D_{x}u_{j}$,
		$h_{j} = \partial_{t} u_{j}$ and
		\begin{equation*}
			b_{0, j}(x, t) = \chi_{0, j}(x, t) \psi_{j}(\lvert v_{j} \rvert/\lvert h_{j} \rvert)
			\quad (h_{j} \ne 0), \qquad b_{0, j}(x, t) = 0 \quad (h_{j} = 0).
		\end{equation*}
		On~$O_{j}$ every selected root has weight one and every other root has
		weight zero. On~$O_{j}$ and, for large~$j$, on
		each~fixed product, the function
		\begin{align*}
			Q_{0, j}(\xi, c) =
			\left(\sum_{\substack{u_{j}(R_{j} \xi, t) = c\\\lvert t \rvert < R_{j}}}
			b_{0, j}(R_{j} \xi, t)^{2} \right)^{1/2}
		\end{align*}
		is locally Lipschitz. It admits an extension to $\R^{d} \times (-1, 1)$
		which is locally Lipschitz and satisfies $Q_{0, j} \to \sqrt{m}$
		strongly in $H^{1}(\Omega \times I)$.
	\end{lemma}
	
	\begin{proof}
		For~each~$j$, let~$l = l(j)$ be
		as~in~\textbf{\cref{lem:6-2}}. To estimate the derivatives of the weights, first
		differentiate the slope. Suppress the index~$j$.
		For~$h \ne 0$ define~$z = v/(ah)$,
		so~that~$Z_{0} = ah(z, 1)$. The component of
		$\partial_{\alpha} Z_{0}$ orthogonal to~$Z_{0}$
		is $ahP_{(z, 1)^{\perp}}(\partial_{\alpha} z, 0)$. Then on the~trace
		\begin{align*}
			\mathcal{A}_{Z_{0}}
			&= a^{2}h^{2} \sum_{\alpha}
			\left(\lvert \partial_{\alpha} z \rvert^{2} - \frac{(z \cdot \partial_{\alpha} z)^{2}}{1 + \lvert z \rvert^{2}} \right)\\
			&= a^{2}h^{2} \sum_{\alpha}
			(\partial_{\alpha} z)^{T} \mathsf{M}(z) \partial_{\alpha} z, \qquad
			\mathsf{M}(z) = (I_{d} + z \otimes z)^{-1}.
		\end{align*}
		Here~$\alpha$ ranges over the physical trace coordinates. Implicit
		differentiation of~$u(x, t) = c$
		yields~$D_{x_{i}}t = -a z_{i}$
		and~$\partial_{c}t = 1/h$. In~particular,
		\begin{equation*}
			D_{\xi_{i}}z = R(\partial_{x_{i}}z - az_{i} \partial_{t}z),
			\qquad \partial_{c}z = \partial_{t}z/h.
		\end{equation*}
		
		We next assign a~weight to each~root of~$u_{j}(x, t) = c$. At a~simple
		root define the ratio $r$
		by~$r = a_{j} \lvert z \rvert = \lvert v/h \rvert$. Choose a~smooth
		function $\varphi:\R \to [0, 1]$ equal to~one
		on~$(-\infty, 0]$, strictly decreasing
		on~$(0, 1)$ and zero on~$[1, \infty)$.
		For~$0 < b < c$ define the cutoff $L_{b, c}$ by
		\begin{equation*}
			L_{b, c}(r) = \varphi\!\left(\frac{\log (r/b)}{\log (c/b)} \right)
			\quad (r > 0), \qquad L_{b, c}(0) = 1.
		\end{equation*}
		Write~$\kappa = \kappa_{j}$ and introduce the three angular cutoffs
		\begin{equation*}
			\psi_{j} = L_{\kappa^{2}, \kappa}, \qquad
			\omega_{j} = L_{\kappa, \sqrt{\kappa}}, \qquad
			\tau_{j} = L_{\kappa^{3}, \kappa^{2}}.
		\end{equation*}
		In addition to $b_{0, j} = \chi_{0, j} \psi_{j}(r)$ we need one more
		weight,
		\begin{equation*}
			b_{A, j} = \chi_{-, j} \omega_{j}(r) - \chi_{+, j} \tau_{j}(r).
		\end{equation*}
		This weight lies in~$[0, 1]$ because
		$\omega_{j} \geq \tau_{j}$ and
		$\chi_{-, j} \geq \chi_{+, j}$. We claim
		that~$b_{A, j} = 1$ whenever~$0 < b_{0, j} < 1$.
		Indeed, if~$0 < b_{0, j} < 1$,
		then~$\chi_{-, j} = 1$ and~$r < \kappa$, so the
		first product equals one. Either~$\chi_{0, j} < 1$, which
		implies~$\chi_{+, j} = 0$, or~$\psi_{j}(r) < 1$,
		in which case~$r > \kappa^{2}$
		and~$\tau_{j}(r) = 0$. In~both cases
		$b_{A, j} = 1$.
		
		We work on
		$\mathcal{P}_{l} = B_{2l}^{d} \times \operatorname{int} I'_{l}$. Every
		nonzero product above has $\chi_{-, j} > 0$
		and~$r < \sqrt{\kappa}$. Hence
		$\lvert h \rvert = \lvert Du \rvert/\sqrt{1 + r^{2}} \geq c_{I} > 0$ on
		each~fixed phase~interval, with a~possibly smaller $c_{I}$ than before.
		At a~fixed stage the~same assertion holds throughout~$I'_{l}$, with a
		stage-dependent constant. Both weights are defined to be zero
		when~$h = 0$. They vanish near such roots, since either all physical
		cutoffs vanish nearby or~$\lvert v \rvert > 0$ at the root.
		When~$v = 0$ and~$h \ne 0$ the angular factors
		are locally constant.
		
		For~$s = 0, A$ write
		\begin{align*}
			Q_{s, j}^{2} = \sum_{\substack{u_{j}(R_{j} \xi, t) = c\\\lvert t \rvert < R_{j}}} b_{s, j}^{2} .
		\end{align*}
		We evaluate the weights at~$(R_{j} \xi, t)$ and omit zero terms.
		As~in~\textbf{\cref{prop:5-1}}, any limit of roots of nonzero weight lies strictly between
		the endpoints and satisfies~$\lvert h \rvert > 0$. By compactness and
		the implicit function theorem, finitely many smooth graphs suffice locally. In these charts
		$Q_{s, j}$ is the Euclidean norm of a~smooth vector of weights. It is
		locally Lipschitz, and almost~everywhere the square of each derivative is bounded by the sum
		of the squares of the corresponding derivatives of the weights. Sobolev locality yields
		the~same bound at zeros.
		
		To control derivatives with respect to the base~point and the phase, we use the matrix
		$\mathsf{M}(z)$. Each of the three angular cutoffs
		$A(r)$ satisfies
		\begin{equation*}
			(D_{z} A)^{T} \mathsf{M}(z)^{-1}D_{z} A
			= (a_{j}^{2} + r^{2}) \lvert A'(r) \rvert^{2} \leq C \lvert \log \kappa_{j} \rvert^{-2}.
		\end{equation*}
		Indeed, $\lvert A'(r) \rvert \leq C/(r \lvert \log \kappa_{j} \rvert)$
		and $r \geq \kappa_{j}^{3} \gg a_{j}$ wherever
		$A' \ne 0$.
		
		On each implicit branch where~$\chi_{-, j} > 0$
		and~$r < \sqrt{\kappa}$, we
		have~$\lvert h \rvert \geq c_{I}$
		and~$a_{j} \lvert z \rvert \leq 1$. With the notation
		$\lvert b \rvert_{z}^{2} = b^{T} \mathsf{M}(z)b$, the Cauchy--Schwarz
		inequality yields
		\begin{equation*}
			\sum_{\alpha} \lvert \partial_{\alpha} A \rvert^{2}
			\leq \bigl((D_{z}A)^{T} \mathsf{M}(z)^{-1}D_{z}A \bigr)
			\sum_{\alpha} \lvert \partial_{\alpha} z \rvert_{z}^{2}
			\leq \frac{C}{\lvert \log \kappa_{j} \rvert^{2}}
			\frac{\mathcal{A}_{(v, a_{j}h)}}{a_{j}^{2}h^{2}}.
		\end{equation*}
		For a~scalar function~$B = B(x, t)$ on this graph, the chain rule yields
		$D_{\xi}
		B = R_{j}(D_{x}B - a_{j} z \partial_{t}B)$ and
		$\partial_{c} B = \partial_{t}B/h$. Applying both identities to the
		products defining the weights yields
		\begin{align*}
			&\sum_{s = 0, A} \bigl(\lvert D_{\xi} b_{s, j} \rvert^{2} + R_{j}^{2} \lvert \partial_{c} b_{s, j} \rvert^{2} \bigr)\\
			& \qquad \leq C_{I} R_{j}^{2}
			\left(\sum_{s \in \{-, 0, +\}} \lvert D_{X}\chi_{s, j} \rvert^{2} +
			\frac{\mathcal{A}_{(v, a_{j}h)}}{a_{j}^{2} \lvert \log \kappa_{j} \rvert^{2}} \right).
		\end{align*}
		Elsewhere the derivatives of the weights vanish almost~everywhere. Let $\mathcal
		Q_{j} = R_{j}\Omega \times (-R_{j}, R_{j})$. Summing over all the graphs and using
		$d \xi = R_{j}^{-d} \, dx$,
		$dc = \lvert h \rvert \, dt$ and the uniform upper~bound
		for~$\lvert h \rvert$, we obtain
		\begin{align*}
			&\sum_{Q = Q_{0, j}, \, Q_{A, j}} \int_{\Omega \times I}
			(\lvert D_{\xi} Q \rvert^{2} + R_{j}^{2} \lvert \partial_{c} Q \rvert^{2})\\
			& \quad \leq C_{I} R_{j}^{2 - d} \int_{\mathcal{Q}_{j}}
			\left(\sum_{s \in \{-, 0, +\}} \lvert D_{X}\chi_{s, j} \rvert^{2} +
			\frac{\mathcal{A}_{(v, a_{j} h)}}{a_{j}^{2} \lvert \log \kappa_{j} \rvert^{2}} \right) \, dX\\
			& \quad \leq C_{\Omega, I}
			\bigl(C_{j}a_{j}^{2} + \lvert \log \kappa_{j} \rvert^{-2} \bigr) \longrightarrow 0
		\end{align*}
		by~\eqref{eqn:6-2} and the estimate for the exceptional balls.
		
		We now compare the weighted sum with the full root count. Outside
		$\mathcal{B}_{j}$ all the physical cutoffs equal one.
		If~$b_{0, j}$ assigns a~weight less~than one to a~simple root there,
		then~$r > \kappa_{j}^{2}$. Likewise
		$b_{A, j} > 0$ requires $r > \kappa_{j}^{3}$.
		For~$\ell = 2, 3$ and~$r > \kappa_{j}^{\ell}$
		outside $\mathcal{B}_{j}$,
		\begin{equation*}
			\lvert v \rvert = \frac{r}{\sqrt{1 + r^{2}}} \lvert Du_{j} \rvert
			\geq c_{I} \kappa_{j}^{\ell}/\sqrt{2} .
		\end{equation*}
		By the area~formula on the lines, the integral of the number of these roots over
		$\Omega \times I$ is bounded by
		\begin{equation*}
			CR_{j}^{-d} \kappa_{j}^{-2 \ell} \int_{\mathcal{Q}_{j}} \lvert v \rvert^{2} \, dX
			\leq C a_{j}^{2} \kappa_{j}^{-2 \ell}
		\end{equation*}
		by~\eqref{eqn:6-2}. Roots in~$\mathcal{B}_{j}$ contribute at~most
		$CR_{j}^{-d} \lvert \mathcal{B}_{j} \rvert \leq C C_{j} a_{j}^{2}/R_{j}^{2}$.
		For each fixed $x$, the critical values of $t\mapsto u_j(x,t)$
		have measure zero by Sard's theorem. By Fubini's theorem the pairs
		with a critical root form a null set. Consequently
		\begin{equation*}
			0 \leq \int_{\Omega \times I}
			\bigl(N_{j}(R_{j} \xi, c) - Q_{0, j}^{2} + Q_{A, j}^{2} \bigr) \, d \xi \, dc
			\leq C \bigl(a_{j}^{2} \kappa_{j}^{-6} + C_{j} a_{j}^{2}/R_{j}^{2} \bigr) \longrightarrow 0 .
		\end{equation*}
		By~\textbf{\cref{prop:5-1}}, $N_{j}(R_{j} \xi, c) \to m$ in
		$L^{1}(\Omega \times I)$. Since
		$(Q_{0, j} - \sqrt{m})^{2} \leq \lvert Q_{0, j}^{2} - m \rvert$, we
		conclude from the derivative bounds that
		\begin{equation*}
			Q_{0, j} \to \sqrt{m}, \qquad Q_{A, j} \longrightarrow 0
			\quad \textnormal{strongly in }H^{1}(\Omega \times I).
		\end{equation*}
		
		Define the continuous function~$\mathfrak{e}_{j}$ by
		\begin{equation*}
			\mathfrak{e}_{j} = \bigl((Q_{0, j} - \sqrt{m})^{2} + Q_{A, j}^{2}\bigr)^{1/2}.
		\end{equation*}
		The chain rule for the Euclidean norm yields $\mathfrak{e}_{j} \to 0$ in
		$H^{1}(\Omega \times I)$. Choose
		\begin{equation*}
			0 < \delta_{1} < \delta_{0} < \tfrac{1}{2}(\sqrt{m + 1} - \sqrt{m}).
		\end{equation*}
		Where $\mathfrak{e}_{j} < \delta_{0}$, we
		have~$Q_{A, j} < 1$, so no root can
		have~$0 < b_{0, j} < 1$. Then~$Q_{0, j}^{2}$ is
		an integer, necessarily $m$ since
		$\lvert Q_{0, j} - \sqrt{m} \rvert < \delta_{0}$.
		The~$m$ roots of weight one satisfy
		$\chi_{0, j} = \psi_{j} = 1$,
		$\lvert h_{j} \rvert \geq c_{I}$ and
		$\lvert D_{x}T_{j, k} \rvert = r \leq \kappa_{j}^{2}$. Near each~pair
		these roots persist as simple graphs of positive weight, which must remain one as long as
		$\mathfrak{e}_{j} < \delta_{0}$. Their order fixes the labels on
		overlaps.
		
		Since we need the roots only in the interior of~$\mathcal{P}_{l}$, take
		$\mathcal{D}_{l} = B_{l}^{d} \times \operatorname{int} I_{l}\Subset \mathcal{P}_{l}$.
		Define the open~set~$O_{j}$ by
		\begin{equation*}
			O_{j} = \mathcal{D}_{l} \cap \{\mathfrak{e}_{j} < \delta_{0}\}.
		\end{equation*}
		Multiply $Q_{0, j}$ by a~smooth~cutoff compactly supported
		in~$\mathcal{P}_{l}$ and equal to~one near
		$\overline{\mathcal{D}_{l}}$, and extend the product by~zero. We keep
		the~same notation for this locally Lipschitz extension. It agrees with the root formula
		on~$O_{j}$ and eventually on each~fixed product. All the preceding
		local limits therefore hold for the extension.
		
		For~$l \geq 2$ choose a~smooth~cutoff
		$0 \leq \chi_{l} \leq 1$ compactly supported
		in~$\mathcal{D}_{l}$ and equal to~one near
		$\overline{\mathcal{D}_{l - 1}}$. Take a~smooth
		function~$0 \leq A \leq 1$ equal to~one
		up~to~$\delta_{1}/2$ and zero from~$\delta_{1}$
		onwards. On~$\mathcal{D}_{l}$ define $\theta_{j}$
		by $\theta_{j} = \chi_{l} A(\mathfrak{e}_{j})$ and extend it by~zero.
		Its support is a~compact subset of~$O_{j}$ since
		$\delta_{1} < \delta_{0}$. On each~fixed
		product~$\chi_{l} = 1$ eventually, so the chain rule
		yields~$\theta_{j} \to 1$ in~$H^{1}$.
		
		Finally write $O_{j}(c) = \{\xi:(\xi, c) \in O_{j}\}$ and
		\begin{equation*}
			\mathcal{E}_{j} = O_{j}^{c} \cup \{(\xi, c):N_{j}(R_{j} \xi, c) \ne m\}
			\cup \mathcal{C}_{j}^{\mathrm{crit}},
		\end{equation*}
		where $\mathcal{C}_{j}^{\mathrm{crit}}$ consists of pairs with a~root
		in the window at which~$h_{j} = 0$. It is null by the argument
		in~\textbf{\cref{prop:5-1}}. On each~fixed product
		$\mathcal{P} = \Omega \times I$,
		\begin{equation*}
			\lvert \mathcal{E}_{j} \cap \mathcal{P} \rvert
			\leq \lVert 1 - \theta_{j} \rVert_{L^{2}(\mathcal{P})}^{2}
			+\int_{\mathcal{P}} \lvert N_{j}(R_{j} \xi, c) - m \rvert \, d \xi \, dc \longrightarrow 0 .
		\end{equation*}
		For $(\xi, c) \notin \mathcal{E}_{j}$ there are exactly
		$m$ simple roots. Then the~$k$th selected root is
		the~$k$th root in the full list.
	\end{proof}
	
	\section{Convergence of the heights and the energy near the layers}\label{sec:7}
	For the roots selected in~\textbf{\cref{lem:6-3}}, we prove strong convergence of the
	rescaled slopes. We then compute the energy near each~layer and estimate the energy between
	consecutive layers. Stability of~$u_{j}$ yields an inequality for the
	difference between consecutive heights.
	
	\subsection{Strong convergence of the slopes and weak second derivatives}\label{subsec:7-1}
	
	\begin{proposition}\label{prop:7-1}
		Under the assumptions of~\textbf{\cref{def:6-1}}, there exist a~subsequence and functions
		$f_{1} \leq \cdots \leq f_{m}$ in
		$H^{1}_{\mathrm{loc}}(\R^{d}) \cap W^{2, 1}_{\mathrm{loc}}(\R^{d})$.
		For~any bounded domain $\Omega\Subset \R^{d}$, we have
		\begin{equation*}
			\int_{\Omega} \left(\lvert D^{2}f_{k} \rvert^{2} -
			\frac{\lvert D^{2}f_{k}Df_{k} \rvert^{2}}{1 + \lvert Df_{k} \rvert^{2}} \right) \leq C_{\Omega}.
		\end{equation*}
		For the roots selected in~\textbf{\cref{lem:6-3}}, define the heights and slopes
		on~$O_{j}$ by
		\begin{equation*}
			w_{j, k}(\xi, c) = D_{j}^{-1}T_{j, k}(R_{j} \xi, c), \qquad
			z_{j, k}(\xi, c) = \frac{v_{j}}{a_{j}h_{j}}(R_{j} \xi, T_{j, k}(R_{j} \xi, c)).
		\end{equation*}
		Extend both functions by~zero outside $O_{j}$.
		For~$L > 0$, define the truncation $T_{L}$ by
		$T_{L}(s) = \max (-L, \min (L, s))$. Then on each
		product~$\Omega \times I$ as~in~\textbf{\cref{lem:6-3}} we have
		\begin{align*}
			w_{j, k} &\to f_{k} & &\textnormal{in measure}, &
			z_{j, k} &\to -Df_{k} & &\textnormal{in }L^{2},\\
			\theta_{j} T_{L}(w_{j, k}) &\to T_{L}(f_{k}) & &\textnormal{in }H^{1}, &
			\theta_{j} &\longrightarrow 1 & &\textnormal{in }H^{1}.
		\end{align*}
		For the full list, let $t_{j, k}(R_{j} \xi, c)$ denote
		the~$k$th root in increasing order. We take this value to be~zero unless
		all the roots in~$\lvert t \rvert < R_{j}$ are simple and there are
		exactly $m$ of them. Then
		$t_{j, k}(R_{j} \xi, c)/D_{j}$ also converges
		to~$f_{k}$ in~measure, and its truncations converge
		to~$T_{L}(f_{k})$ in~$L^{2}$. All heights are
		measured from~$t = 0$.
		
		Fix a~compact interval $I_{*}\Subset(-1/2, 1/2)$ of positive length.
		There is a~common subsequence along which, for
		almost~every~$c \in I_{*}$, the preceding assertions hold
		on~$\Omega$ with~$c_{j} = c$
		for~every~$L > 0$. At each such $c$ we also have
		$\lvert \Omega \setminus O_{j}(c) \rvert \to 0$ and
		$Q_{0, j}(\cdot, c) \to \sqrt{m}$
		in~$H^{1}(\Omega)$.
		
		A~list is complete if it contains all the roots
		in~$\lvert t \rvert < R_{j}$ and consists of exactly
		$m$ simple roots. There is a~sign
		$e_{1} \in \{-1, 1\}$ such~that on each~fixed product, for~all
		sufficiently large~$j$, the sign
		of~$\partial_{t}u_{j}$ at the~$k$th root of every
		complete list is $e_{k} = e_{1}(-1)^{k - 1}$.
	\end{proposition}
	
	\begin{proof}
		Consider first $\mathcal{P} = \Omega \times I$,
		where~$\Omega$ is a~ball and~$I\Subset(-1, 1)$ is
		a~compact interval of positive length. We choose a~common subsequence on nested products
		exhausting $\R^{d} \times (-1, 1)$. By~\textbf{\cref{lem:6-3}} the
		labels and cutoffs agree on overlaps.
		
		We begin with compactness of the heights and slopes. Fix~$k$ and
		write~$w_{j} = w_{j, k}$, $z_{j} = z_{j, k}$ and
		$\mathcal{Q}_{j} = R_{j}\Omega \times (-R_{j}, R_{j})$. The
		coarea~formula in the~$t$ variable and~\textbf{\cref{prop:5-1}} yield
		\begin{equation*}
			\int_{\mathcal{P}} \lvert w_{j} \rvert
			\leq \frac{1}{D_{j}R_{j}^{d}} \int_{\mathcal{Q}_{j} \cap \{u_{j} \in I\}}
			\lvert t \rvert \, \lvert h_{j} \rvert \, dX \leq C.
		\end{equation*}
		Since~$\lvert h_{j} \rvert \geq c_{I}$ at the selected roots, we have
		\begin{equation*}
			\int_{\mathcal{P}} \lvert z_{j} \rvert^{2} \leq
			\frac{1}{c_{I} S_{j}} \int_{\mathcal{Q}_{j}} \lvert v_{j} \rvert^{2} \, dX \leq C, \qquad
			\int_{\mathcal{P} \cap \{\lvert z_{j} \rvert > K\}} \lvert z_{j} \rvert^{2}
			\leq C(K^{-2/d} + R_{j}^{-2})
		\end{equation*}
		by~\eqref{eqn:6-2} and~\eqref{eqn:6-4}. Write
		$\mathsf{M}(z) = (I_{d} + z \otimes z)^{-1}$ and
		$\lvert b \rvert_{z}^{2} = b^{T} \mathsf{M}(z)b$, summing over columns
		for matrices. Differentiating
		$u_{j}(R_{j} \xi, D_{j}w_{j}(\xi, c)) = c$ with respect
		to~$\xi$ and~$c$, we obtain
		\begin{equation*}
			D_{\xi} w_{j} = -z_{j}, \qquad \partial_{c} w_{j} = \frac{1}{D_{j}h_{j}}.
		\end{equation*}
		Since $Z_{0,j}=a_j h_j(z,1)$, the projection of
		$\partial_\alpha Z_{0,j}$ onto $(z,1)^\perp$ has squared length
		\[
		a_j^2h_j^2\left(\lvert\partial_\alpha z\rvert^2-
		\frac{(z\cdot\partial_\alpha z)^2}{1+\lvert z\rvert^2}\right)
		=a_j^2h_j^2\lvert\partial_\alpha z\rvert_z^2 .
		\]
		For~$z = v_{j}/(a_{j}h_{j})$ in physical variables,
		$\mathcal{A}_{Z_{0, j}} = a_{j}^{2}h_{j}^{2} \sum_{\alpha} \lvert \partial_{\alpha} z \rvert_{z}^{2}$.
		Hence on the selected graph
		\begin{align*}
			\lvert D_{\xi} z_{j} \rvert_{z_{j}}^{2} + R_{j}^{2} \lvert \partial_{c} z_{j} \rvert_{z_{j}}^{2}
			&= R_{j}^{2} \left(\sum_{i = 1}^{d} \lvert \partial_{x_{i}}z - a_{j}z_{i} \partial_{t}z \rvert_{z}^{2}
			+h_{j}^{-2} \lvert \partial_{t}z \rvert_{z}^{2} \right)\\
			&\leq C_{I} R_{j}^{2} \sum_{\alpha} \lvert \partial_{\alpha} z \rvert_{z}^{2}
			= \frac{C_{I} R_{j}^{2}}{a_{j}^{2} h_{j}^{2}} \mathcal{A}_{(v_{j}, a_{j}h_{j})} .
		\end{align*}
		Since $a_{j} \lvert z \rvert \leq \kappa_{j}^{2}$, we may multiply the
		preceding estimate by~$R_{j}^{-d} \lvert h_{j} \rvert$ and integrate
		in~$x, t$ over the points corresponding to the selected roots
		as~$c$ varies. By~\eqref{eqn:6-2} this yields
		\begin{equation} \label{eqn:7-1}
			\int_{\mathcal{P} \cap O_{j}}
			\left(\lvert D_{\xi} z_{j} \rvert_{z_{j}}^{2} + R_{j}^{2} \lvert \partial_{c} z_{j} \rvert_{z_{j}}^{2} \right)
			\leq \frac{C R_{j}^{2 - d}}{a_{j}^{2}}
			\int_{\mathcal{Q}_{j}} \mathcal{A}_{(v_{j}, a_{j}h_{j})} \, dX \leq C .
		\end{equation}
		
		To prove strong convergence of~$z_{j}$, we first truncate
		$z_{j}$. Choose
		$\eta \in C_{c}^{\infty}(B_{2}^{d})$
		with~$0 \leq \eta \leq 1$ and~$\eta = 1$
		on~$B_{1}^{d}$. For fixed~$K > 0$, define
		$\Phi_{K}(z) = z \eta(z/K)$. Then
		\begin{equation*}
			\lvert D \Phi_{K}(z)b \rvert \leq C_{K} \lvert b \rvert_{z} ,
		\end{equation*}
		since on the support of~$D \Phi_{K}$ we have
		$\lvert b \rvert^{2} \leq (1 + 4K^{2}) \lvert b \rvert_{z}^{2}$. Since
		the support of~$\theta_{j}$ in
		$\overline{\mathcal{P}}$ lies in the regular coordinate neighborhoods
		of a~larger product, the zero extension of $\theta_{j} \Phi_{K}(z_{j})$
		belongs to~$H^{1}(\mathcal{P})$. Its derivative is obtained by the
		product rule on~$O_{j}$ and vanishes almost~everywhere outside
		$O_{j}$. By~\eqref{eqn:7-1}, we have
		\begin{align*}
			\lVert D_{\xi}(\theta_{j} \Phi_{K}(z_{j})) \rVert_{2}
			&\leq 2K \lVert D_{\xi} \theta_{j} \rVert_{2} + C_{K},\\
			\lVert \partial_{c}(\theta_{j} \Phi_{K}(z_{j})) \rVert_{2}
			&\leq 2K \lVert \partial_{c} \theta_{j} \rVert_{2} + C_{K}/R_{j} \longrightarrow 0 .
		\end{align*}
		By Rellich's compactness theorem and a~diagonal argument,
		$\theta_{j} \Phi_{K}(z_{j})$ converges strongly
		in~$L^{2}(\mathcal{P})$ along a~common subsequence for~all positive
		integers $K$. The derivative with respect to~$c$
		tends to~zero. Since~$I$ is connected, each~limit is independent
		of~$c$. We estimate the truncation error by
		\begin{equation*}
			\lVert z_{j} - \theta_{j} \Phi_{K}(z_{j}) \rVert_{2}
			\leq \lVert z_{j} \mathbf{1}_{\{\lvert z_{j} \rvert > K\}} \rVert_{2} + 2K \lVert 1 - \theta_{j} \rVert_{2} .
		\end{equation*}
		As~$j \to \infty$, the limsup of the right-hand side is at~most
		$C K^{-1/d}$. Letting $K \to \infty$, we conclude
		that~$\{z_{j}\}$ is Cauchy
		in~$L^{2}(\mathcal{P})$. Write~$z_{k}(\xi)$ for
		its limit.
		
		We turn to the heights and their first derivatives. For the truncated heights, define
		$F_{j, L} = \theta_{j} T_{L}(w_{j})$ and extend by~zero as~before. The
		product rule and locality of weak derivatives yield
		\begin{align*}
			D_{\xi} F_{j, L}
			&= -\theta_{j} z_{j} \mathbf{1}_{\{\lvert w_{j} \rvert < L\}} + T_{L}(w_{j})D_{\xi} \theta_{j},\\
			\lVert \partial_{c} F_{j, L} \rVert_{2}
			&\leq \frac{\lvert \mathcal{P} \rvert^{1/2}}{c_{I} D_{j}} + L \lVert \partial_{c} \theta_{j} \rVert_{2}
			\longrightarrow 0 .
		\end{align*}
		For~each positive integer $L$, the sequence
		$\{F_{j, L}\}$ is bounded
		in~$H^{1}(\mathcal{P})$. As~above, a~common subsequence converges
		strongly in~$L^{2}$ and weakly in~$H^{1}$ to
		a~function~$f_{k}^{L}(\xi)$. The truncations
		$T_{L}(w_{j})$ have the~same limit in~$L^{2}$
		because
		$\lVert T_{L}(w_{j}) - F_{j, L} \rVert_{2} \leq L \lVert 1 - \theta_{j} \rVert_{2}$.
		For~$L < N$, the identity
		$T_{L} \circ T_{N} = T_{L}$ yields
		$T_{L}(f_{k}^{N}) = f_{k}^{L}$ almost~everywhere. In addition,
		\begin{equation*}
			\int_{\Omega} \lvert f_{k}^{L} \rvert \leq C/\lvert I \rvert, \qquad
			\lvert I \rvert^{1/2} \lVert Df_{k}^{L} \rVert_{L^{2}(\Omega)}
			\leq \limsup_{j} \bigl(\lVert z_{j} \rVert_{2} + L \lVert D_{\xi} \theta_{j} \rVert_{2} \bigr) \leq C.
		\end{equation*}
		The first~inequality follows from the bound on the first absolute moment. Both bounds are
		independent of~$L$, so the Poincar\'e inequality bounds
		$\{f_{k}^{L}\}$ in~$H^{1}(\Omega)$. Since
		$T_{L}(f_{k}^{N}) = f_{k}^{L}$ for~$N > L$, the
		absolute values increase with~$L$ and the sign is fixed once the value
		is nonzero. By monotone convergence, the limit~$f_{k}$ exists and is
		finite almost~everywhere, and~$f_{k}^{L} = T_{L}(f_{k})$. Weak
		compactness yields $f_{k} \in
		H^{1}(\Omega)$.
		
		We claim that~$w_{j} \to f_{k}$ in~measure. Indeed,
		for~$0 < \varepsilon < 1$,
		if~$\lvert f_{k} \rvert \leq L - 1$ and
		$\lvert w_{j} - f_{k} \rvert > \varepsilon$, then
		$\lvert T_{L}(w_{j}) - T_{L}(f_{k}) \rvert > \varepsilon$. Since
		$\lvert \{ \lvert f_{k} \rvert > L - 1\} \rvert \to 0$
		as~$L \to \infty$, the claim follows. By~\textbf{\cref{lem:6-3}}, the
		two lists agree outside $\mathcal{E}_{j}$, so the~same conclusion holds
		for the full list. In~particular, $f_{1} \leq \cdots \leq f_{m}$. Since
		the truncations are bounded by~$L$, we also have strong convergence
		in~$L^{2}$ for~every real $L > 0$.
		
		For~all but countably many $L$, the
		set~$\{\lvert f_{k} \rvert = L\}$ has measure~zero. For these
		$L$ we pass to the limit in the derivative formula
		for~$F_{j, L}$ in~$L^{2}$ to obtain
		\begin{equation*}
			D T_{L}(f_{k}) = -z_{k} \mathbf{1}_{\{\lvert f_{k} \rvert < L\}} .
		\end{equation*}
		Indeed, the indicators converge in~measure and~$\theta_{j} \to 1$
		in~measure. Both factors are bounded by one, while $z_{j} \to z_{k}$
		strongly in~$L^{2}$. Letting $L \to \infty$
		yields~$Df_{k} = -z_{k}$. For~every~$L > 0$,
		including the exceptional levels,
		\begin{equation} \label{eqn:7-2}
			\begin{aligned}
				\lVert D_{\xi} F_{j, L} - D T_{L}(f_{k}) \rVert_{2}
				&\leq \lVert \theta_{j}z_{j} + Df_{k} \rVert_{2} + L \lVert D_{\xi} \theta_{j} \rVert_{2}\\
				& \quad +\lVert Df_{k}(\mathbf{1}_{\{\lvert w_{j} \rvert < L\}} - \mathbf{1}_{\{\lvert f_{k} \rvert < L\}}) \rVert_{2}
				\longrightarrow 0 .
			\end{aligned}
		\end{equation}
		For the last~term we use convergence in~measure off
		$\{\lvert f_{k} \rvert = L\}$ and the fact
		that~$Df_{k} = 0$ almost~everywhere on that set by locality of weak
		derivatives. This proves strong convergence in~$H^{1}$ on the product.
		
		We next show that all the weak second derivatives of~$f_{k}$ belong
		to~$L^{1}(\Omega)$. For fixed~$j$,
		$\theta_{j} z_{j}$ belongs
		to~$H^{1}(\mathcal{P})$ by the~same support argument. No uniform
		unweighted $H^{1}$ bound for this product is needed. The matrix
		field~$Y_{j}$ is defined by
		\begin{equation*}
			Y_{j} = \theta_{j} \mathsf{M}(z_{j})^{1/2}D_{\xi} z_{j}
			\quad \textnormal{on }O_{j}, \qquad Y_{j} = 0 \quad \textnormal{off }O_{j} .
		\end{equation*}
		By~\eqref{eqn:7-1}, after passing to a~subsequence, we have
		$Y_{j}\rightharpoonup Y$ in~$L^{2}(\mathcal{P})$.
		To pass to the limit in the derivative of~$\theta_{j}z_{j}$, we use the
		identity
		\begin{equation*}
			B(z) = \mathsf{M}(z)^{-1/2}
			= I_{d} + \frac{z \otimes z}{1 + \sqrt{1 + \lvert z \rvert^{2}}} .
		\end{equation*}
		It is the identity on~$z^{\perp}$ and has eigenvalue
		$\sqrt{1 + \lvert z \rvert^{2}}$ along $z$. Then
		$\lvert B(z) \rvert^{2} = d + \lvert z \rvert^{2}$ for the Frobenius
		norm, and $B(z_{j}) \to B(z_{k})$ strongly
		in~$L^{2}$ by continuity and uniform integrability. The identity
		\begin{equation*}
			D_{\xi}(\theta_{j}z_{j})
			= B(z_{j})Y_{j} + z_{j} \otimes D_{\xi} \theta_{j}, \qquad
			\lVert z_{j} \otimes D_{\xi} \theta_{j} \rVert_{1}
			\leq \lVert z_{j} \rVert_{2} \lVert D_{\xi} \theta_{j} \rVert_{2} \longrightarrow 0
		\end{equation*}
		holds on the whole product. Since $B(z_{j}) \to B(z_{k})$ strongly
		in~$L^{2}$ and $Y_{j}\rightharpoonup Y$ weakly
		in~$L^{2}$, we have $B(z_{j})Y_{j} \to B(z_{k})Y$
		in distributions. Moreover, $\theta_{j}z_{j} \to z_{k}$
		in~$L^{2}$. Then
		$D_{\xi} z_{k} = B(z_{k})Y \in L^{1}(\mathcal{P})$ in the sense of
		distributions. Testing with a~factor
		$\chi(c) \in C_{c}^{\infty}(\operatorname{int}I)$ of integral one shows
		that
		$Dz_{k} = B(z_{k}) \int_{I} \chi(c)Y(\cdot, c) \, dc \in L^{1}(\Omega)$.
		Its extension constant in~$c$ represents
		$D_{\xi} z_{k}$ on~$\mathcal{P}$. Inverting
		$B(z_{k})$ now yields
		$Y = \mathsf{M}(z_{k})^{1/2}Dz_{k}$ almost~everywhere.
		Since~$z_{k} = -Df_{k}$, the weak Hessian is symmetric and
		\begin{equation*}
			\lvert I \rvert \int_{\Omega} \left(\lvert D^{2}f_{k} \rvert^{2} -
			\frac{\lvert D^{2}f_{k} Df_{k} \rvert^{2}}{1 + \lvert Df_{k} \rvert^{2}} \right)
			= \int_{\mathcal{P}} \lvert Y \rvert^{2}
			\leq \liminf_{j} \int_{\mathcal{P}} \lvert Y_{j} \rvert^{2} \leq C .
		\end{equation*}
		Here the integrand is a~pointwise nonnegative quadratic form. We do not need the two terms to
		be separately integrable.
		
		We now choose a~single phase for which all these convergences hold.
		For~$c \in I_{*}$, consider the following nonnegative functions
		of~$c$, indexed by the balls in the exhaustion, the ranks
		$k$ and the positive integers $L$.
		\begin{align*}
			&\lvert \mathcal{E}_{j}(c) \cap \Omega \rvert + \int_{\Omega} \lvert N_{j}(R_{j} \xi, c) - m \rvert \, d \xi,
			\qquad
			\lVert \theta_{j}(\cdot, c) - 1 \rVert_{H^{1}(\Omega)}^{2} +
			\lVert Q_{0, j}(\cdot, c) - \sqrt{m} \rVert_{H^{1}(\Omega)}^{2},\\
			&\lVert z_{j, k}(\cdot, c) + Df_{k} \rVert_{2}^{2}, \qquad
			\lVert T_{L}(w_{j, k}(\cdot, c)) - T_{L}(f_{k}) \rVert_{2}^{2} .
		\end{align*}
		By the estimates on~$\mathcal{P}$ and~\textbf{\cref{prop:5-1,lem:6-3}},
		the integral of each function over $I_{*}$ tends to~zero. We enumerate
		these functions and choose $j_{\ell} > j_{\ell - 1}$ so~that
		at~$j = j_{\ell}$ the sum of the first $\ell$
		integrals is at~most $2^{-\ell}$. By Tonelli's theorem and the slicing
		property of Sobolev functions, for almost~every~$c \in I_{*}$ all the
		slices are well defined and all the errors tend to~zero. We fix such
		a~$c$ and take~$c_{j} = c$. The truncations at
		integer levels imply convergence in~measure for the selected heights and hence for the full
		heights, since $\lvert \mathcal{E}_{j}(c) \cap \Omega \rvert \to 0$.
		For~any real $L > 0$, we apply the chain rule on this slice and
		use~\eqref{eqn:7-2}. Since~$Df_{k} = 0$ almost~everywhere
		on~$\{\lvert f_{k} \rvert = L\}$, the~same choice
		of~$c$ works for~all~$L$.
		
		We now determine the signs of the derivatives at the roots of a~complete list. Passing to
		a~subsequence, we may assume that
		$\operatorname{sgn}u_{j}(0, -R_{j}) = -e_{1}$ is independent
		of~$j$. We enlarge the ball~$\Omega$ and the
		interval~$I$ so~that both contain the~origin.
		By~\textbf{\cref{prop:5-1}}, $u_{j}(R_{j} \xi, -R_{j}) \notin I$
		for~all~$\xi \in \Omega$ and all sufficiently
		large~$j$. By connectedness,
		$\operatorname{sgn}(u_{j}(R_{j} \xi, -R_{j}) - c) = -e_{1}$
		for~every~$c \in I$. Since the sign changes at every simple root and is
		constant between consecutive roots, the sign of the derivative at
		the~$k$th root is~$e_{1}(-1)^{k - 1}$. The~same
		subsequence works on each~fixed product.
	\end{proof}
	
	\subsection{Derivatives of the extension near the layers}\label{subsec:7-2}
	Fix a~phase $c_{j} = c$ as~in~\textbf{\cref{prop:7-1}}. Unless the
	phase is displayed explicitly, we write~$O_{j}$
	for~$O_{j}(c_{j})$ and suppress $c_{j}$ in the
	notation for the roots. Let~$q$, $Q$
	and~$\sigma_{p}$ be as~in~\textbf{\cref{lem:2-11}}, and
	define~$H_{*} = Q_{t}$. Since the selected list can omit roots, we use the
	actual sign of~$\partial_{t} u_{j}$ at each selected root. Define the
	sign and center of the~$k$th crossing by
	\begin{align*}
		\epsilon_{j, k}(\xi) &= \operatorname{sgn} \partial_{t} u_{j}(R_{j} \xi, T_{j, k}(R_{j} \xi)),\\
		S_{j, k}(R_{j} \xi) &= T_{j, k}(R_{j} \xi) - \epsilon_{j, k}(\xi)q^{-1}(c_{j}).
	\end{align*}
	
	\begin{proposition}\label{prop:7-2}
		Let~$c_{j}$, $S_{j, k}$
		and~$\epsilon_{j, k}$ be as~above. For~any bounded domain
		$\Omega\Subset \R^{d}$ and any fixed~$L > 0$, in
		the translated variables $(z, s)$ we have
		\begin{equation*}
			\sup_{\xi \in O_{j} \cap \Omega, \ k \leq m}
			\left\lVert u_{j}(R_{j} \xi + z, S_{j, k}(R_{j} \xi) + s) - \epsilon_{j, k}(\xi)q(s) \right\rVert_{C^{2}(B_{L}^{d + 1})} \longrightarrow 0.
		\end{equation*}
		Around each center take the rectangle
		\begin{equation*}
			\mathcal{C}_{j, k}^{L}(\xi) = \{(t, y):\lvert t - S_{j, k}(R_{j} \xi) \rvert < L, \ 0 < y < L\}.
		\end{equation*}
		On these rectangles
		$H_{j}(R_{j} \xi, t, y) - \epsilon_{j, k}H_{*}(t - S_{j, k}, y)$ tends
		uniformly to~zero, including on the~trace at~$y = 0$. Moreover,
		\begin{equation*}
			\sup_{\xi \in O_{j} \cap \Omega, \ k \leq m}
			\int_{\mathcal{C}_{j, k}^{L}(\xi)}
			\left\lvert \nabla_{t, y}U_{j}(R_{j} \xi, t, y)
			-\epsilon_{j, k} \nabla_{t, y}Q(t - S_{j, k}(R_{j} \xi), y) \right\rvert^{2}
			d_{p}y^{1 - p} \, dt \, dy \longrightarrow 0.
		\end{equation*}
		For~all sufficiently large~$j$, the rectangles are pairwise disjoint at
		each $\xi \in O_{j} \cap \Omega$. Also,
		\begin{equation*}
			\sup_{\xi \in O_{j} \cap \Omega, \ k \leq m} \frac{\lvert S_{j, k}(R_{j} \xi) \rvert}{R_{j}}
			\longrightarrow 0.
		\end{equation*}
		These conclusions also hold when some limiting heights coincide.
	\end{proposition}
	
	\begin{proof}
		Choose a~compact interval~$I\Subset(-1, 1)$ containing
		$I_{*}$ and define
		$A_{I} = \sup_{c \in I} \lvert q^{-1}(c) \rvert$. We prove the
		comparison uniformly for~$c \in I$, keeping the phase explicit
		throughout the proof. At a~selected root $X_{0} = (x, T_{j, k}(x, c))$
		with~$c \in I$, write~$W = W_{l(j)}$
		and~$\eta = \kappa_{j}^{4}$. The root has weight one, so
		$\chi_{0, j}(X_{0}) = 1$ by~\textbf{\cref{lem:6-3}}. The comparison
		in~\textbf{\cref{lem:6-2}} therefore applies at~$X_{0}$. We use the
		unique odd profile with~$q' > 0$ given by~\textbf{\cref{lem:2-5}} and
		the uniform bounds through order three for both traces in~\textbf{\cref{lem:2-3}}. The
		comparison on~$B_{W}(X_{0})$ must be with a~layer
		$q(\nu \cdot (X - X_{0}) + b)$,
		$\lvert \nu \rvert = 1$, since~$c$ stays away
		from the wells. The~$C^{2}$ error is at~most
		$\eta$. Write
		$\epsilon = \epsilon_{j, k} = \operatorname{sgn}h_{j}(X_{0})$.
		Comparing values and first derivatives at~$X_{0}$ yields
		\begin{equation*}
			b = q^{-1}(c) + O_{I}(\eta), \qquad
			\lvert \nu_{x} \rvert \leq C_{I}(\kappa_{j}^{2} + \eta), \qquad
			\lvert \nu_{t} - \epsilon \rvert = \frac{\lvert \nu_{x} \rvert^{2}}{1 + \lvert \nu_{t} \rvert}.
		\end{equation*}
		Indeed $q'$ has a~positive minimum on the compact argument interval,
		$\lvert v_{j} \rvert \leq \kappa_{j}^{2} \lvert h_{j} \rvert$,
		and~$\lvert h_{j} \rvert \geq c_{I}$. The center
		$S_{j, k}(x, c)$ is defined by
		$S_{j, k}(x, c) = T_{j, k}(x, c) - \epsilon q^{-1}(c)$.
		At~$(x + z, S_{j, k} + s)$ the argument is
		\begin{equation*}
			\nu_{x} \cdot z + \nu_{t}(s - \epsilon q^{-1}(c)) + b
			= \epsilon s + O_{I, L}(\eta + \kappa_{j}^{2})
			\qquad (\lvert (z, s) \rvert \leq L),
		\end{equation*}
		with the~same error bound for the first derivatives. The~$C^{2}$
		comparison follows from the oddness of~$q$ and the bounds on its
		derivatives through order three.
		
		Let~$w$ be the difference between $u_{j}$ and the
		comparison layer. If~$W \geq 8(L + A_{I} + 1)$, then by~\eqref{eqn:2-10}
		in~\textbf{\cref{prop:2-1}}, on the rectangle under consideration we have
		\begin{equation*}
			\lvert D_{X}(P_{y}*w) \rvert + y^{1 - p} \lvert \partial_{y}(P_{y}*w) \rvert
			\leq C_{p, L}(\eta + W^{-p}), \qquad 0 < y \leq L .
		\end{equation*}
		By~\textbf{\cref{lem:2-11}}, the extension of the layer in its
		normal coordinate is $Q$. By the preceding comparison, for fixed~$L$ we have
		\begin{align*}
			\sup_{\substack{\xi \in O_{j}(c) \cap \Omega, \ k \leq m, \ c \in I\\
					\lvert t - S_{j, k}(R_{j} \xi, c) \rvert \leq L, \ 0 \leq y \leq L}}
			\lvert H_{j}(R_{j} \xi, t, y) - \epsilon_{j, k}H_{*}(t - S_{j, k}(R_{j} \xi, c), y) \rvert
			\leq \varepsilon^{\mathrm{ext}}_{j}(L), \qquad \varepsilon^{\mathrm{ext}}_{j}(L) \longrightarrow 0.
		\end{align*}
		One may take
		$\varepsilon^{\mathrm{ext}}_{j}(L) = C_{I, L}(\kappa_{j}^{4} + W_{l(j)}^{-p} +
		\kappa_{j}^{2})$. Indeed
		$\lVert Q_{tt} \rVert_{\infty} \leq \lVert q'' \rVert_{\infty}$, and the
		symmetric difference estimate applied to~$q'$ yields
		$\lvert Q_{ty} \rvert \leq C y^{p - 1}$. Then the corresponding error
		for~$(U_{j})_{y}$ is at~most
		$C_{L} \varepsilon^{\mathrm{ext}}_{j}(L)y^{p - 1}$. On a~normal
		rectangle the weighted squared error of the two derivatives is bounded by
		\begin{equation*}
			C_{L} \varepsilon^{\mathrm{ext}}_{j}(L)^{2} \int_{0}^{L}(y^{1 - p} + y^{p - 1}) \, dy
			= C_{L} \varepsilon^{\mathrm{ext}}_{j}(L)^{2} \left(\frac{L^{2 - p}}{2 - p} + \frac{L^{p}}{p} \right) \longrightarrow 0 .
		\end{equation*}
		
		Since~$q' > 0$ on
		$[-B - A_{I} - 1, B + A_{I} + 1]$,
		for~each~fixed~$B > 0$ the~same comparison implies that
		$\epsilon \partial_{t}u_{j} \geq c_{I, B} > 0$ for
		$\lvert t - T_{j, k} \rvert \leq B$. Consequently, there is no~other
		root of the~same phase in this interval. Taking~$B > 2L + 2A_{I}$
		proves that the rectangles $\mathcal{C}_{j, k}^{L}(\xi, c)$, centered
		at $S_{j, k}(R_{j} \xi, c)$, are disjoint over
		$O_{j}(c)$, even when limiting heights agree. Since
		$\lvert S_{j, k} - T_{j, k} \rvert \leq A_{I}$ and
		$\lvert T_{j, k} \rvert = o(R_{j})$ uniformly
		by~\textbf{\cref{prop:5-1}}, we have
		$\lvert S_{j, k} \rvert = o(R_{j})$. In~particular, all the assertions
		hold at the chosen phase $c_{j}$.
	\end{proof}
	
	We next compare the energy in the rectangles with the total energy on each normal~line.
	Choose $\rho \in C_{c}^{\infty}(\R)$
	with~$0 \leq \rho \leq 1$ and~$\rho = 1$ near~zero.
	Define the cutoff $\rho_{R}$ and the measure
	$\mu_{t, y}$ by
	\begin{equation*}
		\rho_{R}(t) = \rho(t/R) \qquad \textnormal{and} \qquad d \mu_{t, y} = d_{p}y^{1 - p} \, dt \, dy .
	\end{equation*}
	For~$\xi \notin O_{j}$ we take the rectangles
	$\mathcal{C}_{j, k}^{L}(\xi)$ to be empty.
	
	\begin{proposition}\label{prop:7-3}
		For $L>0$, define $\sigma_L$ by
		\[
		\sigma_L=\int_{-L}^L\int_0^L H_*(s,y)^2d_p y^{1-p}\,dy\,ds.
		\]
		Under the assumptions of~\textbf{\cref{prop:7-2}}, let
		$\Omega\Subset \R^{d}$ be a~bounded domain. The two~functions
		\begin{align*}
			n_{j}(\xi) &= \int \rho_{R_{j}}(t)H_{j}(R_{j} \xi, t, y)^{2} \, d \mu_{t, y},\\
			e_{j}(\xi) &= a_{j}^{-2} \int \rho_{R_{j}}(t) \lvert V_{j}(R_{j} \xi, t, y) \rvert^{2} \, d \mu_{t, y}
		\end{align*}
		are uniformly integrable on every bounded base, and
		$n_{j} \to m \sigma_{p}$ in
		$L^{1}_{\mathrm{loc}}$. For fixed~$L > 0$, the
		remaining normal energy
		\begin{equation*}
			\mathcal{R}_{j, L}(\xi) = n_{j}(\xi)
			-\mathbf{1}_{O_{j}}(\xi) \sum_{k = 1}^{m}
			\int_{\mathcal{C}_{j, k}^{L}(\xi)}H_{j}(R_{j} \xi, t, y)^{2} \, d \mu_{t, y}
		\end{equation*}
		is nonnegative on~$\Omega$ for~all sufficiently
		large~$j$, and
		\begin{equation*}
			\lim_{L \longrightarrow \infty}\limsup_{j \longrightarrow \infty} \int_{\Omega} \mathcal{R}_{j, L}(\xi) \, d \xi = 0.
		\end{equation*}
	\end{proposition}
	
	\begin{proof}
		It suffices to take~$\Omega$ to be a~ball. We first prove that
		\begin{equation} \label{eqn:7-3}
			\int_{\Omega} n_{j}(\xi) \, d \xi \longrightarrow m \sigma_{p} \lvert \Omega \rvert.
		\end{equation}
		By~\textbf{\cref{prop:4-2}}, every subsequence has a~further subsequence along which the
		covariance measures converge with some unit~normal~$\nu$ in the
		original coordinates. Since the limiting measure vanishes
		on~$\partial B_{1}$, we have
		\begin{equation*}
			R_{j}^{-d}M(R_{j}) \longrightarrow m \sigma_{p} \omega_{d} \, \nu \otimes \nu .
		\end{equation*}
		Pass to a~further subsequence along which the orthonormal frames converge. Since the largest
		eigenvalue is simple, the last~axis converges to~$\nu$
		or~$-\nu$. In these coordinates the rescaled normal~component converges
		to $m \sigma_{p} \, d \xi \, \delta_{0}(dt)$. Indeed, the rotations of
		any continuous, compactly supported test~function converge uniformly on a~common
		compact~support, where the integrals of the~trace are bounded. We may therefore test the
		convergence of the normal~component against
		$\mathbf{1}_{\Omega}(\xi) \rho(t)$ in the rescaled variables. On the
		limiting~plane this function is continuous except possibly over
		$\partial \Omega$, a~set of zero~$d$-dimensional
		measure. Since~$\rho(0) = 1$, the limit in~\eqref{eqn:7-3} is the~same
		along every such subsequence.
		
		Recall the integral $\sigma_L$ defined in~\textbf{\cref{prop:7-3}}.
		By~\textbf{\cref{lem:2-11}} we have $\sigma_{L} \uparrow \sigma_{p}$
		as~$L \to \infty$. The comparison in~\textbf{\cref{prop:7-2}} yields,
		for~each~fixed~$L$,
		\begin{equation*}
			\left\lvert \int_{\mathcal{C}_{j, k}^{L}(\xi)}H_{j}(R_{j} \xi, t, y)^{2} \, d \mu_{t, y} - \sigma_{L} \right\rvert 
			\leq C_L \varepsilon^{\mathrm{ext}}_j(L)\longrightarrow0
		\end{equation*}
		uniformly on $O_j\cap\Omega$. Here $\varepsilon^{\mathrm{ext}}_j(L)$ is the
		supremum of $\lvert H_j-\epsilon_{j,k}H_*(t-S_{j,k},y)\rvert$
		over these rectangles. Indeed, $\lvert H_j\rvert+\lvert H_*\rvert
		\leq C$ by the derivative bounds and convolution, and
		$\int_{\mathcal C_{j,k}^L}d\mu_{t,y}=2d_pL^{3-p}/(2-p)$. Since
		$\lvert S_{j, k} \rvert = o(R_{j})$ uniformly there, for~all
		sufficiently large~$j$ we have~$\rho_{R_{j}} = 1$
		on the rectangles. By their disjointness, $\mathcal{R}_{j, L} \geq 0$.
		By~\textbf{\cref{prop:7-1}}, we have
		$\lvert \Omega \setminus O_{j}(c_{j}) \rvert \leq \lVert 1 - \theta_{j}(\cdot, c_{j}) \rVert_{2}^{2} \to 0$.
		It follows from the uniform comparison on these rectangles that,
		for~each~fixed~$L$,
		\begin{equation*}
			\lVert n_{j} - \mathcal{R}_{j, L} - m \sigma_{L} \rVert_{L^{1}(\Omega)}
			\leq m C_{L} \varepsilon^{\mathrm{ext}}_{j}(L) \lvert \Omega \rvert
			+m \sigma_{L} \lvert \Omega \setminus O_{j}(c_{j}) \rvert \longrightarrow 0.
		\end{equation*}
		By~\eqref{eqn:7-3} and nonnegativity,
		\begin{align*}
			\lim_{j} \int_{\Omega} \mathcal{R}_{j, L} \, d \xi
			&= m(\sigma_{p} - \sigma_{L}) \lvert \Omega \rvert,\\
			\limsup_{j} \lVert n_{j} - m \sigma_{p} \rVert_{L^{1}(\Omega)}
			&\leq 2m(\sigma_{p} - \sigma_{L}) \lvert \Omega \rvert.
		\end{align*}
		Letting $L \to \infty$ yields both the strong convergence
		in~$L^{1}$ of~$n_{j}$ and the desired bound on
		the energy outside the rectangles, even in the presence of additional roots.
		
		To prove uniform integrability of~$\{e_{j}\}$, take a~measurable subset
		$A$ of~$\Omega$ and
		fix~$K \geq 1$. Splitting the integral according to whether
		$\lvert V_{j} \rvert \leq K
		a_{j} \lvert H_{j} \rvert$ yields
		\begin{align*}
			\int_{A} e_{j} \, d \xi \leq K^{2} \int_{A} n_{j} \, d \xi +
			\frac{1}{S_{j}} \int_{\substack{x \in R_{j}\Omega, \ \lvert t \rvert \leq bR_{j}, \ y > 0\\
					\lvert V_{j} \rvert > Ka_{j} \lvert H_{j} \rvert}}
			\lvert V_{j} \rvert^{2} \, d \mu ,
		\end{align*}
		where~$\rho$ is supported in~$(-b, b)$. The
		last~term can be made smaller~than any prescribed $\epsilon > 0$
		for~all large~$j$ by choosing $K$ sufficiently
		large in~\textbf{\cref{lem:6-1}}. Since $n_{j} \to m \sigma_{p}$
		in~$L^{1}(\Omega)$, for this $K$ we can
		choose~$\lvert A \rvert$ sufficiently small so~that the first~term is
		less~than~$\epsilon$. Decreasing
		$\lvert A \rvert$ further, we obtain the~same bound for the finitely
		many remaining indices. By~\eqref{eqn:6-1}, $\int_{\Omega} e_{j}$ is
		uniformly bounded. This proves uniform integrability on balls and hence on every bounded
		subset of~$\R^{d}$.
	\end{proof}
	
	\begin{proposition}\label{prop:7-4}
		Let the phase, centers and cutoffs be as~in~\textbf{\cref{prop:7-2,prop:7-3}}. Outside
		$O_{j}$ we choose arbitrary measurable centers and signs. The
		translated profiles are defined by
		\begin{equation*}
			h_{j, k}(x, t, y) = \epsilon_{j, k}(x/R_{j})H_{*}(t - S_{j, k}(x), y).
		\end{equation*}
		On each bounded base $\Omega\Subset \R^{d}$, for the~same class of
		normal cutoffs $\rho_{R_{j}}$, we have
		\begin{equation} \label{eqn:7-4}
			\frac{1}{R_{j}^{d}} \int_{\{x \in R_{j}\Omega\}} \rho_{R_{j}}(t)
			\left(\left\lvert H_{j} - \sum_{k} h_{j, k} \right\rvert^{2} +
			\left\lvert \frac{V_{j}}{a_{j}} + \sum_{k} Df_{k}(x/R_{j})h_{j, k} \right\rvert^{2} \right)
			\, d \mu \longrightarrow 0 .
		\end{equation}
		Both estimates include all~$y > 0$, with no restriction on coincidences
		among the limiting heights or on the signs.
	\end{proposition}
	
	\begin{proof}
		For the normal derivative~$H_{j}$, we use the identity
		in~\textbf{\cref{lem:2-11}}, namely $\int_{\R \times (0, \infty)}
		H_{*}^{2} \, d \mu_{t, y} = \sigma_{p}$. Since~$q' > 0$
		by~\textbf{\cref{lem:2-5}}, we have
		$H_{*}(t, y) = (P_{y}^{(1)}*q')(t) > 0$
		for~$y > 0$ and $H_{*}(t, 0) = q'(t) > 0$. By
		continuity the model derivative has a~positive minimum on each~compact rectangle, including
		the bottom edge. On every fixed enlargement, the angular estimate~\eqref{eqn:6-1} yields
		\begin{equation*}
			\int \mathcal{A}_{Z_{j}} \, d \mu \leq Ca_{j}^{2}R_{j}^{d - 2}, \qquad
			\mathcal{A}_{Z} = \sum_{\alpha} \frac{\lvert Z \wedge \partial_{\alpha} Z \rvert^{2}}{\lvert Z \rvert^{2}},
			\qquad Z_{j} = (V_{j}, a_{j}H_{j}),
		\end{equation*}
		where the angular integrand vanishes almost~everywhere on~$\{Z = 0\}$
		by locality of weak derivatives.
		
		Define~$b_{k} = -Df_{k}$. With~$\sigma_{L}$
		as~above, the integral outside the model rectangle is
		\begin{equation*}
			\tau_{L} = \sigma_{p} - \sigma_{L} = \sigma_{p} - \int_{(-L, L) \times (0, L)} H_{*}^{2} \, d \mu_{t, y} \longrightarrow 0.
		\end{equation*}
		We first restrict each profile to its own rectangle of size $L$ over
		$O_{j}$ and extend it by~zero elsewhere. In the normalized squared norm
		in~\eqref{eqn:7-4}, the error in the two sums is bounded by
		\begin{equation*}
			m \sum_{k} \left(\tau_{L} \int_{\Omega}(1 + \lvert b_{k} \rvert^{2}) \, d \xi +
			\sigma_{p} \int_{\Omega \setminus O_{j}}(1 + \lvert b_{k} \rvert^{2}) \, d \xi \right).
		\end{equation*}
		The bound follows from
		$\lvert \sum r_{k} \rvert^{2} \leq m \sum \lvert r_{k} \rvert^{2}$
		whether or not the tails overlap. The second integral tends to~zero by absolute continuity.
		For fixed~$L$ the selected rectangles are disjoint for~all sufficiently
		large~$j$. The squared error for the truncated normal profiles is then
		at~most $o_{j}(1) + \int_{\Omega} \mathcal{R}_{j, L} \, d \xi$
		by~\textbf{\cref{prop:7-2,prop:7-3}}. Letting $L \to \infty$ after
		$j \to \infty$ proves the estimate for the normal derivative.
		
		For~$V_{j}/a_{j}$ we compare the slope throughout each rectangle with
		its value at the corresponding root. On~$\{H_{j} \ne 0\}$ define
		$z_{j} = V_{j}/(a_{j}H_{j})$. Suppress the
		index~$j$ for the moment. For
		$F \in C_{c}^{\infty}(\R^{d}; \R^{q})$, the map
		$n \mapsto F(n_{x}/n_{d + 1})$ on the unit~sphere extends smoothly
		by~zero across the equator, since~$F$ has compact~support.
		At~$n = Z/\lvert Z \rvert$ the identity
		$\lvert Dn \rvert^{2} = \mathcal{A}_{Z}/\lvert Z \rvert^{2}$, the chain
		rule and the bound~$a^{2}H^{2} \leq \lvert Z \rvert^{2}$ yield
		\begin{equation*}
			H^{2} \lvert D_{t, y}F(z) \rvert^{2}
			\leq C_{F}a^{-2} \mathcal{A}_{Z}.
		\end{equation*}
		Choose $L > 2 + \sup_{j} \lvert q^{-1}(c_{j}) \rvert$ and fix
		a~rectangle $C = \mathcal{C}_{j, k}^{L}(\xi)$
		as~in~\textbf{\cref{prop:7-2}}. On~$C$ we have
		$0 < c_{L} \leq \lvert H_{j} \rvert \leq C_{L}$ for~all sufficiently
		large~$j$, by uniform convergence and the positivity
		of~$H_{*}$ on the closed model rectangle. With this choice of size the
		point~$P = (T_{j, k}, 0)$ lies on the bottom edge of the selected
		rectangle.
		
		For~every function~$G$ continuous
		on~$\overline{C}$ and smooth in~$C$, we claim
		that
		\begin{equation*}
			\int_{C} y^{1 - p} \lvert G - G(P) \rvert^{2} \, dt \, dy
			\leq C_{p} L^{2} \int_{C} y^{1 - p} \lvert D_{t, y}G \rvert^{2} \, dt \, dy.
		\end{equation*}
		In polar coordinates centered at~$P$ the weighted area~element is
		$r^{2 - p}(\sin \alpha)^{1 - p} \, dr \, d \alpha$,
		with~$0 < \alpha < \pi$. On each ray denote the restriction of the
		function by~$G(r)$. Cauchy--Schwarz yields
		\begin{equation*}
			\lvert G(r) - G(0) \rvert^{2}
			\leq \left(\int_{0}^{r} s^{p - 2} \, ds \right)
			\int_{0}^{r} s^{2 - p} \lvert G'(s) \rvert^{2} \, ds
			= \frac{r^{p - 1}}{p - 1} \int_{0}^{r} s^{2 - p} \lvert G'(s) \rvert^{2} \, ds.
		\end{equation*}
		By continuity we may start at a~positive radius and let it decrease to~zero. Convexity
		implies that each ray meets the rectangle in an interval of length at~most
		$3L$. Multiplication by~$r^{2 - p}$ and
		integration in~$r$ yield the factor
		$\int_{0}^{3L}r \, dr/(p - 1) = 9L^{2}/(2(p - 1))$. Integrating
		in~$\alpha$ with weight $(\sin \alpha)^{1 - p}$
		yields the claim. Here we use~$p > 1$.
		
		Apply this estimate to~$G = F(z_{j})$. Since the rectangles are
		disjoint for~each~$\xi \in
		O_{j}$, the sum of the squared errors divided by~$R_{j}^{d}$
		is bounded by
		\begin{equation*}
			C_{F, L}R_{j}^{-d}a_{j}^{-2} \int \mathcal{A}_{Z_{j}} \, d \mu
			\leq C_{F, L}R_{j}^{-2}.
		\end{equation*}
		At~$P$ we have
		$z_{j, k}(\xi) = z_{j}(R_{j} \xi, T_{j, k}, 0)$.
		Applying~\textbf{\cref{prop:7-1}} at~$c_{j}$ yields
		\begin{equation*}
			\int_{\Omega \cap O_{j}} \lvert F(z_{j, k}) - F(-Df_{k}) \rvert^{2} \, d \xi
			\leq \lVert DF \rVert_{\infty}^{2}
			\int_{\Omega \cap O_{j}} \lvert z_{j, k} + Df_{k} \rvert^{2} \, d \xi \longrightarrow 0.
		\end{equation*}
		Since $\int_{0}^{L} y^{1 - p} \, dy = L^{2 - p}/(2 - p)$
		and~$H_{j}$ is uniformly bounded, the integral
		of~$H_{j}^{2}$ on each rectangle with respect
		to~$\mu_{t, y}$ is at~most $C_{L}$. Combining the
		preceding two estimates, we obtain
		\begin{equation*}
			R_{j}^{-d} \sum_{k} \int_{\textnormal{core }k}
			H_{j}^{2} \lvert F(z_{j}) - F(-Df_{k}(x/R_{j})) \rvert^{2} \, d \mu \longrightarrow 0.
		\end{equation*}
		
		We now remove the truncations in the slope and in the size of the rectangles. Let
		$F_{K}(z) = z \eta(z/K)$, where~$\eta$ is smooth,
		compactly supported, $0 \leq \eta \leq 1$
		and~$\eta = 1$ on~$B_{1}$. We denote
		by~$T_{j}(K)$ the integral
		of~$\lvert V_{j} \rvert^{2}/S_{j}$ over
		$\{\lvert V_{j} \rvert > Ka_{j} \lvert H_{j} \rvert \}$ in the fixed
		enlarged ball of~\textbf{\cref{lem:6-1}}, with all~$y > 0$. This
		includes the contribution from $\{H_{j} = 0, \
		V_{j} \ne 0\}$. On the complement of the selected rectangles, the normalized
		squared norm of~$V_{j}/a_{j}$ is at~most
		$T_{j}(K) + K^{2} \int_{\Omega} \mathcal{R}_{j, L} \, d \xi$, by
		splitting at $\lvert V_{j} \rvert = K a_{j} \lvert H_{j} \rvert$. This
		includes the bases outside $O_{j}$. On the~$k$th
		rectangle, we have
		\begin{align*}
			V_{j}/a_{j} - b_{k} h_{j, k}
			= {} &H_{j}(z_{j} - F_{K}(z_{j})) + H_{j}(F_{K}(z_{j}) - F_{K}(b_{k}))\\
			&+H_{j}(F_{K}(b_{k}) - b_{k}) + b_{k}(H_{j} - h_{j, k}).
		\end{align*}
		Since the rectangles are disjoint, the sum of the normalized squared norms of the first~term
		is at~most $T_{j}(K)$. By the preceding estimate
		with~$F = F_{K}$, the contribution of the second~term tends to~zero. On
		the~$k$th rectangle,
		$\int H_{j}^{2} \, d \mu_{t, y} \leq \sigma_{p} + o_{j}(1)$ uniformly
		for fixed~$L$, so the contribution of the third~term is bounded by
		$(\sigma_{p} + o_{j}(1)) \int_{\Omega \cap \{\lvert b_{k} \rvert > K\}} \lvert b_{k} \rvert^{2}$.
		For the fourth term the bound is $o_{j}(1) \lVert b_{k} \rVert_{2}^{2}$
		for fixed~$L$, by the uniform comparison of~\textbf{\cref{prop:7-2}}.
		We now use the estimate at the beginning of the proof with
		weight~$\lvert b_{k} \rvert^{2}$ to recover the full profiles. For the
		transverse error $E_{j}$ in~\eqref{eqn:7-4}, we obtain
		\[
		\begin{split}
			\limsup_{j} E_{j} \leq C \biggl[ &\limsup_{j}T_{j}(K)
			+K^{2}\limsup_{j} \int_{\Omega} \mathcal{R}_{j, L} \, d \xi\\
			&+\sum_{k} \int_{\Omega \cap \{\lvert b_{k} \rvert > K\}} \lvert b_{k} \rvert^{2} \, d \xi
			+\tau_{L} \sum_{k} \int_{\Omega} \lvert b_{k} \rvert^{2} \, d \xi \biggr].
		\end{split}
		\]
		Here the contribution from $\Omega \setminus O_{j}$ tends to~zero, and
		$\mathcal{R}_{j, L}$ includes all~$y > 0$. For
		fixed~$K$, we let~$L \to \infty$ and
		apply~\textbf{\cref{prop:7-3}}. We then let~$K \to \infty$.
		By~\textbf{\cref{lem:6-1}} and the fact that $b_{k} \in L^{2}(\Omega)$,
		the right hand side tends to~zero.
	\end{proof}
	
	\subsection{The energy between consecutive layers}\label{subsec:7-3}
	To estimate the energy between consecutive layers, we first locate the points where
	$\lvert u_{j} \rvert < \sqrt{2/3}$.
	
	\begin{lemma}\label{lem:7-1}
		Use the notation of~\textbf{\cref{def:6-1,prop:7-1}}.
		Let~$\mathcal{Q}_{j}$ be a~box in the trace space contained
		in~$B_{bR_{j}}$ for~some fixed~$b > 0$. Fix
		$I = [-\vartheta, \vartheta]$ with
		$\sqrt{2/3} < \vartheta < 1$. At the chosen phase
		$c_{j}$, write
		$q_{j}(\xi) = Q_{0, j}(\xi, c_{j})$ on each~fixed bounded base for~all
		sufficiently large~$j$. Define
		$m_{c} = \lvert Du_{j} \rvert \mathbf{1}_{\{\lvert u_{j} \rvert < \sqrt{2/3}\}}$
		on~$\R^{d + 1}$. Then there is a decomposition
		$m_{c} = m_{*} + r_{*}$ in~$\mathcal{Q}_{j}$,
		with~$m_{*}, r_{*} \geq 0$, such~that
		\begin{equation*}
			\lVert r_{*} \rVert_{1} = o(S_{j}), \qquad
			\int_{\R} m_{*}(R_{j} \xi, t) \, dt \leq C q_{j}(\xi)^{2}, \qquad
			q_{j} \to \sqrt{m} \quad \textnormal{in }H^{1}_{\mathrm{loc}}.
		\end{equation*}
		Extend $m_{*}$ and~$r_{*}$ by~zero outside
		$\mathcal{Q}_{j}$. The function~$r_{*}$ vanishes
		outside a~region of volume $o(S_{j})$.
		On~$\{m_{*} > 0\}$ we have
		$\lvert Du_{j} \rvert \geq c_{I} > 0$.
		For~every~point~$(x, t)$ with~$m_{*}(x, t) > 0$,
		there is a~root within normal distance~$C_{I}$ at phase
		$c_{j}$ with weight one. On~$O_{j}(c_{j})$ this
		root belongs to the selected list.
	\end{lemma}
	
	\begin{proof}
		We work in a~fixed enlargement of the box. By~\textbf{\cref{prop:5-1}}, every~point there
		with~$u_{j} \in I$
		satisfies~$\lvert t \rvert = o(R_{j})$ uniformly. In~particular every
		such root is in~$(-R_{j}, R_{j})$. By~\textbf{\cref{prop:7-1}}, we
		have~$q_{j} \to \sqrt{m}$ in
		$H^{1}_{\mathrm{loc}}(\R^{d})$. We now construct
		$m_{*}$ and~$r_{*}$. By~\textbf{\cref{lem:2-3}},
		we have $\lVert Du_{j} \rVert_{\infty} \leq C$.
		
		Write~$v = D_{x}u_{j}$ and
		$h = \partial_{t} u_{j}$. By~\textbf{\cref{lem:6-2}}, we have
		$\lvert Du_{j} \rvert \geq c_{I} > 0$
		on~$\{u_{j} \in I\}$ outside $\mathcal{B}_{j}$.
		Choose
		\begin{equation*}
			M = 1 + \max_{c \in I} \lvert q^{-1}(c) \rvert, \qquad A_{0} = 4(M + 1).
		\end{equation*}
		We exclude the closed $A_{0}$-neighborhood
		of~$\mathcal{B}_{j}$ and the points of the central band where
		$\lvert v \rvert \geq c_{I} \kappa_{j}^{2}/4$. Their combined volume
		is~$o(S_{j})$ by~\textbf{\cref{lem:6-2}} and~\eqref{eqn:6-9}.
		Let~$r_{*}$ be the restriction of~$m_{c}$ to the
		discarded region and~$m_{*}$ its restriction to the rest of the box.
		The uniform gradient~bound implies
		$\lVert r_{*} \rVert_{1} = o(S_{j})$.
		
		At~$X = (x, t)$ with~$m_{*}(X) > 0$ we have
		$\lvert h(X) \rvert \geq c_{I}/2$ and
		$\lvert v(X)/h(X) \rvert \leq \kappa_{j}^{2}/2$. The comparison
		of~\textbf{\cref{lem:6-2}} on~$B_{A_{0}}(X)$ must be with a~layer,
		since $\lvert u_{j}(X) \rvert < \sqrt{2/3}$. For
		large~$j$,
		\begin{equation*}
			\lVert u_{j}(X + \cdot) - q(\nu \cdot (\cdot) + b) \rVert_{C^{2}(B_{A_{0}})}
			\leq \kappa_{j}^{4}, \qquad \lvert \nu \rvert = 1, \quad \lvert b \rvert \leq M .
		\end{equation*}
		Indeed
		$\lvert q(b) \rvert \leq \sqrt{2/3} + \kappa_{j}^{4} < \vartheta$. The
		bound
		$q'(b) \lvert \nu_{x} \rvert \leq \lvert v(X) \rvert + \kappa_{j}^{4}$
		and positivity of~$q'$ on~$[-M, M]$ imply
		$\lvert \nu_{x} \rvert \leq C_{I} \kappa_{j}^{2}$
		and~$\lvert \nu_{t} \rvert \geq 1/2$. For
		$\epsilon = \operatorname{sgn} \nu_{t}$ the layer arguments at
		$t \pm \epsilon A_{0}$
		are~$b \pm A_{0} \lvert \nu_{t} \rvert$. They are respectively at~least
		$M + 2$ and at~most $-M - 2$. Consequently,
		$u_{j}(x, t - \epsilon A_{0}) < c_{j} < u_{j}(x, t + \epsilon A_{0})$
		for~all sufficiently large~$j$.
		
		Along $\lvert s \rvert \leq A_{0}$ the~same comparison yields
		\begin{align*}
			\epsilon h(x, t + s) &\geq
			\tfrac{1}{2}\min_{\lvert \tau \rvert \leq M + A_{0}}q'(\tau) - \kappa_{j}^{4} \geq c'_{I} > 0,\\
			\lvert \nu_{t} v(x, t + s) - \nu_{x} h(x, t + s) \rvert &\leq C \kappa_{j}^{4}.
		\end{align*}
		The two layer terms in the second line cancel. Since
		$\epsilon \partial_{t}u_{j}$ is positive, there is a~unique
		$t'$ in this segment
		such~that~$u_{j}(x, t') = c_{j}$. Comparing $v/h$
		with~$\nu_{x}/\nu_{t}$ at both $t$
		and~$t'$ yields
		\begin{equation*}
			\left\lvert \frac{v(x, t')}{h(x, t')} \right\rvert 
			\leq \left\lvert \frac{v(x, t)}{h(x, t)} \right\rvert + C_{I} \kappa_{j}^{4}
			\leq \kappa_{j}^{2} .
		\end{equation*}
		Since $\operatorname{dist}(X, \mathcal{B}_{j}) > A_{0}$, we have
		$\chi_{0, j}(x, t') = 1$. The definition
		of~$\psi_{j}$ in~\textbf{\cref{lem:6-3}} now
		yields~$b_{0, j}(x, t') = 1$. If
		$x/R_{j} \in O_{j}(c_{j})$, then~$t'$ belongs to
		the selected list.
		
		At~$x = R_{j} \xi$ there are at~most
		$q_{j}(\xi)^{2}$ roots of weight one, by the sum of squares defining
		$Q_{0, j}$. The points on the line
		with~$m_{*} > 0$ lie in intervals of
		radius~$A_{0}$ about them, so
		\begin{equation*}
			\int_{\R} m_{*}(R_{j} \xi, t) \, dt
			\leq 2A_{0} \lVert Du_{j} \rVert_{\infty} q_{j}(\xi)^{2}.
		\end{equation*}
		This estimate also covers bases outside $O_{j}(c_{j})$.
	\end{proof}
	
	\begin{proposition}\label{prop:7-5}
		Let~$\mathcal{Q}_{j}$, $m_{c}$,
		$m_{*}$ and~$r_{*}$ be
		as~in~\textbf{\cref{lem:7-1}}. Let~$C_{j}$ be a~measurable subset
		of~$\mathcal{Q}_{j}$ such~that
		\begin{equation*}
			\lvert C_{j} \rvert \leq CR_{j}^{d}\ell_{j}, \qquad \ell_{j} \longrightarrow \infty, \qquad \ell_{j} \leq CR_{j}.
		\end{equation*}
		Assume that
		$\operatorname{dist}(C_{j}, \mathcal{Q}_{j}^{c}) \geq cR_{j}$ and
		that~$E_{j} \subset \R^{d}$ is measurable. For
		almost~every~point~$X = (x, t)$
		with~$m_{*}(X) > 0$ and~$x/R_{j} \notin E_{j}$,
		assume that $\operatorname{dist}(X, C_{j}) \geq c\ell_{j}$. Let
		$0 \leq \theta_{j} \leq 1$ be any cutoffs supported
		in~$O_{j}(c_{j})$, with common compact~support in the enlarged scaled
		base and uniformly bounded $H^{1}$ norms. Suppose
		that~$\theta_{j} = 0$ almost~everywhere
		on~$E_{j}$. Then
		\begin{equation*}
			\int_{C_{j}} \theta_{j}(x/R_{j})^{2}
			\left[W(u_{j}) + \int_{0}^{\infty} d_{p}y^{1 - p} \lvert DU_{j} \rvert^{2} \, dy \right] \, dX
			\leq C R_{j}^{d}\ell_{j}^{1 - p} + o(S_{j}).
		\end{equation*}
		Moreover, for~$0 < \alpha < 1 < A$, we write
		$\theta = \theta_{j}(x/R_{j})$, $\ell = \ell_{j}$
		and~$R = R_{j}$. Then
		\begin{equation} \label{eqn:7-5}
			\begin{aligned}
				\int_{C_{j}} \theta^{2} W(u_{j}) \, dX
				&\leq C R^{d} \ell^{1 - 2p} + o(S_{j}),\\
				\int_{C_{j} \times (0, \alpha \ell)} \theta^{2} \lvert DU_{j} \rvert^{2} \, d \mu
				&\leq C R^{d} \ell^{1 - p}(\alpha + \ell^{-1}) + o(S_{j}),\\
				\int_{C_{j} \times (A \ell, \infty)} \theta^{2} \lvert DU_{j} \rvert^{2} \, d \mu
				&\leq C R^{d} \ell^{1 - p}A^{-p}.
			\end{aligned}
		\end{equation}
		The constants and the error terms are independent of~$\alpha$
		and~$A$. They may depend on the separation constants and the uniform
		$H^{1}$ bound for~$\theta_{j}$.
	\end{proposition}
	
	\begin{proof}
		We use the derivative bounds of~\textbf{\cref{lem:2-3}} and the growth
		estimate~\eqref{eqn:1-4} in the rotated coordinates. We first~estimate the energy in terms of
		the function~$m_{c}$.
		Write~$g = \lvert Du_{j} \rvert$. By~\eqref{eqn:2-6}
		for~$Y = Du_{j}$ we have~$g \leq 2G_{1}*m_{c}$ on
		all of~$\R^{n}$. With~$\mathscr{L}_{T}$
		as~in~\textbf{\cref{prop:2-2}}, the kernel~$J_{T}$ is defined by
		\begin{equation*}
			J_{T} = \mathscr{L}_{T}*G_{1} \quad (0 < T \leq \infty).
		\end{equation*}
		By~\textbf{\cref{lem:2-1}}, $G_{1} \leq C \mathscr{L}$,
		since~$p - n > 2 - n - p$ near~zero
		and~$-n - p < 1 - n - p$ at~infinity. Then~\eqref{eqn:2-14} yields
		$J_{T} \leq J_{\infty} \leq C \mathscr{L}$, and~\eqref{eqn:2-15}
		at~$r = \infty$ and~\eqref{eqn:2-16} imply
		\begin{equation} \label{eqn:7-6}
			W(u_{j}) \leq C(\mathscr{L}*m_{c})^{2}, \qquad
			d_{p} \int_{0}^{T} y^{1 - p} \lvert DU_{j} \rvert^{2} \, dy \leq C J_{T}*m_{c} .
		\end{equation}
		For~$r = \lvert Z \rvert \geq 2$ we also have
		\begin{equation} \label{eqn:7-7}
			J_{T}(Z) \leq C \mathscr{L}(Z) \left[\min (1, T/r) + r^{-1} \right].
		\end{equation}
		Indeed, in $\int \mathscr{L}_{T}(Z - H)G_{1}(H) \, dH$ the part
		with~$\lvert H \rvert < r/2$ is at~most
		$\mathscr{L}(r/2) \min (1, 2T/r) \int G_{1}$. On the complement
		$G_{1}(H) \leq Cr^{-n - p}$, so this part is bounded by
		$Cr^{-n - p} \lVert \mathscr{L} \rVert_{1} \leq C'\mathscr{L}(Z)/r$.
		
		We next bound the contributions of~$r_{*}$ and of the points
		with~$x/R_{j} \in E_{j}$. Using the zero extensions, define
		\begin{equation*}
			m_{E}(Z) = \mathbf{1}_{E_{j}}(z/R)m_{*}(Z), \qquad m' = m_{c} - r_{*} - m_{E},
			\qquad Z = (z, s).
		\end{equation*}
		Then~$m'$ includes the sources outside the box. We multiply
		$q_{j}$ by a~nonnegative smooth compact cutoff equal to~one on the
		scaled base of the box and the supports of~$\theta_{j}$. The product
		has uniformly bounded $H^{1}(\R^{d})$ norm by~\textbf{\cref{lem:7-1}}.
		On $\{\theta_{j} > 0\} \subset O_{j}(c_{j})$ exactly
		$m$ roots have positive weight, and each weight is one.
		Then~$q_{j} = \sqrt{m}$ there. Applying~\textbf{\cref{lem:5-3}}, more
		precisely~\eqref{eqn:5-5}, to~$m_{E}$
		with~$q_{0} = \sqrt{m}$ and~$K = \mathscr{L}$,
		and using~\eqref{eqn:5-8} and Tonelli's theorem, we have
		\begin{equation*}
			\int_{\R^{n}} \theta^{2} \bigl[\mathscr{L}*(r_{*} + m_{E})\bigr] \, dX
			\leq \lVert \mathscr{L} \rVert_{1} \lVert r_{*} \rVert_{1} + CR^{d + 1 - p} = o(S_{j}).
		\end{equation*}
		Here we used~\eqref{eqn:5-6}. The~same estimate applies with~$J_{T}$ in
		place of~$\mathscr{L}$, uniformly in~$T$. It also
		applies to the square of $\mathscr{L}*(r_{*} + m_{E})$, since
		$\mathscr{L}*m_{c} \leq \lVert \mathscr{L} \rVert_{1} \lVert g \rVert_{\infty} \leq C$.
		This step needs no bound on the measure of~$E_{j}$.
		
		It remains to estimate the contribution of~$m'$. By the assumptions on
		the distances to~$C_{j}$ and to the exterior of the box, we
		have~$m' = 0$ almost~everywhere within
		distance~$c'\ell$ of~$C_{j}$ for~some
		$c' > 0$ independent of~$j$.
		For~$X \in C_{j}$ and~$r_{k} = 2^{k}c'\ell$, we
		have $\int_{B_{2r_{k}}(X)}m' \leq C r_{k}^{n - 1}$ by
		$0 \leq m' \leq \lvert Du_{j} \rvert$ and~\eqref{eqn:1-4}. Hence
		\begin{equation*}
			(\mathscr{L}*m')(X) \leq C \sum_{k \geq 0} r_{k}^{1 - n - p}r_{k}^{n - 1}
			\leq C'\ell^{-p}.
		\end{equation*}
		If~$T = \alpha \ell$, then by~\eqref{eqn:7-7} the estimate
		for~$J_{T}*m'$ contains an additional factor bounded by
		$C(\alpha + \ell^{-1})$. By~\eqref{eqn:7-6} and
		$(a + b)^{2} \leq 2a^{2} + 2b^{2}$, at
		each~$X \in C_{j}$ the contribution of~$m'$ to
		the potential is bounded by~$C \ell^{-2p}$. Its contribution to the
		extension energy is bounded by~$C \ell^{-p}$
		for~$0 < y < \infty$ and by
		$C \ell^{-p}(\alpha + \ell^{-1})$
		for~$0 < y < \alpha \ell$. For the last~inequality in~\eqref{eqn:7-5},
		differentiate the Poisson kernel. Since $\lvert u_j\rvert\leq1$
		by~\textbf{\cref{lem:2-3}}, we have
		\begin{align*}
			\frac{\lvert D_{X,y}P_y(X)\rvert}{P_y(X)}
			&\leq \frac{p}{y}+\frac{n+p}{(\lvert X\rvert^2+y^2)^{1/2}}
			\leq \frac{n+2p}{y},\\
			\lvert DU_j\rvert&\leq\frac{n+2p}{y}\int_{\R^n}P_y\,dX
			=\frac{n+2p}{y},\\
			d_p\int_{A\ell}^\infty y^{1-p}\lvert DU_j\rvert^2\,dy
			&\leq C\int_{A\ell}^\infty y^{-1-p}\,dy
			=\frac{C}{p}(A\ell)^{-p}.
		\end{align*}
		Multiplying by $\lvert C_{j} \rvert \leq CR^{d} \ell$ and adding the
		preceding $o(S_{j})$ bounds proves all the assertions.
	\end{proof}
	
	\subsection{Stability for consecutive layers}\label{subsec:7-4}
	\begin{lemma}\label{lem:7-2}
		In~\textbf{\cref{def:6-1}} and~\textbf{\cref{prop:7-1}},
		suppose~$\lambda > 0$. Then every adjacent
		gap~$g_{i} = f_{i + 1} - f_{i}$ is positive almost~everywhere, its
		power~$g_{i}^{-p - 1}$ is locally integrable, and
		\begin{equation*}
			\frac{16c_{1, p} \lambda}{m \sigma_{p}}
			\int \sum_{i = 1}^{m - 1}g_{i}^{-p - 1} \phi^{2} \leq \int \lvert D \phi \rvert^{2}
			\qquad (\phi \in C_{c}^{\infty}(\R^{d})).
		\end{equation*}
	\end{lemma}
	
	\begin{proof}
		To estimate the interaction between each~pair of consecutive layers, apply~\eqref{eqn:2-23}
		with~$e = e_{t}$, $h_{j} = \partial_{t} u_{j}$,
		$H_{j} = \partial_{t} U_{j}$ and~$n = d + 1$. Fix
		$0 \leq \phi \in C_{c}^{\infty}(\R^{d})$, compact phase intervals
		$I_{1}, I_{2}\Subset(-1, 1)$,
		a~radius~$L < \infty$ and a~ball~$\Omega$
		containing the support of~$\phi$. Consider pairs of points with
		\begin{equation*}
			(\xi, z, c, c') \in \Omega \times B_{L}^{d} \times I_{1} \times I_{2}, \qquad
			x = R_{j} \xi, \quad x' = R_{j} \xi + D_{j}z.
		\end{equation*}
		Call a~pair complete if the lists of roots at~$(x, c)$
		and~$(x', c')$ are both complete. By~\textbf{\cref{lem:6-3}} the
		measure of the incomplete pairs tends to~zero. For the shifted endpoint, change variables
		from~$\xi$ to~$\xi + a_{j}z$. The latter lies in
		a~fixed larger ball~$\Omega'$ for large~$j$.
		
		On each complete list define the rescaled height by
		$w^{*}_{j, k}(\xi, c) = t_{j, k}(R_{j} \xi, c)/D_{j}$ and
		define~$w^{*}_{j, k} = 0$ elsewhere. By~\textbf{\cref{prop:7-1}} these
		heights converge in~measure on $\Omega' \times I_{s}$
		for~$s = 1, 2$. At the shifted endpoint we also have convergence
		in~measure on the preceding product. Indeed, the~same change of variables controls
		$w^{*}_{j, k}(\xi + a_{j}z, c') - f_{k}(\xi + a_{j}z)$. The remaining
		difference satisfies
		\begin{equation*}
			\int_{B_{L}} \int_{\Omega} \lvert f_{k}(\xi + a_{j}z) - f_{k}(\xi) \rvert^{2} \, d \xi \, dz
			\leq a_{j}^{2} \int_{B_{L}} \lvert z \rvert^{2} \, dz \int_{\Omega'} \lvert Df_{k} \rvert^{2} \, d \xi \longrightarrow 0
		\end{equation*}
		by the Sobolev translation estimate. Consequently, the difference
		$w^{*}_{j, i + 1}(\xi + a_{j}z, c') - w^{*}_{j, i}(\xi, c)$ tends
		to~$g_{i}(\xi)$ in~measure.
		
		On each complete pair the two ranks have opposite signs $e_{i}$
		and~$-e_{i}$ by~\textbf{\cref{prop:7-1}}, even at different phases and
		bases. Choose $0 \leq \gamma \leq 1$ smooth, one
		on~$[-1/2, 1/2]$ and supported in~$(-1, 1)$, and
		write $\gamma_{R_{j}}(t) = \gamma(t/R_{j})$.
		By~\textbf{\cref{prop:5-1}}, we have~$\gamma_{R_{j}} = 1$ at~all these
		roots for large~$j$. We choose~$\rho = 1$ on
		$\operatorname{supp} \gamma$ as~in~\textbf{\cref{prop:7-3}} and use the
		test function
		\begin{equation*}
			\eta_{j}(X) = \phi(x/R_{j})\gamma_{R_{j}}(t), \qquad
			\lvert D_{X} \eta_{j} \rvert^{2} = \frac{\gamma_{R_{j}}(t)^{2}}{R_{j}^{2}} \lvert D \phi(x/R_{j}) \rvert^{2}
			+\phi(x/R_{j})^{2} \lvert \gamma_{R_{j}}'(t) \rvert^{2} .
		\end{equation*}
		By~\textbf{\cref{prop:7-3}} with cutoff $\gamma^{2}$, we have
		$n_{j}^{\gamma^{2}} \to m \sigma_{p}$
		in~$L^{1}(\Omega)$. The term involving
		$\gamma_{R_{j}}'$ tends to~zero. Indeed,
		\begin{equation*}
			R_{j}^{2 - d} \int H_{j}^{2} \phi(x/R_{j})^{2} \lvert \gamma_{R_{j}}'(t) \rvert^{2} \, d \mu
			\leq C_{\phi} \int_{\Omega} (n_{j}^{\rho} - n_{j}^{\gamma^{2}}) \, d \xi \longrightarrow 0 .
		\end{equation*}
		Here the superscript specifies the cutoff in the column, and
		$\lvert \gamma' \rvert^{2} \leq C(1 - \gamma^{2})$ follows by Taylor's
		inequality for the nonnegative function~$1 - \gamma$ with bounded
		second derivative. Then
		\begin{equation*}
			R_{j}^{2 - d} \int H_{j}^{2} \lvert D_{X} \eta_{j} \rvert^{2} \, d \mu \longrightarrow
			m \sigma_{p} \int \lvert D \phi \rvert^{2} .
		\end{equation*}
		
		Since the integrand on the left hand side is nonnegative, we only need to consider
		the~$m - 1$ pairs of consecutive roots
		with~$\lvert z \rvert \leq L$. If~$e_{i} = 1$, we
		take~$X$ on the branch of rank $i$ with phase
		in~$I_{1}$ and~$Y$ on the branch of rank
		$i + 1$ with phase in~$I_{2}$.
		If~$e_{i} = -1$, we interchange $X$
		and~$Y$. In this way we obtain disjoint subsets of the integral over
		the ordered pairs with positive and negative derivatives, respectively. Indeed, the two
		points determine their own phases and ranks. Their unordered pair of ranks determines
		$i$ uniquely, and the positive point must be $X$.
		Even if~$I_{1}$ and~$I_{2}$ overlap, each~pair is
		counted at~most once. On incomplete vertical lines we count nothing. This requires the full
		lists, since two successive roots of positive weight may skip a~crossing.
		With~$\lvert h_{j} \rvert \, dt = dc$ in the coarea~formula,
		$x = R_{j} \xi$ and~$x' = R_{j} \xi + D_{j}z$,
		the Jacobians and the kernel contribute the factor
		\begin{equation*}
			R_{j}^{d}D_{j}^{d}D_{j}^{-d - 1 - p} = R_{j}^{d}D_{j}^{-p - 1}
			= \lambda_{j}R_{j}^{d - 2}.
		\end{equation*}
		After division of~\eqref{eqn:2-23} by~$R_{j}^{d - 2}$, their integrands
		are therefore the nonnegative functions
		\begin{equation*}
			4c_{d + 1, p} \lambda_{j}
			\frac{\phi(\xi) \phi(\xi + a_{j}z)}
			{ \bigl(\lvert z \rvert^{2} + r_{j, i}^{2}\bigr)^{(d + 1 + p)/2}},
			\qquad
			r_{j, i} = \frac{t_{j, i + 1}(R_{j} \xi + D_{j}z, c') - t_{j, i}(R_{j} \xi, c)}{D_{j}},
		\end{equation*}
		integrated in $d \xi \, dz \, dc \, dc'$ on the complete pairs. We
		extend each integrand by~zero on the omitted set. Passing to a~subsequence, we may assume
		that the indicators of the complete pairs and all the functions
		$r_{j, i}$ converge almost~everywhere.
		Since~$z \ne 0$ almost~everywhere, the limiting denominator is positive
		even when~$g_{i} = 0$. By Fatou's lemma, we obtain
		\begin{equation*}
			4c_{d + 1, p} \lambda \lvert I_{1} \rvert \lvert I_{2} \rvert
			\int \phi(\xi)^{2} \sum_{i = 1}^{m - 1} \int_{\lvert z \rvert \leq L}
			\frac{dz \, d \xi}{(\lvert z \rvert^{2} + g_{i}(\xi)^{2})^{(d + 1 + p)/2}}
			\leq m \sigma_{p} \int \lvert D \phi \rvert^{2}.
		\end{equation*}
		We first deduce that~$g_{i} > 0$ almost~everywhere
		for~each~$i$. Otherwise, the set~$\{g_{i} = 0\}$
		would have positive measure in some ball. Choose~$\phi = 1$ on that
		ball. On its intersection with~$\{g_{i} = 0\}$ the inner integral
		equals $\lvert \Sph^{d - 1} \rvert \int_{0}^{L}
		r^{-2 - p} \, dr = \infty$. This contradicts the preceding bound
		since~$\lambda > 0$.
		
		For~$g > 0$, apply the kernel identity~\eqref{eqn:2-5}
		with~$n = d + 1, \ k = 1$ to obtain
		\begin{equation*}
			c_{d + 1, p} \int_{\R^{d}}(\lvert z \rvert^{2} + g^{2})^{-(d + 1 + p)/2} \, dz
			= c_{1, p}g^{-1 - p}.
		\end{equation*}
		Let~$L \to \infty$ and then enlarge both phase intervals
		to~$(-1, 1)$. By monotone convergence,
		\begin{equation*}
			16c_{1, p} \lambda \int \phi^{2} \sum_{i = 1}^{m - 1}g_{i}^{-p - 1}
			\leq m \sigma_{p} \int \lvert D \phi \rvert^{2}.
		\end{equation*}
		The factor~$16$ is the
		product~$4 \cdot 2 \cdot 2$, with the last~two factors coming from the
		lengths of the phase intervals in~the~limit. Taking~$\phi = 1$ on an
		arbitrary compact~set shows that
		$g_{i}^{-p - 1} \in L^{1}_{\mathrm{loc}}$. To allow a real-valued
		test~function $\phi \in C_{c}^{\infty}$, define
		$\phi_{\varepsilon} = \sqrt{\phi^{2} + \varepsilon^{2}} - \varepsilon$.
		These smooth nonnegative functions have support in
		$\operatorname{supp} \phi$, satisfy
		$\lvert D \phi_{\varepsilon} \rvert \leq \lvert D \phi \rvert$ and
		increase to~$\lvert \phi \rvert$ as
		$\varepsilon \downarrow 0$. Monotone convergence now yields the
		stability inequality for the original test~function.
	\end{proof}
	\section{The height equations and the proof of \textup{\textbf{Theorem~\ref{thm:1-2}}} for \texorpdfstring{$1/2<s<1$}{1/2 < s < 1}}\label{sec:8}
	\subsection{The normal stress between two consecutive layers}\label{subsec:8-1}
	
	For the classical equation, the separation of consecutive layers is related to a~Toda system.
	See Wang and Wei~\cite{WangWei2019} and the curvature and multiplicity estimates of Chodosh
	and Mantoulidis~\cite{ChodoshMantoulidis2020}. For the fractional equation we compute the
	interaction by integrating the normal~stress between consecutive layers.
	
	After rescaling by~$D_{j}$, each transition converges to a~jump. We fix
	a~horizontal strip and integrate only over those $\xi$ for which the
	strip lies between the two~layers. At positive rescaled heights we use the Poisson formula.
	Near~$y = 0$ and for large~$y$ we estimate the
	integral by~\eqref{eqn:7-5}.
	
	Let the notation be as~in~\textbf{\cref{prop:7-1,prop:7-5}}. At the chosen phase, we write
	$w_{j, k}(\xi) = T_{j, k}(R_{j} \xi)/D_{j}$. Let
	$\Omega\Subset\Omega'$ be two balls in~$\R^{d}$,
	$1 \leq
	i \leq m$, $r \in \R$
	and~$0 < \delta < 1$. Fix smooth nondecreasing functions
	$b, \zeta:\R \to [0, 1]$ with
	\begin{equation*}
		b = 0\ \textnormal{on }(-\infty, 2], \quad b = 1\ \textnormal{on }[3, \infty),
		\qquad
		\zeta = 0\ \textnormal{on }(-\infty, -1/2], \quad
		\zeta = 1\ \textnormal{on }[1/2, \infty).
	\end{equation*}
	For~$i < m$, the cutoffs $B_{i}$,
	$K_{i}$ and~$K_{j, i}$ are defined by
	\begin{align*}
		B_{i}(s_{1}, \ldots, s_{m})
		&= b \left(\frac{r - s_{i}}{\delta} \right)
		b \left(\frac{s_{i + 1} - r}{\delta} \right),\\
		K_{i}(w) &= \zeta \left(\frac{w - r}{\delta} \right), \qquad
		K_{j, i}(t) = K_{i}(t/D_{j}).
	\end{align*}
	If~$i = m$, we take~$B_{m} = 1$
	and~$K_{m} = K_{j, m} = 0$.
	
	\begin{lemma}\label{lem:8-1}
		Let $\Omega, \Omega', i, r, \delta$ and the functions
		$B_{i}, K_{j, i}$ be as~above. There are cutoffs
		$0 \leq \beta_{j} \leq 1$ supported in $K\cap O_j(c_j)$ for a fixed
		compact subset $K\subset\Omega'$, with
		$\beta_{j} \leq \theta_{j}(\cdot, c_{j})$ and
		\begin{equation*}
			\beta_{j} \longrightarrow \beta \quad \textnormal{strongly in }H^{1}(\Omega'),
			\qquad \beta = B_{i}(f_{1}, \ldots, f_{m}) \quad \textnormal{on }\Omega .
		\end{equation*}
		If~$i < m$, then on~$\{\beta_{j} > 0\}$ we have
		\begin{equation} \label{eqn:8-1}
			w_{j, i} < r - 2 \delta, \qquad w_{j, i + 1} > r + 2 \delta .
		\end{equation}
		Suppose~$i < m$ and fix~$C_{I}$. For~all
		large~$j$, the strip
		\begin{equation*}
			\mathcal{C}_{j, i} = \{(x, t):\beta_{j}(x/R_{j}) > 0, \ \lvert t/D_{j} - r \rvert \leq \delta/2\}
		\end{equation*}
		is at distance at~least $\delta D_{j}$ from all
		points~$(z, s)$ with $\beta_{j}(z/R_{j}) > 0$ and
		$\min_{k} \lvert s - T_{j, k}(z) \rvert \leq C_{I}$. For~any
		fixed~$A > 0$ and all sufficiently large~$j$, we
		have
		\begin{equation*}
			\beta_{j}(\xi) > 0, \quad \lvert t - T_{j, k}(R_{j} \xi) \rvert \leq A
			\quad \Longrightarrow \quad K_{j, i}(t) = \mathbf{1}_{\{k > i\}} .
		\end{equation*}
		For~$i = m$ we take
		$\mathcal{C}_{j, m} = \varnothing$.
	\end{lemma}
	
	\begin{proof}
		Write $\theta_{j}(\xi) = \theta_{j}(\xi, c_{j})$. Choose
		$\chi \in
		C_{c}^{\infty}(\Omega')$ with~$0 \leq \chi \leq 1$
		and~$\chi = 1$ near~$\overline{\Omega}$. Define
		$\beta_{j}$ and~$\beta$ by
		\begin{equation*}
			\beta_{j} = \chi \theta_{j} B_{i}(w_{j, 1}, \ldots, w_{j, m}),
			\qquad \beta = \chi B_{i}(f_{1}, \ldots, f_{m}).
		\end{equation*}
		By~\textbf{\cref{lem:6-3}}, the first product vanishes outside
		$O_{j}(c_{j})$ and has compact~support in
		$\Omega' \cap O_{j}(c_{j})$. If~$i < m$,
		then~\eqref{eqn:8-1} follows from the definition of~$B_{i}$. We write
		$w_{j} = (w_{j, 1}, \ldots, w_{j, m})$, with the zero extension
		in~\textbf{\cref{prop:7-1}}. Since $D_{\xi} w_{j, k} = -z_{j, k}$
		on~$O_{j}(c_{j})$, we have
		\begin{equation*}
			D \beta_{j} = B_{i}(w_{j})D(\chi \theta_{j})
			-\chi \theta_{j} \sum_{k}(\partial_{k} B_{i})(w_{j})z_{j, k}.
		\end{equation*}
		The factors $B_{i}(w_{j})$ and
		$(\partial_{k} B_{i})(w_{j})$ are bounded by~$1$
		and~$C/\delta$, respectively, and converge in~measure to the
		corresponding factors at~$f$. For convergence
		in~$H^{1}$, we use the following observation.
		If~$\lvert A_{j} \rvert \leq M$, $A_{j} \to A$
		in~measure and~$B_{j} \to B$ in~$L^{2}$, then
		\begin{equation*}
			\lVert A_{j}B_{j} - AB \rVert_{2}
			\leq M \lVert B_{j} - B \rVert_{2} + \lVert (A_{j} - A)B \rVert_{2} \longrightarrow 0
		\end{equation*}
		by absolute continuity of the integral of~$\lvert B \rvert^{2}$. We
		have~$\theta_{j} \to 1$ in~$H^{1}$
		and~$z_{j, k} \to -Df_{k}$ in~$L^{2}$. Applying
		the preceding observation to each~term in~$D \beta_{j}$ and using the
		chain rule yields $D \beta_{j} \to D \beta$
		in~$L^{2}$.
		
		It remains to verify the distance estimate when~$i < m$.
		Let~$(x, t)$ belong to the strip and let~$(z, s)$
		be as~in the statement. By the ordering of the roots and~\eqref{eqn:8-1}
		at~$z/R_{j}$, we have
		\begin{equation*}
			\lvert s - t \rvert \geq \min_{k} \lvert T_{j, k}(z) - rD_{j} \rvert - C_{I} - \lvert t - rD_{j} \rvert
			\geq \tfrac{3}{2} \delta D_{j} - C_{I} \geq \delta D_{j} .
		\end{equation*}
		In~particular, $x/R_{j}$ and~$z/R_{j}$ need not
		belong to the~same component of~$O_{j}(c_{j})$. The~same inequalities
		show that fixed neighborhoods of the first $i$ roots lie below the
		strip and those of the remaining roots lie above it. Finally
		$\lvert \mathcal{C}_{j, i} \rvert \leq \lvert \Omega' \rvert \delta R_{j}^{d}D_{j}$,
		$\lvert K_{j, i}' \rvert \leq \lVert \zeta' \rVert_{\infty}/(\delta D_{j})$,
		and there is no horizontal derivative.
	\end{proof}
	
	\begin{lemma}\label{lem:8-2}
		Let~$1 \leq p < 2$, $s_{1} \leq \cdots \leq s_{m}$
		be finite and~$b, e_{i} \in \R$. The function~$v$
		and its extension $P$ are defined by
		\begin{equation*}
			v(w) = b + \sum_{i = 1}^{m} e_{i} \operatorname{sgn}(w - s_{i}), \qquad
			P(w, h) = (P_{h}^{(1)}*v)(w).
		\end{equation*}
		For $w \notin \{s_{1}, \ldots, s_{m}\}$, the
		function~$\Pi$ is defined by
		\begin{equation*}
			\Pi(w) = \frac{d_{p}}{2} \int_{0}^{\infty}
			h^{1 - p}(P_{w}^{2} - P_{h}^{2})(w, h) \, dh .
		\end{equation*}
		Then
		\begin{equation} \label{eqn:8-2}
			\Pi(w) = \frac{4c_{1, p}}{p}
			\sum_{s_{i} < w < s_{l}} e_{i} e_{l} (s_{l} - s_{i})^{-p}.
		\end{equation}
		In~particular, $\Pi$ is constant in each gap and vanishes on the two
		unbounded intervals. If~$s_{l} = s_{i}$, the pair
		$(i, l)$ does not occur in the sum. Moreover, for
		$Q_{i} = P_{h}^{(1)}*\operatorname{sgn}(\cdot -s_{i})$, we have
		\begin{equation*}
			\int_{0}^{\infty} h^{1 - p} \lvert \nabla Q_{i}(w, h) \rvert^{2} \, dh \leq C_{p} \lvert w - s_{i} \rvert^{-p}
			\qquad (w \ne s_{i}).
		\end{equation*}
	\end{lemma}
	
	\begin{proof}
		For coincident jumps we add their coefficients. Expanding the products then recovers the sum
		in~\eqref{eqn:8-2}, so it suffices to treat the
		case~$s_{1} < \cdots < s_{m}$. Define
		$Q_{i} = P_{h}^{(1)}*\operatorname{sgn}(\cdot -s_{i})$. The
		Poisson~kernel formula yields
		\begin{align*}
			Q_{i}(w, h) &= 2 \kappa_{1, p} \int_{0}^{(w - s_{i})/h}
			(1 + z^{2})^{-(1 + p)/2} \, dz,\\
			Q_{i, w} &= \frac{2 \kappa_{1, p} h^{p}}
			{((w - s_{i})^{2} + h^{2})^{(1 + p)/2}}, &
			Q_{i, h} &= -\frac{w - s_{i}}{h}Q_{i, w}.
		\end{align*}
		Here $p d_{p} \kappa_{1, p} = c_{1, p}$ as~in
		\textbf{Subsection~\ref{subsec:2-4}}. These constants also satisfy the identity
		at~$p = 1$, since~$d_{1} = 1$ and
		$\kappa_{1, 1} = c_{1, 1} = 1/\pi$. Writing
		$z = (w - s_{i})/h$ and~$Q_{i} = F(z)$, we obtain
		for~$h > 0$
		\begin{equation*}
			h^{2} \bigl(Q_{i, ww} + Q_{i, hh} + (1 - p)Q_{i, h}/h \bigr)
			= (1 + z^{2})F'' + (1 + p)z F' = 0
		\end{equation*}
		since $F' = 2 \kappa_{1, p}(1 + z^{2})^{-(1 + p)/2}$. Changing
		variables $h = \lvert w - s_{i} \rvert y$ yields
		\begin{equation*}
			\int_{0}^{\infty} h^{1 - p} \lvert \nabla Q_{i} \rvert^{2} \, dh
			= 4 \kappa_{1, p}^{2} \lvert w - s_{i} \rvert^{-p}
			\int_{0}^{\infty} \frac{y^{p - 1}}{(1 + y^{2})^{p}} \, dy .
		\end{equation*}
		By the Cauchy--Schwarz inequality, all the integrals defining the stress are absolutely
		convergent and tend to~zero as~$\lvert w \rvert \to \infty$.
		
		If~$Q$ satisfies
		$\operatorname{div}(h^{1 - p} \nabla Q) = 0$ in the upper half-plane,
		then
		\begin{equation*}
			\partial_{w}\!\left(\tfrac{1}{2} h^{1 - p}(Q_{w}^{2} - Q_{h}^{2}) \right)
			= -\partial_{h}(h^{1 - p}Q_{w}Q_{h}).
		\end{equation*}
		Indeed, after moving the right hand side to the left, the mixed derivatives cancel and we
		obtain $Q_{w} \operatorname{div}(h^{1 - p} \nabla Q) = 0$. We integrate
		this identity on a~rectangle $[a, b'] \times [\rho, H]$,
		where~$a$ and~$b'$ are distinct from all
		the~$s_{i}$. Since each derivative of~$Q_{i}$
		is~$O(H^{-1})$ at~$h = H$, the integral on the
		upper side tends to~zero as~$H \to \infty$.
		If~$[a, b']$ contains no jump, then the integral on the lower side
		is~$O(\rho^{p})$. Consequently, the stress of a~single jump is constant
		on either~side of the jump. Since it tends to~zero at both ends, it vanishes identically
		there.
		
		For~$i < l$ the coefficient of~$e_{i} e_{l}$
		in~$\Pi$ is
		\begin{equation*}
			C_{il}(w) = d_{p} \int_{0}^{\infty} h^{1 - p}
			(Q_{i, w}Q_{l, w} - Q_{i, h}Q_{l, h}) \, dh .
		\end{equation*}
		Applying the preceding identity to~$Q_{i} + Q_{l}$ and subtracting the
		identities for~$Q_{i}$ and~$Q_{l}$, we obtain
		\begin{equation*}
			C_{il}(b') - C_{il}(a) = \lim_{\rho \downarrow 0}
			d_{p} \int_{a}^{b'} \rho^{1 - p}
			(Q_{i, w}Q_{l, h} + Q_{l, w}Q_{i, h})(w, \rho) \, dw .
		\end{equation*}
		If~$[a, b']$ contains neither jump, the right-hand side vanishes. Then
		$C_{il}$ is constant on each of the three intervals determined
		by~$s_{i}$ and~$s_{l}$. Decay at~infinity yields
		zero on both unbounded intervals. To compute the value
		on~$(s_{i}, s_{l})$,
		choose~$a < s_{i} < b' < s_{l}$. Uniformly
		on~$[a, b']$ we have
		\begin{equation*}
			d_{p} \rho^{1 - p}Q_{l, h}(w, \rho)
			= 2d_{p} \kappa_{1, p} \frac{s_{l} - w}{((s_{l} - w)^{2} + \rho^{2})^{(1 + p)/2}}
			\longrightarrow \frac{2c_{1, p}}{p}(s_{l} - w)^{-p}.
		\end{equation*}
		Also $Q_{i, w}(\cdot, \rho) = 2P_{\rho}^{(1)}(\cdot -s_{i})$ converges
		weakly as a~measure to~$2\delta_{s_{i}}$. For the other product we need
		an estimate only on the fixed interval~$(a, b')$. Choose
		$C_{0} > 1 + \lvert a - s_{i} \rvert + \lvert b' - s_{i} \rvert$.
		Since~$s_{l} > b'$, we have
		\begin{align*}
			\lVert Q_{l, w}(\cdot, \rho) \rVert_{L^{\infty}(a, b')} &\leq C \rho^{p},\\
			\int_{a}^{b'} \lvert Q_{i, h}(w, \rho) \rvert \, dw
			&\leq 4 \kappa_{1, p} \int_{0}^{C_{0}/\rho}
			\frac{z \, dz}{(1 + z^{2})^{(1 + p)/2}}
			\leq C \left(1 + \int_{1}^{C_{0}/\rho} z^{-p} \, dz \right).
		\end{align*}
		Multiplying the last estimate by~$d_{p} \rho^{1 - p}$ and using the
		first~bound yields an error of~order~$\rho$
		for~$p > 1$ and of~order $\rho \log (C_{0}/\rho)$
		for~$p = 1$. Letting $\rho \downarrow 0$ yields
		$C_{il} = 4c_{1, p}(s_{l} - s_{i})^{-p}/p$
		on~$(s_{i}, s_{l})$. Summing over $i < l$
		yields~\eqref{eqn:8-2}.
	\end{proof}
	
	\begin{lemma}\label{lem:8-3}
		In the notation of~\textbf{\cref{def:6-1,prop:7-1}}, the rescaled functions are defined by
		\begin{equation*}
			\widetilde{u}_{j}(\xi, w) = u_{j}(R_{j} \xi, D_{j}w), \qquad
			P_{j}(\xi, w, h) = U_{j}(R_{j} \xi, D_{j} w, D_{j} h).
		\end{equation*}
		We use the signs $e_{i} = e_{1}(-1)^{i - 1}$
		in~\textbf{\cref{prop:7-1}}. With
		\begin{equation*}
			v(\xi, w) = -e_{1} + 2 \sum_{i = 1}^{m} e_{i} \mathbf{1}_{\{w > f_{i}(\xi)\}},
			\qquad P(\xi, w, h) = P_{h}^{(1)}*_{w}v(\xi, w),
		\end{equation*}
		we have
		\begin{equation*}
			\widetilde{u}_{j} \to v\ \textnormal{in }L^{1}_{\mathrm{loc}}(d \xi \, dw), \qquad
			D_{w, h}P_{j} \to D_{w, h}P\ \textnormal{in }L^{2}_{\mathrm{loc}}
			(\R^{d} \times \R \times (0, \infty)).
		\end{equation*}
		For~each~fixed $0 < \alpha < A < \infty$, the latter convergence holds
		with the weight~$h^{1 - p}$ on bounded sets with
		$\alpha \leq h \leq A$.
	\end{lemma}
	
	\begin{proof}
		We first prove the convergence of~$\widetilde{u}_{j}$.
		Let~$\Omega$ be a~bounded ball in~$\R^{d}$,
		$L > 0$ and~$I\Subset(-1, 1)$ a~compact interval
		of positive length. Since~$D_{j}/R_{j} \to 0$, for~all sufficiently
		large~$j$ we have~$\lvert D_{j}w \rvert < R_{j}$
		whenever~$\lvert w \rvert < L$. If the list at
		$(\xi, c) \in \Omega \times I$ is complete, then
		by~\textbf{\cref{prop:7-1}}, for almost~every such $w$ we have
		\begin{equation*}
			\operatorname{sgn}(\widetilde{u}_{j}(\xi, w) - c)
			= -e_{1} + 2 \sum_{k = 1}^{m} e_{k}
			\mathbf{1}_{\{w > t_{j, k}(R_{j} \xi, c)/D_{j}\}} .
		\end{equation*}
		The identity
		$\int_{-L}^{L} \lvert \mathbf{1}_{\{w > a\}} - \mathbf{1}_{\{w > b\}} \rvert \, dw = \lvert T_{L}(a) - T_{L}(b) \rvert$
		and convergence of the truncated heights in the full list show that the integral of the
		absolute difference between this sign and~$v$ over the complete lists
		and~$\lvert w \rvert < L$ tends to~zero. Since the signs alternate,
		$\lvert v \rvert = 1$ almost~everywhere even if some heights coincide.
		The integral over the incomplete lists is at~most $4L$ times the
		measure of the corresponding pairs $(\xi, c)$. This measure tends
		to~zero by~\textbf{\cref{lem:6-3}}.
		
		For~$c \notin I$ the integral is bounded by
		$4L \lvert \Omega \rvert(2 - \lvert I \rvert)$. Letting the compact
		intervals $I$ increase to~$(-1, 1)$, we obtain
		\begin{equation*}
			\int_{\Omega \times (-L, L)} \lvert \widetilde{u}_{j} - v \rvert \, d \xi \, dw
			\leq \frac{1}{2} \int_{\Omega \times (-L, L) \times (-1, 1)}
			\lvert \operatorname{sgn}(\widetilde{u}_{j} - c) - v \rvert \, d \xi \, dw \, dc
			\longrightarrow 0 ,
		\end{equation*}
		where we used
		$\frac{1}{2} \int_{-1}^{1} \operatorname{sgn}(s - c) \, dc = s$
		for~$\lvert s \rvert \leq 1$.
		
		We turn to the convergence of the derivatives of~$P_{j}$. Let
		$Z = (z, r) \in \R^{d} \times \R$, $n = d + 1$
		and~$a_{j} = D_{j}/R_{j}$. A~change of variables in the Poisson formula
		yields
		\begin{equation*}
			P_{j}(\xi, w, h) = \int_{\R^{n}}P_{h}^{(n)}(z, r)
			\widetilde{u}_{j}(\xi - a_{j}z, w - r) \, dz \, dr .
		\end{equation*}
		To compute $\partial_{w}P_{j}$, we use~$w - r$ as
		the integration variable and differentiate the kernel with respect
		to~$r$ for fixed~$z$. To compute
		$\partial_{h}P_{j}$, we differentiate the kernel with respect
		to~$h$. For $\alpha \leq h \leq A$, both
		derivatives are bounded by
		$C_{\alpha, A}(1 + \lvert Z \rvert)^{-n - p}$.
		For~each~fixed~$Z$ and each bounded box $B$
		in~$(\xi, w)$, we have
		\begin{align*}
			&\lVert \widetilde{u}_{j}(\xi - a_{j}z, w - r) - v(\xi, w - r) \rVert_{L^{1}(B)}\\
			& \qquad \leq \lVert \widetilde{u}_{j} - v \rVert_{L^{1}(B_{Z})}
			+\lVert v(\xi - a_{j}z, w - r) - v(\xi, w - r) \rVert_{L^{1}(B)}
			\longrightarrow 0 ,
		\end{align*}
		where~$B_{Z}$ contains the translated boxes for
		large~$j$. By the continuity of translations in
		$L^{1}_{\mathrm{loc}}$, the second~term tends to~zero. Since
		$\lvert \widetilde{u}_{j} \rvert, \lvert v \rvert \leq 1$, we can apply
		the dominated convergence theorem in~$Z$ and~$h$.
		Integrating in~$z$ as~in~\eqref{eqn:2-5}, we obtain the one-dimensional
		Poisson~kernel. This proves the local $L^{1}$ convergence of both
		derivatives. Since the derivatives and~$h^{1 - p}$ are uniformly
		bounded for $\alpha \leq h \leq A$, we also obtain the stated
		$L^{2}$ convergence.
	\end{proof}
	
	\subsection{The equations for the heights}\label{subsec:8-2}
	
	To derive the equations for~$f_{1}, \ldots, f_{m}$, we first obtain the
	equation for the partial sum $f_{1} + \cdots+f_{i}$.
	When~$\lambda > 0$, subtraction of the equations for consecutive
	partial sums yields the equation for~each~$f_{i}$.
	When~$\lambda = 0$, we must also treat the points where some heights
	coincide. We then rule out this case using the covariance matrix.
	
	\begin{proposition}\label{prop:8-1}
		Under the assumptions of~\textbf{\cref{def:6-1}},
		let~$f_{1}, \ldots, f_{m}$ be the functions obtained
		in~\textbf{\cref{prop:7-1}}. If~$\lambda > 0$, then all adjacent gaps
		$g_{i} = f_{i + 1} - f_{i}$ are positive almost~everywhere and
		$g_{i}^{-p - 1} \in L^{1}_{\mathrm{loc}}$. Moreover, almost~everywhere
		and in the sense of distributions, we have
		\begin{equation*}
			\Delta f_{k} = C_{\lambda} \sum_{l \ne k}(-1)^{k + l} \operatorname{sgn}(l - k) \lvert f_{l} - f_{k} \rvert^{-p},
			\quad C_{\lambda} = \frac{4c_{1, p} \lambda}{p \sigma_{p}},
		\end{equation*}
		and, for~every real $\phi \in C_{c}^{\infty}(\R^{d})$,
		\begin{equation*}
			\int V \phi^{2} \leq \int \lvert D \phi \rvert^{2},
			\qquad V = \frac{16c_{1, p} \lambda}{m \sigma_{p}} \sum_{i = 1}^{m - 1}g_{i}^{-p - 1}.
		\end{equation*}
		If~$\lambda = 0$, every~$f_{k}$ is harmonic and
		all gaps are constant. The vector~$b = -Df_{1} = -Df_{k}$ is constant.
		In~this~case, taking $\vartheta_{j} \equiv 1$ in~\eqref{eqn:8-3}, the
		limits of the mixed and transverse covariance densities are
		\begin{equation*}
			B = m \sigma_{p} b, \qquad G = m \sigma_{p} b \otimes b.
		\end{equation*}
		The choice of the last~coordinate axis also yields
		\begin{equation*}
			\int_{B_{1}} B \, d \xi = 0, \qquad \int_{B_{1}} \operatorname{tr}G \, d \xi = 1 .
		\end{equation*}
		The first~identity forces $b = 0$, in contradiction with the second.
	\end{proposition}
	
	\begin{proof}
		We begin by choosing test~functions for the partial sums. We use the coordinates
		of~\textbf{\cref{def:6-1}} and suppress the index~$j$ when there is no
		ambiguity. Define~$V = D_{x}U$, $H = \partial_{t} U$
		and $d \mu = d_{p}y^{1 - p} \, dx \, dt \, dy$. Denote the original
		variable by~$x$ and the rescaled variable
		by~$\xi = x/R$.
		
		For~each horizontal strip we keep the rescaled height~$r$ and
		width~$\delta > 0$ fixed as~$j \to \infty$.
		A~countable family of strips suffices. Indeed, whenever
		$f_{i}(\xi) < f_{i + 1}(\xi)$, we can take~$r$
		rational and~$\delta$ small~enough that the strip lies strictly between
		the two heights. Where the heights coincide, we use their weak second derivatives.
		
		We write~$R = R_{j}$, $D = D_{j}$,
		$a = D/R$, $S = a^{2}R^{d}$,
		$F = S/D$ and~$Z = (V, aH)$. The two ratios used
		below are
		\begin{equation*}
			\frac{R^{d - 1}a}{F} = 1, \qquad
			\frac{R^{d}D^{-p}}{F} = \frac{R^{2}}{D^{p + 1}} = \lambda_{j} .
		\end{equation*}
		We use~\eqref{eqn:6-1} and the bound
		$\int \lvert Z \rvert^{2} \, d \mu \leq CS$ on every fixed enlargement.
		
		Choose smooth cutoffs $0 \leq \rho, \gamma \leq 1$
		with~$\rho = 1$ on~$[-3, 3]$, supported
		in~$(-4, 4)$, and~$\gamma = 1$
		on~$[-1/2, 1/2]$, supported in~$(-1, 1)$. Write
		$\rho_{R}(t) = \rho(t/R)$ and
		$\gamma_{R_{j}}(t) = \gamma(t/R)$. We integrate over
		all~$y > 0$. By~\textbf{\cref{prop:5-1}}, all the roots with phase in
		a~fixed compact subinterval of~$(-1, 1)$ in the enlarged box
		satisfy~$\lvert t \rvert = o(R)$. Consequently, both cutoffs are equal
		to~one in any fixed neighborhood of these roots for~all sufficiently
		large~$j$.
		
		We now choose a~cutoff which separates the first $i$ roots from the
		remaining ones. The partial sums are defined by~$\Phi_{0} = 0$ and
		$\Phi_{i} = \sum_{l = 1}^{i} f_{l}$
		for~$1 \leq i \leq m$. Fix~$i$. We choose balls
		$\Omega\Subset\Omega'$ and a~box which, after rescaling
		by~$R_{j}$, contains a~fixed neighborhood of
		$\Omega' \times [-4, 4]$. For fixed~$r \in \R$
		and~$0 < \delta < 1$, we apply~\textbf{\cref{lem:8-1}} at the chosen
		phase. The cutoffs $\beta_{j} \to \beta$
		in~$H^{1}(\Omega')$ have common compact~support
		in~$\Omega'$. We extend them by~zero and apply~\textbf{\cref{prop:7-5}}
		with $\theta_{j} = \beta_{j}$ and
		$E_{j} = \{\beta_{j} = 0\}$.
		
		By~\textbf{\cref{lem:7-1}}, each selected source outside the excluded bases lies within
		normal distance~$C_{I}$ of a~selected root.
		For~$i < m$ its distance from the strip
		$\mathcal{C}_{j, i}$ is therefore at~least
		$\delta D_{j}$. Its distance from the collars
		$R_{j}/2 \leq \lvert t \rvert \leq R_{j}$ is at~least
		$R_{j}/4$ for large~$j$ by the uniform
		confinement $\lvert T_{j, k} \rvert = o(R_{j})$. Restricting
		to~$x \in R_{j}\Omega'$, the volumes of the strip and the two outer
		regions are bounded by~$C R_{j}^{d}D_{j}$
		and~$C R_{j}^{d + 1}$, respectively. Applying~\textbf{\cref{prop:7-5}}
		with~$\ell_{j} = D_{j}$, we obtain
		\begin{equation*}
			\int_{\mathcal{C}_{j, i}} \beta_{j}(x/R)^{2}
			\left[W(u) + \int_{0}^{\infty} d_{p}y^{1 - p} \lvert DU \rvert^{2} \, dy \right] \, dX
			\leq C_{\delta} R^{d}D^{1 - p} + o(S) = C_{\delta} \lambda_{j} S + o(S).
		\end{equation*}
		On $R_{j}/2 \leq \lvert t \rvert \leq R_{j}$, we
		take~$\ell_{j} = R_{j}$. By~\eqref{eqn:5-6}, the corresponding bound is
		$O(R^{d + 1 - p}) + o(S) = o(S)$. Consequently, after division
		by~$F$, a~derivative of size $O(1/R)$ in this
		region contributes at~most $o(S)/(RF) = o(D/R)$. We also need a~better
		estimate for the horizontal energy in the strip. At each selected base,
		$\lvert t - S_{k} \rvert \geq c \delta D$ on the strip for~every center
		$S_{k}$, since~$\lvert S_{k} - T_{k} \rvert$ is
		bounded. By~\textbf{\cref{prop:7-4}} with~$H_{*} = Q_{t}$ and
		$\lvert \sum_{k = 1}^{m} v_{k} \rvert^{2} \leq m \sum_{k} \lvert v_{k} \rvert^{2}$,
		we obtain
		\begin{equation*}
			\frac{1}{S} \int_{\mathcal{C}_{j, i} \times (0, \infty)}
			\beta_{j}(x/R)^{2} \lvert V \rvert^{2} \, d \mu
			\leq o(1) + 2m \sum_{k} \lVert Df_{k} \rVert_{L^{2}(\Omega')}^{2}
			\int_{\lvert t \rvert > c \delta D} \int_{0}^{\infty}
			H_{*}^{2} \, d_{p} y^{1 - p} \, dy \, dt = o(1).
		\end{equation*}
		Here~$\Omega'$ is a~fixed enlarged base. The last~integral is a~tail of
		the finite layer energy $\sigma_{p}$.
		
		To compute the limits of products of derivatives, we use the cutoff
		\begin{equation*}
			\vartheta_{j}(t) = \gamma_{R_{j}}(t)^{2}(1 - K_{j, i}(t))
		\end{equation*}
		from~\textbf{\cref{lem:8-1}}, with~$K_{j, m} = 0$.
		Since~$\rho_{R_{j}} = 1$ on its support, we have
		$\rho_{R_{j}}\vartheta_{j} = \vartheta_{j}$. Moreover,
		\begin{equation*}
			\lvert \partial_{t}\vartheta_{j} \rvert \leq C_{\delta}/D_{j} + C/R_{j}, \qquad
			D_{x}\vartheta_{j} = 0 .
		\end{equation*}
		In the computation of these limits we also allow
		$\vartheta_{j} \equiv 1$. On every bounded subset
		of~$\R^{d}$, we have
		$S_{j, k}(R_{j} \xi)/D_{j} \to f_{k}$ in~measure
		by~\textbf{\cref{prop:7-1,prop:7-2}}, since
		$\lvert S_{j, k} - T_{j, k} \rvert \leq \sup_{c \in I_{*}} \lvert q^{-1}(c) \rvert$
		on~$O_{j}$ and the complement has vanishing measure. Use arbitrary
		measurable centers and signs off $O_{j}$.
		Since~$\gamma_{R_{j}} = 1$ on the selected rectangles of each~fixed
		size for large~$j$,
		\begin{equation*}
			\vartheta_{j}(S_{j, k}(R_{j} \xi)) \longrightarrow
			\vartheta_{*, k} = 1 - K_{i}(f_{k}) \quad \textnormal{in measure}.
		\end{equation*}
		If $\vartheta_{j} \equiv 1$, we take
		$\vartheta_{*, k} = 1$.
		
		Write $d \mu_{t, y} = d_{p}y^{1 - p} \, dt \, dy$ and evaluate the
		fields at~$(R_{j} \xi, t, y)$. Using the signs of the selected roots,
		define
		\begin{equation*}
			h_{j, k} = \epsilon_{j, k}(\xi)H_{*}(t - S_{j, k}(R_{j} \xi), y), \quad
			\mathsf{H}_{j} = \sum_{k} h_{j, k}, \qquad
			\mathsf{V}_{j} = -\sum_{k} Df_{k}(\xi)h_{j, k}.
		\end{equation*}
		By~\eqref{eqn:7-4}, in the norm of $L^{2}(\Omega \times \R \times (0, \infty),
		\rho_{R_{j}} \, d \xi \, d \mu_{t, y})$ we have
		\begin{equation*}
			\lVert H_{j} - \mathsf{H}_{j} \rVert_{2} + \lVert a_{j}^{-1}V_{j} - \mathsf{V}_{j} \rVert_{2} \longrightarrow 0 .
		\end{equation*}
		
		For the integrals of products of~two translated profiles, we claim that
		\begin{equation*}
			C^{\vartheta}_{j, lk}
			= \int \rho_{R_{j}}\vartheta_{j} h_{j, l}h_{j, k} \, d \mu_{t, y},
			\qquad \lvert C^{\vartheta}_{j, lk} \rvert \leq \sigma_{p},
		\end{equation*}
		\begin{equation*}
			C^{\vartheta}_{j, lk} \to
			\mathbf{1}_{\{l = k\}} \sigma_{p}\vartheta_{*, k}
			\quad \textnormal{in measure}.
		\end{equation*}
		By~\textbf{\cref{lem:2-11,prop:7-3}}, we have
		$\sigma_{L} \uparrow \sigma_{p}$. On~$O_{j}$, the
		error from restricting both factors to their respective rectangles is at~most
		$2 \sqrt{\sigma_{p}(\sigma_{p} - \sigma_{L})}$ by the Cauchy--Schwarz
		inequality. If~$l \ne k$, then the two rectangles are disjoint for~all
		sufficiently large~$j$, even if~$f_{l} = f_{k}$.
		If~$l = k$, then~$\rho_{R_{j}} = 1$ on the
		rectangle, $\epsilon_{j, k}^{2} = 1$, and the difference between
		$\vartheta_{j}$ and its value at the center is at~most
		$C_{\delta, L}(D_{j}^{-1} + R_{j}^{-1})$. Letting first
		$j \to \infty$ and then~$L \to \infty$, we obtain
		the claim.
		
		The bounds for~$n_{j}, e_{j}$ and the identity
		$\int h_{j, k}^{2} \, d \mu_{t, y} = \sigma_{p}$ yield uniform bounds on
		the norms of all four functions in the preceding $L^{2}$ estimate. By
		Cauchy--Schwarz, replacing both factors in the products below by their approximations
		introduces an error tending to~zero in~$L^{1}(\Omega)$. Since
		$\lvert C^\vartheta_{j, lk} \rvert \leq \sigma_{p}$, we may first
		truncate the integrable weights $\lvert Df_{k} \rvert$
		and~$\lvert Df_{l} \rvert \lvert Df_{k} \rvert$ and then let the
		truncation level tend to~infinity. This yields the following strong convergence in
		$L^{1}_{\mathrm{loc}}$.
		\begin{equation} \label{eqn:8-3}
			\begin{aligned}
				\mathcal{J}_{j}(\xi) &:= a_{j}^{-1} \int \rho_{R_{j}}\vartheta_{j} H_{j} V_{j} \, d \mu_{t, y}
				\longrightarrow -\sigma_{p} \sum_{k}\vartheta_{*, k} Df_{k},\\
				G_{j}(\xi) &:= a_{j}^{-2} \int \rho_{R_{j}} V_{j} \otimes V_{j} \, d \mu_{t, y}
				\longrightarrow \sigma_{p} \sum_{k} Df_{k} \otimes Df_{k} .
			\end{aligned}
		\end{equation}
		For the second limit we take $\vartheta_{j} \equiv 1$. The first limit
		belongs to $L^{2}_{\mathrm{loc}}$ since
		$Df_{k} \in L^{2}_{\mathrm{loc}}$ and
		$0 \leq \vartheta_{*, k} \leq 1$.
		
		To apply~\textbf{\cref{lem:5-6}}, we next prove that the divergences
		of~$\mathcal{J}_{j}$ are uniformly integrable. We return to
		$\vartheta_{j} = \gamma_{R_{j}}^{2}(1 - K_{j, i})$. Then
		$\rho_{R_{j}}\vartheta_{j} = \vartheta_{j}$ and
		$\lvert \vartheta_{j}' \rvert \leq C_{\delta} \rho_{R_{j}}/D_{j}$. The
		vector field~$\mathcal{J}_{j}$ is smooth for
		fixed~$j$. Indeed, differentiating the~trace
		at~$y \leq 1$ and the Poisson kernel at~$y > 1$
		yields
		$\lVert D_{X}^{\ell} U(\cdot, y) \rVert_{\infty} \leq C_{\ell} \min (1, y^{-\ell})$
		for~$\ell \geq 1$. The differentiated integrands have compact
		$t$-support and are bounded by a~multiple, depending
		on~$j$, of $y^{1 - p} \min (1, y^{-2})$.
		In~particular $\mathcal{J}_{j}$ belongs
		to~$L^{2}$ on each bounded base.
		
		Since $D_{x}H = \partial_{t} V$, we have
		\begin{equation*}
			\operatorname{div}_{x}(HV) = \partial_{t} \lvert V \rvert^{2} - \mathscr{W}, \qquad
			\mathscr{W} = V \cdot D_{x}H - H \operatorname{div}_{x}V .
		\end{equation*}
		Each summand of $a \mathscr{W} = \sum_{\alpha = 1}^{d}
		(V_{\alpha} \partial_{x_{\alpha}}(aH) - aH \partial_{x_{\alpha}}V_{\alpha})$ is
		a~component of $Z \wedge \partial_{x_{\alpha}}Z$. Hence
		\begin{equation*}
			a^{2} \lvert \mathscr{W} \rvert^{2} \leq d \sum_{\alpha = 1}^{d}
			\lvert Z \wedge \partial_{x_{\alpha}}Z \rvert^{2} \leq d \lvert Z \rvert^{2} \mathcal{A}_{Z} .
		\end{equation*}
		Integrating by parts in~$t$, we obtain
		\begin{equation*}
			\operatorname{div}_{\xi} \mathcal{J}_{j}
			= -\frac{R_{j}}{a_{j}} \int
			\bigl[\vartheta_{j}'\lvert V_{j} \rvert^{2} + \vartheta_{j} \mathscr{W}_{j}\bigr] \, d \mu_{t, y}.
		\end{equation*}
		The function~$\Gamma_{j}$ is defined by
		$\Gamma_{j}(\xi) = R_{j}^{2}a_{j}^{-2} \int \rho_{R_{j}} \mathcal{A}_{Z_{j}} \, d \mu_{t, y}$
		at~$x = R_{j} \xi$. By~\eqref{eqn:6-1},
		$\int_{\Omega}\Gamma_{j} \leq C R_{j}^{2 - d}a_{j}^{-2}S_{j}/R_{j}^{2} = C$.
		Also
		$\int \rho_{R} \lvert Z \rvert^{2} \, d \mu_{t, y} = a^{2}(e_{j} + n_{j})$.
		Using~$Ra/D = 1$ in the first~term and Cauchy--Schwarz in the second,
		we obtain
		\begin{equation*}
			\lvert \operatorname{div}_{\xi} \mathcal{J}_{j} \rvert
			\leq C_{\delta} e_{j} + \sqrt{d(e_{j} + n_{j})\Gamma_{j}}.
		\end{equation*}
		For~$E \subset \Omega$ the integral of the second~term over
		$E$ is bounded by
		$C(\int_{E}(e_{j} + n_{j}))^{1/2}$. Both~terms are therefore uniformly
		integrable by~\textbf{\cref{prop:7-3}}.
		
		We can now identify the term involving the gradient of the partial sum
		$\Phi_{i}$. For
		$\eta \in C_{c}^{\infty}(\Omega)$, define
		\begin{equation*}
			b_{j} = \eta \beta_{j}^{2}, \qquad b_{\infty} = \eta \beta^{2}, \qquad
			\varphi_{j}(x, t) = b_{j}(x/R_{j})\vartheta_{j}(t).
		\end{equation*}
		By the product rule and the argument in~\textbf{\cref{lem:8-1}},
		$b_{j} \to b_{\infty}$ in~$H^{1}$. Moreover, the
		functions $b_{j}$ are uniformly bounded and supported in
		$\operatorname{supp} \eta$. On~$\{\beta > 0\}$,
		for~$i < m$ we have~$f_{i} < r - 2 \delta$ and
		$f_{i + 1} > r + 2 \delta$. Then
		\begin{equation*}
			\vartheta_{*, k} = \mathbf{1}_{\{k \leq i\}} \qquad \textnormal{on }\{\beta > 0\}.
		\end{equation*}
		For~$i = m$ this holds everywhere. Also
		$Db_{\infty} = 0$ almost~everywhere
		on~$\{\beta = 0\}$ by Sobolev locality. Since
		$D_{x}\vartheta_{j} = 0$,
		$F_{j}R_{j} = a_{j}R_{j}^{d}$ and
		$\rho_{R_{j}}\vartheta_{j} = \vartheta_{j}$, we have
		\begin{align*}
			F_{j}^{-1} \int H_{j} V_{j} \cdot D_{x}\varphi_{j} \, d \mu
			&= \int \mathcal{J}_{j} \cdot Db_{j} \, d \xi\\
			&\longrightarrow -\sigma_{p} \int \sum_{k}\vartheta_{*, k} Df_{k} \cdot Db_{\infty}
			= -\sigma_{p} \int D \Phi_{i} \cdot Db_{\infty} .
		\end{align*}
		Indeed, by~\eqref{eqn:8-3}, the sequence $\mathcal{J}_{j}$ converges
		in~$L^{1}$ to a~limit in~$L^{2}$. The uniform
		integrability of the divergences allows us to apply~\textbf{\cref{lem:5-6}} to the
		test~functions $b_{j}$.
		
		It remains to compute the contribution from the strip between the two~layers. We
		apply~\eqref{eqn:2-25} to $Y(X) = \varphi_{j}(x, t)e_{t}$. Since
		$b_{j} \in H^{1}_{c}(\Omega)$ and the cutoff is smooth with bounded
		derivatives for fixed~$j$, $Y$ is a~compactly
		supported $H^{1}$ vector field. We only need
		the~$t$-row of the tensor. By its definition, we have
		\begin{align*}
			(eI_{n} - M)_{t x_{\alpha}}
			&= -d_{p} \int_{0}^{\infty} y^{1 - p}H_{j}(V_{j})_{\alpha} \, dy,\\
			(eI_{n} - M)_{tt}
			&= W(u_{j}) + \frac{d_{p}}{2} \int_{0}^{\infty} y^{1 - p}
			\bigl(\lvert V_{j} \rvert^{2} + U_{j, y}^{2} - H_{j}^{2} \bigr) \, dy .
		\end{align*}
		Consequently
		\begin{equation} \label{eqn:8-4}
			\begin{aligned}
				\int H_{j}V_{j} \cdot D_{x}\varphi_{j} \, d \mu
				&= \int W(u_{j})\varphi_{j, t} \, dX\\
				& \quad +\frac{1}{2} \int
				(\lvert V_{j} \rvert^{2} + U_{j, y}^{2} - H_{j}^{2})\varphi_{j, t} \, d \mu .
			\end{aligned}
		\end{equation}
		By the estimate on the region $R/2 \leq \lvert t \rvert \leq R$, the term
		containing $\gamma_{R_{j}}'$ is~$o(F)$.
		If~$i = m$, there is no~other term. If~$i < m$
		and~$\lambda = 0$, then after division by~$F$ the
		absolute value of the contribution from the strip is bounded by
		\begin{equation*}
			\frac{C_{\eta, \delta}}{DF}
			\left(\lambda_{j} S + o(S) \right) = o(1)
		\end{equation*}
		by the estimate on the strip and~$DF = S$. Here we do not need
		a~positive lower~bound for~$f_{i + 1} - f_{i}$.
		For~$i < m$ and~$\lambda > 0$, the derivative on
		the strip is
		\begin{equation*}
			\varphi_{j, t} = -D^{-1} b_{j}(x/R)L_{i}(t/D),
			\qquad L_{i}(w) = K_{i}'(w) = \delta^{-1} \zeta'((w - r)/\delta).
		\end{equation*}
		Indeed $\gamma_{R_{j}} = 1$ on the strip for
		large~$j$ since
		$(\lvert r \rvert + \delta)D_{j} = o(R_{j})$. We
		have~$L_{i} \geq 0$,
		$\int_{\R} L_{i}(w) \, dw = 1$, and~$L_{i}$ is
		supported in $[r - \delta/2, r + \delta/2]$.
		Take~$\ell_{j} = D_{j}$ in~\eqref{eqn:7-5}. After division
		by~$F$, the~trace contribution has absolute value bounded by
		\begin{equation*}
			C_{\delta} \frac{R^{d}D^{1 - 2p} + o(S)}{DF}
			\leq C_{\delta} \lambda_{j}D^{-p} + o(1) \longrightarrow 0 .
		\end{equation*}
		The horizontal energy estimate bounds the term involving
		$\lvert V_{j} \rvert^{2}$ by~$o(S)/(DF) = o(1)$.
		It remains to compute the limit of
		\begin{equation*}
			\frac{1}{2DF} \int b_{j}(x/R)L_{i}(t/D)
			(H_{j}^{2} - U_{j, y}^{2}) \, d \mu .
		\end{equation*}
		The coefficient of~$H_{j}^{2}$ is positive since the cutoff for the
		first $i$ layers is decreasing.
		
		We make the change of variables $x = R \xi, \ t = Dw, \ y = Dh$.
		With~$P_{j}, P$ as~in~\textbf{\cref{lem:8-3}}, we have
		$H_{j} = D^{-1}P_{j, w}$ and
		$U_{j, y} = D^{-1}P_{j, h}$. Then the coefficient is
		\begin{equation*}
			\frac{R^{d} D^{2} D^{1 - p}D^{-2}}{DF}
			= \frac{R^{d}D^{-p}}{F} = \lambda_{j}.
		\end{equation*}
		In~particular the integral is
		\begin{equation*}
			\lambda_{j} \frac{d_{p}}{2} \int b_{j}(\xi)L_{i}(w)
			(P_{j, w}^{2} - P_{j, h}^{2}) \, h^{1 - p} \, d \xi \, dw \, dh .
		\end{equation*}
		For~$0 < \alpha < 1 < A$, the contribution from
		$h \notin [\alpha, A]$ has absolute value at~most
		\begin{equation*}
			C_{\delta} \lambda_{j}(\alpha + D^{-1} + A^{-p}) + o(1)
		\end{equation*}
		by~\eqref{eqn:7-5}, since~$DF = S$.
		On~$[\alpha, A]$ both squares converge in~$L^{1}$
		on the fixed box, using
		$\lVert a^{2} - b^{2} \rVert_{1} \leq \lVert a - b \rVert_{2} \lVert a + b \rVert_{2}$
		and~\textbf{\cref{lem:8-3}}. Since~$b_{j}$ is uniformly bounded and
		converges in~measure to~$b_{\infty}$, we can pass to the limit in the
		products on this interval.
		
		For almost~every~$\xi$ with
		$b_{\infty}(\xi) \ne 0$, $f_{i} < r - 2 \delta$
		and $f_{i + 1} > r + 2 \delta$. The support
		of~$L_{i}$ lies in gap~$i$ at distance at~least
		$3 \delta/2$ from every jump. By~\textbf{\cref{lem:8-2}},
		\begin{equation*}
			\int_{0}^{\infty} h^{1 - p}(\lvert P_{w} \rvert^{2} + \lvert P_{h} \rvert^{2}) \, dh
			\leq C_{p} m \sum_{k} \lvert w - f_{k} \rvert^{-p} \leq C_{p, m} \delta^{-p}
			\qquad (w \in \operatorname{supp} L_{i}).
		\end{equation*}
		This integrable bound on the support of~$b_{\infty} L_{i}$ permits
		$\alpha \downarrow 0, \ A \uparrow \infty$ after
		$j \to \infty$. The stress~\eqref{eqn:8-2} is constant there
		in~$w$. Since~$\int L_{i} = 1$, its integral
		against $L_{i}$ equals
		\begin{equation*}
			\frac{4c_{1, p}}{p}
			\sum_{k \leq i < l}(-1)^{k + l}(f_{l} - f_{k})^{-p}.
		\end{equation*}
		Indeed
		$v = -e_{1} + \sum_{k} e_{k} + \sum_{k} e_{k} \operatorname{sgn}(w - f_{k})$
		away from its jumps. The constant has no effect and
		$e_{k} e_{l} = (-1)^{k + l}$. Only pairs crossing the strip enter.
		
		Combining the two limits, we obtain an equation for~each partial sum on the region where the
		corresponding gap is positive. The regions $E_{i}$ are defined by
		$E_{i} = \{f_{i} < f_{i + 1}\}$ for~$i < m$
		and~$E_{m} = \R^{d}$. On each region and its complement, the
		function~$P_{i}$ is defined by
		\begin{equation*}
			P_{i} = \sum_{k \leq i < l}(-1)^{k + l}(f_{l} - f_{k})^{-p} \quad \textnormal{on }E_{i},
			\qquad P_{i} = 0 \quad \textnormal{off }E_{i} .
		\end{equation*}
		The sum for~$i = m$ is empty. When~$i < m$, on
		$\{\beta > 0\} \cap \Omega$ every term crosses a~gap of width at~least
		$4 \delta$, so
		$\lvert P_{i} \rvert \leq m^{2}(4 \delta)^{-p}$ there. Substituting the
		two limits into~\eqref{eqn:8-4}, we obtain
		\begin{equation} \label{eqn:8-5}
			-\sigma_{p} \int D \Phi_{i} \cdot D(\eta \beta^{2})
			= \frac{4c_{1, p} \lambda}{p} \int \eta \beta^{2} P_{i} .
		\end{equation}
		For~$i = m$ only the outer collar occurred and its contribution
		vanished, so this identity holds in that case too.
		
		By~\textbf{\cref{prop:7-1}},
		$\Phi_{i} \in H^{1}_{\mathrm{loc}} \cap W^{2, 1}_{\mathrm{loc}}$.
		Applying~\eqref{eqn:5-9} to~$J = D \Phi_{i}$ and
		$\eta \beta^{2} \in H^{1}_{c}(\Omega) \cap L^{\infty}$ and
		using~\eqref{eqn:8-5}, we have
		\begin{equation*}
			\int_{\Omega} \eta \, \beta^{2}(\Delta \Phi_{i} - C_{\lambda} P_{i}) = 0,
			\qquad C_{\lambda} = \frac{4c_{1, p} \lambda}{p \sigma_{p}}.
		\end{equation*}
		Since both~terms are integrable and $\eta \in C_{c}^{\infty}(\Omega)$
		is arbitrary, we have $\Delta \Phi_{i} = C_{\lambda} P_{i}$
		almost~everywhere on $\{\beta > 0\} \cap \Omega$.
		
		We now take~$r \in \mathbb{Q}$
		and~$\delta = 1/N$, $N = 2, 3, \ldots$. If
		$f_{i}(\xi) < f_{i + 1}(\xi)$ and both are finite, then we can choose
		a~rational number~$r$ between them and then an integer
		$N$ sufficiently large so~that
		\begin{equation*}
			3/N < \min \{r - f_{i}(\xi), \, f_{i + 1}(\xi) - r\}.
		\end{equation*}
		For this choice $\beta(\xi) = 1$ in~$\Omega$. The
		union of the exceptional null sets for this countable collection of tests and a~countable
		exhaustion of the base is still null. We conclude that
		\begin{equation*}
			\Delta \Phi_{i} = C_{\lambda} P_{i} \quad \textnormal{a.e. on } E_{i}, \qquad 1 \leq i \leq m.
		\end{equation*}
		This argument requires neither openness of~$E_{i}$ nor a~uniform
		estimate as $\delta \downarrow 0$.
		
		If~$\lambda > 0$, \textbf{\cref{lem:7-2}} yields the stability
		inequality in the statement, positivity of the gaps almost~everywhere and
		$g_{i}^{-p - 1} \in L^{1}_{\mathrm{loc}}$. Then
		$(f_{l} - f_{k})^{-p} \leq g_{i}^{-p} \leq 1 + g_{i}^{-p - 1}$
		for~$k \leq i < l$, so the identities hold in distributions on the
		entire base. Subtracting the equation for~$\Phi_{i - 1}$ from that
		for~$\Phi_{i}$, we see that the terms
		with~$k < i < l$ cancel. Then we obtain
		\begin{equation*}
			\Delta f_{i} = C_{\lambda} \left[
			\sum_{l > i}(-1)^{i + l}(f_{l} - f_{i})^{-p}
			-\sum_{k < i}(-1)^{k + i}(f_{i} - f_{k})^{-p} \right].
		\end{equation*}
		This proves the assertion for~$\lambda > 0$.
		If~$\lambda = 0$, we have shown
		$\mathbf{1}_{E_{i}} \Delta \Phi_{i} = 0$ almost~everywhere
		for~every~$i$.
		
		We prove that~$f_{k}$ is harmonic in~$\R^{d}$
		even where heights coincide. Define
		$w = f_{i} - f_{k} \in W^{2, 1}_{\mathrm{loc}}$. By locality of weak
		derivatives, $Dw = 0$ almost~everywhere
		on~$\{w = 0\}$. Each~component of~$Dw$ belongs to
		$W^{1, 1}_{\mathrm{loc}}$, so its gradient vanishes almost~everywhere
		on its own zero~set and hence on~$\{w = 0\}$. Then
		$D^{2}f_{i} = D^{2}f_{k}$ almost~everywhere
		on~$\{f_{i} = f_{k}\}$. Since there are only finitely many pairs and
		partial sums, we may discard a~single null set. At any remaining point take a~maximal block
		$f_{a} = \cdots = f_{b}$ of equal heights. On either~side of the block
		there is a strictly positive gap unless the block reaches an end of the list.
		If $a>1$, then $f_{a-1}<f_a$, so $\Delta\Phi_{a-1}=0$ on this block.
		If $a=1$, then $\Phi_{a-1}=\Phi_0=0$.
		Similarly, if $b<m$, then $f_b<f_{b+1}$ and $\Delta\Phi_b=0$.
		If $b=m$, then $\Delta\Phi_b=\Delta\Phi_m=0$ by the equation for the full sum.
		It follows that
		\begin{equation*}
			0 = \Delta \Phi_{b} - \Delta \Phi_{a - 1}
			= \sum_{k = a}^{b} \Delta f_{k} = (b - a + 1) \Delta f_{a} .
		\end{equation*}
		Since there are only finitely many blocks, $\Delta f_{k} = 0$
		almost~everywhere for~all~$k$. Since
		$f_{k} \in W^{2, 1}_{\mathrm{loc}}$, we have
		$\int f_{k} \Delta \varphi = 0$ for~every $\varphi \in
		C_{c}^{\infty}(\R^{d})$. By Weyl's lemma, each~$f_{k}$ has
		a~smooth harmonic representative. By continuity,
		$f_{1} \leq \cdots \leq f_{m}$ everywhere. In~particular,
		each~$f_{k + 1} - f_{k}$ is a~nonnegative harmonic function
		on~$\R^{d}$ and hence is constant.
		
		We next show that the common gradient of the~$f_{k}$ is constant. Let
		$B_{j}^{\mathrm{mix}}$ denote the vector
		field~$\mathcal{J}_{j}$ with
		$\vartheta_{j} \equiv 1$. By~\eqref{eqn:8-3}, even if two of the
		rescaled heights coincide, we have the strong convergence in
		$L^{1}_{\mathrm{loc}}$
		\begin{equation*}
			B_{j}^{\mathrm{mix}} \longrightarrow B = -\sigma_{p} \sum_{k} Df_{k}, \qquad
			G_{j} \longrightarrow G = \sigma_{p} \sum_{k} Df_{k} \otimes Df_{k} .
		\end{equation*}
		Since the differences $f_{k + 1} - f_{k}$ are constant, all the
		gradients agree. Writing $b = -Df_{1}$, we
		have~$B = m \sigma_{p} b$ and
		$G = m \sigma_{p} b \otimes b$. For~$L \geq 2$,
		the region $\{\lvert x \rvert < LR_{j}, \ \lvert t \rvert < 4R_{j}\}$
		lies in~$B_{3LR_{j}}$. Apply~\textbf{\cref{prop:5-2}}
		at~$3L$ in the~same frame to obtain
		\begin{equation*}
			m \sigma_{p} \int_{B_{L}} \lvert b \rvert^{2}
			= \int_{B_{L}} \operatorname{tr}G
			= \lim_{j} \int_{B_{L}} \operatorname{tr}G_{j}
			\leq CL^{d}(1 + \log L)^{2}.
		\end{equation*}
		For~each~fixed~$z$ and all sufficiently
		large~$L$, the interior derivative estimate for the harmonic
		vector~$b$, applied on $B_{L}(z) \subset B_{2L}$,
		yields
		\begin{equation*}
			\lvert Db(z) \rvert \leq CL^{-1 - d/2} \lVert b \rVert_{L^{2}(B_{L}(z))}
			\leq C \frac{1 + \log L}{L} \longrightarrow 0.
		\end{equation*}
		Hence $b$ is a~constant vector.
		
		Finally, we compute the covariance matrix on the ball~$B_{R_{j}}$ to
		obtain a contradiction. The chosen axis is an eigenvector, so in our coordinates
		\begin{equation*}
			\int_{B_{R_{j}} \times (0, \infty)}H_{j}V_{j} \, d \mu = 0, \qquad
			\int_{B_{R_{j}} \times (0, \infty)} \lvert V_{j} \rvert^{2} \, d \mu = E(R_{j}).
		\end{equation*}
		On each bounded subset of the base the columns $n_{j}, e_{j}$
		from~\textbf{\cref{prop:7-3}} are uniformly integrable. Their sum dominates the absolute
		normalized mixed and transverse column densities, since
		$a_{j}^{-1} \lvert H_{j}V_{j} \rvert \leq (H_{j}^{2} + a_{j}^{-2} \lvert V_{j} \rvert^{2})/2$.
		For~every fixed~$\eta > 0$ the complete normal and transverse integrals
		also satisfy
		\begin{equation} \label{eqn:8-6}
			R_{j}^{-d} \int_{\{\lvert x \rvert < CR_{j}, \ \lvert t \rvert > \eta R_{j}\}}
			\rho_{R_{j}}(t) \left(H_{j}^{2} + a_{j}^{-2} \lvert V_{j} \rvert^{2} \right) \, d \mu \longrightarrow 0.
		\end{equation}
		To prove~\eqref{eqn:8-6}, we use~\eqref{eqn:7-4}. Since
		$\max_{k} \lvert S_{j, k} \rvert/R_{j} \to 0$ uniformly
		on~$O_{j} \cap B_{C}$, for~all sufficiently
		large~$j$ we have
		$\lvert t - S_{j, k} \rvert \geq \eta R_{j}/2$
		whenever~$\lvert t \rvert > \eta R_{j}$. Consequently, the squared norm
		in~$(t, y)$ of each translated profile in this region is at~most
		$\int_{\lvert s \rvert > \eta R_{j}/2}H_{*}^{2}(s, y) \, d \mu_{s, y} \to 0$.
		We multiply this estimate by $m \sum_{k}(1 + \lvert Df_{k} \rvert^{2})$
		and integrate in~$\xi$. On
		$B_{C} \setminus O_{j}$ we use~$\sigma_{p}$ in
		place of the last~integral and apply the absolute continuity of the integral. This
		proves~\eqref{eqn:8-6}. By the Cauchy--Schwarz inequality, the~same conclusion holds for the
		mixed term.
		
		With~$x = R_{j} \xi$ the physical ball is
		\begin{equation*}
			\widehat{B}_{j} = \{(\xi, t):\lvert \xi \rvert^{2} + (t/R_{j})^{2} < 1\}.
		\end{equation*}
		On~$B_{1}^{d}$
		and~$\lvert t \rvert \leq \eta R_{j}$,
		$0 < \eta < 1$, the cap equals one and the indicators
		of~$\widehat{B}_{j}$ and~$B_{1}^{d}$ differ only
		for $\sqrt{1 - \eta^{2}} \leq \lvert \xi \rvert < 1$. The integral
		of~$e_{j} + n_{j}$ over this annulus tends to~zero uniformly
		in~$j$ as~$\eta \downarrow 0$.
		For~$\lvert t \rvert > \eta R_{j}$, \eqref{eqn:8-6} controls the
		difference at each~fixed~$\eta$. Letting first
		$j \to \infty$ and then~$\eta \downarrow 0$, we
		see that the limits on the ball and on the cylinder over $B_{1}^{d}$
		agree. By the strong $L^{1}$ convergence and the identities in our
		coordinates, we have
		\begin{equation*}
			\int_{B_{1}}B \, d \xi = 0, \qquad
			\int_{B_{1}} \operatorname{tr}G \, d \xi
			= \lim_{j} \frac{E(R_{j})}{S_{j}} = 1 .
		\end{equation*}
		Since~$b$ is constant, we now have
		\begin{equation*}
			0 = m \sigma_{p} \lvert B_{1} \rvert b, \qquad 1 = m \sigma_{p} \lvert B_{1} \rvert \lvert b \rvert^{2}.
		\end{equation*}
		The first equality yields~$b = 0$, contradicting the second.
	\end{proof}
	
	\subsection{An estimate for negative powers}\label{subsec:8-3}
	
	To complete the proof for~$1 < p < 2$, it remains to exclude
	$m \geq 2$. We prove the next two lemmas
	for~$1 \leq p < 2$ so~that they also apply to the half-Laplacian in
	\textbf{Section~\ref{sec:11}}. We seek an estimate for a~negative power
	of~$G = f_{m} - f_{1}$. Subtracting the equation
	for~$f_{1}$ from that for~$f_{m}$ yields
	$\Delta G \leq GV/p$, where~$V$ is the potential
	in the stability inequality. The choice of exponent below depends on the
	factor~$1/p$.
	
	\begin{lemma}\label{lem:8-4}
		Let~$1 \leq p < 2$, $q_{*} = p + 1$,
		$1 \leq d \leq 6$ and~$\kappa > 0$.
		Let~$O \subset \R^{d}$ be open. Suppose
		$G \in H^{1}_{\mathrm{loc}}(O)$ is positive almost~everywhere,
		$V \in L^{1}_{\mathrm{loc}}(O)$, and
		\begin{equation*}
			V \geq \kappa G^{-q_{*}}, \qquad
			\int_{O} V \phi^{2} \leq \int_{O} \lvert D \phi \rvert^{2} \quad (\phi \in C_{c}^{\infty}(O)).
		\end{equation*}
		Then $GV \in L^{1}_{\mathrm{loc}}(O)$. Assume in addition that
		$\Delta G \leq p^{-1}GV$ in distributions. Then for~any ball
		$B_{2R}(x)\Subset O$, we have
		\begin{equation*}
			\int_{B_{R}(x)} G^{-M} \leq C(d, p, \kappa) R^{d - 2M/q_{*}},
			\qquad M = 3q_{*} + \tfrac{1}{2}.
		\end{equation*}
		In~particular, no such pair $G, V$ exists
		when~$O = \R^{d}$.
	\end{lemma}
	
	\begin{proof}
		We first prove $GV \in L^{1}_{\mathrm{loc}}(O)$. Approximate any
		compactly supported $H^{1}$ function in~$O$ by
		smooth, compactly supported functions converging strongly in~$H^{1}$
		and almost~everywhere. Fatou's lemma extends the stability inequality to the given function.
		For~each~$K\Subset O$, choose
		$\chi \in C_{c}^{\infty}(O)$ with~$\chi = 1$
		on~$K$. Testing with~$\chi G$ yields
		\begin{equation*}
			\int_{K} VG \leq
			\left(\int_{K} V \right)^{1/2} \left(\int V(\chi G)^{2} \right)^{1/2}
			\leq \left(\int_{K} V \right)^{1/2} \lVert D(\chi G) \rVert_{2} < \infty .
		\end{equation*}
		
		For~$\epsilon > 0$, define~$u = G + \epsilon$ and
		choose~$b = q_{*} + 1/4 = p + 5/4$.
		Then~$M = q_{*} + 2b$ and
		\begin{equation*}
			2b + 1 - \frac{b^{2}}{p} = p + 1 - \frac{25}{16p} \geq \frac{7}{16},
			\qquad 2(1 - b/p) = -\frac{5}{2p}.
		\end{equation*}
		For real $\eta \in C_{c}^{\infty}(O)$, define
		\begin{align*}
			I &= \int_{O} V u^{-2b} \eta^{2}, &
			P &= \int_{O} u^{-2b - 2} \lvert DG \rvert^{2} \eta^{2},\\
			T &= \int_{O} u^{-2b - 1} \eta DG \cdot D \eta, &
			J &= \int_{O} u^{-2b} \lvert D \eta \rvert^{2}.
		\end{align*}
		Test the stability inequality with~$u^{-b} \eta$ and the differential
		inequality with~$u^{-2b - 1} \eta^{2}$. For the second test, note
		that~$u^{-2b - 1} \eta^{2}$ is a~bounded, nonnegative
		$H^{1}$ function with compact~support. Its mollifications with
		a~nonnegative kernel are uniformly bounded and converge in~$H^{1}$ and
		almost~everywhere. Since $GV \in L^{1}_{\mathrm{loc}}(O)$, we may pass
		to the limit by Cauchy--Schwarz on the left and dominated convergence on the right.
		
		By the chain rule and~$0 < G/u \leq 1$, we have
		\begin{equation*}
			(2b + 1)P - 2T = -\int DG \cdot D(u^{-2b - 1} \eta^{2}) \leq I/p, \qquad
			I \leq b^{2}P - 2bT + J.
		\end{equation*}
		Substituting the second inequality into the first and using
		$\lvert T \rvert \leq \sqrt{PJ}$, we obtain
		\begin{equation*}
			\frac{7}{16}P \leq -\frac{5}{2p}T + \frac{J}{p}
			\leq \frac{5}{2} \sqrt{PJ} + J
			\leq \frac{7}{32}P + \left(\frac{50}{7} + 1 \right)J .
		\end{equation*}
		Then~$P \leq C J$ and
		$I \leq (b \sqrt{P} + \sqrt{J})^{2} \leq C_{p} J$.
		
		Choose a~smooth function~$0 \leq \zeta \leq 1$ supported
		in~$B_{2R}(x)$, equal to~one on~$B_{R}(x)$ and
		satisfying $\lvert D \zeta \rvert \leq C/R$.
		Define~$\eta = \zeta^{k}$, $k = 4 > M/q_{*}$,
		$\alpha = 2b/M$ and
		$X = \int_{O} u^{-M} \zeta^{2k}$. Since
		$2k - 2 - 2k \alpha = 2kq_{*}/M - 2 > 0$, H\"older's inequality yields
		\begin{equation*}
			\kappa X \leq I \leq C J
			\leq C R^{-2} \int_{B_{2R}(x)}(u^{-M} \zeta^{2k})^{\alpha}
			\leq C R^{-2}X^{\alpha} R^{d(1 - \alpha)}.
		\end{equation*}
		Here~$X$ is finite for fixed~$\epsilon$, and the
		first~inequality uses $V \geq \kappa G^{-q_{*}} \geq \kappa u^{-q_{*}}$.
		Since~$1 - \alpha = q_{*}/M$, we may divide
		by~$X^{\alpha}$ and raise both~sides to the
		power~$M/q_{*}$ to obtain
		\begin{equation*}
			\int_{B_{R}(x)}u^{-M} \leq X \leq C R^{d - 2M/q_{*}}.
		\end{equation*}
		Letting $\epsilon \downarrow 0$ yields the desired estimate by monotone
		convergence. Since~$d \leq 6$, we have
		\begin{equation*}
			d - \frac{2M}{q_{*}} \leq 6 - \frac{2(3q_{*} + 1/2)}{q_{*}} = -\frac{1}{q_{*}} < 0.
		\end{equation*}
		If~$O = \R^{d}$, letting $R \to \infty$ yields
		$\int_{B_{1}}G^{-M} = 0$, contradicting
		$0 < G < \infty$ almost~everywhere.
	\end{proof}
	
	\begin{lemma}\label{lem:8-5}
		Let~$d \in \{3, 4, 5, 6\}$ and~$1 \leq p < 2$. Fix
		an integer $m \geq 2$ and a~constant~$C > 0$.
		There is no finite ordered family $f_{1} \leq \cdots \leq f_{m}$ in
		$H^{1}_{\mathrm{loc}} \cap
		W^{2, 1}_{\mathrm{loc}}(\R^{d})$ with adjacent gaps
		$g_{i} = f_{i + 1} - f_{i}$ positive almost~everywhere and
		$g_{i}^{-p - 1} \in L^{1}_{\mathrm{loc}}$ that satisfies
		\begin{equation*}
			\Delta f_{k} = C \sum_{l \ne k}(-1)^{k + l} \operatorname{sgn}(l - k) \lvert f_{l} - f_{k} \rvert^{-p},
			\qquad
			\int V \phi^{2} \leq \int \lvert D \phi \rvert^{2},
			\quad V = \frac{4pC}{m} \sum_{i = 1}^{m - 1}g_{i}^{-p - 1},
		\end{equation*}
		where the equations hold almost~everywhere for~$k = 1, \ldots, m$, and
		stability is required for~every real $\phi \in C_{c}^{\infty}(\R^{d})$.
	\end{lemma}
	
	\begin{proof}
		Suppose such a~family exists and define
		$G = f_{m} - f_{1} = \sum_{i = 1}^{m - 1}g_{i}$.
		Then~$G$ is positive and finite almost~everywhere and belongs to
		$H^{1}_{\mathrm{loc}} \cap
		W^{2, 1}_{\mathrm{loc}}$. We verify the assumptions of~\textbf{\cref{lem:8-4}}.
		Numbering the layers from each end, we define two sequences by
		\begin{equation*}
			A_{r} = (f_{r + 1} - f_{1})^{-p}, \qquad
			B_{r} = (f_{m} - f_{m - r})^{-p} \qquad (1 \leq r \leq m - 1).
		\end{equation*}
		Taking~$k = 1$ and~$k = m$ in the equations for
		the heights, we obtain
		\begin{equation*}
			-C^{-1} \Delta f_{1} = \sum_{r = 1}^{m - 1}(-1)^{r - 1}A_{r},
			\qquad
			C^{-1} \Delta f_{m} = \sum_{r = 1}^{m - 1}(-1)^{r - 1}B_{r}.
		\end{equation*}
		Positivity of the adjacent gaps implies that both sequences are positive and strictly
		decreasing almost~everywhere. For~any decreasing positive sequence
		$a_{1}, \ldots, a_{N}$, we have
		$0 \leq \sum_{r = 1}^{N}(-1)^{r - 1}a_{r} \leq a_{1}$. Grouping
		$a_{1} - a_{2}, a_{3} - a_{4}, \ldots$ yields the first~inequality, and
		grouping $a_{2} - a_{3}, a_{4} - a_{5}, \ldots$ yields the second. This
		applies to both sums for either parity of~$m$.
		
		In~particular, for~all~$m \geq 2$,
		\begin{equation*}
			0 \leq \Delta G \leq C(g_{1}^{-p} + g_{m - 1}^{-p})
			\leq 2C \sum_{i = 1}^{m - 1}g_{i}^{-p}.
		\end{equation*}
		When~$m = 2$, the two endpoint terms coincide and are counted twice.
		Writing $n = m - 1$, we also have
		\begin{align*}
			G \sum_{i = 1}^{n} g_{i}^{-p - 1} - n \sum_{i = 1}^{n} g_{i}^{-p}
			&= \sum_{i, j}(g_{j} - g_{i})g_{i}^{-p - 1}\\
			&= \sum_{i < j}(g_{j} - g_{i})(g_{i}^{-p - 1} - g_{j}^{-p - 1}) \geq 0 ,
		\end{align*}
		since~$t^{-p - 1}$ is decreasing. Then almost~everywhere
		\begin{equation*}
			\Delta G \leq \frac{2C}{m - 1}G \sum_{i} g_{i}^{-p - 1}
			= \frac{m}{2(m - 1)} \frac{GV}{p} \leq \frac{GV}{p}.
		\end{equation*}
		For~$m = 2$ the estimate at the two~endpoints is an equality, namely
		$\Delta G = 2CG^{-p} = GV/p$. Moreover,
		$0 < g_{i} \leq G$ almost~everywhere, so
		\begin{equation*}
			V \geq \kappa G^{-p - 1}, \qquad
			\kappa = \frac{4pC(m - 1)}{m} > 0.
		\end{equation*}
		Since $g_{i}^{-p - 1} \in L^{1}_{\mathrm{loc}}$, we have
		$V \in L^{1}_{\mathrm{loc}}$. Stability and the first~part
		of~\textbf{\cref{lem:8-4}} yield $GV \in L^{1}_{\mathrm{loc}}$. As
		$G \in
		W^{2, 1}_{\mathrm{loc}}$, the inequality $\Delta G \leq GV/p$
		holds also in distributions. The~same lemma with~$O = \R^{d}$ now
		yields a contradiction.
	\end{proof}
	
	\subsection{Classification for \texorpdfstring{$1<p<2$}{1 < p < 2}}\label{subsec:8-4}
	\begin{proof}[Proof of~\textbf{\cref{thm:1-2}} for $1/2<s<1$]
		Define~$u = v$, $d = 6$
		and~$p = 2s$. If~$u$ is constant,
		\textbf{\cref{lem:2-3}} yields~$u = 1$
		or~$u = -1$. Assume henceforth that~$u$ is
		nonconstant. By~\eqref{eqn:1-4} and~\textbf{\cref{prop:4-2,cor:4-1}},
		the multiplicity~$m$ is a~positive integer
		and~$E(r) = o(r^{d})$. In view of~\textbf{\cref{prop:4-3}} it remains
		to prove~$m = 1$.
		
		Suppose~$m \geq 2$. Choose~$R_{j}$
		as~in~\textbf{\cref{lem:5-1}} with $S(r) = E(r) + r^{d - 1}$. At
		each~radius, choose the last~coordinate direction to be a~unit eigenvector for the largest
		eigenvalue of the covariance matrix. The bounds on the number of roots and their first moment
		in~\textbf{\cref{prop:5-1}} allow us to apply~\textbf{\cref{prop:5-2}}. In~particular, with
		$D_{j}^{2} = R_{j}^{2 - d}S(R_{j})$ we obtain
		\begin{equation*}
			0 < \lambda_{j} = \frac{R_{j}^{2}}{D_{j}^{p + 1}} \leq C, \qquad
			\frac{E(R_{j})}{S(R_{j})} \longrightarrow 1 .
		\end{equation*}
		Pass to a~subsequence such~that $\lambda_{j} \to \lambda$. The
		hypotheses of~\textbf{\cref{def:6-1}} are now satisfied. For~each~$j$
		the coordinates remain fixed on all larger balls.
		
		We now apply~\textbf{\cref{prop:7-1,prop:8-1}}. If~$\lambda = 0$, the
		two covariance identities contradict each other. If~$\lambda > 0$, then
		the ordered heights belong to
		$H^{1}_{\mathrm{loc}} \cap W^{2, 1}_{\mathrm{loc}}$. Their adjacent
		gaps are positive almost~everywhere with
		$g_{i}^{-p - 1} \in L^{1}_{\mathrm{loc}}$. The coefficient in the force
		equation and the stability potential are
		\begin{equation*}
			C_{\lambda} = \frac{4c_{1, p} \lambda}{p \sigma_{p}} > 0, \qquad
			V = \frac{4p C_{\lambda}}{m} \sum_{i = 1}^{m - 1}g_{i}^{-p - 1}
		\end{equation*}
		by~\textbf{\cref{lem:2-11}} and the two limiting identities. Applying~\textbf{\cref{lem:8-5}}
		with~$C = C_{\lambda}$ rules out these heights. Then
		$m = 1$, and~\textbf{\cref{prop:4-3}} yields the conclusion.
	\end{proof}
	\section{The limiting hyperplane for the half-Laplacian}\label{sec:9}
	\subsection{Growth and the limit at infinity}\label{subsec:9-1}
	In~\textbf{Sections~\ref{sec:9}--\ref{sec:11}} we prove~\textbf{\cref{thm:1-2}}
	for~$s = 1/2$. Here~$p = 2s = 1$,
	$n = 7$ and~$d = 6$.
	Let~$u$ be a~bounded, nonconstant stable~solution
	in~$\R^{n}$. By~\textbf{\cref{lem:2-6}} there is
	a~point~$z \in \R^{n}$ with~$u(z) = 0$.
	
	Define~$h = \lvert Du \rvert$ and~$d \mu = h \, dX$,
	and define~$\nu = Du/h$ wherever~$h > 0$. At points
	where~$h = 0$, choose an arbitrary unit~vector
	for~$\nu$. The harmonic extension~$U$
	of~$u$ is given by
	\begin{equation*}
		U(X, y) = P_{y}*u(X), \qquad
		P_{y}(H) = c_{n, 1} \frac{y}{(\lvert H \rvert^{2} + y^{2})^{(n + 1)/2}}, \qquad
		c_{n, 1} = \frac{\Gamma((n + 1)/2)}{\pi^{(n + 1)/2}} .
	\end{equation*}
	By~\cite[Proposition~3.1]{FI}, with~$d_1=1$ and~$u\in C_b^2$ (by~\textbf{\cref{lem:2-3}}), we have
	$U_y(\cdot,0)=-Au=W'(u)$. We denote the gradients with respect
	to~$X$ and~$(X, y)$
	by~$D_{X}$ and~$D$, respectively.
	For~each~$z \in \R^{n}$, define
	\begin{align*}
		V_{z}(r) &= \mu(B_{r}(z)), & P_{z}(r) &= \int_{B_{r}(z)} W(u) \, dX,\\
		J_{z}(r) &= \frac{1}{2} \int_{B_{r}^{+}((z, 0))} \lvert DU \rvert^{2} \, dX \, dy + P_{z}(r).
	\end{align*}
	Here~$B_{r}^{+}((z, 0)) = B_{r}((z, 0)) \cap \{y > 0\}$. The subscript
	in the Poisson kernel~$P_{y}$ denotes the
	height~$y > 0$, whereas the subscript in the potential
	energy~$P_{z}(r)$ denotes the
	center~$z \in \R^{n}$.
	
	The pointwise estimate in~\cite[Proposition~4.1(i), (4.3)]{FI} yields
	\begin{equation} \label{eqn:9-1}
		(1 - \lvert u(X) \rvert)^{2} + h(X) \leq C(1 + \operatorname{dist}(X, \{u = 0\}))^{-2}.
	\end{equation}
	Stability of~$u$ allows us to take~$I = 0$
	in~\cite[Theorem~1.2(i), (1.9)--(1.10)]{FI}. Since~$d_{1} = 1$
	and~$B_{r}^{+}((z, 0)) \subset B_{r}(z) \times (0, \infty)$, we obtain
	\begin{equation} \label{eqn:9-2}
		V_{z}(r) + P_{z}(r) \leq C r^{d}, \qquad
		J_{z}(r) \leq \int_{B_{r}(z)}e \, dX \leq C r^{d} \log (2r) \quad (r \geq 1),
	\end{equation}
	where
	$e = W(u) + \tfrac{1}{2} \int_{0}^{\infty} \lvert DU \rvert^{2} \, dy$.
	For~$0 < r < 1$, the bound in~\textbf{\cref{lem:2-3}}
	yields~$V_{z}(r) \leq C r^{d + 1}$.
	
	For a zero $z$, write $x=\log r$ and
	$F_z(x)=e^{-dx}J_z(e^x)$ as in~\cite[(13.16)]{FI}.
	By~\eqref{eqn:9-2},
	\[
	0\leq F_z(x)/x\leq C(1+x^{-1}\log 2)\qquad(x>0).
	\]
	Then the limit in~\cite[(13.16)]{FI} is positive and bounded
	by a constant depending only on the dimension, since $I=0$.
	By the estimate following that formula, the following upper bound
	holds simultaneously at all zeros. For arbitrary fixed $z'$ the inclusions
	$B^+_{r-\lvert z-z'\rvert}((z,0))\subset B^+_r((z',0))
	\subset B^+_{r+\lvert z-z'\rvert}((z,0))$
	yield the same limit. Hence, for a constant $L>0$,
	\begin{equation} \label{eqn:9-3}
		\lim_{r \longrightarrow \infty} \frac{J_{z}(r)}{r^{d} \log r} = L, \qquad
		\sup_{u(z) = 0} \frac{J_{z}(r)}{r^{d} \log r}
		\leq \left(\sqrt{L} + \frac{C}{\sqrt{\log r}} \right)^{2}
	\end{equation}
	for all sufficiently large $r$. The second estimate applies also
	when the zero depends on $r$.
	
	\subsection{Stability and the first variation}\label{subsec:9-2}
	We first derive two inequalities from the stability of~$u$. For
	a~constant matrix~$B$, define~$Z = B D_{X}U$
	and~$\mathcal{A}_{Z} = \lvert DZ \rvert^{2} - \lvert D \lvert Z \rvert \rvert^{2}$.
	Let~$\Psi$ be a~Lipschitz function with compact~support in the closed
	upper half-space and write~$\psi(X) = \Psi(X, 0)$ for its trace.
	By~\cite[Proposition~3.1]{FI},
	\begin{equation*}
		0 \leq Q_{u}(\psi) \leq \int_{y > 0} \lvert D \Psi \rvert^{2} + \int_{y = 0} W''(u) \psi^{2} .
	\end{equation*}
	Let~$\eta$ be a~Lipschitz function with compact~support in the~same
	half-space. For~each~$i$, we
	have~$\Delta Z_{i} = 0$ and
	$(Z_{i})_{y}(X, 0) = W''(u(X))Z_{i}(X, 0)$. Testing the equation
	for~$Z_{i}$ with~$\eta^{2}Z_{i}$, integrating by
	parts and summing over~$i$ yields the first~identity below. The
	inequality follows by taking~$\Psi = \eta \lvert Z \rvert$ in the
	preceding stability estimate and
	using~$\lvert D(\eta Z) \rvert^{2} - \lvert D(\eta \lvert Z \rvert ) \rvert^{2} = \eta^{2} \mathcal{A}_{Z}$.
	\begin{align}
		\int \lvert D(\eta Z) \rvert^{2} + \int_{y = 0}W''(u) \eta^{2} \lvert Z \rvert^{2} &= \int \lvert Z \rvert^{2} \lvert D \eta \rvert^{2}, \nonumber\\
		\int \eta^{2} \mathcal{A}_{Z} &\leq \int \lvert Z \rvert^{2} \lvert D \eta \rvert^{2}. \label{eqn:9-4}
	\end{align}
	At $Z\ne0$, we have
	\begin{align*}
		\lvert Z\rvert^2\mathcal A_Z
		&=\sum_\alpha \bigl(\lvert Z\rvert^2\lvert\partial_\alpha Z\rvert^2
		-(Z\cdot\partial_\alpha Z)^2\bigr)\\
		&=\sum_{\alpha}\sum_{i<k}
		(Z_i\partial_\alpha Z_k-Z_k\partial_\alpha Z_i)^2
		=\lvert Z\rvert^4\lvert D(Z/\lvert Z\rvert)\rvert^2 .
	\end{align*}
	The first two equalities hold almost everywhere, also on $\{Z=0\}$.
	
	For~$X = (x, t)$, define~$H = U_{t}$,
	$h_{+} = \max \{u_{t}, 0\}$
	and~$h_{-} = \max \{-u_{t}, 0\}$. We claim that every compactly
	supported nonnegative Lipschitz function~$\eta = \eta(X)$ satisfies
	\begin{equation} \label{eqn:9-5}
		4 \iint K_{n}(X - X') \eta(X)h_{+}(X) \eta(X')h_{-}(X') \, dX \, dX'
		\leq \int H^{2} \lvert D \eta \rvert^{2}.
	\end{equation}
	Indeed, define~$w = \eta u_{t}$.
	Using~$w^{2} = \lvert w \rvert^{2}$ as~in the proof
	of~\eqref{eqn:2-23}, we obtain
	\begin{equation*}
		Q_{u}(w) - Q_{u}(\lvert w \rvert) = 4 \iint K_{n}(X - X')w_{+}(X)w_{-}(X') \, dX \, dX'.
	\end{equation*}
	We have~$Q_{u}(\lvert w \rvert) \geq 0$, and~$w$
	is the~trace of~$\eta H$. The identity in~\eqref{eqn:9-4}
	with~$Z = H$ therefore yields~\eqref{eqn:9-5}.
	
	To justify the use of~$\eta H$, we first multiply it by a~cutoff
	$\chi_{T}(y)$ and then let~$T \to \infty$.
	Let~$B$ be a~ball containing the support
	of~$\eta$. Boundary regularity of~$U$ and the
	Poisson formula yield~$\lvert DU \rvert \leq C/(1 + y)$
	and~$\lvert D^{2}U \rvert \leq C/(1 + y)^{2}$.
	Choose~$\chi_{T}$ equal to~one below~$T$ and zero
	above~$2T$,
	with~$\lvert \chi_{T}' \rvert \leq C/T$. Then
	\begin{equation*}
		\int_{B \times (T, 2T)} \lvert Z \rvert^{2} \lvert \chi_{T}' \rvert^{2}
		\leq C_{B} T^{-2} \int_{T}^{2T}y^{-2} \, dy = O_{B}(T^{-3}).
	\end{equation*}
	By Cauchy--Schwarz the mixed terms also tend to~zero as~$T \to \infty$.
	Finally, by~\textbf{\cref{lem:2-10}} with $p=1$ we have
	\begin{equation} \label{eqn:9-6}
		\int (eI_{n} - M):DY = 0, \quad
		M = \int_{0}^{\infty} D_{X}U \otimes D_{X}U \, dy
	\end{equation}
	for~each compactly supported $H^{1}$ vector
	field~$Y$. Indeed, the bound on $DU$ implies
	$\lvert M\rvert\leq 2e\leq C$ since $\int_0^\infty(1+y)^{-2}\,dy=1$.
	
	For~each ball~$B$, define
	\begin{equation*}
		\mathcal{A}(B^{2}) = \iint_{B^{2}}K_{n}(X - X')
		(1 - \nu(X) \cdot \nu(X')) \, d \mu(X) \, d \mu(X').
	\end{equation*}
	Since~$u$ has Morse~index zero, there are no exceptional balls
	in~\cite[(13.4)]{FI}. Taking~$r$ as the cutoff length
	in~\cite[(13.1)]{FI} and using~\eqref{eqn:9-2}, we find that
	for~every~$r \geq 2$,
	\begin{equation} \label{eqn:9-7}
		\begin{aligned}
			\mathcal{A}(B_{r}(z)^{2})
			&\leq C r^{-2} \bigl((1 + \log r)V_{z}(3r) + r^{n - 1} \bigr)
			+Cr^{-n - 1} V_{z}(2r)^{2}\\
			&\leq C r^{d - 2} \log r .
		\end{aligned}
	\end{equation}
	In~particular, for~any fixed~$A \geq 1$, the hypothesis
	in~\cite[(13.17)]{FI} holds in~$B_{AR}$ after any translation and
	rotation.
	
	\subsection{Energy at different heights}\label{subsec:9-3}
	To estimate the energy of~$U$ at height~$y$,
	define~$\ell = \log R$ for~$R$ sufficiently large.
	We apply~\cite[Lemmas~13.2 and~13.3]{FI} in the
	range~$\ell^{B} \leq y \leq R/\ell^{B}$ and, for the remaining values
	of~$y$, use~\eqref{eqn:9-2}.
	
	\begin{lemma}\label{lem:9-1}
		Let~$A \geq 1$, $k \geq 0$
		and~$M_{0} \geq 1$. Suppose that~$\psi$ is
		supported in~$B_{AR}$, $\lvert \psi \rvert \leq 1$
		and $\operatorname{Lip} \psi \leq \ell^{k}/R$.
		Define~$\mathcal{T}$ and~$\mathcal{N}$ by
		\begin{equation*}
			\mathcal{T} = (D_{X}U \otimes D_{X}U, U_{y}^{2}), \qquad
			\mathcal{N} = (\nu \otimes \nu, 1).
		\end{equation*}
		Fix~$B \geq 400 n^{2}(M_{0} + k + 1)$. Then
		for~every~$\ell^{B} \leq y \leq R/\ell^{B}$,
		\begin{equation*}
			\left\lvert y \int \psi \mathcal{T} \, dX
			-\frac{1}{\pi} \int \psi \mathcal{N} \, d \mu \right\rvert 
			\leq C R^{d} \ell^{-M_{0}}.
		\end{equation*}
		Moreover,
		\begin{equation*}
			\int_{0}^{\infty} \int \psi \mathcal{T} \, dX \, dy
			= \frac{\ell}{\pi} \int \psi \mathcal{N} \, d \mu + O(R^{d} \log \ell).
		\end{equation*}
	\end{lemma}
	
	\begin{proof}
		Since~$\ell^{2B} \leq R$ for~all sufficiently
		large~$R$, we may take~$T = \ell$,
		$M = M_{0}$ and~$B_{*} = B$
		in~\cite[Lemmas~13.2 and 13.3]{FI}. The bounds~\eqref{eqn:9-2} and~\eqref{eqn:9-7} yield the
		two estimates required there even without the
		factor~$\Lambda = \sqrt{\ell}$. This proves the first~inequality.
		Since~$\int_{\ell^{B}}^{R/\ell^{B}}dy/y = \ell - 2B \log \ell$,
		integration against~$dy/y$ yields an error
		of~order~$O(R^{d} \ell^{1 - M_{0}})$.
		
		It remains to estimate the integrals over~$0 < y < \ell^{B}$
		and~$y > R/\ell^{B}$.
		Combining~$D_{X}U = P_{y}*Du$ with~\eqref{eqn:9-2} yields,
		for~every~$y > 0$,
		\begin{equation*}
			\int_{B_{AR}} \lvert D_{X}U(X, y) \rvert \, dX
			\leq \int P_{y}(H)V_{-H}(AR) \, dH \leq C_{A} R^{d} .
		\end{equation*}
		Since $\lvert D_{X}U \rvert \leq C/(1 + y)$, we obtain
		$\int_{B_{AR}} \lvert D_{X}U \rvert^{2} \leq C_{A} R^{d}/(1 + y)$.
		
		To estimate~$U_{y}$, let
		$\chi \in C_{c}^{\infty}(B_{2AR})$
		satisfy~$0 \leq \chi \leq 1$, $\chi = 1$
		on~$B_{AR}$ and~$\lvert D \chi \rvert \leq C/R$.
		Define~$H_{\chi}(y) = \int \chi(U_{y}^{2} - \lvert D_{X}U \rvert^{2}) \, dX$.
		Using~$U_{yy} = -\Delta_{X} U$, we differentiate
		in~$y$ and integrate by parts in~$X$ to obtain
		\begin{equation*}
			H_{\chi}'(y) = 2 \int U_{y} D_{X}U \cdot D \chi \, dX, \qquad
			\lvert H_{\chi}'(y) \rvert \leq \frac{C_{A} R^{d - 1}}{1 + y}.
		\end{equation*}
		The bound~$\lvert H_{\chi}(R) \rvert \leq C_{A} R^{d - 1}$ then yields,
		for~$0 < y \leq R$,
		\begin{equation*}
			\lvert H_{\chi}(y) \rvert \leq C_{A} R^{d - 1}
			\left(1 + \log \frac{1 + R}{1 + y} \right) \leq \frac{C_{A} R^{d}}{1 + y}.
		\end{equation*}
		For~$0 < y \leq R$, the definition of~$H_{\chi}$
		yields~$\int_{B_{AR}}U_{y}^{2} \leq \lvert H_{\chi}(y) \rvert + \int \chi \lvert D_{X}U \rvert^{2} \leq C_{A} R^{d}/(1 + y)$.
		For~$y > R$ we use~$\lvert DU \rvert \leq C/y$.
		Combining these bounds yields
		\begin{equation*}
			\int_{(0, \ell^{B}) \cup (R/\ell^{B}, \infty)}
			\int_{B_{AR}} \lvert DU \rvert^{2} \, dX \, dy
			\leq C_{A} R^{d} \left(\log (1 + \ell^{B}) + B \log \ell +
			R \int_{R}^{\infty} y^{-2} \, dy \right).
		\end{equation*}
		The right-hand side is~$O(R^{d} \log \ell)$.
		Since~$\mu(B_{AR}) \leq C_{A} R^{d}$, the second~estimate follows.
	\end{proof}
	
	\subsection{Pairing a regular level with the trace}\label{subsec:9-4}
	We compare a~level surface of~$U(\cdot, Y)$ with the~trace
	of~$U$. As~$R \to \infty$, both the center and
	the orthonormal coordinates may vary with~$R$. Take the center as
	the~origin. For~$Y = R^{\tau}$, define
	\begin{equation*}
		\Sigma_{Y, c} = \{X:U(X, Y) = c\}, \qquad g = \lvert D_{X}U(\cdot, Y) \rvert, \quad
		N = D_{X}U/g, \quad b(c) = \frac{2}{\pi} \cos^{2} (\pi c/2).
	\end{equation*}
	We consider only regular values $c$
	of~$U(\cdot, Y)$ and denote by~$dS$ the
	area~measure on~$\Sigma_{Y, c}$.
	Let~$I\Subset(0, 1)$ and~$J\Subset(-1, 1)$ be
	compact intervals of positive length. Here~$N$ denotes the unit~normal
	to~$\Sigma_{Y, c}$ in~$\R^{n}$. To identify the
	factor~$b(c)$, note that
	\begin{equation*}
		A(t) = \frac{2}{\pi} \arctan t, \qquad A'(A^{-1}(c)) = b(c).
	\end{equation*}
	By~\eqref{eqn:9-2} and~\eqref{eqn:9-7}, with $a=A$, $\varrho=1$
	and $\Lambda=\sqrt{\log R}$, we have
	\[
	\mathcal A(B_{(A+4)R}^2)
	\leq C_A R^{d-2}\log R\leq C_A\Lambda R^{d-2}\log R
	\qquad(R\geq e).
	\]
	Then~\cite[(13.17) and Lemma~13.4]{FI} apply with $\mathcal I=I$
	and the preceding $J$. We choose the exponent $\delta$ in that lemma
	before constructing the measure. We may require the estimates on
	its support. Indeed, restrict the measure to pairs with at least
	one coordinate in $B_{AR}$. This part is finite by the two projection
	bounds. By inner regularity we may restrict it further to a compact
	subset of the good pairs, losing at most $R^{d-\delta}$ in each projection.
	
	\begin{lemma}\label{lem:9-2}
		Fix~$A > 1$. Outside a~subset of~$I \times J$ of
		measure~$O(R^{-\delta})$,
		each~$(\tau, c) \in I \times J$ admits a~positive measure on
		pairs~$(Z, X)$ coupling portions of~$d \mu/2$
		and~$dS$. Every pair in its support satisfies
		\begin{equation*}
			\lvert X - Z \rvert \leq Y R^{4 \delta}, \qquad
			\lvert \nu(Z) - N(X) \rvert + \lvert Yg(X) - b(c) \rvert \leq R^{-\delta}.
		\end{equation*}
		Its projections onto the~$Z$ and~$X$ variables
		are bounded by~$d \mu/2$ and~$dS$, respectively.
		In~$B_{AR}$, each of the two unpaired parts has measure at~most
		$C_{A} R^{d - \delta}$. We may take~$\delta > 0$
		arbitrarily small.
	\end{lemma}
	We henceforth choose~$\delta$
	so~that~$\max I + 4 \delta < 1$.
	In~particular,~$\lvert X - Z \rvert \leq R^{\max I + 4 \delta} = o(R)$.
	
	\subsection{Stationarity and integrality}\label{subsec:9-5}
	We show that every limit of the rescaled varifolds is stationary and integral. We use the
	notation of~\textbf{Section~\ref{sec:3}} and allow a~translation and rotation of the
	coordinates for~each~$R$. By~\eqref{eqn:9-2} we can pass to
	a~subsequence along which the varifolds
	\begin{equation*}
		\mathcal{V}_{R}(F) = \frac{1}{2R^{d}} \int F(X/R, I_{n} - \nu \otimes \nu) \, d \mu
	\end{equation*}
	converge to a~varifold~$\mathcal{V}$.
	For~every~$z \in \R^{n}$ and~$r > 0$ we
	have~$\lVert \mathcal{V} \rVert(B_{r}(z)) \leq C r^{d}$.
	Define~$\sigma = 2/\pi$. We claim that
	for~every~$\phi \in C_{c}^{\infty}(\R^{n})$,
	\begin{equation} \label{eqn:9-8}
		\frac{1}{R^{d} \ell} \int \phi(X/R)(e, M) \, dX
		\longrightarrow \sigma \int \phi(Z)(1, I_{n} - P) \, d \mathcal{V}(Z, P).
	\end{equation}
	Taking the~trace of the matrix in~\textbf{\cref{lem:9-1}} and applying~\eqref{eqn:9-2} to the
	potential term yields
	\begin{equation*}
		\frac{1}{R^{d} \ell} \int \phi(X/R)(e, M) \, dX
		= \frac{1}{\pi R^{d}} \int \phi(X/R)(1, \nu \otimes \nu) \, d \mu
		+O_{\phi} \left(\frac{\log \ell}{\ell} \right).
	\end{equation*}
	The definition of~$\mathcal{V}_{R}$ now yields~\eqref{eqn:9-8}. Testing
	with~$Y(X/R)$ in~\eqref{eqn:9-6} and multiplying
	by~$R^{1 - d}/\ell$ yields
	\begin{equation*}
		0 = \frac{1}{R^{d} \ell} \int (eI_{n} - M):DY(X/R) \, dX
		\longrightarrow \sigma \int P:DY(Z) \, d \mathcal{V}(Z, P).
	\end{equation*}
	Since~$Y$ is arbitrary, $\mathcal{V}$ is
	stationary.
	
	To prove integrality of~$\mathcal{V}$, we apply~\eqref{eqn:9-4}
	with~$Z = D_{X}U$ and a~cutoff equal to~one
	on~$B_{AR}$ and zero outside~$B_{2AR}$.
	Since~$g^{2} \lvert A_{\Sigma_{Y, c}} \rvert^{2} \leq \mathcal{A}_{Z}$
	on each regular level and~$dY = Y \ell \, d \tau$, the coarea~formula
	yields
	\begin{equation} \label{eqn:9-9}
		\begin{aligned}
			&\int_{I \times J} \int_{R^{-1}(\Sigma_{Y, c} \cap B_{AR})}
			Yg \lvert A_{R^{-1}\Sigma_{Y, c}} \rvert^{2} \, dS \, dc \, d \tau\\
			& \quad \leq \frac{R^{2 - d}}{\ell}
			\int_{B_{AR} \times (0, \infty)} \mathcal{A}_{Z}
			\leq \frac{C}{R^{d} \ell} \int_{B_{2AR} \times (0, \infty)} \lvert D_{X}U \rvert^{2} \leq C_{A}.
		\end{aligned}
	\end{equation}
	Before applying this estimate, we remove the parts of the levels
	where~$Yg$ is not close to~$b(c)$. We show that,
	after rescaling, both the area removed and the area of the resulting boundary tend to~zero
	on~average.
	
	Fix~$\epsilon > 0$. Cover~$B_{AR}$ by balls of
	radius~$Y$ centered on a~lattice of
	mesh~$Y/\sqrt{n}$. Call a~ball exceptional if it contains
	a~point~$X$ with~$U(X, Y) \in J$
	and~$\lvert Yg(X) - b(U(X, Y)) \rvert > \epsilon$. We claim that there
	are positive constants~$C_{\epsilon}$
	and~$c_{\epsilon}$ such~that every exceptional
	ball~$B_{Y}(z)$ with~$Y$ sufficiently large
	satisfies
	\begin{equation*}
		\iint_{B_{C_{\epsilon} Y}(z)^{2}} K_{n}(X - X')
		(1 - \nu(X) \cdot \nu(X')) \, d \mu(X) \, d \mu(X')
		\geq c_{\epsilon} Y^{d - 2}.
	\end{equation*}
	Otherwise we could find exceptional balls~$B_{Y_{j}}(z_{j})$
	with~$Y_{j} \to \infty$ and
	points~$z_{j} + Y_{j} Z_{j}$,
	$\lvert Z_{j} \rvert \leq 1$, satisfying the two preceding conditions, for
	which~$\mathcal{A}(B_{jY_{j}}(z_{j})^{2}) < Y_{j}^{d - 2}/j$.
	Define~$v_{j}(Z) = u(z_{j} + Y_{j} Z)$
	and~$d \lambda_{j} = \lvert Dv_{j} \rvert \, dZ$. For~each
	fixed~$a > 1$, the estimate~\eqref{eqn:9-2} yields
	\begin{equation*}
		\lambda_{j}(B_{a}) \leq C a^{d}, \qquad
		\int_{B_{a}}W(v_{j}) \, dZ \leq C a^{d}/Y_{j} .
	\end{equation*}
	By the compactness theorem for~$BV$ on bounded domains, we may pass to
	a~subsequence such~that~$v_{j} \to v$
	in~$L^{1}_{\mathrm{loc}}$
	and~$\lambda_{j}\rightharpoonup \lambda$.
	Then~$v = \pm 1$ almost~everywhere
	and~$\lvert Dv \rvert \leq \lambda$.
	Define~$\nu_{j} = Dv_{j}/\lvert Dv_{j} \rvert$
	wherever~$\lvert Dv_{j} \rvert > 0$.
	Since~$2d - (n + 1) = d - 2$, a~change of variables yields
	\begin{equation*}
		0 \leq \lambda_{j}(B_{a})^{2} - \left\lvert \int_{B_{a}}Dv_{j} \, dZ \right\rvert^{2}
		= \iint_{B_{a}^{2}}(1 - \nu_{j} \cdot \nu_{j}') \, d \lambda_{j} \, d \lambda_{j}'
		\leq C a^{n + 1}/j .
	\end{equation*}
	Letting $j \to \infty$, for~any~$a$ with
	$\lambda(\partial B_{a}) = 0$, we have
	$\lambda(B_{a}) = \lvert Dv(B_{a}) \rvert$. By the equality case of the
	triangle inequality on these nested balls, either~$\lambda = 0$
	or~$Dv = e \lambda$ for~some fixed
	unit~vector~$e$. If~$\lambda = 0$,
	then~$v \equiv 1$ or~$v \equiv -1$.
	If~$Dv = e \lambda$ and~$\lambda \ne 0$, then the
	derivatives of~$v$ in directions perpendicular
	to~$e$ vanish and $\partial_{e} v \geq 0$.
	Since~$v$ takes only the values $1$
	and~$-1$ almost~everywhere, we have
	$v(Z) = \operatorname{sgn}(e \cdot Z - t_{0})$ for~some
	$t_{0} \in \R$.
	
	Passing to a~subsequence, we may assume that~$Z_{j} \to Z_{*}$.
	Since~$P_{1}$ and~$DP_{1}$ are integrable,
	$P_{1}*v_{j}$ and~$D(P_{1}*v_{j})$ converge
	locally uniformly to~$P_{1}*v$ and~$D(P_{1}*v)$,
	respectively. In the first~case, $P_{1}*v(Z_{*}) = \pm 1 \notin J$. In
	the second~case, we have
	$P_{1}*v(Z) = (2/\pi) \arctan(e \cdot Z - t_{0})$ and
	$\lvert D(P_{1}*v) \rvert = b(P_{1}*v)$. Both~cases contradict the
	choice of~$Z_{j}$.
	
	By~\eqref{eqn:9-7} and the bounded overlap of the enlarged balls,
	at~most~$C_{A, \epsilon} \ell \, (R/Y)^{d - 2}$ balls are exceptional.
	For~each of them we remove a~concentric ball of radius in~$(2Y, 3Y)$.
	Since~$g \leq C/Y$, the coarea~formula bounds the area removed in
	each~ball, integrated in~$c$, by~$CY^{d}$. On the
	boundary sphere the~same formula yields the bound~$CY^{d - 1}$ for the
	integral of the boundary area.
	
	We choose the radii independently and uniformly in~$(2Y, 3Y)$. For~any
	subfamily of centers $z_{1}, \ldots, z_{k}$, we apply Sard's theorem to
	\begin{equation*}
		X \longmapsto \bigl(U(X, Y), \lvert X - z_{1} \rvert^{2}, \ldots, \lvert X - z_{k} \rvert^{2} \bigr).
	\end{equation*}
	Since there are only finitely many subfamilies for fixed~$R$
	and~$Y$, the intersections are transverse for almost~every choice
	of~$c$ and the radii. After rescaling and integrating with respect
	to~$c$, the sum of the removed area and the boundary area is bounded by
	\begin{equation*}
		C_{A, \epsilon} \ell(R/Y)^{d - 2}
		\left((Y/R)^{d} + (Y/R)^{d - 1} \right)
		= O_{A, \epsilon}(\ell Y/R).
	\end{equation*}
	Since~$\max I < 1$, we may let
	$\epsilon \downarrow 0$ and~$A \uparrow \infty$
	sufficiently slowly so~that this bound still tends to~zero. By enumerating the lattice points
	and integrating over the radii, we can make the choices measurably. We also cut along
	a~sphere with center zero and radius in~$(AR/2, AR)$. We include
	$\lvert X \rvert^{2}$ in the preceding application of Sard's theorem. After
	rescaling, this sphere is outside any fixed compact~set for~all
	large~$R$.
	
	To select the levels, define~$\mathcal{R} = I \times J$ and use the
	product of Lebesgue measure on~$\mathcal{R}$ and the probability
	measure for the radii. For~each fixed~$k$, consider the portion removed
	in~$B_{k}$ after rescaling. Both its area and the area of the resulting
	boundary tend to~zero in the mean. By~\textbf{Lemma~\ref{lem:9-2}}, apart from a~set of
	parameters of measure~$o(1)$, the unpaired areas divided
	by~$R^{d}$ also tend to~zero.
	
	Chebyshev's inequality yields, along a~subsequence, sets of
	parameters~$\mathcal{G}_{j}$ on which all three errors tend uniformly
	to~zero on each~fixed ball,
	with~$\lvert \mathcal{G}_{j}^{c} \rvert = o(1)$. At
	step~$j$, choose~$R_{j}$ so large that the set of
	parameters for which at~least one error exceeds~$1/j$ on some
	ball~$B_{k}$ with~$k \leq j$ has measure
	at~most~$1/j$.
	
	Let~$f$ be a~continuous function of position and tangent~plane with
	compact~support in~$B_{k}$, and let~$\omega_{f}$
	denote its modulus of continuity. On the paired part, the integrals of this function over the
	rescaled level and the~trace differ by at~most
	\begin{equation*}
		C_{k} \, \omega_{f} \bigl(R^{\max I + 4 \delta - 1} + 2R^{-\delta} \bigr)
	\end{equation*}
	by~\eqref{eqn:9-2}. Since the contribution of the omitted part is
	$o(1) \lVert f \rVert_{\infty}$, for~each such
	$f$ we have uniform convergence of the integrals over the remaining
	surfaces to~$\mathcal{V}(f)$
	on~$\mathcal{G}_{j}$.
	
	Since $Yg \geq \min_{J} b/2$ on the remaining levels for
	large~$j$, \eqref{eqn:9-9} bounds the integral in the parameters of the
	squared curvature on~$B_{k}$ by some $C_{k}$. We
	can choose one sequence of levels in~$\mathcal{G}_{j}$ with these
	curvature integrals at~most $2^{k + 2} C_{k}/\lvert \mathcal{R} \rvert$
	for~every~$k \leq j$. The excluded measure is at~most
	$\lvert \mathcal{R} \rvert \sum_{k \geq 1}2^{-k - 2} = \lvert \mathcal{R} \rvert/4$.
	The irregular levels and the nontransverse intersections form a~null set of parameters, so we
	can choose regular levels with transverse intersections. By the first~variation formula and
	Cauchy--Schwarz, the first variations on compact subsets are bounded
	by~$\sqrt{d} \, (\int \lvert A \rvert^{2} \int 1)^{1/2} + \mathcal{H}^{d - 1}(\partial)$.
	Allard's compactness theorem~\cite{Allard1972} now implies
	that~$\mathcal{V}$ is integral. The surfaces just constructed also meet
	the hypotheses of~\textbf{Lemma~\ref{lem:3-2}}.
	
	\subsection{Stability and the number of planes}\label{subsec:9-6}
	We first show that the regular part of~$V = \mathcal{V}$ is stable. Let
	$\mathcal{R} = I \times J$ and
	$b_{\mathcal{R}} = \int_{\mathcal{R}}b(c) \, dc \, d \tau$. We denote
	by $\langle \, \cdot \, \rangle_{j}$ the integral over each rescaled
	cut level, followed by integration over $\mathcal{G}_{j}$ with
	weight~$b(c)$. Since the preceding convergence is uniform
	on~$\mathcal{G}_{j}$ and
	$\lvert \mathcal{G}_{j}^{c} \rvert \to 0$, we have
	$\langle f \rangle_{j} \to b_{\mathcal{R}} \mathcal{V}(f)$. The
	preceding boundary and curvature estimates allow us to apply~\textbf{\cref{lem:3-3}}. Then
	every~$\phi \in C_{c}^{\infty}$ supported away from the singular set
	satisfies
	\begin{equation*}
		b_{\mathcal{R}} \int_{\operatorname{reg}V} \phi^{2} \lvert A_{V} \rvert^{2} \, d \lVert V \rVert
		\leq \liminf_{j} \langle \phi^{2} \lvert A_{j} \rvert^{2} \rangle_{j} .
	\end{equation*}
	Since~$\sup \lvert Yg - b(c) \rvert \to 0$ on the remaining
	levels,~\eqref{eqn:9-9} shows that replacing~$b(c)$
	by~$Yg$ introduces an error tending to~zero. The integrand is
	nonnegative, so we obtain an upper~bound by including all parameters and restoring the
	removed portions of the levels. By~\eqref{eqn:9-4}, the coarea~formula and~\eqref{eqn:9-8},
	we obtain
	\begin{equation*}
		b_{\mathcal{R}} \int \phi^{2} \lvert A_{V} \rvert^{2} \, d \lVert V \rVert
		\leq \liminf_{j} \frac{R^{2 - d}}{\ell} \int \phi^{2}(X/R) \mathcal{A}_{D_{X}U}
		\leq \sigma \int \lvert D \phi \rvert^{2}d \lVert V \rVert.
	\end{equation*}
	Letting $\mathcal{R}$ increase to
	$(0, 1) \times (-1, 1)$, we have
	$b_{\mathcal{R}} \to \int_{-1}^{1} b(c) \, dc = 2/\pi = \sigma$.
	By~\textbf{\cref{lem:3-1}}, the multiplicity is constant on each connected component of the
	regular part. Dividing by the multiplicity and extending the test~functions by the nearest
	point projection as~in the proof of~\textbf{\cref{prop:4-1}} yields the stability inequality
	in~\textbf{\cref{prop:3-1}}. Since the approximating surfaces satisfy the hypotheses
	of~\textbf{\cref{lem:3-2}}, we conclude from~\textbf{\cref{prop:3-1}}
	that~$V$ is a~finite~sum of parallel affine planes.
	
	To determine the number of planes,
	define~$\omega_{d} = \lvert B^{d}_{1} \rvert$. We claim that
	for~every~$r > 0$,
	\begin{equation*}
		\frac{J_{z}(Rr)}{R^{d} \ell} \longrightarrow \sigma \lVert V \rVert(B_{r}),
	\end{equation*}
	where~$z$ is the center before translation. In~fact,
	for~$0 < \epsilon < r$, we have
	$B_{(r - \epsilon)R}(z) \times (0, \epsilon R) \subset B_{Rr}^{+}((z, 0))
	\subset B_{Rr}(z) \times (0, \infty)$. The energy over the smaller~ball above
	height~$\epsilon R$ is~$O_{r, \epsilon}(R^{d})$,
	and~$\lVert V \rVert(\partial B_{r}) = 0$. Applying~\eqref{eqn:9-8} and
	then letting~$\epsilon \downarrow 0$ proves the claim.
	
	If~$z$ is fixed, then by~\eqref{eqn:9-3}, the limit equals
	$Lr^{d}$. Let~$h_{i}$ be the distances from~zero
	to the distinct planes and~$m_{i}$ their multiplicities. Dividing
	both~sides by $\sigma \omega_{d} r^{d}$, we obtain
	\begin{equation*}
		\frac{L}{\sigma \omega_{d}} = \sum_{i} m_{i}(1 - h_{i}^{2}/r^{2})_{+}^{d/2}.
	\end{equation*}
	Comparing the limits as~$r \downarrow 0$
	and~$r \to \infty$
	yields~$\sum_{h_{i} = 0}m_{i} = \sum_{i} m_{i}$.
	Since~$m_{i} > 0$, we have~$h_{i} = 0$
	for~every~$i$. Then for~each~fixed center the limit is a~single plane
	through the~origin with multiplicity
	\begin{equation} \label{eqn:9-10}
		m = L/(\sigma \omega_{d}) \in \{1, 2, \ldots\}.
	\end{equation}
	If~$z$ varies with~$R$
	and~$u(z) = 0$, then~\eqref{eqn:9-3}
	yields~$\sigma \lVert V \rVert(B_{r}) \leq Lr^{d}$
	for~every~$r > 0$. Dividing by~$r^{d}$ and
	letting~$r \to \infty$
	yields~$\sum_{i} m_{i} \leq m$. In~particular,
	for~$m = 1$ and any sequences~$z_{j}$
	and~$R_{j}$ with~$u(z_{j}) = 0$
	and~$R_{j} \to \infty$, we may pass to a~subsequence
	such~that~$\lim_{j} R_{j}^{-d} V_{z_{j}}(R_{j}) = 2 \lVert V \rVert(B_{1}) \leq 2 \omega_{d}$.
	This proves~\eqref{eqn:9-11} below.
	
	We next prove local convergence of the rescaled zero sets to the support
	of~$V$. Suppose first that there are
	zeros~$X_{j}$ for which~$X_{j}/R$ remains in
	a~fixed compact~set at distance at~least~$2b > 0$ from the support.
	By~\eqref{eqn:2-8},
	\begin{equation*}
		R^{-d} \mu(B_{bR}(X_{j})) \geq c b^{d}
	\end{equation*}
	Pass to a~subsequence along which~$X_{j}/R$ converges. Testing with
	a~cutoff equal to~one near the limit and supported away from the planes yields a
	contradiction. Conversely, if~$B_{bR}(X_{j})$ contains no zero,
	then~\eqref{eqn:9-1} yields
	\begin{equation*}
		R^{-d} \mu(B_{bR/2}(X_{j})) \leq
		C R^{-d}(bR)^{d + 1}(bR)^{-2} = C b^{d - 1}/R \longrightarrow 0 .
	\end{equation*}
	Then~$X_{j}/R$ cannot converge to a~point of the support. Passing to
	a~subsequence, we may fix the sign of~$u$ on compact subsets of each
	component of the complement in the rescaled variables. By~\eqref{eqn:9-1}, the rescaled
	functions converge locally uniformly there to~$1$
	or~$-1$.
	
	\subsection{Counting intersections on lines}\label{subsec:9-7}
	We count the intersections of a~line normal to the limiting~plane with a~regular level
	of~$U$. Take a~zero of~$u$ as the~origin and
	suppose the limiting~plane along a~sequence is~$\{t = 0\}$. For the
	levels chosen above, consider the cylinder
	$B_{AR}^{d} \times (-BR, BR)$ with~$A, B > 0$
	fixed. For~each~fixed~$0 < \epsilon < B$, the regions
	$\epsilon R \leq \pm t \leq BR$ over this base have distance at~least
	$bR$ from the zeros for~some $b > 0$. If
	$s_{\pm} \in \{-1, 1\}$ are the two limiting values there, then
	\begin{equation*}
		\lvert U(X, Y) - s_{\pm} \rvert
		\leq \sup_{B_{bR/2}(X)} \lvert u - s_{\pm} \rvert
		+2 \int_{\lvert Z \rvert > bR/2}P_{Y}(Z) \, dZ
		\leq C_{b}(1 + Y)/R = o(1).
	\end{equation*}
	Since~$J\Subset(-1, 1)$ and~$\max I < 1$, the
	signs of~$U - c$ on the caps are~$s_{\pm}$ and
	all intersections satisfy~$\lvert t \rvert = o(R)$ uniformly for
	$(\tau, c) \in I \times J$.
	
	For almost~every~$\xi \in B_{A}^{d}$, we count the roots
	of~$U(R \xi, t, Y) = c$. Denote the rescaled surface in the cylinder
	after the cuts by~$\Gamma$ and
	define~$\pi(\xi, s) = \xi$. Choose a~smooth even
	function~$\chi$ such~that~$0 \leq \chi \leq 1$,
	$\chi(N_{t}) = 0$
	for~$\lvert N_{t} \rvert \leq 1/2$
	and~$\chi(N_{t}) = 1$
	for~$\lvert N_{t} \rvert \geq 3/4$. The area~formula yields,
	for~every~$\varphi \in C_{c}(B_{A}^{d})$,
	\begin{equation*}
		Q(\xi) = \sum_{P \in \Gamma \cap \pi^{-1}(\xi)} \chi(N_{t}(P)), \qquad
		\int \varphi Q \, d \xi = \int_{\Gamma}(\varphi \circ \pi)\chi(N_{t}) \lvert N_{t} \rvert \, dS
		\longrightarrow m \int \varphi \, d \xi .
	\end{equation*}
	The integrand on the surface depends only on position and tangent~plane. We show that the
	weighted counts satisfy~$Q \to m$
	in~$L^{1}_{\mathrm{loc}}$. To account for the oriented
	Jacobian~$N_{t}$ of the projection, multiply the weight
	by~$\operatorname{sgn}N_{t}$. Take a~smooth vector
	field~$F$ compactly supported in the base
	with~$\lvert F \rvert \leq 1$. Applying Stokes' theorem to the pullback
	of~$\iota_{F}(d \xi_{1} \wedge \cdots \wedge d \xi_{d})$ multiplied by
	this signed weight yields
	\begin{equation*}
		\lvert DQ \rvert(B_{A}^{d}) \leq C \int_{\{1/2 < \lvert N_{t} \rvert < 3/4\}} \lvert A_{\mathrm{cut}} \rvert \, dS +
		C \mathcal{H}^{d - 1}(\partial_{\mathrm{cut}}) = o(1).
	\end{equation*}
	Indeed, the test~function vanishes near the lateral boundary. Varifold convergence implies
	that the area of~$\{1/2 < \lvert N_{t} \rvert < 3/4\}$ tends to~zero.
	By Cauchy--Schwarz and the curvature bound, the first~integral also tends to~zero. The
	compactness theorem for~$BV$ proves the claim.
	Let~$N_{\mathrm{all}}$ count all intersections. The area~formula yields,
	for~any smaller ball~$B'\Subset B_{A}^{d}$,
	\begin{equation*}
		\int_{B'} \lvert N_{\mathrm{all}} - Q \rvert
		\leq \mathcal{H}^{d}(\textnormal{removed portion})
		+\int_{\Gamma} (1 - \chi(N_{t})) \lvert N_{t} \rvert \, dS = o(1).
	\end{equation*}
	For~$m = 1$ we have
	$\lvert \{N_{\mathrm{all}} \ne 1\} \cap B' \rvert \leq \int_{B'} \lvert N_{\mathrm{all}} - 1 \rvert \to 0$.
	By Sard's theorem applied to the projection, all roots are simple on almost~every line. Since
	a~single simple root changes the sign of~$U - c$, we
	have~$s_{+} = -s_{-}$. The signs of~$u$ on the
	two ends of the cylinder are also $s_{+}$
	and~$s_{-}$, respectively.
	
	Taking~$A = B = 1$ and writing $Z = \{u = 0\}$,
	we have
	$d_{R} = R^{-1} \sup_{(x, t) \in Z \cap B_{R}} \lvert t \rvert \to 0$.
	Each of the two regions $B_{R} \cap \{\pm t > d_{R} R\}$ is connected
	and contains the corresponding point~$(0, \pm R/2)$ for~all
	large~$R$. Then, reversing the axis if~necessary, we obtain the sign
	conditions in~\textbf{\cref{prop:9-1}}.
	
	\subsection{The case of multiplicity one}\label{subsec:9-8}
	
	We now prove that if~$m = 1$, then~$u$ is
	a~layer. In view of~\textbf{Subsection~\ref{subsec:9-7}}, it suffices to prove the following
	proposition. Write~$X = (x, t)$
	with~$x \in \R^{d}$. We may choose any unit~vector as the
	last~coordinate direction. Define~$C(l, a) = B_{l}^{d} \times [-a, a]$
	and~$Z = \{u = 0\}$.
	
	\begin{proposition}\label{prop:9-1}
		Suppose~$0 \in Z$ and
		\begin{equation} \label{eqn:9-11}
			\limsup_{r \longrightarrow \infty} \sup_{z \in Z}r^{-d} \int_{B_{r}(z)} \lvert Du \rvert
			\leq 2 \omega_{d} .
		\end{equation}
		Suppose that for~some $R_{j} \to \infty$,
		$\delta_{j} \to 0$ and~$\nu_{j} \in \Sph^{d}$ we
		have
		\begin{equation*}
			u(X) > 0\ \textnormal{if }X \cdot \nu_{j} > \delta_{j} R_{j}, \qquad
			u(X) < 0\ \textnormal{if }X \cdot \nu_{j} < -\delta_{j} R_{j}
			\quad (X \in B_{R_{j}}).
		\end{equation*}
		Then~$u$ is a~layer.
	\end{proposition}
	
	\begin{proof}
		We explain how~\eqref{eqn:9-11} enters the oscillation argument of
		Savin~\cite[Sections~3 and~4]{SavinHalf}. We use his contact estimates for solutions.
		Here~$\Delta U = 0$ for~$y > 0$
		and~$U_{y} = W'(u)$ at~$y = 0$.
		Let~$q$ denote the increasing layer
		with~$q(0) = 0$. Since~$W''(t) = 3t^{2} - 1$, we
		choose~$\lambda > 0$ such~that
		$q(\lambda) > 1/\sqrt{3}$. Replacing $u(X)$,
		$W$ and~$q(t)$
		by~$u(\lambda X)$, $\lambda W$
		and~$q(\lambda t)$, respectively, we obtain the convexity condition
		in~\cite[(2.3)]{SavinHalf}. Since
		$\int_{B_{r}(z)} \lvert D(u(\lambda X)) \rvert \, dX = \lambda^{-d} \int_{B_{\lambda r}(\lambda z)} \lvert Du \rvert \, dX$,
		the hypotheses are unchanged. Moreover, we have
		\begin{equation} \label{eqn:9-12}
			1 - \lvert u(X) \rvert \leq C(1 + \operatorname{dist}(X, Z))^{-1}
		\end{equation}
		by~\cite[Proposition~4.1(i)]{FI}, with the constant adjusted for the fixed dilation.
		In~particular, if~$B_{\rho}(Y)$ lies
		in~$\{u < 0\}$,
		then~$u(Y) \leq -1 + C/(1 + \rho)$. Then all the large tangent balls
		used below satisfy the interior condition in~\cite[Lemma~3.5]{SavinHalf}.
		If~$B_{\rho}(Y) \subset \{u > 0\}$, the~same argument
		yields~$u(Y) \geq 1 - C/(1 + \rho)$.
		
		We begin with the oscillation of the zero~set. Suppose
		that~$Z \cap C(l, l) \subset C(l, a)$,
		$a \geq a_{0} > 0$ and~$a/l \to 0$. Assume also
		that the two balls of radius~$r = C'l^{2}/a$ centered
		at~$\pm(a + r)e_{n}$ lie in~$\{\pm u > 0\}$,
		respectively, with~$C'$ as~in~\cite[Proposition~5.1]{SavinHalf}. We
		claim that, for~$a/l$ small~enough, the zeros
		in~$C(l/4, l/4)$ lie in one of the intervals
		\begin{equation*}
			[-a, (1 - \omega)a], \qquad [-(1 - \omega)a, a]
		\end{equation*}
		in the~$t$ variable, for a~fixed~$\omega > 0$
		independent of~$a_{0}$. The required smallness
		of~$a/l$ may depend on~$a_{0}$.
		
		Otherwise, along a sequence with $a/l\to0$, there are zeros
		at heights below $-(1-\omega)a$ and above $(1-\omega)a$
		over $B_{l/4}^d$. We use only the part of Savin's proof
		before the comparison of energies. In that part the hypotheses
		on the tangent balls follow from~\eqref{eqn:9-12}, and the
		barrier arguments use the equation and the signs on the two balls.
		The contact argument in the proof of~\cite[Proposition~5.1, through (5.7)--(5.8)]{SavinHalf}
		yields two subsets of~$B_{l/4}^{d}$, each of measure
		at~least~$3 \lvert B_{l/4}^{d} \rvert/4$. Over the first there is
		a~zero~$t_{-} \leq -a/2$, and over the second
		a~zero~$t_{+} \geq a/2$. On the corresponding lines, for~each
		fixed~$T > 0$,
		\begin{equation*}
			\sup_{\lvert \tau \rvert \leq 2T} \lvert u(x, t_{\pm}+\tau) - q(\tau) \rvert = o_{T}(1)
			\quad \textnormal{as }a/l \longrightarrow 0.
		\end{equation*}
		In the coordinates~$(x/l,t/a)$ the lower touching paraboloids have the form
		$z_{n} = b - \mu_{0} \lvert z' - z'_{0} \rvert^{2}/2$ with
		$\mu_{0} \in [\omega_{0}, 1]$ for
		a~fixed~$\omega_{0} > 0$. Their comparison balls have radii
		$q_{0} = l^{2}/(2 \mu_{0}a) \to \infty$, and the normals differ
		from~$e_{n}$ by at~most $C a/l$. The interior
		condition was checked in~\eqref{eqn:9-12}. On a~fixed segment the error
		in~\cite[(5.7)]{SavinHalf} is at~most $C_{T}(l^{-3/4} + a/l)$. The weak
		Harnack estimate for the contact points in (5.8) of that paper yields the asserted lower~bound
		on the measure of the first subset. Applying the~same argument
		to~$-u(x, -t)$ and using the oddness of~$q$ yields
		the bound for the second.
		
		Let~$E_{-}$ and~$E_{+}$ be these two subsets.
		Then
		$\lvert E_{-} \cap E_{+} \rvert \geq \lvert E_{-} \rvert + \lvert E_{+} \rvert - \lvert B_{l/4}^{d} \rvert \geq \lvert B_{l/4}^{d} \rvert/2$.
		For~any~$\varepsilon > 0$, we choose~$T$ so large
		that $2q(T) > 2 - \varepsilon/2$. If
		$x \in E_{-} \cap E_{+}$,
		then~$t_{+}-t_{-} \geq a_{0}$.
		If~$t_{+}-t_{-} \leq 2T$, then
		$0 < q(a_{0}) \leq q(t_{+}-t_{-}) \leq \lvert u(x, t_{+}) \rvert + o_{T}(1) = o_{T}(1)$,
		a contradiction. Then the intervals of radius~$T$ centered
		at~$t_{-}$ and~$t_{+}$ are disjoint for~all
		sufficiently large~$l$. On each interval,
		\begin{equation*}
			\int_{t_{\pm}-T}^{t_{\pm}+T} \lvert u_{t}(x, t) \rvert \, dt
			\geq u(x, t_{\pm}+T) - u(x, t_{\pm}-T)
			\geq 2q(T) - o_{T}(1) > 2 - \varepsilon .
		\end{equation*}
		For~$0 < \eta < 1/8$ fixed, the values
		at~$t = \pm \eta l$ have opposite signs on the whole base
		$B_{l/4}^{d}$ by connectedness and the two balls. Their distances
		to~$Z$ are at~least $\eta l/2$.
		By~\eqref{eqn:9-12}, the integral of~$\lvert u_{t} \rvert$ between
		these heights is at~least $2 - \varepsilon$
		for~every~$x \in B_{l/4}^{d}$. If
		$x \in E_{-} \cap E_{+}$, both intervals are between these heights, so
		the integral is at~least $2(2 - \varepsilon)$.
		Let~$z$ be a~zero on the central line
		with~$\lvert z \rvert \leq a$. Since
		$C(l/4, \eta l) \subset B_{(1/4 + 2 \eta)l}(z)$, integrating with
		respect to~$x$ and using~\eqref{eqn:9-11}, we obtain
		\begin{equation*}
			\tfrac{3}{2}(2 - \varepsilon) \omega_{d}(l/4)^{d}
			\leq \int_{B_{(1/4 + 2 \eta)l}(z)} \lvert Du \rvert
			\leq (2 \omega_{d} + o(1))(1/4 + 2 \eta)^{d}l^{d} .
		\end{equation*}
		Dividing by~$\omega_{d}(l/4)^{d}$ and
		letting~$l \to \infty$, $\eta \downarrow 0$
		and~$\varepsilon \downarrow 0$ in~turn yields the
		contradiction~$3 \leq 2$.
		
		To iterate this estimate, define~$l' = l/4$
		and~$a' = (1 - \omega/2)a$. Shift the center vertically
		by~$\pm \omega a/2$ to the midpoint of the new interval. The new balls
		have radius~$r' = r/[16(1 - \omega/2)]$. For horizontal
		distance~$s \in [l/4, r']$, the difference between the heights of the
		two spherical caps above their lowest points is
		\begin{equation*}
			\int_{0}^{s} v \left((r'^{2} - v^{2})^{-1/2} - (r^{2} - v^{2})^{-1/2} \right)dv
			\geq \frac{s^{2}}{2}(1/r' - 1/r)
			\geq \frac{16(1 - \omega/2) - 1}{32C'}a .
		\end{equation*}
		After decreasing~$\omega$, this exceeds the possible inward
		shift~$\omega a$. The top of the new upper ball lies below the center
		of the old upper ball. Then the new upper ball lies inside the old one
		for~$s \geq l/4$. For~$s < l/4$ the part below
		$l/4$ is in the positive phase by the improved interval and the sign
		above $a$. The old ball covers the rest, since its lower boundary is
		at~most $a + l^{2}/(16r) < l/4$. Reflection proves the lower inclusion.
		In the shifted cylinder no additional zeros occur, by the old bound wherever
		$\lvert t \rvert \geq l/4$.
		
		By changing the last~coordinate direction we next improve the estimate at a~smaller radius.
		Define~$\alpha = 1/4$ and~$\beta = 3/8$. Suppose
		that~$\theta \geq \theta_{0} > 0$,
		that~$\epsilon = \theta/L$ is small, and that
		\begin{equation} \label{eqn:9-13}
			\lvert \nu \cdot P \rvert \leq \theta \max \{1, (\lvert P \rvert/L)^{1 + \beta}\}
			\qquad (P \in Z).
		\end{equation}
		Assume also $u(\pm L \nu/2)$ have signs $\pm$,
		respectively. We claim that for~some fixed~$0 < \lambda_{0} < 1/8$ the
		bound in~\eqref{eqn:9-13} and the two sign conditions hold with
		\begin{equation*}
			L' = \lambda_{0} L, \qquad
			\theta' = \lambda_{0}^{1 + \alpha} \theta, \qquad
			\lvert \nu' - \nu \rvert \leq C \epsilon
		\end{equation*}
		when~$\epsilon$ is sufficiently small depending
		on~$\theta_{0}$.
		
		If this were not true, we could find a~sequence with~$\epsilon \to 0$
		for which the conclusion fails. After a~rotation, we may assume
		that~$\nu = e_{n}$. If~$\lvert x \rvert \leq 3L/4$
		and~$\lvert t \rvert \leq L/2$, then all zeros
		satisfy~$\lvert t \rvert \leq \theta$. By the sign conditions, there is
		at~least one zero on each vertical line in this cylinder.
		
		We first verify that the following balls lie in the required regions.
		For~$\lvert x_{0} \rvert \leq L/2$, an integer
		$m \geq 0$ fixed independently of~$\epsilon$ and
		\begin{equation*}
			H_{m} = M2^{3m/2} \theta, \qquad 0 < r_{m} \leq 2^{m/2}L^{2}/\theta ,
		\end{equation*}
		the balls centered at $(x_{0}, \pm(H_{m} + r_{m}))$ of
		radius~$r_{m}$ lie in the indicated phases if~$M$
		is a sufficiently large fixed constant. In~fact a~zero in~either ball would satisfy
		$\lvert P \rvert/L \leq C_{m}/\epsilon$. By~\eqref{eqn:9-13},
		$\lvert t \rvert/L \leq o(1)(1 + \lvert P \rvert/L)$
		since~$\beta < 1$. Writing
		$s = \lvert x - x_{0} \rvert/L$, we have
		$\lvert P \rvert/L \leq 3(1 + s)$ and
		\begin{equation*}
			M2^{3m/2} + 2^{-1 - m/2}s^{2}
			\leq \lvert t \rvert/\theta \leq C(1 + s^{1 + \beta}).
		\end{equation*}
		Setting~$s = 2^{m} v$ and dividing by~$2^{3m/2}$,
		we use~$1 + \beta < 3/2$ to
		obtain~$M + v^{2}/2 \leq C(1 + v^{1 + \beta})$. This is impossible
		for~$M$ sufficiently large, independently of~$m$.
		Evaluating the signs on the central line just beyond~$\pm H_{m}$ yields
		the required conclusion.
		
		Take~$l = c_{0}L$ and~$a = M \theta$
		with~$c_{0} < 1/8$ and~$C'c_{0}^{2} \leq M$. We
		may then apply the oscillation estimate at each such~$x_{0}$.
		After~$k$ iterations the oscillation
		of~$t/\theta$ on the ball of
		radius~$c_{0} 4^{-k}L$ is
		at~most~$2M(1 - \omega/2)^{k}$. For fixed~$k$,
		the height parameters remain bounded~below
		by~$M(1 - \omega/2)^{k} \theta_{0}$ while the aspect ratios tend
		to~zero.
		
		Over the smaller base, all original zeros
		with~$\lvert t \rvert \leq \theta$ lie in the shifted cylinders for
		large~$L$. By compactness, in the
		coordinates~$(x/L, t/\theta)$ these zeros converge along a~subsequence
		to the graph of a~continuous function~$w$
		on~$B_{1/2}^{d}$. Indeed, the oscillation estimate forces each vertical
		section of any Hausdorff limit to consist of a~single point. We
		have~$w(0) = 0$ and~$\lvert w \rvert \leq 1$.
		
		To prove that~$w$ is harmonic, consider a~quadratic
		polynomial~$P$ touching~$w$ from below
		at~$x_{0}$. We must show that~$\Delta P \leq 0$
		and establish the reverse inequality for contact from above.
		Suppose~$\tau = \Delta P > 0$. By subtracting a sufficiently small
		multiple of~$\lvert x - x_{0} \rvert^{2}$ from the polynomial, we can
		make the contact strict and still have~$\tau > 0$. Choose a~small
		closed~ball $\overline{B}_{r}(x_{0}) \subset B_{1/2}^{d}$ and minimize
		$t/\theta - P(x/L)$ on the compact~set of zeros with
		$x/L \in \overline{B}_{r}(x_{0})$
		and~$\lvert t \rvert \leq \theta$. By strict contact the minimizing
		points~$(Lx_{i}, b_{i})$
		satisfy~$x_{i} \to x_{0}$,
		$\lvert b_{i} \rvert \leq \theta$. After horizontal translation and
		rotation the touching polynomial in the original variables is
		\begin{equation*}
			b_{i} + b' \cdot x + \tfrac{1}{2} \sum_{k = 1}^{d} a_{k} x_{k}^{2}, \qquad
			\lvert b' \rvert \leq K \theta/L, \quad \lvert a_{k} \rvert \leq K \theta/L^{2}, \quad
			\sum_{k = 1}^{d} a_{k} = \tau \theta/L^{2},
		\end{equation*}
		where~$K$ bounds $\lvert DP \rvert$
		and~$\lvert D^{2}P \rvert$ in that ball.
		Choose~$\delta > 0$ small, $c = \delta^{3/2}$,
		$\bar{l} = cL$, $\bar{\theta} = M \theta$,
		$\bar{R} = \bar{l}^{2}/\bar{\theta}$. For~$c$
		small~enough this contact is from below throughout the ball of
		radius~$\bar{l}$. Indeed, for large~$i$ we
		have~$\lvert x_{i} - x_{0} \rvert + c < r$
		and~$\lvert x_{i} \rvert + c < 1$. Then every zero in that ball
		satisfies~$\lvert t \rvert \leq \theta$ by~\eqref{eqn:9-13}, so it was
		included in the minimum. The part below the polynomial is
		in~$\{u < 0\}$ by the lower cap sign. We have
		\begin{equation*}
			\frac{\bar{l}^{3}}{\bar{R}} = cLM \theta \longrightarrow \infty, \qquad
			\frac{\bar{l}}{\bar{R}} = \frac{M \epsilon}{c} \longrightarrow 0, \qquad
			\bar{R}\max_{k} \lvert a_{k} \rvert \leq Kc^{2}/M \leq \delta, \qquad
			\frac{\bar{R} \lvert b' \rvert}{\bar{l}} \leq Kc/M \leq \delta .
		\end{equation*}
		The balls checked above at horizontal center $Lx_{i}$ include the two
		required balls with~$m = 0, m(\delta)$ and
		$r_{m} = 2^{m/2} \bar{R}$. For fixed~$\delta$ we
		first take~$L$ large, so~that
		$\bar{R}^{1/3} \leq \bar{l} \leq \delta^{3} \bar{R}$ by the preceding
		limits. Also $\lvert b_{i} \rvert \leq \theta \leq \bar{\theta}$.
		By~\cite[Proposition~4.1]{SavinHalf},
		\begin{equation*}
			\tau \delta^{3}/M = \bar{R} \sum_{k = 1}^{d} a_{k} \leq \delta^{4},
		\end{equation*}
		which is impossible for~$\delta < \tau/M$. Reflection yields the reverse
		inequality for contact from above. Then~$w$ is a~viscosity solution
		of~$\Delta w = 0$, so~$w$ is harmonic.
		
		Let~$v_{0} = Dw(0)$. By the interior estimates,
		$\lvert v_{0} \rvert \leq C$ and
		$\lvert w(x) - v_{0} \cdot x \rvert \leq C \lvert x \rvert^{2}$
		for~$\lvert x \rvert \leq 1/4$.
		Define~$\nu' = (-\epsilon v_{0}, 1)/(1 + \epsilon^{2} \lvert v_{0} \rvert^{2})^{1/2}$.
		For~$P \in Z$ write~$s = \lvert P \rvert/L$. By
		convergence to the graph of~$w$ in the first~case and
		by~\eqref{eqn:9-13} in the second, we obtain
		\begin{align*}
			\lvert \nu' \cdot P \rvert/\theta \leq
			\begin{cases}
				Cs^{2} + o(1), &s \leq 1/4,\\
				\max \{1, s^{1 + \beta}\} + Cs \leq C_{1}s^{1 + \beta}, &s \geq 1/4 .
			\end{cases}
		\end{align*}
		Choose~$\lambda_{0}$ so small that
		$C \lambda_{0}^{1 - \alpha} + C_{2} \lambda_{0}^{\beta - \alpha} < 1/2$,
		where~$C_{2} = \max (C, C_{1})$.
		For~$s \leq \lambda_{0}$ the first~bound is at~most
		$\lambda_{0}^{1 + \alpha}$ for large~$i$.
		For~$s > \lambda_{0}$ we use
		$s^{2} \leq s^{1 + \beta}$ when~$s \leq 1/4$ and
		obtain the bound $\lambda_{0}^{\alpha - \beta}s^{1 + \beta}$, absorbing
		the~$o(1)$ term. These are exactly the two required estimates. The
		points~$\pm L'\nu'/2$ are in the old caps
		$\{\pm t > \theta\} \cap B_{L}$. This proves the claim.
		
		We now iterate the estimate to show that~$Z$ is a~hyperplane.
		Given~$\theta_{0} > 0$, choose~$\epsilon > 0$
		small~enough for the claim to hold.
		Define~$L = \epsilon^{1/\beta}R_{j}/2$,
		$\theta = \epsilon L$ and~$\nu = \nu_{j}$.
		If~$\lvert P \rvert < R_{j}$, then for~all sufficiently
		large~$j$ we
		have~$\lvert \nu \cdot P \rvert \leq \delta_{j}R_{j} < \theta$.
		If~$\lvert P \rvert \geq R_{j}$, then
		$\theta(\lvert P \rvert/L)^{1 + \beta} = \epsilon(\lvert P \rvert/L)^{\beta} \lvert P \rvert \geq \lvert P \rvert$.
		The sign conditions also hold. We repeat the argument until the first time that the
		height~$\theta_{*}$ is less~than~$\theta_{0}$.
		Since $\theta'/L' = \lambda_{0}^{\alpha} \theta/L$, we may apply the
		claim at each step. Then we have
		\begin{equation*}
			\lambda_{0}^{1 + \alpha} \theta_{0} \leq \theta_{*} < \theta_{0}, \qquad
			L_{*} = L(\theta_{*}/\theta)^{1/(1 + \alpha)} \longrightarrow \infty .
		\end{equation*}
		Let~$\theta_{0} \downarrow 0$, choosing~$j$
		sufficiently large at each step that~$L_{*} \to \infty$. Passing to
		a~subsequence, we may assume that the final normals converge
		to~$\nu_{\infty}$. Within~$B_{L_{*}}$ the two
		caps have opposite signs by connectedness and the sign condition. Each~fixed point
		with~$\pm X \cdot \nu_{\infty} > 0$ eventually lies in the
		corresponding cap. Continuity yields~$Z = \{X \cdot \nu_{\infty} = 0\}$.
		
		Returning to the original scale and rotating the coordinates, we may assume
		that~$Z = \{t = 0\}$ and~$u > 0$
		on~$\{t > 0\}$. By~\eqref{eqn:9-12}, we have
		\begin{equation*}
			\sup_{x} \lvert u(x, t) - \operatorname{sgn}t \rvert \leq C/(1 + \lvert t \rvert) \qquad (t \ne 0).
		\end{equation*}
		Since $-(-\Delta)^{1/2}u = W'(u)$,
		$\inf_{\lvert r \rvert \geq 1}W''(r) = 2$ and
		$u \in W^{3, \infty}$ by~\textbf{\cref{lem:2-3}}, we can
		apply~\cite[Theorem~1.2 and (3.1)]{FarinaValdinoci2011}.
		Then~$u(x, t) = v(t)$ with~$v' > 0$.
		Since~$v(0) = 0$, by~\eqref{eqn:2-5} and~\textbf{\cref{lem:2-5}}, we
		obtain~$v = q$.
	\end{proof}
	
	\section{The heights of the layers for the half-Laplacian}\label{sec:10}
	\subsection{Choice of radii and coordinates}\label{subsec:10-1}
	Assume henceforth that~$m \geq 2$. We shall derive a contradiction.
	After a~translation we may suppose that~$u(0) = 0$.
	For~$r \geq e$, define the matrix~$T_{r}$ and the
	functions~$E$ and~$S_{0}$ by
	\begin{equation*}
		T_{r} = \int_{B_{r}} \nu \otimes \nu \, d \mu, \quad
		E(r) = \operatorname{tr}T_{r} - \lambda_{1}(T_{r}), \qquad
		S_{0}(r) = E(r) + \frac{r^{d}}{\log r}.
	\end{equation*}
	The fixed-center result in~\textbf{Subsection~\ref{subsec:9-6}}
	yields~$E(r) = o(r^{d})$
	and~$r^{-d} \operatorname{tr}T_{r} \to 2m \omega_{d}$. We first choose
	a~sequence~$R = R_{j} \to \infty$ such~that
	\begin{equation} \label{eqn:10-1}
		S_{0}(r) \leq S_{0}(R)
		\begin{cases}
			(r/R)^{d - 3/2} &(e \leq r \leq R),\\
			(r/R)^{d} &(r \geq R).
		\end{cases}
	\end{equation}
	Since~$S_{0}(r)/r^{d - 3/2} \to \infty$, for~each sufficiently
	large~$j$ we can take~$r_{j}$ to be the first
	radius where this quotient equals~$j$.
	Since~$S_{0}(r)/r^{d} \to 0$, this latter quotient attains its maximum
	on~$[r_{j}, \infty)$ at some~$R \geq r_{j}$.
	For~$r_{j} \leq r \leq R$ we have
	$S_{0}(r)/r^{d - 3/2} \leq r^{3/2}S_{0}(R)/R^{d} \leq S_{0}(R)/R^{d - 3/2}$.
	If~$e \leq r < r_{j}$, then
	$S_{0}(r)/r^{d - 3/2} \leq j \leq S_{0}(R)/R^{d - 3/2}$.
	For~$r \geq R$, the second inequality follows from the choice
	of~$R$.
	
	Choose as the last~coordinate direction a~unit eigenvector of~$T_{R}$
	corresponding to~$\lambda_{1}(T_{R})$. Define
	\begin{equation*}
		X = (x, t), \quad \xi = x/R, \quad \ell = \log R, \quad a^{2} = R^{-d}S_{0}(R),
		\quad D = aR, \quad w = t/D, \quad S = a^{2} R^{d} \ell .
	\end{equation*}
	Then $1/\sqrt{\ell} \leq a \to 0$. Passing to a~subsequence, we have
	\begin{equation*}
		\lambda_{j} = \frac{R^{d}}{S} = \frac{1}{a^{2} \ell}
		= \frac{R^{2}}{D^{2} \log R} \longrightarrow \lambda \in [0, 1].
	\end{equation*}
	By the choice of the last~axis,
	$\int_{B_{R}} \lvert \nu_{x} \rvert^{2} \, d \mu = E(R) = a^{2}R^{d} - R^{d}/\ell$.
	Hence
	\begin{equation} \label{eqn:10-2}
		\int_{B_{R}} \nu_{t} \nu_{x} \, d \mu = 0, \qquad
		\frac{1}{a^{2}R^{d}} \int_{B_{R}} \lvert \nu_{x} \rvert^{2} \, d \mu = 1 - \lambda_{j}.
	\end{equation}
	
	\subsection{Tilt and height}\label{subsec:10-2}
	For~$r \geq D$, let~$e_{r}$ be a~unit eigenvector
	of~$T_{r}$ corresponding to~$\lambda_{1}(T_{r})$.
	Define~$\epsilon(r) = a \max (1, (R/r)^{3/4})$.
	Whenever~$r \leq t' \leq 2r$, we have
	\begin{equation*}
		c r^{d} \lvert e_{r} \otimes e_{r} - e_{t'} \otimes e_{t'} \rvert^{2}
		\leq C(E(r) + E(t')) \leq C r^{d} \epsilon(r)^{2} .
	\end{equation*}
	Indeed,
	$\lvert \nu \otimes \nu - e_{r} \otimes e_{r} \rvert^{2} = 2(1 - \lvert \nu \cdot e_{r} \rvert^{2})$.
	After integration over $B_{r}$ the squared triangle inequality yields
	\begin{equation*}
		\mu(B_{r}) \lvert e_{r} \otimes e_{r} - e_{t'} \otimes e_{t'} \rvert^{2}
		\leq 4E(r) + 4E(t').
	\end{equation*}
	The desired estimate follows from~\eqref{eqn:10-1}
	and~$\mu(B_{r}) \geq cr^{d}$. Summing over dyadic radii
	between~$r$ and~$R$, we
	bound~$\lvert e_{r} \otimes e_{r} - e_{R} \otimes e_{R} \rvert$
	by~$C \epsilon(r) \sum_{k \geq 0}2^{-3k/4}$
	if~$r \leq R$ and by~$Ca(1 + \log (r/R))$
	if~$r \geq R$. Hence
	\begin{equation} \label{eqn:10-3}
		\int_{B_{r}} \lvert \nu_{x} \rvert^{2} \, d \mu \leq
		\begin{cases} C r^{d} \epsilon(r)^{2} &D \leq r \leq R,\\
			C r^{d} a^{2}(1 + \log (r/R))^{2} &r \geq R .
		\end{cases}
	\end{equation}
	In~particular, for~$D \leq r \leq AR$ with~$A$
	fixed, every limit after division by~$r$ is the horizontal plane with
	multiplicity~$m$,
	since~$\epsilon(D) = a^{1/4} \to 0$. A contradiction argument yields
	uniform confinement of the zeros and uniform convergence off the plane throughout this range.
	
	We claim that for~every fixed~$A \geq 1$,
	\begin{equation} \label{eqn:10-4}
		\int_{B_{AR}} \lvert t \rvert \, d \mu \leq C_{A} D R^{d} .
	\end{equation}
	To prove~\eqref{eqn:10-4}, choose smooth cutoffs~$\chi$
	and~$\zeta$ equal to~one on the unit balls and zero outside the balls
	of radius two in~$\R^{d}$ and~$\R$, respectively.
	Define~$k_{r} = \chi(x/r)\zeta(t/r)$
	and~$I(r) = r^{-d} \int \lvert t \rvert k_{r} \, d \mu$.
	Differentiation in~$r$ yields
	\begin{equation*}
		I'(r) = -r^{-d} \int \frac{\lvert t \rvert}{r}
		\bigl[(d \chi + (x/r) \cdot D \chi)\zeta + \chi \, (t/r)\zeta'\bigr] \, d \mu ,
	\end{equation*}
	where~$\chi$ and~$\zeta$ are evaluated
	at~$x/r$ and~$t/r$, respectively. In this
	cylinder the support of~$\zeta'(t/r)$ stays at distance
	at~least~$cr$ from the zeros, so~\eqref{eqn:9-1} bounds the last~term
	by~$O_{A}(1/r)$. To estimate the first~term we use the following vector
	field in~\eqref{eqn:9-6}.
	\begin{equation*}
		Y = (x, 0) \, k_{r} \, \frac{\sqrt{t^{2} + (r/\log r)^{2}}}{r} .
	\end{equation*}
	We have~$\lvert DY \rvert \leq C$
	and~$\lvert D^{2}Y \rvert \leq C \log r/r$.
	Applying~\textbf{\cref{lem:9-1}} to each~component of~$DY$ at
	scale~$r$ and
	using~$\int_{B_{3r}}W(u) \leq C r^{d}$ yields
	\begin{equation*}
		0 = \int (eI_{n} - M):DY
		= \frac{\log r}{\pi} \int (I_{n} - \nu \otimes \nu):DY \, d \mu
		+O(r^{d} \log \log r).
	\end{equation*}
	In~particular,
	\begin{equation*}
		r^{-d} \left\lvert \int (I_{n} - \nu \otimes \nu):DY \, d \mu \right\rvert 
		\leq C \frac{\log \log r}{\log r}.
	\end{equation*}
	By~\eqref{eqn:10-3}, the error in replacing $\nu \otimes \nu$
	by~$e_{t} \otimes e_{t}$ is at~most
	$C_{A} \epsilon(r)$. Since
	$0 \leq \sqrt{t^{2} + (r/\log r)^{2}} - \lvert t \rvert \leq r/\log r$,
	the resulting horizontal divergence differs from the first integrand
	in~$-I'(r)$ by~$O(1/\log r)$.
	Since~$I(D) \leq CD$ and $\log r \asymp \ell$
	for~$D \leq r \leq AR$, we obtain
	\begin{align*}
		I(AR) &\leq CD + C_{A} \int_{D}^{AR}
		\left(\epsilon(r) + \frac{\log \ell}{\ell} \right) \, dr,\\
		\int_{D}^{AR} \epsilon(r) \, dr
		&= 4aR \bigl(1 - (D/R)^{1/4} \bigr) + (A - 1)aR \leq (A + 3)D.
	\end{align*}
	Since $R \log \ell/\ell \leq D \log \ell/\sqrt{\ell} = o(D)$
	and~$k_{AR} = 1$ on~$B_{AR}$, this
	proves~\eqref{eqn:10-4}.
	
	\subsection{The energy of the first six derivatives}\label{subsec:10-3}
	Let~$V = D_{x}U$, $H = U_{t}$,
	$Z = (V, aH)$. If~$\psi$ is supported
	in~$B_{AR}$, $\lvert \psi \rvert \leq 1$ and
	$\lvert D \psi \rvert \leq \ell^{k}/R$ with
	fixed~$k$, then
	\begin{align}
		\int \psi \lvert V \rvert^{2} \, dX \, dy
		&= \frac{\ell}{\pi} \int \psi \lvert \nu_{x} \rvert^{2} \, d \mu + o(S), \label{eqn:10-5}\\
		\int \psi HV \, dX \, dy
		&= \frac{\ell}{\pi} \int \psi \nu_{t} \nu_{x} \, d \mu + o(S/a). \label{eqn:10-6}
	\end{align}
	For~$\ell^{B} \leq y \leq R/\ell^{B}$, we
	apply~\textbf{Lemma~\ref{lem:9-1}} with~$M_{0} = 4$. To treat the other
	values of~$y$, we first show that
	for~$0 < y \leq R$,
	\begin{equation*}
		\int_{B_{AR}} \lvert V(X, y) \rvert \, dX \leq C_{A} R^{d}(a + y/R), \qquad
		\lvert V \rvert \leq C/(1 + y).
	\end{equation*}
	To prove the first~estimate, split~$P_{y}*D_{x}u$ using a~smooth~cutoff
	equal to~one on~$B_{(A + 1)R}$ and zero
	outside~$B_{(A + 2)R}$. For the first~part, Cauchy--Schwarz
	and~\eqref{eqn:10-3}
	yield~$\int_{B_{(A + 2)R}} \lvert D_{x}u \rvert \leq C_{A} aR^{d}$. For
	the second, integrate by parts and
	use~$\int_{\lvert Z' \rvert > R} \lvert DP_{y}(Z') \rvert \, dZ' \leq Cy/R^{2}$.
	For~any fixed~$0 < \delta < 1$, let
	$J = (0, \ell^{B}) \cup (R/\ell^{B}, \delta R)$. Then we have
	\begin{equation*}
		\frac{1}{S} \int_{J} \int_{B_{AR}} \lvert V \rvert^{2}
		\leq \frac{C_{A}}{a^{2} \ell} \int_{J} \frac{a + y/R}{1 + y} \, dy
		\leq C_{A, B} \left(\frac{\log \ell}{\sqrt{\ell}} + \delta + \frac{\ell^{B}}{R} \right).
	\end{equation*}
	For~$y \geq \delta R$ write~$y = Rr$. Every
	limiting trace depends only on~$t/R$, so
	$R V(RX, Rr) \to 0$ by the Poisson formula. Since
	$\lvert R V(RX, Rr) \rvert \leq C/r$, dominated convergence yields
	\begin{equation*}
		R^{-d} \int_{\delta R}^{\infty} \int_{B_{AR}} \lvert V \rvert^{2}
		= \int_{\delta}^{\infty} \int_{B_{A}} \lvert R V(RX, Rr) \rvert^{2} \, dX \, dr \longrightarrow 0.
	\end{equation*}
	Letting~$\delta \downarrow 0$ and
	using~$R^{d} \leq S$, we see that the integral
	of~$\lvert V \rvert^{2}$ over the two remaining intervals
	is~$o(S)$. By Cauchy--Schwarz the corresponding integral
	of~$\lvert HV \rvert$ is
	at~most~$o(S^{1/2})(C_{A} R^{d} \ell)^{1/2} = o(S/a)$.
	Replacing~$\ell - 2B \log \ell$ by~$\ell$ in the
	leading terms introduces errors of~order~$O(S \log \ell/\ell)$
	and~$O((S/a) \log \ell/\ell)$, respectively.
	In~particular,~\eqref{eqn:9-4} yields
	\begin{equation} \label{eqn:10-7}
		\int_{B_{AR} \times (0, \infty)}(\lvert Z \rvert^{2} + R^{2} \mathcal{A}_{Z}) \leq C_{A} S .
	\end{equation}
	
	\subsection{Points where the gradient is small}\label{subsec:10-4}
	In this and the next two subsections we select a~regular
	level~$\Sigma_{Y, c}$
	with~$1/4 \leq \tau \leq 1/3$, $Y = R^{\tau}$
	and~$\lvert c \rvert \leq 1/3$. In preparation for the implicit function
	theorem, we bound the number of balls needed to cover the points where the gradient is small.
	Let $0 < b_{0} < \min_{\lvert c \rvert \leq 1/3} b(c)/4$. We call
	$P$ exceptional
	if~$\lvert U(P, Y) \rvert \leq 1/3$
	and~$Yg(P) \leq 2b_{0}$.
	
	We claim that there are constants~$C_{1} > 2$
	and~$c_{1} > 0$ with the following property. Fix any sufficiently
	large~$K$. For~all sufficiently large~$Y$,
	depending on~$K$, every exceptional point~$P$
	satisfies
	\begin{equation} \label{eqn:10-8}
		\iint_{\substack{X, X' \in B_{KY}(P)\\
				Y/C_{1} < \lvert X - X' \rvert < C_{1}Y}}
		K_{n}(X - X')(1 - \nu(X) \cdot \nu(X')) \, d \mu(X) \, d \mu(X')
		\geq c_{1} K^{d} Y^{d - 2}.
	\end{equation}
	Let~$Y \to \infty$ along an arbitrary sequence and choose a
	corresponding exceptional point~$P$ at each height.
	Translate~$P$ to the~origin and divide the coordinates
	by~$Y$. By~\textbf{Section~\ref{sec:9}} we may pass to a~subsequence
	along which the measures~$Y^{-d} \mu$ converge to twice the
	area~measure of a~family of parallel planes counted with multiplicity. The vector
	measures~$Y^{-d}Du \, dX$ converge to the distributional gradient of
	the limiting trace. This trace is constant on each~component of the complement of the planes,
	with value~$\pm 1$. On each plane its distributional gradient has
	density~$2s_{i} e$, where~$s_{i} = 0, 1$
	or~$-1$ and~$e$ is a~common unit~normal. At
	height one both the extension and its first derivatives converge. We first show that for~some
	fixed~$C_{2}$, either a~plane in~$B_{C_{2}}$ has
	multiplicity greater than~$\lvert s_{i} \rvert$ or two~planes in the
	ball have opposite nonzero signs. Otherwise, since the nonzero jumps alternate, the~trace in
	the ball would be constant or have a~single step. By the Poisson formula the contribution
	from outside the ball to the value and gradient at~$(0, 1)$
	is~$O(1/C_{2})$. A~constant trace would
	contradict~$\lvert U(P, Y) \rvert \leq 1/3$ for
	large~$C_{2}$. For a~single step, the formula
	for~$b(c)$ yields a contradiction
	to~$Yg(P) \leq 2b_{0}$.
	
	If a~plane satisfies the strict multiplicity inequality, take both points on that plane. In
	the case of opposite signs, take one point on each plane. In rescaled variables the limiting
	difference of the product
	measures~$d \mu \, d \mu' - Du \cdot Du' \, dX \, dX'$ has
	density~$4(m_{i} m_{l} - s_{i} s_{l}) \geq 4$ on these pairs,
	where~$m_{i}$ denotes the multiplicity. We restrict the tangential
	position to~$B_{K/2}^{d}$ and the tangential difference
	to~$1 < \lvert z \rvert < 2$.
	If~$C_{1} > 4C_{2} + 4$, then the kernel is bounded below there by
	a~positive constant. Since the difference of measures is nonnegative before taking the limit,
	by weak convergence on compact subsets away from the diagonal, we obtain a~lower bound of the
	form~$cK^{d}$ in the rescaled variables. This proves~\eqref{eqn:10-8}.
	
	Integrate the left-hand side of~\eqref{eqn:10-8} over~$B_{2AR}^{2}$
	with the~same restriction on the distance, and then in~$\tau$. For
	fixed~$b = \lvert X - X' \rvert > 0$, this restriction is equivalent to
	\begin{equation*}
		(\log b - \log C_{1})/\ell < \tau < (\log b + \log C_{1})/\ell.
	\end{equation*}
	This interval has length~$2 \log C_{1}/\ell$, so~\eqref{eqn:9-7} bounds
	the integral by~$C_{A} R^{d - 2}$. In the next subsection we
	choose~$\tau$ so~that the~same bound holds at the chosen height on
	every fixed~ball, possibly with larger constants. For such a~$\tau$,
	take a~maximal disjoint family of balls of radius~$KY$ centered at
	exceptional points in~$B_{AR}$. If~$N_{A}$
	denotes their number, then~\eqref{eqn:10-8}
	yields~$c_{1}N_{A}K^{d}Y^{d - 2} \leq C_{A} R^{d - 2}$, or equivalently,
	\begin{equation} \label{eqn:10-9}
		N_{A} (KY/R)^{d - 2} \leq C_{A}/K^{2} .
	\end{equation}
	The concentric balls of radius~$3KY$ cover all the exceptional points.
	We specify the order of the choices of $K$ and $R$ below.
	
	\subsection{Choice of the level}\label{subsec:10-5}
	We now choose the height and level. Combining~\eqref{eqn:10-7} with the
	identity~$d \tau = dY/(Y \ell)$ yields
	\begin{equation*}
		\int_{1/4}^{1/3}Y \int_{B_{AR}}(\lvert Z \rvert^{2} + R^{2} \mathcal{A}_{Z})(X, Y)
		\, dX \, d \tau \leq C_{A} S/\ell = C_{A}a^{2} R^{d}.
	\end{equation*}
	By Chebyshev's inequality in~$\tau$ we can also require
	\begin{equation*}
		Y \int_{B_{AR}}(\lvert Z \rvert^{2} + R^{2} \mathcal{A}_{Z})(X, Y) \, dX
		\leq C_{A} a^{2}R^{d} .
	\end{equation*}
	We also require that the exceptional values of $c$ in
	\textbf{\cref{lem:9-2}} occupy a small part of the interval of levels.
	After choosing the disjoint balls, we take a regular value $c$ for which,
	on~$\Sigma = \Sigma_{Y, c}$,
	\begin{equation} \label{eqn:10-10}
		\frac{Y}{a^{2} R^{d}} \int_{\Sigma \cap B_{AR}}
		\frac{\lvert Z \rvert^{2} + R^{2} \mathcal{A}_{Z}}{g} \, dS \leq C_{A}, \qquad
		\sum_{P} \mathcal{H}^{d}(\Sigma \cap B_{6KY}(P)) \leq C N_{A_{*}}(KY)^{d} .
	\end{equation}
	To see that such a~$c$ exists, integrate in~$c$.
	For the first~inequality, apply the coarea~formula and the preceding bound on each~fixed
	ball. In the second, sum over the centers of the disjoint balls chosen
	in~$B_{A_{*}R}$. Since~$g \leq P_{Y}*h$, Fubini's
	theorem and~\eqref{eqn:9-2}
	yield~$\int_{B_{6KY}(P)}g \leq \int P_{Y}(H)V_{P - H}(6KY) \, dH \leq C(KY)^{d}$.
	The second~estimate now follows from the coarea~formula.
	
	We detail the simultaneous choices. Write $I=[1/4,1/3]$ and
	$J=[-1/3,1/3]$. At step $j$ take $A_*=j+2$.
	For each integer $2\leq A\leq A_*$ choose
	$0<\delta_A<1/12$ in~\textbf{\cref{lem:9-2}}, independently of $j$.
	Denote its exceptional subset of $I\times J$ by $E_A(R)$.
	First enlarge the constants in the two bounds in $\tau$ and the
	first bound in~\eqref{eqn:10-10} so that each excludes a proportion
	at most $2^{-A-5}$ in the corresponding interval.
	For the second bound in~\eqref{eqn:10-10} exclude at most $1/8$ of $J$.
	Choose $K=K_j\geq j$ so large that $C_{A_*}/K^2\leq1/j$
	in~\eqref{eqn:10-9}. Along the sequence in~\eqref{eqn:10-1}
	choose $R=R_j$ large enough for~\eqref{eqn:10-8} to hold for this $K$,
	for $K R^{1/3}\leq R^{1/2}$, and for
	\[
	\left\lvert \mathcal B_R\right\rvert
	\leq\sum_{A=2}^{A_*} C_A R^{-\delta_A}
	\leq\frac{\lvert I\rvert\lvert J\rvert}{64},
	\qquad \mathcal B_R=\bigcup_{A=2}^{A_*}E_A(R).
	\]
	By Fubini's theorem,
	\[
	\left\lvert\{\tau\in I:\lvert \mathcal B_R(\tau)\rvert>\lvert J\rvert/8\}\right\rvert
	\leq 8\lvert \mathcal B_R\rvert/\lvert J\rvert\leq \lvert I\rvert/8,
	\qquad \mathcal B_R(\tau)=\{c:(\tau,c)\in \mathcal B_R\}.
	\]
	Since $\sum_{A\geq2}2^{-A-5}=1/64$, both choices leave a positive
	measure of parameters. Sard's theorem allows us to choose $c$ regular.
	For each fixed $A$ we may use the pairing on $B_{AR}$, enlarging
	$A$ first if needed. The pairings on different balls need not agree.
	Indeed, each calculation uses one pairing on a fixed larger ball, where
	\[
	YR^{4\delta_A}\leq R^{2/3},\qquad
	\frac{C_A R^{d-\delta_A}}{a^2 R^d}
	\leq C_A(\log R)R^{-\delta_A}\longrightarrow0 .
	\]
	
	Let~$\zeta_{j}$ be a~smooth function equal to~zero in the balls of
	radius~$3KY$ and one outside the balls of
	radius~$4KY$, with
	$\lvert D\zeta_{j} \rvert \leq C/(KY)$. Since the enlarged balls have
	bounded overlap, we can take the product of the individual cutoffs. By~\eqref{eqn:10-9}, we
	have $\delta_{j} = N_{A_{*}}(KY/R)^{d - 2} \to 0$.
	Since~$KY \leq R^{1/2}$ and~$a^{2} \geq 1/\ell$,
	by~\eqref{eqn:10-10}, we obtain
	\begin{align*}
		R^{-d} \mathcal{H}^{d}(\Sigma \cap \{\zeta_{j} < 1\})
		&\leq C\delta_{j}(KY/R)^{2} = o(a^{2}),\\
		R^{2 - d} \int_{\Sigma} \lvert D\zeta_{j} \rvert^{2} \, dS
		&\leq C\delta_{j} = o(1).
	\end{align*}
	On the rescaled base we choose a~Lipschitz cutoff~$\zeta_{j}^{*}$ that
	vanishes on the projections of the quadruple balls and equals one outside their doubles,
	with~$\zeta_{j}^{*} \to 1$
	in~$H^{1}_{\mathrm{loc}}$. Indeed, take the minimum of the individual
	cutoffs. The integral of the squared gradient is
	at~most~$C N_{A_{*}}(KY/R)^{d - 2} = o(1)$ and the volume removed is
	at~most~$C N_{A_{*}}(KY/R)^{d} = o(1)$.
	
	\subsection{Large slopes}\label{subsec:10-6}
	Define~$\gamma = \lvert Z(X, Y) \rvert$. By the choice of the exceptional
	balls, in each~fixed rescaled box we have~$2b_{0} < Yg \leq C$
	on~$\{\zeta_{j} > 0\} \cap \Sigma$ for~all
	large~$j$. We claim that for~each
	fixed~$A \geq 1$,
	\begin{equation} \label{eqn:10-11}
		\limsup_{j} R^{-d} \int_{\Sigma \cap B_{AR} \cap \{\lvert N_{x} \rvert > La\}}
		\frac{\lvert N_{x} \rvert^{2}}{a^{2}} \, dS
		\leq C_{A} L^{-2/(d - 2)} \qquad (L \geq 1).
	\end{equation}
	To prove this, define~$F(x, s) = U(x, as, Y)$,
	so~that~$D_{x, s}F = Z$. Let~$M = \{F = c\}$.
	Complete an orthonormal basis of the tangent~space of~$M$ by
	adjoining~$Z/\gamma$ as the last vector. In this basis the Hessian
	of~$F$ takes the
	form~$\left(\begin{smallmatrix}B &b\\b^{T} &c\end{smallmatrix} \right)$.
	Then $\lvert B \rvert^{2} = \gamma^{2} \lvert A_{M} \rvert^{2}$,
	$b = D_{M} \gamma$ and
	$\lvert D_{x, s} \gamma \rvert^{2} = \lvert b \rvert^{2} + c^{2}$.
	Subtraction yields
	\begin{equation*}
		\gamma^{2} \lvert A_{M} \rvert^{2} + \lvert D_{M} \gamma \rvert^{2}
		= \lvert D_{x, s}Z \rvert^{2} - \lvert D_{x, s} \gamma \rvert^{2} \leq \mathcal{A}_{Z} .
	\end{equation*}
	Under the map $(x, t) \mapsto (x, t/a)/R$ the area factor is
	\begin{equation*}
		\frac{1}{aR^{d}} \lvert (N_{x}, aN_{t}) \rvert = \frac{\gamma}{aR^{d}g}.
	\end{equation*}
	We write~$\widehat{M} = M/R$ for the resulting hypersurface.
	Define~$l = Y \gamma/a$ and choose a~smooth
	cutoff~$\chi(X/R)$ equal to~one on~$B_{AR}$ and
	zero outside~$B_{2AR}$. Combining the Sobolev inequality on
	hypersurfaces~\cite{MichaelSimon1973,CabreMiraglio2020} with
	exponent~$q_{\mathrm{S}} = d/(d - 2)$ and the bound~\eqref{eqn:10-10}
	yields
	\begin{align*}
		\left(\int_{\widehat{M}} \chi^{2q_{\mathrm{S}}}l^{q_{\mathrm{S}}} \right)^{1/q_{\mathrm{S}}}
		&\leq C \int_{\widehat{M}}
		(\lvert D_{\widehat{M}}(\chi \sqrt{l}) \rvert^{2} + \lvert A_{\widehat{M}} \rvert^{2} \chi^{2} l)\\
		&\leq \frac{CY}{a^{2}R^{d}} \int_{\Sigma \cap B_{2AR}}
		\frac{\gamma^{2} + R^{2} \mathcal{A}_{Z}}{g} \, dS \leq C_{A}.
	\end{align*}
	Here
	$\lvert D_{M} \sqrt{l} \rvert^{2} = Y \lvert D_{M} \gamma \rvert^{2}/(4a \gamma)$
	and $\lvert D_{x, s} \chi \rvert \leq C/R$. On the good part
	$l \geq 2b_{0} \lvert N_{x} \rvert/a$ and
	$l \, dS_{\widehat{M}} \geq 2b_{0} \lvert N_{x} \rvert^{2} \, dS/(a^{2} R^{d})$.
	On the support where~$\chi = 1$ the tail is bounded by
	\begin{equation*}
		\int_{\widehat{M} \cap \{l > 2b_{0} L, \, \chi = 1\}}l
		\leq (2b_{0}L)^{1 - q_{\mathrm{S}}} \int_{\widehat{M}} \chi^{2q_{\mathrm{S}}}l^{q_{\mathrm{S}}}
		\leq C_{A} L^{-2/(d - 2)}.
	\end{equation*}
	Since the area of the exceptional part is~$o(a^{2}R^{d})$, we
	obtain~\eqref{eqn:10-11}. By \textbf{Lemma~\ref{lem:9-2}}, the~same estimate holds, up~to
	a~constant, with~$\lvert \nu_{x} \rvert$
	and~$d \mu$ on the~trace. In~particular, on any part of area
	$o(R^{d})$, the integral of
	$\lvert N_{x} \rvert^{2}/(a^{2}R^{d})$ tends to~zero. Indeed, on
	$\{\lvert N_{x} \rvert \leq La\}$ this integral is at~most
	$L^{2}o(1)$, and on the complement we use~\eqref{eqn:10-11} and
	let~$L \to \infty$. The~same conclusion holds on the~trace.
	
	\subsection{The ordered roots}\label{subsec:10-7}
	We select~$m$ ordered~roots
	of~$U(R \xi, t, Y) = c$ in~$\lvert t \rvert < R$
	over most points~$\xi$ of any fixed bounded ball. Confinement of the
	zeros yields~$\lvert t \rvert = o(R)$ uniformly at the roots in any
	fixed larger box. In~particular, there are no roots near either end.
	
	We first show that the number of all roots converges to~$m$ in
	$L^{1}_{\mathrm{loc}}$. By \textbf{Lemma~\ref{lem:9-2}}, the selected
	levels converge to the plane. On~$\{\zeta_{j} > 0\}$, we have
	\begin{equation*}
		\lvert D_{X}N \rvert^{2} \leq \mathcal{A}_{Z}/(a^{2}g^{2}), \qquad
		R^{2 - d} \int_{\Sigma \cap B_{AR} \cap \{\zeta_{j} > 0\}} \lvert D_{X}N \rvert^{2} \, dS \leq C_{A}.
	\end{equation*}
	To prove the first inequality, let $T_a=\operatorname{diag}(1,\ldots,1,1/a)$
	and $\widehat Z=Z/\lvert Z\rvert$. Since $T_a Z=D_XU=gN$, for $1\leq i\leq n$ we have
	\begin{align*}
		g\,\partial_{X_i}N
		&=(I_n-N\otimes N)T_a\,\partial_{X_i}Z\\
		&=(I_n-N\otimes N)T_a(I_n-\widehat Z\otimes\widehat Z)\,\partial_{X_i}Z .
	\end{align*}
	Indeed, $T_a\widehat Z$ is parallel to $N$. Since $0<a\leq1$, we obtain
	\begin{equation*}
		g^2\lvert D_XN\rvert^2
		\leq a^{-2}\sum_{i=1}^n\left(\lvert\partial_{X_i}Z\rvert^2
		-\lvert\partial_{X_i}\lvert Z\rvert\rvert^2\right)
		\leq a^{-2}\mathcal A_Z .
	\end{equation*}
	On $\{\zeta_j>0\}$ we have $Yg\geq 2b_0$. Hence, by~\eqref{eqn:10-10},
	\begin{equation*}
		R^{2-d}\int_{\Sigma\cap B_{AR}\cap\{\zeta_j>0\}}\lvert D_XN\rvert^2\,dS
		\leq \frac{YR^{2-d}}{2b_0a^2}
		\int_{\Sigma\cap B_{AR}}\frac{\mathcal A_Z}{g}\,dS\leq C_A .
	\end{equation*}
	On the rescaled surface $\Gamma=R^{-1}\Sigma$ in the cylinder,
	let $\widetilde\zeta(P)=\zeta_j(RP)$ and choose a smooth even
	function $0\leq\chi\leq1$ such that $\chi(s)=0$ for $\lvert s\rvert\leq1/2$
	and $\chi(s)=1$ for $\lvert s\rvert\geq3/4$. Write $N_j$ for the number of
	all roots and $Q=\sum\widetilde\zeta\chi(N_t)$ for the weighted count.
	By the area formula and convergence to the horizontal plane,
	$Q\,d\xi\rightharpoonup m\,d\xi$ and, on each fixed smaller cylinder,
	\begin{align*}
		\int\lvert N_j-Q\rvert
		&\leq \mathcal H^d(\Gamma\cap\{\widetilde\zeta<1\})
		+\int_\Gamma(1-\chi(N_t))\lvert N_t\rvert\,dS=o(1).
	\end{align*}
	Apply Stokes' theorem as in~\textbf{Subsection~\ref{subsec:9-7}},
	with signed weight $\widetilde\zeta\chi(N_t)\operatorname{sgn}N_t$.
	For $G=\Gamma\cap\{1/2<\lvert N_t\rvert<3/4\}$ we obtain
	\begin{align*}
		\lvert DQ\rvert(B_A^d)
		&\leq C\bigl(\mathcal H^d(\Gamma)\int_\Gamma
		\lvert D\widetilde\zeta\rvert^2\,dS\bigr)^{1/2}
		+C\bigl(\mathcal H^d(G)\int_{\Gamma\cap\{\widetilde\zeta>0\}}
		\lvert D_\Gamma N\rvert^2\,dS\bigr)^{1/2}=o(1).
	\end{align*}
	Here the surface integrals are on a fixed larger cylinder,
	$\int_\Gamma\lvert D\widetilde\zeta\rvert^2\,dS=o(1)$ by the cutoff
	estimate and $\mathcal H^d(G)=o(1)$ by convergence of the tangent planes.
	By compactness in $BV$, we have $N_j\to m$ in $L^1_{\rm loc}$.
	
	At each~root with~$N_{t} \ne 0$, define
	\begin{equation*}
		z = \frac{N_{x}}{aN_{t}}, \quad \rho = \lvert N_{x}/N_{t} \rvert = a \lvert z \rvert, \quad
		\mathsf{M}(z) = (I_{d} + z \otimes z)^{-1} = I_{d} - \frac{z \otimes z}{1 + \lvert z \rvert^{2}}, \qquad
		\lvert b \rvert_{z}^{2} = b^{T} \mathsf{M}(z)b .
	\end{equation*}
	If~$N_{t} = 0$, we take~$\rho = +\infty$. For
	matrices, we sum the squared norms of the columns. By implicit differentiation, on
	a~graph~$w = t/D$ we have
	\begin{equation*}
		D_{\xi} w = -z, \qquad
		D_{\xi_{i}}z = R(\partial_{x_{i}}z - a z_{i} \partial_{t} z).
	\end{equation*}
	Since~$Z = aH(z, 1)$,
	\begin{equation*}
		\lvert \partial_{\alpha} Z \rvert^{2} - \lvert \partial_{\alpha}  \lvert Z \rvert \rvert^{2}
		= a^{2}H^{2} \lvert \partial_{\alpha} z \rvert_{z}^{2} .
	\end{equation*}
	If~$\rho < 2$ and~$\zeta_{j} > 0$, then
	$\lvert H \rvert \geq g/\sqrt{5} \geq c_{0}/Y$. By the area~formula,
	\eqref{eqn:10-10} and~\eqref{eqn:10-11}, we obtain
	\begin{equation} \label{eqn:10-12}
		\int \sum (\lvert D_{\xi} z \rvert_{z}^{2} + \lvert z \rvert^{2}) \, d \xi \leq C, \qquad
		\lim_{L \longrightarrow \infty}\limsup_{j} \int \sum_{\lvert z \rvert > L} \lvert z \rvert^{2} \, d \xi = 0 .
	\end{equation}
	The sums run over these graphs. For example, the derivative term is bounded
	by~$C R^{2 - d}Y a^{-2} \int_{\Sigma} \mathcal{A}_{Z}/g$ on the
	corresponding box. The derivative of~$\log \rho$
	for~$\lvert z \rvert \geq 1$ has norm
	at~most~$\sqrt{2} \lvert D_{\xi} z \rvert_{z}$ because the smallest
	eigenvalue of~$\mathsf{M}$
	is~$(1 + \lvert z \rvert^{2})^{-1}$.
	
	Let~$b_{j}^{0}(\rho)$ be one for
	$\rho \leq a^{1/2}$ and zero for
	$\rho \geq a^{1/4}$. Let~$b_{j}^{1}$ be one on
	$[a^{1/2}, a^{1/4}]$ and zero outside
	$(a^{3/4}, a^{1/8})$. Interpolate linearly
	in~$\log \rho$. The weighted counts $Q_{0}$
	and~$Q_{1}$ are defined by
	\begin{equation*}
		Q_{i} = \Bigl(\sum_{\mathrm{roots}}(\zeta_{j} b_{j}^{i})^{2} \Bigr)^{1/2} \quad (i = 0, 1).
	\end{equation*}
	The weights vanish near vertical tangencies, so the sums are locally finite in regular graph
	charts. Indeed, over a~compact base the closed portion
	with~$\lvert N_{t} \rvert \geq 1/\sqrt{5}$ is compact,
	and~$c$ is a~regular value. Differentiating the Euclidean norm in each
	sum yields
	\begin{equation*}
		\int \lvert D Q_{i} \rvert^{2} \leq C R^{2 - d} \int_{\Sigma} \lvert D\zeta_{j} \rvert^{2} +
		\frac{C}{\lvert \log a \rvert^{2}} \int \sum \lvert D_{\xi} z \rvert_{z}^{2} = o(1).
	\end{equation*}
	Next we show that~$Q_{0} \to \sqrt{m}$
	and~$Q_{1} \to 0$ in $L^{2}_{\mathrm{loc}}$.
	Let~$N_{j}(\xi)$ denote the number of all roots on the line over
	$\xi$. By~\eqref{eqn:10-11} with~$L = 1$ and the
	area estimate, for~any fixed ball~$B_{A}$, we have
	\begin{equation*}
		R^{-d} \int_{\Sigma \cap B_{(A + 2)R}} \lvert N_{x} \rvert^{2} \, dS \leq C_{A} a^{2}.
	\end{equation*}
	For~$0 < \beta < 1$, projection and
	$\lvert N_{x} \rvert^{2} = \rho^{2}/(1 + \rho^{2})$ yield
	\begin{equation*}
		\int_{B_{A}} \sum_{\rho > a^{\beta}}1 \, d \xi
		\leq 2a^{-2 \beta}R^{-d}
		\int_{\Sigma \cap B_{(A + 2)R}} \lvert N_{x} \rvert^{2} \, dS \leq C_{A} a^{2 - 2 \beta}.
	\end{equation*}
	Taking~$\beta = 1/2$ and~$3/4$, respectively, and
	using the bound on the area where~$\zeta_{j} < 1$, we obtain
	\begin{equation*}
		\lVert N_{j} - Q_{0}^{2} \rVert_{L^{1}(B_{A})} \leq C_{A} a + o(a^{2}), \qquad
		\lVert Q_{1} \rVert_{L^{2}(B_{A})}^{2} \leq C_{A} a^{1/2}.
	\end{equation*}
	Since~$N_{j} \to m$ in $L^{1}_{\mathrm{loc}}$ and
	$\lvert Q_{0} - \sqrt{m} \rvert^{2} \leq \lvert Q_{0}^{2} - m \rvert$,
	we have~$Q_{0} \to \sqrt{m}$ and~$Q_{1} \to 0$
	strongly in $H^{1}_{\mathrm{loc}}$.
	
	Define~$\theta_{j}$ as the product
	of~$\zeta_{j}^{*}$ and a~Lipschitz cutoff equal to~one
	near~$(Q_{0}, Q_{1}) = (\sqrt{m}, 0)$ and supported
	in~$\{\lvert Q_{0}^{2} - m \rvert < 1/3, \ Q_{1} < 1/2\}$.
	Then~$\theta_{j} \to 1$ strongly
	in~$H^{1}_{\mathrm{loc}}$.
	Wherever~$\theta_{j} > 0$, we
	have~$\zeta_{j} = 1$ at every root.
	Since~$Q_{1} < 1/2$, the tilt of each~root lies
	outside~$[a^{1/2}, a^{1/4}]$. Then~$Q_{0}^{2}$ is
	an integer, and~$\lvert Q_{0}^{2} - m \rvert < 1/3$
	implies~$Q_{0}^{2} = m$. Write the~$m$ ordered
	heights with~$\rho < a^{1/2}$ as~$w_{j, k}$ and
	the corresponding slopes as~$z_{j, k}$. The strict inequalities and the
	implicit function theorem imply that these functions are locally smooth. The labels agree on
	overlaps. At boundary points of the positive region where a~cutoff factor vanishes, we use
	products with that cutoff and extend them by~zero. For bounded factors the weak product rule
	holds provided the displayed derivatives are integrable. To see this, first
	replace~$\theta_{j}$
	by~$(\theta_{j} - \epsilon)_{+}$ and then apply dominated convergence.
	All the following lists are extended by~zero off $\{\theta_{j} > 0\}$
	unless multiplied by a~cutoff. Except on a~set of base measure $o(1)$
	they are the complete lists. The sign of~$N_{t}$ at
	the~$k$th root on a~complete list is
	$e_{k} = (-1)^{k - 1}e_{1}$, where~$-e_{1}$ is
	the limiting sign at the lower cap, fixed along a~subsequence. Sard's theorem excludes
	nonsimple crossings on almost~every line.
	
	We also need to detect roots of intermediate tilt. Let~$b^{*}(\rho)$ be
	one on~$[0, 1]$, zero on~$[3/2, \infty)$, with
	bounded derivative. The two sums
	\begin{equation*}
		Q_{*} = \Bigl(\sum (\zeta_{j} b^{*})^{2} \Bigr)^{1/2}, \qquad
		Q_{2} = \Bigl(\sum (\zeta_{j} b^{*}(1 - b_{j}^{0}))^{2} \Bigr)^{1/2}
	\end{equation*}
	are locally bounded in~$H^{1}$ by the~same calculation, since
	on~$\rho \leq 2$,
	\begin{equation*}
		\lvert D_{\xi} \rho \rvert \leq a(1 + \lvert z \rvert^{2})^{1/2} \lvert D_{\xi} z \rvert_{z}
		\leq \sqrt{5} \, \lvert D_{\xi} z \rvert_{z} .
	\end{equation*}
	We also have~$0 \leq Q_{2} \leq Q_{*}$
	and~$Q_{2} \to 0$ in~$L^{2}_{\mathrm{loc}}$ by
	the count on~$\rho > a^{1/2}$.
	Define~$\widehat{\theta}_{j}$ as the product
	of~$\theta_{j}$ and a~cutoff equal to~one
	for~$Q_{2} < 1/4$ and zero for~$Q_{2} \geq 1/2$.
	This product tends to~one in~$L^{2}_{\mathrm{loc}}$ and is bounded
	in~$H^{1}_{\mathrm{loc}}$. Wherever it is positive, every root
	with~$\rho \leq 1$ belongs to the selected list. We use this fact to
	estimate the stress in a~gap.
	
	\subsection{Compactness}\label{subsec:10-8}
	We now prove compactness of the heights and their derivatives. By~\eqref{eqn:10-4}
	and~\textbf{Lemma~\ref{lem:9-2}}, on each bounded ball in the base we
	have~$\int \sum_{k} \lvert w_{j, k} \rvert \leq C$. Indeed, the
	displacement divided by~$D$ is~$o(1)$, and the
	unpaired part contributes~$O(R^{-\delta}/a)$. We claim that along
	a~subsequence,
	\begin{equation} \label{eqn:10-13}
		w_{j, k} \to f_{k}\textnormal{ in measure locally}, \qquad
		z_{j, k} \to -D f_{k}\textnormal{ in }L^{2}_{\mathrm{loc}}, \qquad
		f_{1} \leq \cdots \leq f_{m}, \quad f_{k} \in H^{1}_{\mathrm{loc}} \cap W^{2, 1}_{\mathrm{loc}}.
	\end{equation}
	Suppress the index~$k$ and
	define~$\Phi_{L}(z) = z \chi(z/L)$, where~$\chi = 1$
	on~$B_{1}^{d}$ and~$\chi$ is supported
	in~$B_{2}^{d}$. For fixed~$L$, we
	have~$\lvert D \Phi_{L}(z)b \rvert \leq C_{L} \lvert b \rvert_{z}$.
	Then~$\theta_{j} \Phi_{L}(z_{j})$ is locally bounded
	in~$H^{1}$ by~\eqref{eqn:10-12}. On each~ball in the base,
	\begin{equation*}
		\lVert z_{j} - \theta_{j} \Phi_{L}(z_{j}) \rVert_{2} \leq
		\lVert z_{j} \mathbf{1}_{\{\lvert z_{j} \rvert > L\}} \rVert_{2} + 2L \lVert 1 - \theta_{j} \rVert_{2}.
	\end{equation*}
	By Rellich compactness, diagonal extraction and~\eqref{eqn:10-12},
	$z_{j}$ converges strongly in
	$L^{2}_{\mathrm{loc}}$ to some $z$. For
	$T_{L}(t) = \max (-L, \min (t, L))$, use
	\begin{equation*}
		D(\theta_{j} T_{L}(w_{j})) = -\theta_{j} \mathbf{1}_{\{\lvert w_{j} \rvert < L\}}z_{j} +
		T_{L}(w_{j})D \theta_{j} .
	\end{equation*}
	The right-hand side is bounded in~$L^{2}_{\mathrm{loc}}$ for
	fixed~$L$. Passing to a~further subsequence, we may therefore assume
	that~$\theta_{j} T_{L}(w_{j})$ converges
	in~$L^{2}_{\mathrm{loc}}$ for~every positive
	integer~$L$. Since~$\theta_{j} \to 1$
	in~$L^{2}_{\mathrm{loc}}$
	and~$\lvert \{ \lvert w_{j} \rvert > L\} \rvert \leq C/L$ on each~fixed
	ball,~$w_{j}$ converges in~measure to a~finite
	function~$f$. For~all but countably many~$L$, we
	have~$\lvert \{ \lvert f \rvert = L\} \rvert = 0$. Passing to the limit
	in the preceding identity
	yields~$D T_{L}(f) = -\mathbf{1}_{\{\lvert f \rvert < L\}}z$. By
	Poincar\'e's inequality and the uniform $L^{1}$ bound, the functions
	$T_{L}(f)$ are bounded in~$H^{1}$ on each~ball
	independently of~$L$. Letting $L \to \infty$, we
	obtain $f \in H^{1}_{\mathrm{loc}}$
	and~$Df = -z$. Passing to the limit almost~everywhere, we have
	$f_{1} \leq \cdots \leq f_{m}$.
	
	The selected root is smooth on~$\{\theta_{j} > 0\}$. Define the matrix
	field~$B_{j}$
	by~$B_{j} = \mathsf{M}(z_{j})^{1/2}Dz_{j}$ there,
	with~$Dz_{j}$ denoting the classical derivative, and
	define~$B_{j} = 0$ elsewhere. Along
	a~subsequence,~$B_{j}\rightharpoonup B$ locally
	in~$L^{2}$. The continuous matrix
	$\mathsf{M}(z)^{-1/2}$ has norm at~most
	$1 + \lvert z \rvert$. By strong $L^{2}$
	convergence and uniform integrability,
	$\theta_{j} \mathsf{M}(z_{j})^{-1/2} \to \mathsf{M}(z)^{-1/2}$ in
	$L^{2}_{\mathrm{loc}}$. The identity
	\begin{equation*}
		D(\theta_{j} z_{j}) = \theta_{j} \mathsf{M}(z_{j})^{-1/2}B_{j} +
		z_{j} \otimes D \theta_{j}
	\end{equation*}
	holds since $\lvert z_{j} \rvert \leq a^{-1/2}$
	for~each~fixed~$j$. Since
	$\lVert z_{j} \otimes D \theta_{j} \rVert_{1} \leq \lVert z_{j} \rVert_{2} \lVert D \theta_{j} \rVert_{2} \to 0$
	locally, passing to the limit in distributions, we obtain
	$Dz = \mathsf{M}(z)^{-1/2}B \in L^{1}_{\mathrm{loc}}$. This
	proves~\eqref{eqn:10-13}.
	
	\subsection{The trace in the two coordinates}\label{subsec:10-9}
	For the limits in this subsection, we may restrict the paired measure
	of~\textbf{Lemma~\ref{lem:9-2}} to complete selected lists
	with~$\theta_{j} > 0$. Indeed, if~$E_{j}$ denotes
	the discarded part of the base in a~fixed box,
	then~$\lvert E_{j} \rvert = o(1)$ and
	\begin{equation*}
		\int_{E_{j}}N_{j} \leq \lVert N_{j} - m \rVert_{1} + m \lvert E_{j} \rvert = o(1), \qquad
		R^{-d} \int_{\Sigma}(1 - \lvert N_{t} \rvert) \, dS
		\leq R^{-d} \int_{\Sigma} \lvert N_{x} \rvert^{2} \, dS = O(a^{2})
	\end{equation*}
	on that box. By projection the lost area is~$o(R^{d})$. Its normalized
	squared tilt is~$o(1)$ by~\eqref{eqn:10-11}. For continuous compactly
	supported $\phi(\xi)$, bounded Lipschitz $k(w)$
	and any smooth $\chi(t/R)$ compactly supported and one near~zero, we
	have
	\begin{align}
		&\frac{1}{2R^{d}} \int \phi(\xi) k(w)\chi(t/R)
		\left(1, \nu_{t}, \frac{\nu_{t} \nu_{x}}{a}, \frac{\lvert \nu_{x} \rvert^{2}}{a^{2}} \right) \, d \mu
		\nonumber\\
		&\hspace{12mm} \longrightarrow
		\int \phi(\xi) \sum_{l = 1}^{m} k(f_{l})
		\left(1, e_{l}, -Df_{l}, \lvert Df_{l} \rvert^{2} \right) \, d \xi . \label{eqn:10-14}
	\end{align}
	Since~$R^{2/3}/D \to 0$ and the error in the normals is
	at~most~$R^{-\delta}$, replacing the paired variables by those on the
	level introduces an error of~$o(1)$. The area factor of each~graph
	is~$\sqrt{1 + a^{2} \lvert z \rvert^{2}} = 1 + O(a)$
	and~$N_{x} = aN_{t} z$, so~\eqref{eqn:10-13} yields the limit. The~same
	argument applies with~$\mathbf{1}_{B_{R}}(X)$ in place
	of~$\phi \chi$ and~$\mathbf{1}_{B_{1}^{d}}(\xi)$
	in~the~limit, since~$t/R \to 0$ on the graphs and the limiting base
	measures are absolutely continuous. Consequently~\eqref{eqn:10-2} yields
	\begin{equation} \label{eqn:10-15}
		\int_{B_{1}^{d}} \sum_{k} Df_{k} = 0, \qquad
		2 \int_{B_{1}^{d}} \sum_{k} \lvert Df_{k} \rvert^{2} = 1 - \lambda .
	\end{equation}
	By~\eqref{eqn:10-3} on larger balls we also have
	$\int_{B_{A}^{d}} \sum \lvert Df_{k} \rvert^{2} \leq C A^{d}(1 + \log A)^{2}$
	for~$A \geq 1$.
	
	We claim that in $L^{1}_{\mathrm{loc}}(d \xi \, dw)$,
	\begin{equation} \label{eqn:10-16}
		u(R \xi, Dw) \to -e_{1} +
		\sum_{k = 1}^{m}e_{k}(1 + \operatorname{sgn}(w - f_{k}(\xi))).
	\end{equation}
	Indeed the rescaled functions are bounded in local $BV$, since
	\begin{equation*}
		R^{-d} \int_{B_{AR}}(\lvert u_{t} \rvert + a^{-1} \lvert D_{x}u \rvert) \leq C_{A}
	\end{equation*}
	by~\eqref{eqn:10-3}. By the second component of~\eqref{eqn:10-14}, the derivative of any
	limit with respect to~$w$ is
	$2 \sum e_{k}\delta_{f_{k}}$. To determine the constant of integration,
	we integrate from~$t = -R$ to~$t = Dw$
	with~$-2L < w < -L$. The integral of the absolute difference over
	a~bounded ball in the base is at~most
	$R^{-d} \int_{B_{AR} \cap \{\lvert t \rvert \geq LD\}}h \leq C_{A}/L$
	by~\eqref{eqn:10-4}. The value at~$-R$ converges uniformly
	to~$-e_{1}$. Letting $L \to \infty$ identifies
	the constant, including when several heights coincide.
	
	\subsection{Stability for the adjacent gaps}\label{subsec:10-10}
	Let~$g_{i} = f_{i + 1} - f_{i}$.
	If~$\lambda > 0$, we claim
	\begin{equation} \label{eqn:10-17}
		16 c_{1, 1} \lambda \int \phi^{2} \sum_{i = 1}^{m - 1}g_{i}^{-2}
		\leq m \sigma \int \lvert D \phi \rvert^{2} \qquad (\phi \in C_{c}^{\infty}(\R^{d})).
	\end{equation}
	The left~side is interpreted by monotone convergence. Take
	$\eta(X) = \lvert \phi(x/R) \rvert \chi(t/R)$ in~\eqref{eqn:9-5},
	where~$\chi$ is a~nonnegative smooth~cutoff equal to~one near~zero.
	Define $F(\xi,s)=\chi(s)^2\lvert D\phi(\xi)\rvert^2
	+\phi(\xi)^2\lvert\chi'(s)\rvert^2$. Then
	$R^2\lvert D\eta\rvert^2=F(X/R)$ almost everywhere.
	Apply~\textbf{\cref{lem:9-1}} to the $tt$ entry, dividing $F$
	by a fixed bound for its $C^1$ norm. By convergence of the trace
	varifolds to the horizontal plane with multiplicity $m$, we have
	\begin{align*}
		\frac{1}{R^{d-2}\ell}\int H^2\lvert D\eta\rvert^2\,dX\,dy
		&=\frac{1}{\pi R^d}\int F(X/R)\nu_t^2\,d\mu
		+O_\phi\left(\frac{\log\ell}{\ell}\right)\\
		&\longrightarrow\frac{2m}{\pi}\int_{\R^d} F(\xi,0)\,d\xi
		=m\sigma\int_{\R^d}\lvert D\phi\rvert^2\,d\xi .
	\end{align*}
	
	On the left-hand side we restrict attention to pairs of consecutive graphs on complete lists.
	Let~$\pi_{j}$ be the pairing in~\textbf{Lemma~\ref{lem:9-2}}. We use
	the product measure~$(2 \pi_{j}) \otimes (2 \pi_{j})$ since the
	projection of each factor onto the~trace is bounded by~$\mu$. The signs
	of~$\nu_{t}$ and~$N_{t}$ agree since
	$\lvert \nu_{t} - N_{t} \rvert = o(1)$
	and~$\lvert N_{t} \rvert \to 1$ uniformly on these graphs. On each
	projected graph the measure weighted by~$\lvert \nu_{t} \rvert$ differs
	from~$2R^{d} d \xi$ by~$o(R^{d})$ in total
	variation on fixed bases, and has density at~most $C R^{d}$. These
	assertions follow from the missed area estimate,
	$\lvert N_{t} \rvert \, dS = R^{d} d \xi$, and the convergence of the
	count.
	
	Restrict the paired base coordinates to
	$\delta < \lvert \xi' - \xi \rvert/a < L$ with
	$0 < \delta < L < \infty$. We can exchange the two variables for either
	orientation because the integrand is symmetric apart from the choice of signs. Each
	consecutive pair is counted once. The kernel on this region is at~most
	$C_{\delta} D^{-d - 2}$. Displacements of at~most
	$R^{2/3} = o(D)$ change it by
	$o_{\delta}(D^{-d - 2})$. The other projection within
	$\lvert \xi' - \xi \rvert \leq La$ has measure at~most
	$C_{L}D^{d}$. Then replacing one measure yields an error bounded
	by~$C_{\delta, L}D^{-d - 2}D^{d} \, o(R^{d}) = o_{\delta, L}(R^{d}/D^{2})$.
	The changes in the kernel and the cutoff satisfy the~same bound. With the
	substitution~$\xi' = \xi + ah$ the coefficient of the integral becomes
	\begin{equation*}
		4(2R^{d})^{2} a^{d} c_{n, 1}D^{-d - 2}
		= 16c_{n, 1}R^{d}/D^{2} .
	\end{equation*}
	The lower~bound for the left~side, multiplied by~$D^{2}/R^{d}$, is
	\begin{equation*}
		16 c_{n, 1} \sum_{i = 1}^{m - 1}
		\int \int_{\delta < \lvert h \rvert < L}
		\frac{\lvert \phi(\xi) \phi(\xi + ah) \rvert}
		{(\lvert h \rvert^{2} + \lvert w_{j, i + 1}(\xi + ah) - w_{j, i}(\xi) \rvert^{2})^{(d + 2)/2}} \, dh \, d \xi
		+o(1).
	\end{equation*}
	For fixed~$h$, the convergence in~\eqref{eqn:10-13} and continuity of
	translations in local measure imply that the height difference converges in~measure
	to~$g_{i}(\xi)$. The continuity assertion follows by truncation. The
	kernel is bounded on this annulus, so we can pass to the limit
	using~$R^{d}/D^{2} = \lambda_{j} R^{d - 2} \ell$.
	Letting~$\delta \downarrow 0$ and~$L \to \infty$,
	we obtain by monotone convergence and~\eqref{eqn:2-5}
	\begin{equation*}
		c_{n, 1} \int_{\R^{d}} \frac{dh}{(\lvert h \rvert^{2} + g^{2})^{(d + 2)/2}}
		= c_{1, 1}g^{-2} \quad (g > 0).
	\end{equation*}
	For~$g = 0$ the integral diverges as
	$\int_{0}^{1} r^{-3} \, dr$. This proves~\eqref{eqn:10-17}.
	If~$\lambda > 0$, testing with~$\phi = 1$ on any
	given ball shows that~$g_{i} > 0$ almost~everywhere there
	and~$g_{i}^{-2}$ is locally integrable.
	
	\subsection{Energy above small subsets of the base}\label{subsec:10-11}
	For a~fixed box $\lvert x \rvert \leq AR$,
	$\lvert t \rvert \leq AR$, we prove that the functions
	\begin{equation*}
		C_{j}(\xi) = \frac{1}{a^{2} \ell} \int_{\lvert t \rvert \leq AR} \int_{0}^{\infty}
		\lvert Z(R \xi, t, y) \rvert^{2} \, dy \, dt
	\end{equation*}
	are uniformly integrable on~$B_{A}^{d}$. The estimate~\eqref{eqn:10-7}
	yields boundedness in~$L^{1}$, so it suffices to show
	that~$\int_{E_{j}}C_{j} \to 0$ for~every
	sequence~$E_{j} \subset B_{A}^{d}$
	with~$\lvert E_{j} \rvert \to 0$.
	
	Let~$0 < \epsilon < 1/4$. The contribution
	of~$y < R^{\epsilon}$ and $y > R^{1 - \epsilon}$
	to the full integral is $O_{A}(\epsilon) + o(1)$. In~fact, we use
	a~smooth majorant supported on a~larger ball and apply the estimates at the two ends in the
	proof of~\eqref{eqn:10-5} for~$\lvert V \rvert^{2}$ and
	\textbf{Lemma~\ref{lem:9-1}} for~$H^{2}$. On the remaining intervals of
	logarithmic length at~most $2 \epsilon \ell$, we use the first estimate
	of \textbf{Lemma~\ref{lem:9-1}}.
	
	For the remaining heights, since
	$Z = P_{y}*((\nu_{x}, a \nu_{t}) \mu)$, Cauchy--Schwarz and
	$\mu(B_{b}) \leq C b^{d}$ yield
	\begin{align*}
		y(P_{y}*\mu) &\leq C \sum_{k \geq 0}
		y^{2}(2^{k}y)^{-n - 1}(2^{k}y)^{d} \leq C,\\
		y \lvert Z \rvert^{2} &\leq y(P_{y}*\mu) \, P_{y}*((\lvert \nu_{x} \rvert^{2} + a^{2} \nu_{t}^{2}) \mu)
		\leq C P_{y}*((\lvert \nu_{x} \rvert^{2} + a^{2}) \mu).
	\end{align*}
	Summing over annuli outside a~larger ball~$B_{C_{A} R}$ bounds this
	part of the right-hand side by~$C_{A} y/R^{2}$. After normalization its
	contribution is~$O_{A}(R^{-\epsilon}/a^{2}) = o(1)$. Inside the larger
	ball, the~trace estimate in~\eqref{eqn:10-11} shows that the contribution
	from~$\lvert \nu_{x} \rvert > La$ tends to~zero
	as~$L \to \infty$. It remains to prove that uniformly
	for~$R^{\epsilon} \leq y \leq R^{1 - \epsilon}$,
	\begin{equation*}
		R^{-d} \int_{B_{C_{A} R}} F_{y}(X) \, d \mu(X) = o(1), \qquad
		F_{y}(X) = P_{y}*\mathbf{1}_{\{x/R \in E_{j}\}}(X).
	\end{equation*}
	Here~$0 \leq F_{y} \leq 1$,
	$\lvert DF_{y} \rvert \leq C/y$, and~$F_{y}$ is
	independent of~$t$. Choose an auxiliary level
	as~in~\textbf{Subsection~\ref{subsec:9-5}}
	with~$\epsilon/4 \leq \tau \leq \epsilon/3$
	and~$\lvert c \rvert \leq 1/3$. By the curvature estimates there, we can
	require both the pairing and~$L^{1}$ convergence of the full count on
	larger boxes. The displacement is at~most~$R^{\epsilon/2}$, so the
	error in~$F_{y}$ is~$O(R^{-\epsilon/2})$. Since
	the surfaces converge to the horizontal plane, the area~formula allows us to
	replace~$dS$ by~$\lvert N_{t} \rvert \, dS$ with
	an error of~order~$o(R^{d})$. If~$N_{j}^{*}$
	denotes the count on this auxiliary level, we obtain the upper~bound
	\begin{equation*}
		2 \int_{B_{C_{A} + 1}^{d}} F_{y}(R \xi, 0)N_{j}^{*}(\xi) \, d \xi + o(1)
		\leq 2m \lvert E_{j} \rvert + 2 \lVert N_{j}^{*} - m \rVert_{1} + o(1).
	\end{equation*}
	For the last bound write~$Z' = (Z'_{x}, Z'_{t})$. By Fubini's theorem,
	we have
	\begin{equation*}
		\int_{\R^{d}}F_{y}(R \xi, 0) \, d \xi
		= \int_{\R^{n}}P_{y}(Z') \int_{\R^{d}} \mathbf{1}_{E_{j}}(\xi - Z'_{x}/R) \, d \xi \, dZ'
		= \lvert E_{j} \rvert.
	\end{equation*}
	If the conclusion failed along a~subsequence, we could select auxiliary levels along
	a~further subsequence and apply the~same estimates.
	Letting~$j \to \infty$, then~$L \to \infty$ and
	finally~$\epsilon \downarrow 0$, we
	obtain~$\int_{E_{j}}C_{j} \to 0$. This proves uniform integrability.
	
	\section{The height equations and the proof of \textup{\textbf{Theorem~\ref{thm:1-2}}} for \texorpdfstring{$s=1/2$}{s = 1/2}}\label{sec:11}
	\subsection{The stress between two layers}\label{subsec:11-1}
	
	We first~estimate the energy in a~strip containing no selected root and then compute the
	limiting stress there. Recall that~$d = 6$,
	$n = d + 1$, $X = (x, t)$,
	$\xi = x/R$, $w = t/D$ and
	\begin{equation*}
		\ell = \log R, \qquad D = aR, \qquad \ell^{-1/2} \leq a = o(1), \qquad
		S = a^{2}R^{d} \ell, \qquad R^{d}/S \longrightarrow \lambda .
	\end{equation*}
	We suppress the index~$j$ in~$R, a, D, S, u, U$
	and~$\mu = \lvert Du \rvert \, dX$. As~before, we
	write~$H = U_{t}$ and~$V = D_{x}U$.
	
	\begin{lemma}\label{lem:11-1}
		Assume that $\mu(B_{b}(Z)) \leq Cb^{d}$
		for~all~$b > 0$ and all~$Z$. Let
		$0 \leq \beta_{j} \leq 1$ be supported in a~fixed compact subset
		of~$\R^{d}$, with
		$\lVert \beta_{j} \rVert_{H^{1}} \leq C$
		and~$\beta_{j} \to \beta$ in~$L^{2}$. For
		fixed~$r \in \R$ and~$\delta > 0$, define the
		strip $T$ by
		\begin{equation*}
			T = \{X: \xi \in \operatorname{supp} \beta_{j}, \ \lvert w - r \rvert < \delta\}.
		\end{equation*}
		Suppose that~$B_{C_{0}R}$ contains
		the~$R$-neighborhood of~$T$ and that
		$\mu = \nu_{j} + \rho_{j}$ in this ball,
		where~$\nu_{j}$ and~$\rho_{j}$ are nonnegative
		measures with $\rho_{j}(B_{C_{0}R}) = o(a^{2}R^{d})$. Assume further
		that~$\nu_{j}$ is the first projection of a~positive measure
		$\pi_{j}$ on pairs
		$(Z, Z') = ((z, s), (R \xi', Dw'))$ satisfying
		\begin{equation*}
			\lvert Z - Z' \rvert \leq R^{2/3}, \qquad
			\beta_{j}(\xi') > 0\  \Longrightarrow \ \lvert w' - r \rvert \geq 2 \delta .
		\end{equation*}
		Suppose also that the projection of~$\pi_{j}$ onto
		$\xi'$ is bounded by $CR^{d}q_{j}^{2} \, d \xi'$
		with $\lVert q_{j} \rVert_{H^{1}(B_{C_{0} + 2})} \leq C$. Then,
		for~$0 < \alpha < 1 < A$,
		\begin{align*}
			\int_{T} \beta_{j}(\xi)^{2} \left(W(u) + \int_{0}^{\alpha D} \lvert DU \rvert^{2} \, dy \right) \, dX
			&\leq o(S) + C \alpha^{1/3}R^{d},\\
			\int_{T} \beta_{j}(\xi)^{2} \int_{AD}^{\infty} \lvert DU \rvert^{2} \, dy \, dX
			&\leq CR^{d}/A .
		\end{align*}
	\end{lemma}
	
	\begin{proof}
		For~$b \geq 1$, define the kernels
		$\mathcal{P}_{b}$ and~$\mathcal{P}_{*}$ by
		\begin{equation*}
			\mathcal{P}_{b}(Z) = \frac{b^{1/2}}{(b + \lvert Z \rvert)^{n + 1/2}}, \qquad
			\mathcal{P}_{*}(Z) = \mathcal{P}_{1}(Z) + \mathbf{1}_{\{\lvert Z \rvert < 1\}} \lvert Z \rvert^{1 - n} \log (2/\lvert Z \rvert).
		\end{equation*}
		We claim that
		\begin{equation*}
			W(u) + \int_{0}^{1} \lvert DU \rvert^{2} \, dy \leq C \mathcal{P}_{*} *\mu, \qquad
			\lvert DU(\cdot, y) \rvert^{2} \leq C y^{-1} \mathcal{P}_{y}*\mu \quad (y \geq 1).
		\end{equation*}
		To estimate~$W(u)$, choose a~zero~$Z_{0}$ nearest
		to~$X$ and define~$b = 1 + \lvert X - Z_{0} \rvert$.
		By~\eqref{eqn:9-1} and~\eqref{eqn:2-8} at $Z_0$, for a sufficiently large
		fixed~$C_{1}$ we have
		\begin{equation*}
			W(u(X)) \leq Cb^{-2}, \qquad
			\mathcal{P}_{1}*\mu(X) \geq c b^{-n - 1/2} \mu(B_{C_{1} b}(Z_{0}))
			\geq c b^{-3/2}.
		\end{equation*}
		As~$b \geq 1$, it follows that
		$W(u) \leq C \mathcal{P}_{1}*\mu$. If~$u$ has no
		zero, the~same decay estimate shows that~$u$ is constant.
		
		To estimate~$DU$, we use the Poisson~kernel identity
		$\partial_{y} P_{y} = -\operatorname{div}_{Z}(ZP_{y}/y)$ and the
		formula~$D_{X}U = P_{y}*Du$. Integration by parts yields
		\begin{equation*}
			\lvert DU(X, y) \rvert \leq C \int (y + \lvert X - Z \rvert)^{-n} \, d \mu(Z).
		\end{equation*}
		The boundary integral at radius~$M$
		is~$O(M^{-1})$. Summing the contributions
		from~$\lvert X - Z \rvert < y$ and the dyadic annuli of radii
		$2^{k} y$, we obtain
		\begin{equation*}
			\int (y + \lvert X - Z \rvert)^{-n + 1/2} \, d \mu(Z)
			\leq C \sum_{k \geq 0}(2^{k}y)^{-1/2} \leq C y^{-1/2}.
		\end{equation*}
		Since $-n = \tfrac{1}{2}(-n + 1/2) + \tfrac{1}{2}(-n - 1/2)$, the
		Cauchy--Schwarz inequality yields
		\begin{equation*}
			\lvert DU(X, y) \rvert^{2}
			\leq C y^{-1/2} \int (y + \lvert X - Z \rvert)^{-n - 1/2} \, d \mu(Z)
			= C y^{-1}(\mathcal{P}_{y}*\mu)(X) \qquad (y \geq 1).
		\end{equation*}
		For~$0 < y < 1$, the~same argument
		on~$\{\lvert X - Z \rvert \geq 1\}$ bounds the square of the integral
		over this region by $C \mathcal{P}_{1}*\mu$.
		Since~$\lvert Du \rvert \leq C$, the integral over
		$\{\lvert X - Z \rvert < 1\}$ is at~most
		$C \log (2/y)$. We use this bound for one factor in the square. To
		integrate the product in~$y$, we use
		\begin{equation*}
			\int_{0}^{1} (y + b)^{-n} \log (2/y) \, dy
			\leq C b^{1 - n} \log (2/b) \quad (0 < b < 1).
		\end{equation*}
		This proves the claim.
		
		We now compare the two projections of~$\pi_{j}$. Denote
		by~$\sigma_{*}$ the projection of
		$R^{-d} \mu|_{B_{C_{0}R}}$ onto $z/R$. A~cylinder
		of radius~$bR$ and length~$2C_{0}R$ can be
		covered by~$C/b$ balls of radius~$2bR$
		for~$0 < b < 1$. Hence
		$\sigma_{*}(B_{b}) \leq Cb^{d - 1}$. Let
		$\beta_{j, \varrho}$ be the convolution
		of~$\beta_{j}$ with a~smooth nonnegative mollifier of
		radius~$\varrho$. Poincar\'e's inequality yields
		\begin{equation*}
			\lvert \beta_{j, \varrho}(v) - \beta_{j, \varrho/2}(v) \rvert^{2} \leq C \varrho^{2 - d}
			\int_{B_{\varrho}(v)} \lvert D \beta_{j} \rvert^{2} .
		\end{equation*}
		Let $\widetilde{\sigma}_{*}$ be any translate
		of~$\sigma_{*}$. Integrating against
		$d \widetilde{\sigma}_{*}(v)$ and applying Fubini's theorem, we bound
		the square of the~$L^{2}$ norm by
		\begin{equation*}
			C \varrho^{2 - d} \int \lvert D \beta_{j}(z) \rvert^{2}
			\widetilde{\sigma}_{*}(B_{\varrho}(z)) \, dz
			\leq C \varrho \lVert D \beta_{j} \rVert_{2}^{2} \leq C'\varrho .
		\end{equation*}
		Since $\widetilde{\sigma}_{*}$ is absolutely continuous, we can sum the
		norms at radii $2^{-k} \varrho$ to obtain
		\begin{equation*}
			\int \lvert \beta_{j} - \beta_{j, \varrho} \rvert^{2} \, d \widetilde{\sigma}_{*} \leq C \varrho .
		\end{equation*}
		For the second projection we use the Sobolev embedding
		in~dimension~$d = 6$, which
		yields~$\lVert q_{j} \rVert_{3} \leq C$.
		The~$H^{1}$ bound and the translation estimate yield
		$\lVert \beta_{j} - \beta_{j, \varrho} \rVert_{2} \leq C \varrho$.
		H\"older's inequality and interpolation with~$L^{\infty}$ now yield
		\begin{equation*}
			\int_{B_{C_{0} + 1}} \lvert \beta_{j} - \beta_{j, \varrho} \rvert^{2}q_{j}^{2}
			\leq C \lVert \beta_{j} - \beta_{j, \varrho} \rVert_{6}^{2}
			\leq C \lVert \beta_{j} - \beta_{j, \varrho} \rVert_{2}^{2/3} \leq C \varrho^{2/3}.
		\end{equation*}
		Since~$R^{2/3} = o(D)$, the condition
		$\lvert s - rD \rvert < 3 \delta D/2$
		implies~$\lvert w' - r \rvert < 2 \delta$ for~all sufficiently
		large~$j$. The assumption on~$\pi_{j}$ then
		yields~$\beta_{j}(\xi') = 0$. For~$h \in \R^{d}$
		with $e = R^{-1/3} + \lvert h \rvert < 1$ we have
		$\lvert z/R + h - \xi' \rvert \leq e$. Combining the two preceding
		integral estimates with
		$\lVert D \beta_{j, \varrho} \rVert_{\infty} \leq C/\varrho$ and
		choosing $\varrho = \sqrt{e}$, we obtain
		\begin{equation*}
			R^{-d} \int_{\lvert s - rD \rvert < 3 \delta D/2} \beta_{j}(z/R + h)^{2} \, d \nu_{j}(Z)
			\leq C(\varrho + \varrho^{2/3} + e^{2}/\varrho^{2}) \leq Ce^{1/3}.
		\end{equation*}
		For~$e \geq 1$ the last bound follows from
		$\nu_{j}(B_{C_{0}R}) \leq CR^{d}$.
		
		Let~$K = \mathcal{P}_{b}$ for~$1 \leq b \leq D$,
		or~$K = \mathcal{P}_{*}$ with~$b = 1$. Then
		$\int K(Z)(1 + \lvert Z \rvert^{1/3}/b^{1/3}) \, dZ \leq C$. For
		$\lvert s - rD \rvert < 3 \delta D/2$ we integrate the preceding bound
		against $K(Y) \, dY$ with~$Y = X - Z$
		and~$h = Y_{x}/R$. For
		$\lvert s - rD \rvert \geq 3 \delta D/2$
		and~$X \in T$ we have
		$\lvert X - Z \rvert \geq \delta D/2$. The moment estimate therefore
		bounds the integral of the kernel over $T$
		by~$C(b/D)^{1/3}$ for~each such $Z$. Summing over
		dyadic annuli bounds the contribution from outside $B_{C_{0}R}$ by
		$C \lvert T \rvert b^{1/2}R^{-3/2}$.
		As~$\lvert T \rvert \leq CR^{d}D$
		and~$b \leq D \leq R$, we have
		\begin{equation*}
			D b^{1/2}R^{-3/2} = (D/R)^{3/2}(b/D)^{1/2} \leq (b/D)^{1/3}.
		\end{equation*}
		The contribution of~$\rho_{j}$ is at~most
		$o(a^{2}R^{d}) \lVert K \rVert_{1}$. Collecting these bounds yields
		\begin{equation*}
			\int_{T} \beta_{j}(\xi)^{2}(K*\mu)(X) \, dX
			\leq o(a^{2}R^{d}) + CR^{d} \left(R^{-1/9} + (b/D)^{1/3} \right).
		\end{equation*}
		We apply this inequality first to~$\mathcal{P}_{*}$ and then
		to~$\mathcal{P}_{y}$, integrating the latter estimate against
		$dy/y$ from~$1$
		to~$\alpha D$. Since
		\begin{equation*}
			\int_{1}^{\alpha D} \left(\frac{y}{D} \right)^{1/3} \frac{dy}{y}
			= 3 \left(\alpha^{1/3} - D^{-1/3} \right) \leq 3 \alpha^{1/3},
			\qquad R^{d} \ell R^{-1/9} = o(S),
		\end{equation*}
		we obtain the first~assertion. For the second, the bounds
		$\lvert DU \rvert \leq C/y$
		and~$\lvert T \rvert \leq CR^{d}D$ yield
		\begin{equation*}
			\int_{T} \beta_{j}(\xi)^{2} \int_{AD}^{\infty} \lvert DU \rvert^{2} \, dy \, dX
			\leq C \lvert T \rvert \int_{AD}^{\infty} \frac{dy}{y^{2}}
			\leq \frac{C R^{d}}{A}.
		\end{equation*}
	\end{proof}
	
	\begin{lemma}\label{lem:11-2}
		Under the hypotheses of~\textbf{\cref{lem:11-1}}, fix~$1 \leq i < m$.
		Suppose further that, in $L^{1}_{\mathrm{loc}}$,
		\begin{equation*}
			u(R \xi, Dw) \longrightarrow
			-e_{1} + \sum_{k = 1}^{m}e_{k} +
			\sum_{k = 1}^{m}e_{k} \operatorname{sgn}(w - f_{k}(\xi)),
			\qquad e_{k} = (-1)^{k - 1}e_{1}, \quad \lvert e_{1} \rvert = 1 ,
		\end{equation*}
		where $f_{1} \leq \cdots \leq f_{m}$ and
		$f_{i} \leq r - \delta < r + \delta \leq f_{i + 1}$
		on~$\{\beta > 0\}$. For
		$L \in C_{c}^{\infty}(r - \delta, r + \delta)$
		with~$L \geq 0$, $\int L = 1$, and
		$\eta \in C_{c}^{\infty}(\R^{d})$ we have
		\begin{align*}
			&\frac{1}{2S} \int_{T} \beta_{j}(\xi)^{2} \eta(\xi)L(w)
			\int_{0}^{\infty} (H^{2} - U_{y}^{2} - \lvert V \rvert^{2}) \, dy \, dX\\
			& \qquad \longrightarrow
			4c_{1, 1} \lambda \int_{\{\beta > 0\}} \beta^{2} \eta
			\sum_{k \leq i < l} \frac{(-1)^{k + l}}{f_{l} - f_{k}} \, d \xi .
		\end{align*}
	\end{lemma}
	
	\begin{proof}
		For~each interval $J \subset (0, \infty)$, define
		\begin{equation*}
			I_{j}(J) = \frac{1}{2S} \int_{T} \beta_{j}(\xi)^{2} \eta(\xi)L(w)
			\int_{J} (H^{2} - U_{y}^{2} - \lvert V \rvert^{2}) \, dy \, dX .
		\end{equation*}
		Since $H^{2} + U_{y}^{2} + \lvert V \rvert^{2} = \lvert DU \rvert^{2}$
		and~$R^{d}/S \leq 1$,~\textbf{\cref{lem:11-1}} yields
		\begin{equation*}
			\left\lvert I_{j}((0, \infty)) - I_{j}((\alpha D, AD)) \right\rvert 
			\leq o(1) + C_{\eta, L} \left(\alpha^{1/3} + \frac{1}{A} \right).
		\end{equation*}
		It remains to find the limit of $I_{j}((\alpha D, AD))$. Define
		$v_{j}(\xi, w) = u(R \xi, Dw)$ and~$\tau = y/D$.
		A~change of variables in the Poisson formula yields
		\begin{equation*}
			D \nabla_{X, y}U(R \xi, Dw, D \tau)
			= \int_{\R^{n}} \nabla_{Z, \tau}P_{\tau}(Z)
			v_{j}(\xi - aZ_{x}, w - Z_{t}) \, dZ .
		\end{equation*}
		For~$\alpha \leq \tau \leq A$ the kernels admit the integrable
		bound~$C_{\alpha, A}(1 + \lvert Z \rvert)^{-n - 1}$. By continuity of
		translations in~$L^{1}_{\mathrm{loc}}$ and dominated convergence, the
		right-hand side converges in~$L^{1}_{\mathrm{loc}}$ and is uniformly
		bounded. Integrating in~$Z_{x}$ eliminates the horizontal derivatives
		and leaves a~kernel expressed in terms
		of~$\tau/(\pi(\tau^{2} + Z_{t}^{2}))$. The limit is
		therefore~$(0, Q_{w}, Q_{\tau})$, where
		\begin{equation*}
			Q = -e_{1} + \sum_{k}e_{k} +
			\frac{2}{\pi} \sum_{k}e_{k} \arctan \frac{w - f_{k}}{\tau}.
		\end{equation*}
		Since $dX \, dy = R^{d}D^{2} \, d \xi \, dw \, d \tau$, squaring the
		rescaled derivatives leaves a~factor~$R^{d}/S$. On each~fixed
		interval~$[\alpha, A]$, uniform boundedness
		and~$L^{1}$ convergence yield $L^{1}$ convergence
		of the squares. We may also pass to the limit in the weights since
		$\lVert \beta_{j}^{2} - \beta^{2} \rVert_{1} \to 0$.
		Using~$R^{d}/S \to \lambda$, we obtain
		\begin{equation*}
			\lim_{j \to \infty}I_{j}((\alpha D, AD))
			= \frac{\lambda}{2} \int_{\R^{d}} \beta^{2} \eta
			\int_{\R} L(w) \int_{\alpha}^{A}(Q_{w}^{2} - Q_{\tau}^{2}) \, d \tau \, dw \, d \xi .
		\end{equation*}
		
		On $\{\beta > 0\} \times \operatorname{supp}L$
		write~$b_{k} = w - f_{k}$. Since
		$\operatorname{supp}L\Subset(r - \delta, r + \delta)$,
		the~$\lvert b_{k} \rvert$ are bounded~below by a~positive constant.
		In~particular,
		\begin{equation*}
			\lvert Q_{w} \rvert^{2} + \lvert Q_{\tau} \rvert^{2} \leq C_{m} \sum_{k}(\tau^{2} + b_{k}^{2})^{-1},
			\qquad \int_{0}^{\infty} \frac{d \tau}{\tau^{2} + b_{k}^{2}}
			= \frac{\pi}{2 \lvert b_{k} \rvert}.
		\end{equation*}
		Dominated convergence allows us to let $\alpha \downarrow 0$
		and~$A \to \infty$. We apply~\textbf{\cref{lem:8-2}}
		with~$p = 1$ at almost~every~$\xi$ for
		which~$\beta(\xi) > 0$. Since
		$e_{k} e_{l} = (-1)^{k + l}$
		and~$f_{i} < w < f_{i + 1}$ on the support
		of~$L$, we obtain
		\begin{equation*}
			\frac{1}{2} \int_{0}^{\infty}(Q_{w}^{2} - Q_{\tau}^{2}) \, d \tau
			= 4c_{1, 1} \sum_{k \leq i < l} \frac{(-1)^{k + l}}{f_{l} - f_{k}}.
		\end{equation*}
		The right-hand side is independent of~$w$.
		Since~$\int L = 1$, the result follows by multiplying both~sides by
		$\lambda \eta \beta^{2}L(w)$ and integrating
		in~$w$ and~$\xi$.
	\end{proof}
	
	\subsection{The equations for the partial sums}\label{subsec:11-2}
	To derive the equations for the heights $f_{i}$, we first consider
	their partial sums. Define~$\Phi_{0} = 0$,
	$\Phi_{i} = \sum_{k \leq i}f_{k}$,
	$E_{i} = \{f_{i} < f_{i + 1}\}$
	for~$1 \leq i < m$, and~$E_{m} = \R^{d}$. We claim
	that
	\begin{equation} \label{eqn:11-1}
		\Delta \Phi_{i} = C_{\lambda} P_{i}\ \textnormal{a.e. on }E_{i}, \qquad
		C_{\lambda} = \frac{4c_{1, 1} \lambda}{\sigma}, \quad
		P_{i} = \sum_{k \leq i < l} \frac{(-1)^{k + l}}{f_{l} - f_{k}}.
	\end{equation}
	Off $E_{i}$ we take~$P_{i} = 0$. The sum
	for~$i = m$ is empty, so $P_{m} = 0$.
	
	Fix a~ball $\Omega\Subset \R^{d}$ and a~test~function
	$\eta \in C_{c}^{\infty}(\Omega)$. For~$i < m$,
	fix~$r \in \R$ and~$\delta > 0$. Choose a~smooth
	nondecreasing function~$B$ with~$0 \leq B \leq 1$,
	$B(s) = 0$ for~$s \leq 2 \delta$
	and~$B(s) = 1$ for~$s \geq 3 \delta$.
	Let~$\chi_{0}$ be smooth, supported in a~larger ball, equal to~one
	on~$\Omega$ and taking values in~$[0, 1]$. Define
	the cutoffs $\beta_{j}$ and~$\beta$ by
	\begin{align*}
		\beta_{j} &= \chi_{0} \widehat{\theta}_{j} B(r - w_{j, i})B(w_{j, i + 1} - r),\\
		\beta &= \chi_{0} B(r - f_{i})B(f_{i + 1} - r).
	\end{align*}
	We have~$\beta_{j} \to \beta$ in~$L^{2}$ and
	$\lVert \beta_{j} \rVert_{H^{1}} \leq C$
	by~\eqref{eqn:10-12},~\eqref{eqn:10-13} and the construction of the cutoffs. To verify the
	hypotheses of~\textbf{\cref{lem:11-1}}, we need an error
	of~order~$o(a^{2}R^{d})$. Restricting to complete lists
	as~in~\textbf{Subsection~\ref{subsec:10-9}} yields only $o(R^{d})$. We
	therefore start with twice the measure of~\textbf{\cref{lem:9-2}} on a~larger box. Restrict
	the first variable to~$B_{C_{0}R}$ and the second to
	$\{\zeta_{j} = 1, \ \rho \leq 1\}$. For~some
	$\delta' > 0$, the sum of the unpaired part of the~trace and the part
	where~$\zeta_{j} < 1$ is bounded by
	$O(R^{d - \delta'}) + o(a^{2}R^{d}) = o(a^{2}R^{d})$.
	On~$\rho > 1$, including the case~$N_{t} = 0$, we
	have~$\lvert N_{x} \rvert^{2} \geq 1/2$. For~each
	fixed~$L$ and all sufficiently large~$j$, we
	have~$La < 1/\sqrt{2}$. Then, on this box,~\eqref{eqn:10-11} yields
	\begin{equation*}
		\limsup_{j} \frac{\mathcal{H}^{d}(\Sigma \cap \{\rho > 1\})}{a^{2}R^{d}}
		\leq 2\limsup_{j} R^{-d} \int_{\Sigma \cap \{\lvert N_{x} \rvert > La\}}
		\frac{\lvert N_{x} \rvert^{2}}{a^{2}} \, dS \leq C L^{-2/(d - 2)}.
	\end{equation*}
	Letting $L \to \infty$ yields the required bound on the discarded trace,
	including the factor of~two. By the area~formula, the projection of the remaining measure
	onto $\xi'$ is bounded by
	$2 \sqrt{2} R^{d} Q_{*}^{2} \, d \xi'$, since
	$\lvert N_{t} \rvert \geq 1/\sqrt{2}$ and all these roots lie inside the
	caps for large~$j$. On~$\{\beta_{j} > 0\}$ every
	paired root belongs to the selected list. Then none lies within
	$2 \delta$ of~$r$ in
	the~$w$ coordinate. This verifies the hypotheses
	of~\textbf{\cref{lem:11-1}}. Since~$\beta > 0$
	implies~$f_{i} < r - 2 \delta$ and
	$f_{i + 1} > r + 2 \delta$,~\eqref{eqn:10-16} allows us to
	apply~\textbf{\cref{lem:11-2}} as~well.
	
	Choose a~nonnegative $L_{0} \in C_{c}^{\infty}(r - \delta, r + \delta)$
	of integral one and define $k$ by
	$k(w) = \int_{w}^{\infty} L_{0}(s) \, ds$.
	For~$i = m$ take~$k = 1$ and
	$\beta_{j} = \beta = \chi_{0}$. Let~$\chi$ be
	a~smooth~cutoff supported in~$(-2, 2)$ and equal to~one
	on~$[-1, 1]$. Define the test~functions and the vector
	field~$\mathcal{J}_{j}$ by
	\begin{equation*}
		\psi(t) = \chi(t/R)k(t/D), \quad b_{j} = \eta \beta_{j}^{2}, \quad b = \eta \beta^{2}, \qquad
		\mathcal{J}_{j}(\xi) = \frac{1}{a \ell} \int_{\R \times (0, \infty)}
		\psi(t)(HV)(R \xi, t, y) \, dt \, dy .
	\end{equation*}
	By~\eqref{eqn:10-6} and~\eqref{eqn:10-14},
	\begin{equation*}
		\mathcal{J}_{j} \longrightarrow
		\mathcal{J} = -\sigma \sum_{l = 1}^{m} k(f_{l})Df_{l}
		\quad \textnormal{in distributions}.
	\end{equation*}
	Indeed, for~each~fixed smooth test~function in the base, the Lipschitz constant of the
	corresponding function of~$X$ is at~most
	$C/D \leq C \sqrt{\ell}/R$.
	
	\subsection{Divergence of the mixed term}\label{subsec:11-3}
	To pass to the limit in $\int \mathcal{J}_{j} \cdot Db_{j}$, we
	first~estimate $\operatorname{div}_{\xi} \mathcal{J}_{j}$. Using
	$D_{x}H = \partial_{t} V$ and~$Z = (V, aH)$ as~in
	the proof of~\textbf{\cref{prop:8-1}}, we obtain
	\begin{equation*}
		\operatorname{div}_{x}(HV) = \partial_{t} \lvert V \rvert^{2} - \mathscr{W},
		\qquad \mathscr{W} = V \cdot D_{x}H - H \operatorname{div}_{x}V,
		\qquad \lvert \mathscr{W} \rvert \leq \sqrt{d} \, a^{-1} \lvert Z \rvert \sqrt{\mathcal{A}_{Z}}.
	\end{equation*}
	Integration in~$t$ yields
	\begin{equation*}
		\operatorname{div}_{\xi} \mathcal{J}_{j}
		= -\frac{R}{a \ell} \int \bigl(\psi'\lvert V \rvert^{2} + \psi \mathscr{W} \bigr) \, dt \, dy.
	\end{equation*}
	Let~$E \subset \Omega$ be measurable.
	Since~$\lvert \psi' \rvert \leq C/D$, the integral over
	$E$ of the absolute value of the first~term is at~most
	$C \int_{E} C_{j}$. The Cauchy--Schwarz inequality bounds the
	corresponding integral for the second term by
	\begin{equation*}
		\frac{C R^{1 - d}}{a^{2} \ell}
		\left(S \int_{E} C_{j} \right)^{1/2}
		\left(\frac{S}{R^{2}} \right)^{1/2} \leq C \left(\int_{E} C_{j} \right)^{1/2}
	\end{equation*}
	where we have used~\eqref{eqn:10-7}. Both bounds hold in a~fixed larger box. It follows
	from~\textbf{Subsection~\ref{subsec:10-11}} that the divergences are uniformly integrable.
	For~each~$j$, the local boundedness
	of~$\mathcal{J}_{j}$ follows from the derivative estimates
	in~\textbf{Subsection~\ref{subsec:9-2}}. The distributional
	limit~$\mathcal{J}$ belongs to~$L^{2}(\Omega)$
	by~\eqref{eqn:10-13}. Moreover, $b_{j} \to b$ in~measure, and all these
	functions are uniformly bounded and supported in
	$\operatorname{supp} \eta$. The chain rule yields
	$b_{j}, b \in H^{1}(\Omega)$. We can therefore
	apply~\textbf{\cref{lem:5-6}} to obtain
	\begin{equation*}
		\int \mathcal{J}_{j} \cdot Db_{j} \longrightarrow
		\int \mathcal{J} \cdot Db = -\sigma \int D \Phi_{i} \cdot Db.
	\end{equation*}
	The last~equality uses the fact that~$Db = 0$ almost~everywhere
	on~$\{\beta = 0\}$. Where~$\beta > 0$ we
	have~$k(f_{l}) = 1$ for~$l \leq i$
	and~$k(f_{l}) = 0$ for~$l > i$.
	
	\subsection{The vertical term}\label{subsec:11-4}
	Take $\varphi = b_{j}(x/R) \psi(t)$ as the last component of the test
	vector field in~\eqref{eqn:9-6}, with all other components zero.
	This field belongs to $H^1_c$ since $b_j\in H^1_c$ and $\psi$ is smooth
	with compact support for fixed $j$. With
	$F = S/D = aR^{d - 1} \ell$ we obtain
	\begin{align*}
		\int \mathcal{J}_{j} \cdot Db_{j}
		&= \frac{1}{F} \int HV \cdot D_{x} \varphi \, dX \, dy\\
		&= \frac{1}{F} \int b_{j} \psi'\left[W(u) + \frac{1}{2}
		\int_{0}^{\infty}(\lvert V \rvert^{2} + U_{y}^{2} - H^{2}) \, dy \right] \, dX .
	\end{align*}
	For~$R \leq \lvert t \rvert \leq 2R$ above the support, confinement yields
	$\operatorname{dist}(X, \{u = 0\}) \geq cR$. By~\eqref{eqn:9-1},
	$h + W(u) \leq C/R^{2}$ in~$B_{cR/2}(X)$.
	For~$0 < y \leq R$, subtract $u(X)$ in the
	differentiated Poisson formula. The bound
	$\lvert \nabla_{Z, y}P_{y}(Z) \rvert \leq C(y + \lvert Z \rvert)^{-n - 1}$
	yields
	\begin{align*}
		\lvert DU(X, y) \rvert &\leq \frac{C}{R^{2}} \int_{0}^{cR/2}
		\frac{r^{n}}{(y + r)^{n + 1}} \, dr + C \int_{cR/2}^{\infty} r^{-2} \, dr\\
		&\leq C R^{-2} \log (1 + R/y) + C/R .
	\end{align*}
	Using $\int_{0}^{1} \log^{2} (1 + 1/v) \, dv < \infty$ and the
	estimate~$\lvert DU \rvert \leq C/y$ for heights above
	$R$, we obtain~$e(X) \leq C/R$. Hence the term
	containing $\chi'$ is bounded by
	\begin{equation*}
		\frac{C R^{d + 1}}{R F} \, \frac{1}{R}
		= \frac{C}{a \ell} \leq \frac{C}{\sqrt{\ell}} \longrightarrow 0 .
	\end{equation*}
	
	For~$i = m$ we have~$k = 1$, which
	yields~$\Delta \Phi_{m} = 0$. For~$i < m$ the
	derivative of~$k(t/D)$ is~$-L_{0}(w)/D$. On the
	support of this derivative, $\chi(t/R) = 1$ for~all sufficiently
	large~$j$. Since~$D \cdot F = S$, the remaining
	term is
	\begin{equation*}
		\frac{1}{2S} \int b_{j} L_{0}(w) \int_{0}^{\infty}
		(H^{2} - U_{y}^{2} - \lvert V \rvert^{2}) \, dy \, dX
		-\frac{1}{S} \int b_{j} L_{0}(w) W(u) \, dX .
	\end{equation*}
	By the first~estimate in~\textbf{\cref{lem:11-1}}, the limsup of the absolute value of the
	last~term is at~most $C \alpha^{1/3}$
	for~every~$0 < \alpha < 1$. Letting
	$\alpha \downarrow 0$ and applying~\textbf{\cref{lem:11-2}} to the
	first~term yields
	\begin{equation*}
		-\sigma \int D \Phi_{i} \cdot D(\eta \beta^{2})
		= 4c_{1, 1} \lambda \int \eta \beta^{2}P_{i} .
	\end{equation*}
	This identity holds also when~$\lambda = 0$. By~\eqref{eqn:10-13} we
	have $\Delta \Phi_{i} \in L^{1}_{\mathrm{loc}}$ and
	$D \Phi_{i} \in L^{2}_{\mathrm{loc}}$. We mollify
	$\eta \beta^{2}$ to obtain uniformly bounded smooth approximations.
	Integration by parts and passage to the limit yield
	\begin{equation*}
		\int_{\Omega} \eta \beta^{2}(\Delta \Phi_{i} - C_{\lambda} P_{i}) = 0 .
	\end{equation*}
	Both weighted terms are integrable. Varying $\eta$ yields
	$\Delta \Phi_{i} = C_{\lambda} P_{i}$ almost~everywhere on
	$\{\beta > 0\} \cap \Omega$.
	
	Now take~$r \in \mathbb{Q}$ and~$\delta = 1/N$
	with~$N = 2, 3, \ldots$. If
	$f_{i}(\xi) < f_{i + 1}(\xi)$ and both values are finite, choose
	a~rational $r$ between them and take~$N$ so large
	that
	\begin{equation*}
		3/N < \min \{r - f_{i}(\xi), \, f_{i + 1}(\xi) - r\}.
	\end{equation*}
	For this choice $\beta(\xi) = 1$ in~$\Omega$.
	Taking the union of the exceptional null sets over these countably many choices and
	a~countable exhaustion of the base proves~\eqref{eqn:11-1}.
	If~$\lambda > 0$, then~\eqref{eqn:10-17} implies that the gaps are
	positive almost~everywhere and $g_{i}^{-2} \in L^{1}_{\mathrm{loc}}$.
	Since~$p = 1$, we have
	$(f_{l} - f_{k})^{-p} \leq g_{i}^{-p} \leq 1 + g_{i}^{-p - 1}$
	for~$k \leq i < l$. Then the identities hold in distributions on the
	entire base. Subtracting the equation for~$\Phi_{i - 1}$ from that
	for~$\Phi_{i}$ cancels the terms with~$k < i < l$
	and yields
	\begin{equation*}
		\Delta f_{i} = C_{\lambda} \left[
		\sum_{l > i}(-1)^{i + l}(f_{l} - f_{i})^{-p}
		-\sum_{k < i}(-1)^{k + i}(f_{i} - f_{k})^{-p} \right].
	\end{equation*}
	If~$\lambda = 0$, then~\eqref{eqn:11-1} yields
	$\mathbf{1}_{E_{i}} \Delta \Phi_{i} = 0$
	for~every~$i$. We use the coincidence argument from the proof
	of~\textbf{\cref{prop:8-1}}, which requires only
	$W^{2, 1}_{\mathrm{loc}}$ regularity and the equations for the partial
	sums. Indeed, on a~maximal block $f_{a} = \cdots = f_{b}$, Sobolev
	locality yields
	\begin{equation*}
		(b - a + 1) \Delta f_{a} = \Delta \Phi_{b} - \Delta \Phi_{a - 1} = 0
		\quad \textnormal{almost everywhere}.
	\end{equation*}
	Hence all~$f_{k}$ are harmonic. The bound following~\eqref{eqn:10-15}
	and the interior estimate for the harmonic functions $Df_{k}$ yield, at
	every fixed~point,
	\begin{equation*}
		\lvert D^{2} f_{k} \rvert \leq C A^{-1 - d/2} \lVert Df_{k} \rVert_{L^{2}(B_{2A})}
		\leq C(1 + \log A)/A \longrightarrow 0 .
	\end{equation*}
	Then all the~$f_{k}$ are affine. As
	$f_{1} \leq \cdots \leq f_{m}$ throughout~$\R^{d}$,
	their gradients agree. By the first equality in~\eqref{eqn:10-15} the common gradient
	vanishes, contradicting the second equality when~$\lambda = 0$. Hence
	$\lambda > 0$.
	
	\subsection{Classification for the half-Laplacian}\label{subsec:11-5}
	\begin{proof}[Proof of~\textbf{\cref{thm:1-2}} for $s=1/2$]
		If~$u$ is constant, then~\textbf{\cref{lem:2-3}}
		yields~$u \equiv 1$ or~$u \equiv -1$.
		If~$u$ is nonconstant,~\textbf{\cref{lem:2-6}} allows us to translate
		so~that~$u(0) = 0$. By~\eqref{eqn:9-10}, the
		multiplicity~$m$ at~infinity is a~positive integer. It suffices to
		prove that~$m = 1$.
		
		Suppose to the contrary that~$m \geq 2$.
		By~\textbf{Sections~\ref{sec:10} and~\ref{sec:11}} we
		have~$\lambda > 0$, the height equations with
		$C = C_{\lambda} = 4c_{1, 1} \lambda/\sigma$, and the stability
		inequality~\eqref{eqn:10-17}. Since~$\sigma = 2/\pi$
		and~$c_{1, 1} = 1/\pi$, we have
		\begin{equation*}
			C = 2 \lambda, \qquad
			\frac{16c_{1, 1} \lambda}{m \sigma} = \frac{8 \lambda}{m} = \frac{4C}{m}.
		\end{equation*}
		Then the equations and stability inequality satisfy the hypotheses
		of~\textbf{\cref{lem:8-5}} with $p=1$ and $d=6$.
		That lemma excludes $m\geq2$. Hence $m=1$.
		By~\textbf{Subsection~\ref{subsec:9-7}} and~\textbf{Proposition~\ref{prop:9-1}},
		$u$ is a~layer.
	\end{proof}
	\section{Proof of \textup{\textbf{Theorem~\ref{thm:1-1}}}}\label{sec:12}
	We now prove~\textbf{\cref{thm:1-1}} for~$1/2 \leq s < 1$.
	Let~$U$ be a~solution of~\eqref{eqn:1-1} satisfying the hypotheses
	of~\textbf{\cref{thm:1-1}}. Write
	\begin{equation*}
		X = (x', t) \in \R^{7} \times \R, \qquad b_{8} = (0, \ldots, 0, 1), \qquad
		A_{n} = (-\Delta_{\R^{n}})^{p/2}.
	\end{equation*}
	To apply~\textbf{\cref{thm:1-2}}, we first show that the limits
	of~$U(x', t)$ as~$t \to \pm \infty$ are
	stable~solutions in~$\R^{7}$. If both~limits are constant, Savin's
	symmetry results apply directly. If at~least one limit is nonconstant, we show
	that~$U$ is a~global minimizer with an asymptotically flat zero~set.
	
	\subsection{Stability of the two limits}\label{subsec:12-1}
	
	\begin{lemma}\label{lem:12-1}
		Define $v^{\pm}$ and~$V^{\pm}$ by
		\begin{equation*}
			v^{\pm}(x') = \lim_{t \longrightarrow \pm \infty}U(x', t)
			\qquad \textnormal{and} \qquad V^{\pm}(x', t) = v^{\pm}(x').
		\end{equation*}
		Then
		\begin{equation*}
			-1 \leq V^{-} < U < V^{+} \leq 1.
		\end{equation*}
		Moreover, $v^{-}$ and~$v^{+}$ are bounded smooth
		stable~solutions in~$\R^{7}$, and~$V^{-}$
		and~$V^{+}$ satisfy the~same equation
		in~$\R^{8}$.
	\end{lemma}
	
	\begin{proof}
		By~\textbf{\cref{lem:2-3}}, $\lvert U \rvert \leq 1$ and all derivatives
		of~$U$ are bounded. Since~$\partial_{t}U > 0$,
		both~limits exist and
		\begin{equation*}
			V^{-}(X) \leq U(X - b_{8}) < U(X) < U(X + b_{8}) \leq V^{+}(X).
		\end{equation*}
		By~\textbf{\cref{lem:2-3}}, every sequence of translates
		$U(\cdot +\lambda b_{8})$ with
		$\lambda \to +\infty$ has a~subsequence converging smoothly on
		compact~sets to a~solution of the~same equation. By the definition
		of~$V^{+}$, this limit must equal~$V^{+}$.
		The~same argument as $\lambda \to -\infty$
		yields~$V^{-}$. Consequently,
		\begin{equation*}
			U(\cdot +\lambda b_{8}) \longrightarrow V^{\pm}
			\quad \textnormal{in }C^{k}_{\mathrm{loc}}(\R^{8})
			\quad \textnormal{as } \lambda \longrightarrow \pm \infty, \qquad k \geq 0.
		\end{equation*}
		
		We prove stability by a compact variation. By
		\cite[Corollary~1.4]{CabreErnetaFelipeNavarro2024}, on each ball $B$
		the increasing solution $U$ minimizes $\mathcal E(\cdot;B)$
		among continuous functions equal to $U$ on $B^c$ and lying
		between $V^-$ and $V^+$. Indeed, the primitive in that corollary
		is $-W\in C^3(\R)$ and $(-\Delta)^s U=(-W)'(U)$.
		The energy of $U$ on $B$ is finite since $U$ is bounded and Lipschitz
		and $\int_0^1 r^{1-p}\,dr+\int_1^\infty r^{-1-p}\,dr<\infty$.
		
		Let $\phi\in C_c^\infty(B)$ be real and write $E(v)=\mathcal E(v;B)$.
		By continuity and the preceding strict inequalities,
		\[
		\delta=\min_{\overline B}\min\{U-V^-,V^+-U\}>0 .
		\]
		If $0<\lvert h\rvert$ and $\lvert h\rvert\lVert\phi\rVert_\infty<\delta$,
		then both $U+h\phi$ and $U-h\phi$ are admissible. By~\eqref{eqn:2-4}
		and the formula for $W$,
		\begin{align*}
			0&\leq\frac{E(U+h\phi)+E(U-h\phi)-2E(U)}{h^2}\\
			&=\frac12\iint_{\R^8\times\R^8}
			K_8(X-Y)(\phi(X)-\phi(Y))^2\,dX\,dY\\
			&\quad+\int_B(3U^2-1)\phi^2\,dX+\frac{h^2}{2}\int_B\phi^4\,dX
			\longrightarrow Q_U(\phi).
		\end{align*}
		Since the ball is arbitrary, $U$ and all its translates are stable.
		By~\textbf{\cref{lem:2-3}} the limits $V^{\pm}$ are stable
		in~$\R^{8}$. Since
		$V^{\pm}(x', t) = v^{\pm}(x')$, another application
		of~\textbf{\cref{lem:2-3}} shows that~$v^{\pm}$ are stable
		in~$\R^{7}$.
	\end{proof}
	
	By~\textbf{\cref{thm:1-2}}, each of~$v^{-}$
	and~$v^{+}$ is either constant or a~layer. Since
	$-1 \leq V^{-} < U < V^{+} \leq 1$, a~constant
	lower~limit~$v^{-}$ must
	satisfy~$v^{-} \equiv -1$. Similarly, if~$v^{+}$
	is constant, then~$v^{+} \equiv 1$. For~each nonconstant
	limit,~\textbf{\cref{lem:2-5}} yields
	\begin{equation} \label{eqn:12-1}
		V^{\pm}(X) = q(\nu_{\pm} \cdot X - a_{\pm}), \qquad
		\lvert \nu_{\pm} \rvert = 1, \qquad \nu_{\pm} \cdot b_{8} = 0,
	\end{equation}
	where~$q$ is the increasing layer
	with~$q(0) = 0$. In all cases
	\begin{equation*}
		\inf_{\R^{8}} U = \inf_{\R^{7}}v^{-} = -1, \qquad
		\sup_{\R^{8}} U = \sup_{\R^{7}}v^{+} = 1.
	\end{equation*}
	
	\subsection{Minimality inherited from the two limits}\label{subsec:12-2}
	For the classical equation, Jerison and Monneau~\cite[Theorem~1.3]{JerisonMonneau2004} proved
	that a~bounded solution with $\partial_{x_{n}}u > 0$ is a~global
	minimizer if~and~only~if both~limits are global minimizers
	in~$\R^{n - 1}$. Here we need only the implication from the minimality
	of the limits to that of~$U$.
	
	Let~$\mathcal{E}_{8}$ denote the energy in~\eqref{eqn:2-1}
	for~$n = 8$. We call $f$ a~global minimizer if,
	for~every~ball~$B$ and every function~$g$
	satisfying $g = f$ in~$\R^{8} \setminus B$,
	\begin{equation*}
		\mathcal{E}_{8}(f; B) < \infty \qquad \textnormal{and} \qquad
		\mathcal{E}_{8}(f; B) \leq \mathcal{E}_{8}(g; B).
	\end{equation*}
	The~same comparison holds on any bounded open~set~$\Omega$. Indeed, if
	$\overline{\Omega} \subset B$ and~$g = f$
	on~$\Omega^{c}$, the integrals over
	$B \setminus \Omega$ and
	$\mathcal{Q}(B) \setminus \mathcal{Q}(\Omega)$ agree
	for~$f$ and~$g$.
	
	\begin{lemma}\label{lem:12-2}
		The solution~$U$ is a~global minimizer.
	\end{lemma}
	
	\begin{proof}
		Fix a~ball~$B$ and suppose~$f = U$
		in~$\R^{8} \setminus B$. Write
		$E(g) = \mathcal{E}_{8}(g; B)$. The boundedness
		of~$U$ and~$DU$
		implies~$E(U) < \infty$, so it suffices to
		consider~$E(f) < \infty$. For the truncation
		$T(r) = \max \{-1, \min \{r, 1\}\}$ we have
		\begin{equation*}
			\lvert T(r) - T(s) \rvert \leq \lvert r - s \rvert, \qquad W(T(r)) \leq W(r), \qquad T(U) = U.
		\end{equation*}
		Then $E(T(f)) \leq E(f)$, and we may assume
		that~$\lvert f \rvert \leq 1$.
		
		Suppose first that $f$ is continuous. As in the appendix
		of~\cite{GuiLi2020}, we compare $f$ with the two limits.
		By~\cite[Corollary~1.4]{CabreErnetaFelipeNavarro2024},
		$U$ minimizes $E$ between $V^-$ and $V^+$.
		The same corollary applies to each nonconstant $V^\pm$ after rotation.
		By~\eqref{eqn:12-1} it is increasing in direction $\nu_\pm$
		with limits $-1$ and $1$.
		A~constant~$V^{\pm}$ has zero energy.
		
		To compare $U$ with~$f$, define
		\begin{equation*}
			f_{1} = \max \{f, V^{-}\}, \qquad f_{2} = \min \{f_{1}, V^{+}\}.
		\end{equation*}
		Since~$V^{-} < U < V^{+}$, outside $B$ we have
		\begin{equation*}
			f_{1} = f_{2} = U, \qquad
			\min \{f, V^{-}\} = V^{-}, \qquad \max \{f_{1}, V^{+}\} = V^{+}.
		\end{equation*}
		By~\cite[Lemma~3.3]{GuiLi2020} and the minimality of~$V^{\pm}$,
		\begin{align*}
			E(f_{1}) - E(f) &\leq E(V^{-}) - E(\min \{f, V^{-}\}) \leq 0,\\
			E(f_{2}) - E(f_{1}) &\leq E(V^{+}) - E(\max \{f_{1}, V^{+}\}) \leq 0.
		\end{align*}
		Since $V^{-} \leq f_{2} \leq V^{+}$, it follows that
		$E(U) \leq E(f_{2}) \leq E(f)$.
		
		Now suppose only that~$f$ is measurable.
		Define~$w = f - U$. Since~$w = 0$ outside
		$B$, we have~$w \in L^{2}(\R^{8})$ and
		\begin{equation*}
			[w]_{s}^{2} := \iint_{\R^{8} \times \R^{8}}
			\frac{\lvert w(X) - w(Y) \rvert^{2}}{\lvert X - Y \rvert^{8 + p}} \, dX \, dY
			\leq \frac{8}{c_{8, p}} \bigl(E(f) + E(U) \bigr).
		\end{equation*}
		Choose a~ball~$B'$ with
		$\overline{B} \subset B'$. For a~standard mollifier
		$\rho_{\epsilon}$, define
		$w_{\epsilon} = \rho_{\epsilon}*w$ and
		$f_{\epsilon} = U + w_{\epsilon}$.
		Then~$w_{\epsilon} \to w$ in~$H^{s}(\R^{8})$,
		$\lvert f_{\epsilon} \rvert \leq 3$
		and~$f_{\epsilon} = U$ outside $B'$ for
		small~$\epsilon$. Applying the first~part of the proof
		to~$T(f_{\epsilon})$ yields
		\begin{equation*}
			\mathcal{E}_{8}(U; B') \leq \mathcal{E}_{8}(T(f_{\epsilon}); B')
			\leq \mathcal{E}_{8}(f_{\epsilon}; B').
		\end{equation*}
		Denote by~$K$ the first~term
		of~$\mathcal{E}_{8}$. The triangle inequality and the mean~value
		theorem yield
		\begin{align*}
			\bigl\lvert \sqrt{K(f_{\epsilon}; B')} - \sqrt{K(f; B')} \bigr\rvert 
			&\leq \tfrac{1}{2} \sqrt{c_{8, p}} \, [w_{\epsilon} - w]_{s},\\
			\int_{B'} \lvert W(f_{\epsilon}) - W(f) \rvert
			&\leq \max_{[-3, 3]} \lvert W' \rvert \, \lvert B' \rvert^{1/2} \lVert w_{\epsilon} - w \rVert_{2} .
		\end{align*}
		Since~$w_{\epsilon} \to w$ in~$H^{s}(\R^{8})$, we
		can let $\epsilon \downarrow 0$. Using~$f = U$
		outside $B$, we obtain
		\begin{equation*}
			0 \leq \mathcal{E}_{8}(f; B') - \mathcal{E}_{8}(U; B')
			= \mathcal{E}_{8}(f; B) - \mathcal{E}_{8}(U; B).
		\end{equation*}
		This completes the proof of~\textbf{\cref{lem:12-2}}.
	\end{proof}
	
	\subsection{The case in which the zero set lies in a half-space}\label{subsec:12-3}
	If either limit is a~layer,~\eqref{eqn:12-1} and~\textbf{\cref{lem:12-1}} imply that the
	solution has a~fixed sign in a half-space. We use the following lemma in~this~case.
	
	\begin{lemma}\label{lem:12-3}
		Let~$u$ be a~continuous global minimizer of~\eqref{eqn:2-1}
		in~dimension eight with~$\lvert u \rvert \leq 1$
		and~$u(0) = 0$. Suppose that for~some
		unit~vector~$a$ and some $b \in \R$,
		\begin{equation*}
			u(X) \leq 0 \qquad \textnormal{when }h(X) := a \cdot X < b .
		\end{equation*}
		Then there are~$\ell_{j} \to \infty$
		and~$\theta_{j} > 0$ with
		$\theta_{j}/\ell_{j} \to 0$ such~that
		\begin{equation} \label{eqn:12-2}
			\{u = 0\} \cap B_{\ell_{j}} \subset \{\lvert a \cdot X \rvert < \theta_{j}\}.
		\end{equation}
	\end{lemma}
	
	\begin{proof}
		We first express the energy in the normalization of Savin and
		Valdinoci~\cite{SavinValdinociDensity2011}. For~$c = c_{8, p}$, define
		\begin{equation*}
			\mathcal{K}(f; B) = \frac{1}{2} \iint_{\mathcal{Q}(B)}
			\frac{(f(X) - f(Y))^{2}}{\lvert X - Y \rvert^{8 + p}} \, dX \, dY, \qquad
			\widehat{W} = \frac{2}{c}W .
		\end{equation*}
		Then
		\begin{equation*}
			\frac{2}{c} \mathcal{E}_{8}(f; B) = \mathcal{K}(f; B) + \int_{B} \widehat{W}(f) \, dX.
		\end{equation*}
		Since $\widehat{W}(t) = (1 - t^{2})^{2}/(2c)$, we have
		\begin{equation*}
			\widehat{W} > 0 \quad \textnormal{in }(-1, 1), \qquad
			\widehat{W}(\pm 1) = \widehat{W}'(\pm 1) = 0, \qquad
			\widehat{W}''(\pm 1) = 4/c > 0 .
		\end{equation*}
		Then $\widehat{W}$ satisfies the hypotheses
		of~\cite{SavinValdinociDensity2011}.
		
		For $R>1$, write $u_R(X)=u(RX)$ and define the
		normalizing factor~$L_{p}(R)$ by
		\begin{align*}
			L_{p}(R) =
			\begin{cases}
				\log R, &p = 1,\\
				1, &1 < p < 2.
			\end{cases}
		\end{align*}
		Since $\mathcal{K}(u_{R}; B_{r}) = R^{p - 8} \mathcal{K}(u; B_{Rr})$
		and
		$\int_{B_{r}} \widehat{W}(u_{R}) \, dX = R^{-8} \int_{B_{Rr}} \widehat{W}(u) \, dX$,
		we obtain
		\begin{equation*}
			\frac{R^{1 - p} \mathcal{K}(u_{R}; B_{r}) + R \int_{B_{r}} \widehat{W}(u_{R}) \, dX}
			{L_{p}(R)}
			= \frac{2 \mathcal{E}_{8}(u; B_{Rr})}{cR^{7} L_{p}(R)} .
		\end{equation*}
		The left-hand side is the rescaled functional in~\cite[(1.2)]{SavinValdinociDensity2011}
		with~$\varepsilon = 1/R$. For~all~$1 \leq p < 2$
		the limiting functional is a~positive multiple of the classical perimeter.
		By~\cite[(1.4) and Corollary~1.7(i)--(ii)]{SavinValdinociDensity2011}, there exist a~sequence
		$R_{j} \to \infty$ and a~set~$E$ minimizing
		perimeter under compactly supported changes such~that
		\begin{equation*}
			u_{R_{j}} \longrightarrow 2 \mathbf{1}_{E} - 1
			\quad \textnormal{in }L^{1}_{\mathrm{loc}}(\R^{8}).
		\end{equation*}
		
		We next show that~$\partial E$ agrees with the hyperplane
		$\{h = 0\}$ near the~origin. We take as representative
		of~$E$ the set of its points of density one. Then
		\begin{equation*}
			\partial E = \{P:0 < \lvert E \cap B_{r}(P) \rvert < \lvert B_{r} \rvert \ \textnormal{for every }r > 0\}
			= \operatorname{supp} \lvert D \mathbf{1}_{E} \rvert.
		\end{equation*}
		The first equality follows from the density theorem. The second holds because
		$D \mathbf{1}_{E} = 0$ on a~ball
		if~and~only~if~$\mathbf{1}_{E}$ is almost~everywhere constant there.
		By~\cite[Corollary~1.7(iii)]{SavinValdinociDensity2011}, along the~same subsequence
		we have
		\begin{align*}
			d_{j} := \sup_{\substack{X \in B_{1}\\ \lvert u_{R_{j}}(X) \rvert \leq 1/2}}
			\operatorname{dist}(X, \partial E) \longrightarrow 0 .
		\end{align*}
		Since~$u_{R_{j}}(0) = 0$, it follows
		that~$0 \in \partial E$.
		
		For~each~compact subset $K$ of~$\{h < 0\}$ we
		have~$R_{j}\max_{K} h < b$ for~all sufficiently
		large~$j$. Hence $u_{R_{j}} \leq 0$ there and
		\begin{equation*}
			\lvert K \cap E \rvert \leq \int_{K} \lvert u_{R_{j}} - (2 \mathbf{1}_{E} - 1) \rvert \, dX \longrightarrow 0.
		\end{equation*}
		Since no point of~$\{h = 0\}$ can be a~point of density one
		of~$E$, we have~$E \subset H$,
		where~$H = \{h > 0\}$. Moreover,
		$0 \in \partial E \cap \partial H$.
		
		The half-space $H$ also minimizes perimeter. Indeed,
		if~$F$ agrees with~$H$ outside a~compact subset
		of a~ball~$B$, then
		\begin{equation*}
			\lvert D \mathbf{1}_{H} \rvert(B) = \int_{B} a \cdot D \mathbf{1}_{H}
			= \int_{B} a \cdot D \mathbf{1}_{F} \leq \lvert D \mathbf{1}_{F} \rvert(B).
		\end{equation*}
		The middle equality follows by testing
		$D(\mathbf{1}_{F} - \mathbf{1}_{H})$ against a~cutoff equal to~one near
		the support of the difference.
		
		The strong maximum principle for minimal boundaries~\cite[Section~9, (57)]{Miranda1997} yields
		a~radius~$0 < r < 1$ such~that
		\begin{equation*}
			\partial E \cap B_{r} = \partial H \cap B_{r} .
		\end{equation*}
		We may apply the principle to the complements because
		$H^{c} \subset E^{c}$ and~$0$ is a~regular point
		of~$\partial H$. This requires no regularity
		of~$\partial E$ at the~origin.
		
		For~all sufficiently large~$j$ we
		have~$d_{j} < r/2$. If~$X \in B_{r/2}$
		and~$u_{R_{j}}(X) = 0$, choose a~nearest
		point~$P \in \partial E$. Then
		\begin{equation*}
			\lvert P \rvert \leq \lvert X \rvert + d_{j} < r, \qquad a \cdot P = 0, \qquad
			\lvert a \cdot X \rvert = \lvert a \cdot (X - P) \rvert \leq d_{j}.
		\end{equation*}
		Returning to the original variables, define
		\begin{equation*}
			\ell_{j} = rR_{j}/2, \qquad \theta_{j} = R_{j}(d_{j} + 1/j).
		\end{equation*}
		Then~\eqref{eqn:12-2} holds and
		$\theta_{j}/\ell_{j} = 2(d_{j} + 1/j)/r \to 0$
		as~$j \to \infty$.
	\end{proof}
	
	\subsection{Conclusion of the proof}\label{subsec:12-4}
	\begin{proof}[Proof of~\textbf{\cref{thm:1-1}}]
		We use the pair formulation of Savin's theorems in~\cite{Savin2018Nonlocal}
		for~$1/2 < s < 1$ and in~\cite{SavinHalf}
		for~$s = 1/2$. In~both papers the kinetic term carries
		a~factor~$1/4$ in front of the integral with
		kernel~$\lvert X - Y \rvert^{-8 - p}$. The corresponding energy is
		$\mathcal{E}_{8}/c_{8, p}$ when the potential
		is~$W/c_{8, p}$. This potential satisfies the double-well hypotheses,
		and in this normalization the equation reads
		\begin{equation*}
			\operatorname{PV} \int_{\R^{8}}
			\frac{U(Y) - U(X)}{\lvert X - Y \rvert^{8 + p}} \, dY
			= -\frac{A_{8} U(X)}{c_{8, p}} = \frac{W'(U(X))}{c_{8, p}} .
		\end{equation*}
		
		By~\textbf{\cref{thm:1-2,lem:12-1}} there are two cases.
		
		\noindent\textbf{Case I.} Both $v^{-}$ and~$v^{+}$ are constants.
		
		In~this~case~$v^{-} \equiv -1$
		and~$v^{+} \equiv 1$.
		Since~$U \in C^{2}(\R^{8})$,
		$\lvert U \rvert \leq 1$ and~$\partial_{t} U > 0$,
		we can apply~\cite[Theorem~1.3]{Savin2018Nonlocal} for~$s > 1/2$
		and~\cite[Theorem~1.3]{SavinHalf} for~$s = 1/2$ to conclude
		that~$U$ is one-dimensional.
		
		\noindent\textbf{Case II.} At least one of~$v^{-}$ and~$v^{+}$ is nonconstant.
		
		Since~$\inf U = -1$ and~$\sup U = 1$,
		choose~$X_{0} \in \R^{8}$ with~$U(X_{0}) = 0$.
		If~$v^{+}$ is nonconstant,
		define~$u(X) = U(X + X_{0})$. As~$q$ is strictly
		increasing and~$q(0) = 0$,~\eqref{eqn:12-1} yields
		\begin{equation*}
			\nu_{+} \cdot X < a_{+}-\nu_{+} \cdot X_{0}
			\quad \Longrightarrow \quad u(X) < V^{+}(X + X_{0}) < 0.
		\end{equation*}
		If~$v^{-}$ is nonconstant,
		take~$u(X) = -U(X + X_{0})$. The~same argument yields
		\begin{equation*}
			-\nu_{-} \cdot X < -a_{-}+\nu_{-} \cdot X_{0}
			\quad \Longrightarrow \quad u(X) < -V^{-}(X + X_{0}) < 0.
		\end{equation*}
		By~\textbf{\cref{lem:12-2}}, $U$ is a~global minimizer. Translation and
		sign reversal preserve the energy, so $u$ is also a~global minimizer.
		By~\textbf{\cref{lem:12-3}} the zero~set of~$u$
		satisfies~\eqref{eqn:12-2}. Applying~\cite[Theorem~1.1]{Savin2018Nonlocal}
		for~$1/2 < s < 1$ and~\cite[Theorem~1.1]{SavinHalf}
		for~$s = 1/2$, we conclude that~$u$ is
		one-dimensional. Hence $U$ is one-dimensional as~well.
		
		In~either case, we can choose~$e \in \Sph^{7}$ and a~smooth
		function~$g$ such~that $U(X) = g(e \cdot X)$.
		Since
		\begin{equation*}
			0 < \partial_{t} U(X) = e_{8} g'(e \cdot X),
		\end{equation*}
		we may replace $e$ by~$-e$
		and~$g(r)$ by~$g(-r)$ if~necessary to arrange
		that~$e_{8} > 0$ and~$g' > 0$. By~\eqref{eqn:2-5}
		with~$n = 8$ and~$k = 1$, we
		have~$A_{1}g = g - g^{3}$. Since~$\inf U = -1$
		and~$\sup U = 1$, it follows that
		\begin{equation*}
			\lim_{r \longrightarrow -\infty}g(r) = -1 \qquad \textnormal{and} \qquad
			\lim_{r \longrightarrow +\infty}g(r) = 1.
		\end{equation*}
		There is therefore a~unique $a \in \R$
		such~that~$g(a) = 0$. By~\textbf{\cref{lem:2-5}},
		$g(r + a) = q(r)$ for~all~$r \in \R$. Hence
		\begin{equation*}
			U(X) = q(e \cdot X - a) \qquad \textnormal{for all }X \in \R^{8}.
		\end{equation*}
		This completes the proof of~\textbf{\cref{thm:1-1}}.
	\end{proof}
	
		\section*{Acknowledgments} 
	C. Gui, W. Yang and M. Zhao were supported by the National Natural Science Foundation of China (Grant No. 12531010). C. Gui was also supported by University of Macau research grants CPG2024-00016-FST, CPG202500032-FST, CPSRG20263-0002711-FST, MYRG-GRG2023- 00139-FST-UMDF, UMDF Professorial Fellowship of Mathematics, Macao SAR FDCT0003/2023/RIA1 and Macao SAR FDCT0024/2023/RIB1.  The research of Q. Li is supported by the National Natural Science Foundation of China (Grant Nos. 12522109 and 12471105) and the National Key R\&D Program of China
	(Grant No. 2022YFA1006900). The research of W. Yang is partially supported
	by National Key R\&D Program of China 2022YFA1006800, FDCT No. 0070/2024/RIA1, Multi-Year
	Research Grant No. MYRG-GRG2026-00034-FSC, MYRG-GRG202500051-FST and UMDF-TISF/2025/006/FST. M. Zhao was also supported by the Sichuan Province Science and Technology Program (Grant No. 2025ZYD0157).
	
	\begin{samepage}
		\noindent\textbf{Declaration of AI usage}
		The authors used ChatGPT 6.3 Astra to help explore the proof and check the proofs, draft and revise the text, and prepare the Latex source.
		
	\end{samepage}

\end{document}